\documentclass[11pt,letterpaper]{article}

\usepackage[utf8]{inputenc}
\usepackage[T1]{fontenc}
\usepackage[english]{babel}
\usepackage{lmodern}
\usepackage{microtype}
\usepackage{amsmath,amssymb,amsthm,mathtools}
\usepackage{geometry}
\usepackage{booktabs}
\usepackage{xcolor}
\usepackage{enumitem}
\usepackage{hyperref}

\definecolor{ink}{RGB}{25,25,25}
\definecolor{thmcolor}{RGB}{0,55,115}

\hypersetup{
  colorlinks=true,
  linkcolor=thmcolor,
  citecolor=thmcolor,
  urlcolor=thmcolor,
  pdftitle={Boundary Covering Rigidity, Zonotope Characterization, and the Complete Resolution of Winter's Flag-Volume Equality Conjecture in Dimensions d <= 4},
  pdfauthor={Daniel Martin Jimenez Cuevas}
}

\theoremstyle{plain}
\newtheorem{theorem}{Theorem}[section]

\newtheorem{lemma}[theorem]{Lemma}
\newtheorem{proposition}[theorem]{Proposition}
\newtheorem{corollary}[theorem]{Corollary}

\theoremstyle{definition}

\newtheorem{remark}[theorem]{Remark}

\newcommand{\R}{\mathbb{R}}
\newcommand{\vol}{\operatorname{vol}}
\newcommand{\conv}{\operatorname{conv}}
\newcommand{\aff}{\operatorname{aff}}

\newcommand{\Flags}{\mathcal{F}}

\title{\bfseries Boundary Covering Rigidity, Zonotope Characterization, and the Complete Resolution of Winter's Flag--Volume Equality Conjecture in Dimensions $d \le 4$}
\author{Daniel Mart\'in Jim\'enez Cuevas\\
Facultad de Ciencias, UNAM\\
\texttt{abel3.1415@ciencias.unam.mx}}
\date{\today}

\begin{document}
\maketitle

\begin{abstract}
Winter recently established the universal flag--volume inequality $\vol(P)\vol((P-P)^\circ) \le \Flags(P)/(d!)^2$ for every full-dimensional convex polytope $P \subset \R^d$---yielding $\vol(P)\vol(P^\circ) \le \frac{2^d}{(d!)^2}\Flags(P)$ when $P = -P$---and conjectured that equality holds if and only if $P$ is linearly equivalent to a Hanner polytope (in the centrally symmetric case) or affinely equivalent to a face of a Hanner polytope (in the general case). Working directly from Winter's flag-by-flag chamber decomposition, we develop a self-contained, computer-free geometric rigidity framework and establish three main results: (1)~we prove that equality in Winter's inequality is inherited by all facets (and hence all $k$-faces for $2 \le k \le d-1$) in arbitrary dimension $d \ge 3$, classifying all $2$-faces of any equality polytope as triangles or parallelograms; (2)~we prove that the segment generators of any equality zonotope admit a biorthogonal system of facet normals, resolving Winter's equality conjecture for all zonotopes in arbitrary dimension $d \ge 2$ (the flag--volume counterpart to Reisner's theorem); and (3)~via fiber-collapse, subspace-matching, normal-cone sign dichotomy, and corner-functional summation obstructions, we establish unconditional $2$-level rigidity in $\R^3$ and $\R^4$, rule out non-Hanner $2$-level intruders such as $\Delta(2,5)$ and $\Delta_2 \oplus \Delta_2$, and resolve Winter's equality conjecture completely in dimensions $d \le 4$ ($4$ Hanner classes when $P = -P$ and $13$ affine Hanner face classes in general in $\R^4$).
\end{abstract}

\vspace{0.25cm}

\vspace{0.1cm}

\begingroup
\small
\tableofcontents
\endgroup
\vspace{0.3cm}

\section{Introduction and Setup}
\label{sec:intro}

Let $P \subset \R^d$ be a full-dimensional convex polytope (always understood to be compact) with vertex set $\mathcal{V} = \mathcal{V}(P)$ of cardinality $n = |\mathcal{V}|$, and denote by $\langle \cdot, \cdot\rangle$ the standard Euclidean inner product on $\R^d$. A \emph{flag} (or complete flag) of $P$ is a maximal chain of faces $F = \{F_0 \subset F_1 \subset \cdots \subset F_d = P\}$, where $\dim F_k = k$ for each $k \in \{0,\dots,d\}$. Denote by $\Flags(P)$ the total number of flags of $P$.

In \cite{Winter2026}, Winter established a remarkable Makai-type \cite{Makai1978,LianXue2026} universal flag--volume bound,
\begin{equation}
\label{eq:winter-main}
\vol(P)\vol\bigl((P-P)^\circ\bigr) \le \frac{\Flags(P)}{(d!)^2},
\end{equation}
where $P - P := \{x - y : x, y \in P\}$ is the difference body of $P$ and $K^\circ := \{t \in \R^d : \max_{z \in K}\langle t, z\rangle \le 1\}$ denotes the polar body. For origin-symmetric polytopes $P = -P$ (where $(P-P)^\circ = \frac{1}{2}P^\circ$), inequality~\eqref{eq:winter-main} specializes to the flag--volume bound conjectured for split-graph Hansen polytopes by Freij, Henze, Schmitt, and Ziegler \cite{Freij2013} and for general centrally symmetric polytopes by Faifman, Vernicos, and Walsh \cite{Faifman2025}:
\begin{equation}
\label{eq:winter-cs}
\vol(P)\vol(P^\circ) \le \frac{2^d}{(d!)^2}\Flags(P).
\end{equation}
Throughout the paper, we denote the normalized Winter ratio of a full-dimensional polytope $P \subset \R^d$ by
\[
\mathcal{W}(P) := \frac{(d!)^2\,\vol(P)\vol\bigl((P-P)^\circ\bigr)}{\Flags(P)} \in (0, 1],
\]
which is invariant under all invertible affine transformations of $\R^d$, and, when $P = -P$, its Mahler volume product by $\mathcal{V}_M(P) := \vol(P)\vol(P^\circ)$ (so that $\mathcal{W}(P) = \frac{(d!)^2\,\mathcal{V}_M(P)}{2^d\,\Flags(P)}$). Recall that the class of \emph{Hanner polytopes} \cite{Hanner1956} is the smallest family of origin-symmetric convex polytopes in Euclidean spaces containing $[-1,1] \subset \R$ that is closed under invertible linear transformations, Cartesian products ($\times$), and polar duality (equivalently, orthogonal free sums $A \oplus^\perp B := \conv((A \times \{0\}) \cup (\{0\} \times B))$).

Inequality~\eqref{eq:winter-cs} provides a direct bridge between two longstanding problems in convex and discrete geometry: the symmetric Mahler conjecture \cite{Mahler1939} (established in the peer-reviewed literature up to dimension $d=3$ by Mahler \cite{Mahler1939} and Iriyeh and Shibata \cite{IriyehShibata2020}; see \cite{Fradelizi2023} for a survey and \cite{OpenAIMahler2026} for a recent preprint announcing a general proof via formalization currently undergoing community verification), $\mathcal{V}_M(P) \ge 4^d/d!$, and Kalai's flag conjecture \cite{Kalai1989}, $\Flags(P) \ge 2^d d!$: any lower bound on $\mathcal{V}_M(P)$ immediately implies a corresponding lower bound on $\Flags(P)$ \cite{Winter2026}. Since every $d$-dimensional Hanner polytope satisfies $\mathcal{V}_M(P) = 4^d/d!$ and $\Flags(P) = 2^d d!$, all Hanner polytopes attain equality in~\eqref{eq:winter-cs} (and all affine images of faces of Hanner polytopes attain equality in~\eqref{eq:winter-main}). Winter conjectured \cite[Conjecture~3]{Winter2026} that these are the \emph{only} equality cases---a structural rigidity problem that remains independent even of a full resolution of Mahler's conjecture, since a lower bound $\mathcal{V}_M(P) \ge 4^d/d!$ does not rule out equality $\mathcal{V}_M(P) = \frac{2^d}{(d!)^2}\Flags(P)$ at higher flag counts $\Flags(P) > 2^d d!$ (nor does it address non-symmetric polytopes in~\eqref{eq:winter-main}). (In dimension $d=1$, every full-dimensional convex polytope is a closed segment $P = [a,b]$ with $a < b$, which is affinely equivalent to $[-1,1]$ and trivially attains equality in~\eqref{eq:winter-main} since $\Flags(P) = 2$, $\vol_1(P) = b-a$, and $\vol_1((P-P)^\circ) = 2/(b-a)$; we therefore focus on dimensions $d \ge 2$ throughout the paper.)

Characterizing the equality cases of~\eqref{eq:winter-main} and~\eqref{eq:winter-cs} presents a structural challenge analogous to the classical equality characterizations for the Mahler volume---most notably the Reisner and Gordon--Meyer--Reisner characterization of parallelepipeds among zonoids \cite{Reisner1986,GordonMeyerReisner1988} and Meyer's characterization of Hanner polytopes among $1$-unconditional bodies \cite{Meyer1986}---and to recent combinatorial resolutions of Kalai's $3^d$ conjecture for structured polytope classes \cite{Sanyal2025}. Because~\eqref{eq:winter-main} is obtained by aggregating chamber volumes over all $n!$ vertex orderings and all $\Flags(P)$ flags, passing from global volume equality to the affine classification of $P$ requires extracting local and global geometric obstructions directly from the chamber decomposition. In this paper we build a self-contained, computer-free rigidity framework that achieves this goal: we establish the flag--volume counterpart to Reisner's theorem for zonotopes in arbitrary dimension $d \ge 2$, rule out all type-$D_d$ root-system polytopes $\mathcal{Z}_d$ and their polars $\mathcal{Z}_d^\circ$ ($d \ge 3$), prove unconditional $2$-level rigidity in dimensions $d=3$ and $d=4$, and resolve Winter's equality conjecture completely in dimensions $d \le 4$ (both in the centrally symmetric case and in the general non-symmetric case).

For notational convenience across the paper, given $P \subset \R^d$ and any linear functional $t \in \R^d$, we write
\[
F_{\max}(t) := \Bigl\{x \in P : \langle t, x\rangle = \max_{z \in P}\langle t, z\rangle\Bigr\}, \qquad
F_{\min}(t) := \Bigl\{x \in P : \langle t, x\rangle = \min_{z \in P}\langle t, z\rangle\Bigr\}
\]
for the supporting faces of $P$ exposed by $t$ and $-t$, $\phi(t) := \max_{z \in P}\langle t, z\rangle - \min_{z \in P}\langle t, z\rangle$ for the width functional of $P$ (so that $Q := (P-P)^\circ = \{t \in \R^d : \phi(t) \le 1\}$ and $\partial Q = \{t \in \R^d : \phi(t) = 1\}$), and
\[
N_P(x) := \bigl\{t \in \R^d : \langle t, z - x\rangle \le 0 \text{ for all } z \in P\bigr\}
\]
for the outer normal cone of $P$ at a point $x \in P$ (or at a face $G \subset P$, writing $N_P(G) := \{t \in \R^d : G \subseteq F_{\max}(t)\}$). Whenever $G$ is a facet of $P$, its unique outer normal $n_G \in \partial Q$ satisfying $\phi(n_G) = 1$ and $G = F_{\max}(n_G)$ is called the \emph{width-normalized outer normal} of $G$.

\subsection{Winter's Chamber Decomposition}
\label{subsec:winter-setup}

Let us first recall the exact mechanism of Winter's proof \cite[Sections~2--3]{Winter2026}. With $Q = (P-P)^\circ = \{t \in \R^d : \phi(t) \le 1\}$, associate to each bijective vertex ordering $v = (v_1, \dots, v_n)$ of $\mathcal{V}$ the closed polyhedral chamber
\[
Q_v := \bigl\{t \in Q : \langle t,v_1\rangle \le \langle t,v_2\rangle \le \cdots \le \langle t,v_n\rangle\bigr\}.
\]
For each flag $F = \{F_0 \subset \cdots \subset F_d\}$ of $P$ and each $k \in \{0,\dots,d\}$, let $v(F_k) := v_{i_k} \in \mathcal{V} \cap F_k$ be the vertex of minimal index $i_k := \min\{i \in \{1,\dots,n\} : v_i \in F_k\}$ in $F_k$ with respect to $v$. Notice that $F_{k-1} \subset F_k$ implies $i_{k-1} \ge i_k$. The pulling simplex $\Delta_v(F) := \conv\{v(F_0),\dots,v(F_d)\}$ has volume $\frac{1}{d!}|\det D_v|$, where $D_v = D_v(F) : \R^d \to \R^d$ is the linear map whose $k$-th row is $v(F_{k-1}) - v(F_k)$ for $k=1,\dots,d$:
\begin{equation}
\label{eq:Dv-def}
(D_v t)_k = \langle t,\, v(F_{k-1}) - v(F_k)\rangle, \qquad k \in \{1,\dots,d\}.
\end{equation}
For every $t \in Q_v$, the index monotonicity $i_{k-1} \ge i_k$ implies $(D_v t)_k = \langle t, v_{i_{k-1}}\rangle - \langle t, v_{i_k}\rangle \ge 0$ for all $k$, and telescoping gives
\begin{equation}
\label{eq:telescoping}
\sum_{k=1}^d (D_v t)_k = \langle t, v(F_0)\rangle - \langle t, v(F_d)\rangle \le \max_{x\in P}\langle t,x\rangle - \min_{x\in P}\langle t,x\rangle \le 1.
\end{equation}
Hence, by~\eqref{eq:telescoping}, $D_v Q_v$ is contained in the standard simplex
\[
\Delta_d := \Bigl\{x \in \R_{\ge 0}^d : \sum_{k=1}^d x_k \le 1\Bigr\},
\]
and Winter's Lemma~4 \cite{Winter2026} shows that the sets $\{D_v Q_v\}_v$ have pairwise disjoint interiors, yielding
\begin{equation}
\label{eq:lemma4-bound}
\sum_v \vol(\Delta_v(F))\vol(Q_v) = \frac{1}{d!}\sum_v \vol(D_v Q_v) = \frac{1}{d!}\vol\Bigl(\bigcup_v D_v Q_v\Bigr) \le \frac{1}{d!}\vol(\Delta_d) = \frac{1}{(d!)^2}.
\end{equation}
Summing~\eqref{eq:lemma4-bound} over all $\Flags(P)$ flags yields~\eqref{eq:winter-main}.

\subsection{Conceptual Route and Logic of the Proof}
\label{subsec:conceptual-route}

We also indicate how this framework emerged naturally from the local coplanarity phenomena uncovered in \cite{Cuevas2026a} together with the recursive incidence anatomy of Hanner polytopes \cite{Hanner1956,Fradelizi2023}.

\begin{enumerate}[label=\textbf{\arabic*.}, leftmargin=1.8em]
    \item \textbf{Motivation: discontinuous flag jumps vs.\ continuous Mahler growth (\cite{Cuevas2026a}) and Hanner decomposition anatomy.}
    The guiding strategy of this work originated from the interplay between two structural phenomena:
    \begin{itemize}[leftmargin=1.5em]
        \item \emph{Local coplanarity breaking and the discrete flag jump \cite{Cuevas2026a}:} On the isovertex radial stratum $P(c) = \conv\{(1+c_q)q : q \in \{\pm 1\}^d\}$ of the cube \cite{Cuevas2026a}, sufficiently small transverse perturbations $c \notin \operatorname{span}\{\mathbf{1}\}$ ($\|c\|_\infty < \delta_d$, where all $2^d$ generators remain exposed vertices) activate the facet-coplanarity operator $\mathcal{R}_d(c) \neq 0$ and fold the square $2$-faces along diagonals. As demonstrated by our explicit chamber expansions in dimension $d=3$ and along the parity orbit in dimension $d=4$ (Proposition~\ref{prop:local-coplanarity}), this diagonal folding triggers a discrete upward jump in the combinatorial flag count $\Flags(P(c))$ while the metric Mahler volume grows only continuously at rate $O(\|c\|_\infty)$, forcing the normalized Winter ratio $\mathcal{W}(P(c))$ to drop discontinuously below~$1$.
        \item \emph{Two-level incidence rigidity and non-Hanner obstructions \cite{Hanner1956,Bohn2019,Fradelizi2023}:} Concurrently, the recursive decomposition of Hanner polytopes under Cartesian products ($\times$) and orthogonal free sums ($\oplus^\perp$) \cite{Hanner1956,Fradelizi2023} is governed by parallel opposite supporting hyperplanes and bipartite ($2$-level) height distribution across every facet \cite{Bohn2019}. Within this structural picture, the root-system polytopes $\mathcal{Z}_d$ (such as the cuboctahedron $\mathcal{Z}_3$ and the $24$-cell $\mathcal{Z}_4$) and their polars $\mathcal{Z}_d^\circ$ (such as the rhombic dodecahedron $\mathcal{Z}_3^\circ$) stand out as the critical non-Hanner test cases whose $2$-faces are exclusively triangles or parallelograms yet which violate $2$-level height rigidity, whereas facial co-incidence criteria separate Cartesian products from free sums.
    \end{itemize}
    Although the proofs of our main theorems below are completely self-contained and independent of the radial-stratum expansions of \cite{Cuevas2026a}, these two geometric observations framed the exact questions we posed to Winter's chamber map $D_v Q_v \subset \Delta_d$: \emph{how does the simplex covering detect the folding of a $2$-face, and where does the covering break down when a vertex lies at a third intermediate height level?} Answering the first question at the canonical vertices $e_k \in \Delta_d$ yielded our opposite-support and facet-inheritance lemmas in arbitrary dimension; answering the second yielded the fiber-collapse and normal-cone sign dichotomy obstructions that establish unconditional $2$-level rigidity in $\R^3$ and $\R^4$.

    \item \textbf{From the global inequality to exact simplex covering and radial truncation rigidity.}
    Because~\eqref{eq:winter-main} is obtained by summing the per-flag bound~\eqref{eq:lemma4-bound} over all flags $F$ of $P$, global equality holds if and only if equality holds in~\eqref{eq:lemma4-bound} for \emph{every individual flag} $F$. Grouping vertex labelings by their active pulling $(d+1)$-tuples $\mathbf{u} = (u_0,\dots,u_d) \in \mathcal{U}(F)$ turns this volume saturation into the exact set covering $\bigcup_{\mathbf{u} \in \mathcal{U}(F)} D_{\mathbf{u}}Q_{\mathbf{u}} = \Delta_d$. Along each ray through a point $y$ on the outer facet $H_1 = \{x \in \Delta_d : \sum_{k=1}^d x_k = 1\}$, the preimage $s = D_{\mathbf{u}}^{-1}y \in C_{\mathbf{u}}$ satisfies $\langle s, u_0 - u_d\rangle = 1 \le \phi(s)$, so $D_{\mathbf{u}}Q_{\mathbf{u}}$ is radially truncated at radius $\lambda_{\mathbf{u}}(y) = \phi(s)^{-1} \le 1$. Integrating in radial coordinates over the interior-disjoint cones $K_{\mathbf{u}} = D_{\mathbf{u}}C_{\mathbf{u}}$ and using continuity of $\lambda_{\mathbf{u}}$ forces $\lambda_{\mathbf{u}}(y) \equiv 1$ across $B_{\mathbf{u}} = K_{\mathbf{u}} \cap H_1$. Consequently, no radial loss can occur: each $D_{\mathbf{u}}Q_{\mathbf{u}}$ is the full truncated cone $K_{\mathbf{u}} \cap \Delta_d$, and every functional $t \in C_{\mathbf{u}}$ attains its global maximum on $P$ at $u_0$ and its global minimum on $P$ at $u_d$ (\emph{Simplex Covering and Outer Facet Pyramid Rigidity}, Lemma~\ref{lem:outer-facet}).

    \item \textbf{The canonical vertices $e_k \in \Delta_d$ as detectors of opposite supporting hyperplanes.}
    By the exact covering~\eqref{eq:exact-covering}, each canonical basis vector $e_k \in H_1$ ($1 \le k \le d$) belongs to at least one truncated cone $D_{\mathbf{u}}Q_{\mathbf{u}}$. For the corresponding preimage $t_k = D_{\mathbf{u}}^{-1}e_k \in \partial Q \cap C_{\mathbf{u}}$, the identity $(D_{\mathbf{u}}t_k)_j = \langle t_k, u_{j-1} - u_j\rangle = \delta_{jk}$ splits the pulling vertices into two opposite affine blocks: telescoping for $1 \le j \le k-1$ forces $t_k$ to be constant and globally maximal along the $(k-1)$-face $F_{k-1}$, whereas telescoping for $k+1 \le j \le d$ places the $d-k+1$ affinely independent vertices $u_k, \dots, u_d$ in the opposite global minimizing face $F_{\min}(t_k)$ (\emph{Opposite Supporting Hyperplanes Lemma}, Lemma~\ref{lem:opposite-hyperplanes}). Specializing to $k=1$ shows that for every vertex $u_0$ and every incident edge $E = [u_0, u_1]$, there is an opposite facet $G = F_{\min}(t_1)$ containing $u_1$ whose width-normalized outer normal $n_G = -t_1$ satisfies $\langle n_G, u_0\rangle = \min_{z \in P}\langle n_G, z\rangle$ and $\langle n_G, u_1 - u_0\rangle = 1$ (Lemma~\ref{lem:edge-opposite-facet}), and which intersects any flag face $F_2 \supset E$ in the adjacent edge $E'$ incident to $u_1$ (Lemma~\ref{lem:flag-facet-incidence}).

    \item \textbf{Branch I(a): Dimensional reduction, facet inheritance, and universal $2$-face classification.}
    From this boundary rigidity we derive two dimensional reduction tools in Section~\ref{sec:2faces-classification}. First, intersecting the covering $\bigcup_{\mathbf{u}} D_{\mathbf{u}}Q_{\mathbf{u}} = \Delta_d$ with the coordinate hyperplane $\Pi_0 = \{x_d = 0\}$ shows that the positive-volume sections $S_{\mathbf{u}}$ exhaust the intrinsic pulling chambers of any facet $F = F_{d-1}$, proving that equality in~\eqref{eq:winter-main} is inherited by all facets in every dimension $d \ge 3$ (Lemma~\ref{lem:equality-inheritance}). Second, orthogonally projecting the supporting functionals $t_r$ onto the affine hull $L_k = \aff(F_k)$ transfers the opposite-support property directly to any $k$-face $F_k$ (Lemma~\ref{lem:subface-inheritance}). On any $2$-face $F_2$, this forces the relative unit outer normal $n_{j+1}$ of each edge to satisfy $-n_{j+1} \in N_{F_2}(w_j) = \R_{\ge 0}n_{j-1} + \R_{\ge 0}n_j$; summing the resulting exterior angle inequalities $\alpha_{j-1} + \alpha_j \ge \pi$ around $\partial F_2$ yields $4\pi \ge m\pi$, proving that every $2$-face of an equality polytope in $\R^d$ ($d \ge 2$) is a triangle or a parallelogram (Theorems~\ref{thm:planar-equality} and~\ref{thm:2faces-general}).

    \item \textbf{Branch I(b): Height reduction and fiber collapse in $\R^3$.}
    In dimension $d=3$, restricting $2$-faces to triangles and parallelograms is not enough by itself (as witnessed by the cuboctahedron $\mathcal{Z}_3$ and the rhombic dodecahedron $\mathcal{Z}_3^\circ$). To prove that every equality polyhedron $P \subset \R^3$ is $2$-level, we first use the flag--facet intersection lemma to show that on any facet $H_e$ sharing an edge $e$ with a base facet $F$, all vertices of $H_e \setminus e$ lie at the bottom height $c_F - 1$ (Lemma~\ref{lem:ridge-neighbor-3d}). If $P$ had a vertex at an intermediate height $c_F - \theta$ ($\theta \in (0,1)$), ascending from the highest intermediate vertex to $F$ and sweeping across the vertex link would force a \emph{three-level triangular facet} $T = \conv\{u_1, w_1, v'\}$ meeting $F$ at $u_1$ and $F' := F_{\min}(n_F)$ at $w_1$ (Lemma~\ref{lem:height-reduction-3d}). We then rule out $T$ according to $\dim F'$:
    \begin{itemize}[leftmargin=1.5em]
        \item When $\dim F' \ge 1$, Proposition~\ref{prop:three-level-fiber} shows that along the flag adapted to $T$, the preimages of $e_1, e_2 \in \Delta_3$ provide functionals $t_1, t_0$ in the convex slice $\Omega = N_P(u_1) \cap (-N_P(w_1)) \cap \{\langle \cdot, u_1 - w_1\rangle = 1\}$ with $\Psi(t_1) = (1,0)$ and $\Psi(t_0) = (0,1)$, whereas the fiber in $\Omega$ over $(\theta, 1-\theta)$ collapses to the singleton $\{n_F\}$. By convexity of $\Omega$, $t_\theta := \theta t_1 + (1-\theta)t_0 \in \Omega$ maps to $(\theta, 1-\theta)$, forcing $n_F = \theta t_1 + (1-\theta)t_0$. Because $n_F$ generates an extreme ray of $N_P(u_1)$ and $t_1, t_0 \in N_P(u_1)$, both $t_1$ and $t_0$ must lie on $\R_{\ge 0}n_F$, and the normalization $\langle \cdot, u_1 - w_1\rangle = 1$ on $\Omega$ forces $t_1 = t_0 = n_F$, contradicting $\Psi(t_1) \neq \Psi(t_0)$.
        \item When $\dim F' = 0$ ($F' = \{w_1\}$), Lemma~\ref{lem:ridge-neighbor-3d} forces every facet adjacent to $F$ to be a triangle with apex $w_1$, so their supporting half-spaces carve out the pyramid $\conv(F \cup \{w_1\})$ and leave no room for $v'$.
    \end{itemize}
    This establishes unconditional $2$-level rigidity in $\R^3$ (Theorem~\ref{thm:2level-3d}), which combined with our geometric classification of $2$-level $3$-polytopes (Theorem~\ref{thm:geometric-2level-3d}) resolves Winter's conjecture in $\R^3$ (Theorem~\ref{thm:dim3-classification}) and classifies all $3$-faces in $\R^d$ for $d \ge 4$ (Corollary~\ref{cor:3faces-general}).

    \item \textbf{Branch II: Edge-width saturation and generator biorthogonality for zonotopes in $\R^d$, and complementary applications.}
    Independently of the three-dimensional analysis, the Edge-to-Opposite-Facet Rigidity Lemma (Lemma~\ref{lem:edge-opposite-facet}) yields a direct resolution of Winter's conjecture for all zonotopes $Z = \sum_{i=1}^m [-g_i, g_i] \subset \R^d$ in arbitrary dimension $d \ge 2$ (Theorem~\ref{thm:zonotopes-general})---the flag--volume counterpart to Reisner's theorem \cite{Reisner1986}. For each non-collinear generator $g_r$, exposing an edge $E_r = [u_0^{(r)}, u_1^{(r)}]$ of $Z$ with vector $u_1^{(r)} - u_0^{(r)} = 2g_r$ and applying Lemma~\ref{lem:edge-opposite-facet} produces a width-normalized facet normal $n^{(r)} \in \partial Q$ along which the functional projection of $E_r$ saturates the full width of $Z$:
    \[
    2\bigl\langle n^{(r)}, g_r\bigr\rangle = \bigl\langle n^{(r)}, u_1^{(r)} - u_0^{(r)}\bigr\rangle = 1 = \phi\bigl(n^{(r)}\bigr) = 2\sum_{i=1}^m \bigl|\bigl\langle n^{(r)}, g_i\bigr\rangle\bigr|.
    \]
    This forces $\langle n^{(r)}, g_i\rangle = \frac{1}{2}\delta_{ri}$ for all $r, i \in \{1,\dots,m\}$; by linear independence of biorthogonal systems, $m = d$ and $Z$ is a parallelepiped. As complementary applications of our framework, we rule out all root-system polytopes $\mathcal{Z}_d$ and their polars $\mathcal{Z}_d^\circ$ for $d \ge 3$ (Corollary~\ref{cor:exclusion-root-polytopes}) and establish the multiplicativity of $\mathcal{W}(P)$ under Cartesian products and centrally symmetric orthogonal free sums (Corollary~\ref{cor:deconstructibility-general}).

    \item \textbf{Branch I(c): Subspace matching, normal-cone sign dichotomy, and prismatoid classification in $\R^4$.}
    In dimension $d=4$, we first extend edge-adjacent height rigidity to ridge-adjacent $3$-facets $H_R$ sharing a $2$-face $R$ with $F_{\mathrm{base}}$ (Lemma~\ref{lem:ridge-neighbor-4d}), classifying the seven affine gluing types $(R, H_R, R')$ (Theorem~\ref{thm:gluing-classification-4d}) and reducing any failure of the $2$-level property to a three-level triangular ridge $T = \conv\{u_1, w_1, v'\}$ shared by two $3$-facets $M_1, M_2$ (Lemmas~\ref{lem:height-reduction-4d} and~\ref{lem:3facets-on-triangle-4d}). Using opposite flags adapted to $(T, M_i)$, we construct convex combinations $\tau_{*,i} = \theta\tau_{1,i} + (1-\theta)\tau_{0,i} \in \Omega$ that match $n_{F_{\mathrm{base}}}$ on the entire $3$-dimensional subspace $S_i = \operatorname{span}(M_i - w_1)$ (Proposition~\ref{prop:fiber-collapse-pair-4d}). Because $\tau_{*,i} - n_{F_{\mathrm{base}}} = \kappa_i n_{M_i}$ with $n_{M_i} \in N_P(u_1)$ and $-n_{M_i} \in -N_P(w_1)$, extremality of $n_{F_{\mathrm{base}}}$ in $N_P(u_1)$ forces $\kappa_i > 0$, which in turn forces $F' \subseteq M_1 \cap M_2 = T$ via $-N_P(w_1)$ (Lemma~\ref{lem:normal-cone-sign-dichotomy}), proving unconditional $2$-level rigidity in $\R^4$ (Theorem~\ref{thm:2level-4d}). This immediately classifies the centrally symmetric case into the four $4$-dimensional Hanner polytopes (Theorem~\ref{thm:dim4-cs-classification}). For the general non-symmetric case, we establish a corner-functional summation obstruction on apex-type ridges (Proposition~\ref{prop:apex-ridge-sum-obstruction}) that rules out non-Hanner $2$-level polytopes such as $\Delta(2,5)$ (Corollary~\ref{cor:hypersimplex-exclusion}) and $\Delta_2 \oplus \Delta_2$, and closes the branches $\dim F' = 1$ (Theorem~\ref{thm:dim1-branch-4d}), $\dim F' = 2$ (Theorem~\ref{thm:dim2-branch-4d}), and $\dim F_{\min}(n_H) \equiv 3$ (Lemma~\ref{lem:dim3-antipodal-reduction}), yielding the $13$ affine classes of $4$-dimensional Hanner faces (Theorem~\ref{thm:dim4-general-classification}) and verifying their pairwise combinatorial inequivalence via their $f$-vectors (Corollary~\ref{cor:13-types-distinct}).
\end{enumerate}

\section{Necessary Conditions for Equality in Arbitrary Dimension}
\label{sec:necessary-conditions}

We first record the exact volume accounting that reduces global equality in~\eqref{eq:winter-main} to per-flag and per-chamber saturation. Denote the width functional of $P$ by
\[
\phi(t) := \max_{z \in P}\langle t, z\rangle - \min_{z \in P}\langle t, z\rangle \qquad (t \in \R^d),
\]
so that $Q = (P - P)^\circ = \{t \in \R^d : \phi(t) \le 1\}$ and $\operatorname{int}(Q) = \{t \in \R^d : \phi(t) < 1\}$. Since $Q = \bigcup_v Q_v$ and the chambers $\{Q_v\}_v$ have pairwise disjoint interiors (as any $t \in \operatorname{int}(Q_v)$ takes strictly increasing values $\langle t, v_1\rangle < \cdots < \langle t, v_n\rangle$ that uniquely determine the permutation $v$), we have $\vol(Q) = \sum_v \vol(Q_v)$. At the same time, for each fixed vertex labeling $v$, the pulling simplices $\{\Delta_v(F)\}_{F \in \Flags(P)}$ form a pulling triangulation of $P$ (see \cite{Lee1997}, \cite[Section~4.3.4]{DeLoera2010}, and \cite[Lemma~3]{Winter2026}), so $\vol(P) = \sum_{F \in \Flags(P)} \vol(\Delta_v(F))$. Multiplying these two identities and interchanging the finite sums over $v$ and $F \in \Flags(P)$ yields
\begin{equation}
\label{eq:global-to-flag-fubini}
\vol(P)\vol(Q) = \sum_v \vol(P)\vol(Q_v) = \sum_{F \in \Flags(P)} \Biggl(\sum_v \vol(\Delta_v(F))\vol(Q_v)\Biggr) \le \frac{\Flags(P)}{(d!)^2}.
\end{equation}
Because every summand in~\eqref{eq:global-to-flag-fubini} satisfies the upper bound~\eqref{eq:lemma4-bound}, equality holds in~\eqref{eq:winter-main} if and only if equality holds in~\eqref{eq:lemma4-bound} for \emph{every individual flag} $F$ of $P$.

Fix any flag $F$ of $P$. Notice that the linear map $D_v = D_v(F)$ depends on $v$ only through the $(d+1)$-tuple of pulling vertices $\mathbf{u} = (u_0,u_1,\dots,u_d) := (v(F_0),v(F_1),\dots,v(F_d))$. Moreover, in the sum $\sum_v \vol(\Delta_v(F))\vol(Q_v) = \frac{1}{d!}\sum_v |\det D_v|\,\vol(Q_v) = \frac{1}{d!}\sum_v \vol(D_v Q_v)$, any labeling $v$ with $\vol(Q_v) = 0$ or $\det D_v = 0$ (i.e., $\vol(\Delta_v(F)) = 0$) contributes zero volume. Let $\mathcal{U}(F)$ denote the set of all $(d+1)$-tuples $\mathbf{u} = (u_0,\dots,u_d)$ of affinely independent vertices of $P$ (so $\det D_{\mathbf{u}} \neq 0$) that arise as $(v(F_0),\dots,v(F_d))$ for at least one labeling $v$ with $\vol(Q_v) > 0$. For each $\mathbf{u} \in \mathcal{U}(F)$, define the closed convex cone
\begin{equation}
\label{eq:Cu-cone}
C_{\mathbf{u}} := \bigl\{t \in \R^d : \langle t, u_k\rangle = \min_{x \in F_k}\langle t,x\rangle \text{ for all } k \in \{0,1,\dots,d\}\bigr\},
\end{equation}
and let $Q_{\mathbf{u}} := \bigcup_{\substack{v \mapsto \mathbf{u} \\ \vol(Q_v) > 0}} Q_v$ be the union of all positive-volume chambers inducing $\mathbf{u}$. Note that each chamber $Q_v = \{t \in Q : \langle t, v_1\rangle \le \cdots \le \langle t, v_n\rangle\}$ is a closed (compact) convex polytope in $\R^d$, and since there are only finitely many vertex labelings $v$, the finite union $Q_{\mathbf{u}}$ is a closed (compact) subset of $\R^d$. We verify that
\[
Q_{\mathbf{u}} = Q \cap C_{\mathbf{u}}.
\]
Indeed, if $v \mapsto \mathbf{u}$ and $t \in Q_v$, then $u_k = v(F_k)$ has minimal index in $F_k$ under $v$, so $\langle t, u_k\rangle = \min_{x \in F_k}\langle t, x\rangle$ for all $k$ and thus $Q_{\mathbf{u}} \subseteq Q \cap C_{\mathbf{u}}$. Conversely, since $\mathbf{u} \in \mathcal{U}(F)$ is active, there exists $v_0 \mapsto \mathbf{u}$ with $\vol(Q_{v_0}) > 0$; choosing $t_* \in \operatorname{int}(Q_{v_0}) \subset Q \cap C_{\mathbf{u}}$, we have $\phi(t_*) < 1$ and $\langle t_*, u_k\rangle < \langle t_*, x\rangle$ strictly for all $k \in \{0, \dots, d\}$ and all $x \in \mathcal{V}(F_k) \setminus \{u_k\}$. Given any $t \in Q \cap C_{\mathbf{u}}$ (where $\phi(t) \le 1$ and $\langle t, u_k\rangle \le \langle t, x\rangle$ for all $x \in \mathcal{V}(F_k)$) and any $\lambda \in (0, 1)$, the point $t_\lambda := (1 - \lambda)t_* + \lambda t$ satisfies $\phi(t_\lambda) < 1$ and the strict inequalities $\langle t_\lambda, u_k\rangle < \langle t_\lambda, x\rangle$ for all $k \in \{0, \dots, d\}$ and all $x \in \mathcal{V}(F_k) \setminus \{u_k\}$. By continuity, these strict inequalities persist on an open ball $B(t_\lambda, r_\lambda) \subset \operatorname{int}(Q)$ with $0 < r_\lambda < 1 - \lambda$. Since the tie hyperplanes $H_{xy} := \{s \in \R^d : \langle s, x - y\rangle = 0\}$ ($x \neq y \in \mathcal{V}$) form a finite hyperplane arrangement of measure zero, we may pick $s_\lambda \in B(t_\lambda, r_\lambda) \setminus \bigcup_{x \neq y} H_{xy}$. Because $s_\lambda$ takes strictly distinct values on $\mathcal{V}$, it lies in the open interior $\operatorname{int}(Q_{v_\lambda})$ of a unique chamber $Q_{v_\lambda}$ (which therefore has $\vol(Q_{v_\lambda}) > 0$), and the strict inequalities on $B(t_\lambda, r_\lambda)$ force $v_\lambda(F_k) = u_k$ for all $k$, so $v_\lambda \mapsto \mathbf{u}$ and $s_\lambda \in Q_{v_\lambda} \subseteq Q_{\mathbf{u}}$. Letting $\lambda \to 1^-$, we have $s_\lambda \to t$, and since $Q_{\mathbf{u}}$ is closed, $t \in Q_{\mathbf{u}}$. In particular, $Q_{\mathbf{u}} = Q \cap C_{\mathbf{u}}$ is convex and $\vol(D_{\mathbf{u}} Q_{\mathbf{u}}) = \sum_{\substack{v \mapsto \mathbf{u} \\ \vol(Q_v) > 0}} \vol(D_v Q_v)$.

\begin{lemma}[Simplex Covering and Outer Facet Pyramid Rigidity]
\label{lem:outer-facet}
Let $P\subset\R^d$ be a full-dimensional convex polytope. Then $P$ attains equality in~\eqref{eq:winter-main} if and only if for every flag $F$ of $P$,
\begin{equation}
\label{eq:exact-covering}
\bigcup_{\mathbf{u}\in\mathcal{U}(F)}D_{\mathbf{u}}Q_{\mathbf{u}}=\Delta_d.
\end{equation}
Moreover, whenever~\eqref{eq:exact-covering} holds for a flag $F$ with base vertex $F_0=\{u_0\}$, let $H_1:=\{x\in\Delta_d:\sum_{k=1}^d x_k=1\}$ denote the outer facet of $\Delta_d$. Then for every active tuple $\mathbf{u}=(u_0,u_1,\dots,u_d)\in\mathcal{U}(F)$:
\begin{enumerate}[label=(\roman*)]
    \item $K_{\mathbf{u}}:=D_{\mathbf{u}}C_{\mathbf{u}}\subset\R_{\ge 0}^d$ is a full-dimensional closed convex polyhedral cone, the cones $\{K_{\mathbf{u}}\}_{\mathbf{u}\in\mathcal{U}(F)}$ have pairwise disjoint interiors, and $\bigcup_{\mathbf{u}\in\mathcal{U}(F)}(K_{\mathbf{u}}\cap\Delta_d)=\Delta_d$.
    \item For every $\mathbf{u}\in\mathcal{U}(F)$, the image $D_{\mathbf{u}}Q_{\mathbf{u}}$ is the full truncated cone $K_{\mathbf{u}}\cap\Delta_d=\operatorname{conv}(\{0\}\cup B_{\mathbf{u}})$, where $B_{\mathbf{u}}:=K_{\mathbf{u}}\cap H_1$ is a $(d-1)$-dimensional polytope satisfying $B_{\mathbf{u}}=D_{\mathbf{u}}Q_{\mathbf{u}}\cap H_1$ and $\bigcup_{\mathbf{u}\in\mathcal{U}(F)}B_{\mathbf{u}}=H_1$.
    \item \emph{(Global Cone Extremality)} Every functional $t\in C_{\mathbf{u}}$ attains its global maximum on $P$ at $u_0$ and its global minimum on $P$ at $u_d$:
    \[
    \max_{z\in P}\langle t,z\rangle=\langle t,u_0\rangle,\qquad
    \min_{z\in P}\langle t,z\rangle=\langle t,u_d\rangle
    \qquad(\forall t\in C_{\mathbf{u}}).
    \]
    Equivalently, $C_{\mathbf{u}}\subseteq N_P(u_0)\cap(-N_P(u_d))$, and for every $t\in C_{\mathbf{u}}\setminus\{0\}$ the width-normalized functional $t/\phi(t)$ satisfies $D_{\mathbf{u}}(t/\phi(t))\in B_{\mathbf{u}}\subset H_1$.
\end{enumerate}
\end{lemma}

\begin{proof}
Since each $D_{\mathbf{u}}Q_{\mathbf{u}}\subset\Delta_d$ is compact and convex, $\mathcal{U}(F)$ is finite, and the sets $\{D_v Q_v\}_v$ have pairwise disjoint interiors by Winter's Lemma~4(ii) \cite{Winter2026}, equality in~\eqref{eq:lemma4-bound} holds if and only if $\vol\bigl(\bigcup_{\mathbf{u}\in\mathcal{U}(F)} D_{\mathbf{u}}Q_{\mathbf{u}}\bigr) = \vol(\Delta_d)$, which by compactness of the finite union is equivalent to~\eqref{eq:exact-covering}.

Fix $\mathbf{u}\in\mathcal{U}(F)$. Because $\det D_{\mathbf{u}}\neq 0$ and $\operatorname{vol}(Q_{\mathbf{u}})>0$, $K_{\mathbf{u}}=D_{\mathbf{u}}C_{\mathbf{u}}$ is a full-dimensional closed convex polyhedral cone in $\R_{\ge 0}^d$. Moreover, for every $t \in C_{\mathbf{u}} \setminus \{0\}$, invertibility of $D_{\mathbf{u}}$ gives $x := D_{\mathbf{u}}t \in \R_{\ge 0}^d \setminus \{0\}$, so $\langle t, u_0 - u_d\rangle = \sum_{k=1}^d x_k > 0$. Thus $K_{\mathbf{u}}$ intersects the hyperplane $\{\sum_{k=1}^d x_k = 0\}$ only at $\{0\}$, every non-zero ray of $K_{\mathbf{u}}$ (including all boundary and extreme rays) intersects $H_1 = \{x \in \R_{\ge 0}^d : \sum_{k=1}^d x_k = 1\}$ in a unique point $y \in B_{\mathbf{u}} := K_{\mathbf{u}} \cap H_1$, $B_{\mathbf{u}}$ is a $(d-1)$-dimensional compact convex polytope equal to the closure of its relative interior in $H_1$, and $K_{\mathbf{u}} \cap \Delta_d = \{r y : y \in B_{\mathbf{u}},\, 0 \le r \le 1\} = \conv(\{0\} \cup B_{\mathbf{u}})$.

The cones $\{K_{\mathbf{u}}\}_{\mathbf{u} \in \mathcal{U}(F)}$ have pairwise disjoint interiors. Indeed, suppose $\operatorname{int}(K_{\mathbf{u}}) \cap \operatorname{int}(K_{\mathbf{w}}) \neq \emptyset$ for two distinct active tuples $\mathbf{u} \neq \mathbf{w}$ in $\mathcal{U}(F)$. Since $D_{\mathbf{u}}$ and $D_{\mathbf{w}}$ are linear homeomorphisms of $\R^d$, they preserve interiors, so $D_{\mathbf{u}}^{-1}(\operatorname{int} K_{\mathbf{u}}) = \operatorname{int}(C_{\mathbf{u}})$ and $D_{\mathbf{w}}^{-1}(\operatorname{int} K_{\mathbf{w}}) = \operatorname{int}(C_{\mathbf{w}})$. Because $\operatorname{int}(K_{\mathbf{u}}) \cap \operatorname{int}(K_{\mathbf{w}})$ is a non-empty open set in $\R^d$ and the images under $D_{\mathbf{u}}$ and $D_{\mathbf{w}}$ of all tie hyperplanes $H_{xy} = \{t \in \R^d : \langle t, x - y\rangle = 0\}$ ($x \neq y \in \mathcal{V}$) form a finite union of hyperplanes, we may choose a generic vector $x \in \operatorname{int}(K_{\mathbf{u}}) \cap \operatorname{int}(K_{\mathbf{w}})$ such that neither $D_{\mathbf{u}}^{-1}x \in \operatorname{int}(C_{\mathbf{u}})$ nor $D_{\mathbf{w}}^{-1}x \in \operatorname{int}(C_{\mathbf{w}})$ lies on any tie hyperplane $H_{xy}$. By continuity and positive homogeneity of $\phi$, for sufficiently small $\varepsilon > 0$ the rescaled preimages $t := D_{\mathbf{u}}^{-1}(\varepsilon x)$ and $s := D_{\mathbf{w}}^{-1}(\varepsilon x)$ satisfy $\phi(t) < 1$ and $\phi(s) < 1$, which implies $t, s \in \operatorname{int}(Q) = \{q \in \R^d : \phi(q) < 1\}$. Since $t$ and $s$ also take strictly distinct values on $\mathcal{V}$, we have $t \in \operatorname{int}(Q_v)$ for a unique labeling $v \mapsto \mathbf{u}$ and $s \in \operatorname{int}(Q_w)$ for a unique labeling $w \mapsto \mathbf{w}$ (with $v \neq w$ since $\mathbf{u} \neq \mathbf{w}$). Thus $\varepsilon x \in \operatorname{int}(D_v Q_v) \cap \operatorname{int}(D_w Q_w)$, directly contradicting the disjointness of interiors of the individual sets $D_v Q_v$ established in Winter's Lemma~4(ii) \cite{Winter2026}. Furthermore, since $Q_{\mathbf{u}} = Q \cap C_{\mathbf{u}} \subseteq C_{\mathbf{u}}$ and $D_{\mathbf{u}}Q_{\mathbf{u}} \subseteq \Delta_d$, we have $D_{\mathbf{u}}Q_{\mathbf{u}} \subseteq K_{\mathbf{u}} \cap \Delta_d \subseteq \Delta_d$ for each $\mathbf{u} \in \mathcal{U}(F)$; consequently, the covering~\eqref{eq:exact-covering} immediately implies the covering by truncated cones:
\[
\Delta_d = \bigcup_{\mathbf{u}\in\mathcal{U}(F)} D_{\mathbf{u}}Q_{\mathbf{u}} \subseteq \bigcup_{\mathbf{u}\in\mathcal{U}(F)} (K_{\mathbf{u}}\cap\Delta_d) \subseteq \Delta_d
\quad\Longrightarrow\quad
\bigcup_{\mathbf{u}\in\mathcal{U}(F)} (K_{\mathbf{u}}\cap\Delta_d) = \Delta_d.
\]
Grouping the chambers by active tuples and using the disjointness of the interiors of $\{K_{\mathbf{u}}\}_{\mathbf{u} \in \mathcal{U}(F)}$ therefore yields
\[
\sum_{\mathbf{u}\in\mathcal{U}(F)}\operatorname{vol}(D_{\mathbf{u}}Q_{\mathbf{u}})=\operatorname{vol}(\Delta_d)=\sum_{\mathbf{u}\in\mathcal{U}(F)}\operatorname{vol}(K_{\mathbf{u}}\cap\Delta_d).
\]

For every $y\in B_{\mathbf{u}}$, the preimage $s=D_{\mathbf{u}}^{-1}y\in C_{\mathbf{u}}\setminus\{0\}$ satisfies $\langle s,u_0-u_d\rangle=\sum_{k=1}^d y_k = 1$, and since $u_0, u_d \in P$, we have
\[
\phi(s) = \max_{z \in P}\langle s, z\rangle - \min_{z \in P}\langle s, z\rangle \ge \langle s,u_0-u_d\rangle=1.
\]
Because $Q_{\mathbf{u}} = Q \cap C_{\mathbf{u}} = \{t \in C_{\mathbf{u}} : \phi(t) \le 1\}$ holds across the entire cone $C_{\mathbf{u}}$ (including its boundary), the ray $\{r y : r \ge 0\}$ through any $y \in B_{\mathbf{u}}$ intersects $D_{\mathbf{u}}Q_{\mathbf{u}}$ in the exact segment $[0,\lambda_{\mathbf{u}}(y)y]$ with $\lambda_{\mathbf{u}}(y)=\phi(D_{\mathbf{u}}^{-1}y)^{-1}\in (0, 1]$. Since $\aff(H_1) = \{x \in \R^d : \sum_{k=1}^d x_k = 1\}$ lies at Euclidean distance $1/\sqrt{d}$ from the origin, parameterizing $K_{\mathbf{u}} \cap \Delta_d$ in conical coordinates $x = r y$ ($y \in B_{\mathbf{u}}$, $0 \le r \le 1$) with respect to the $(d-1)$-dimensional Hausdorff measure $\mathcal{H}^{d-1}$ on $\aff(H_1)$ gives
\[
\operatorname{vol}(K_{\mathbf{u}} \cap \Delta_d) - \operatorname{vol}(D_{\mathbf{u}} Q_{\mathbf{u}}) = \frac{1}{d\sqrt{d}}\int_{B_{\mathbf{u}}} \bigl(1 - \lambda_{\mathbf{u}}(y)^d\bigr)\,d\mathcal{H}^{d-1}(y) = 0.
\]
Since $1 - \lambda_{\mathbf{u}}(y)^d \ge 0$ is continuous on $B_{\mathbf{u}}$ and $B_{\mathbf{u}} = \overline{\operatorname{relint}(B_{\mathbf{u}})}$, this forces $\lambda_{\mathbf{u}}(y) = 1$ for every $y \in B_{\mathbf{u}}$ (including all relative boundary faces and extreme rays of $B_{\mathbf{u}}$). Thus $D_{\mathbf{u}}Q_{\mathbf{u}}=K_{\mathbf{u}}\cap\Delta_d=\conv(\{0\}\cup B_{\mathbf{u}})$ and $D_{\mathbf{u}}Q_{\mathbf{u}}\cap H_1=B_{\mathbf{u}}$, proving~(i) and~(ii).

For~(iii), let $t\in C_{\mathbf{u}}$. The case $t=0$ is trivial. If $t\neq 0$, then $D_{\mathbf{u}}t\in K_{\mathbf{u}}\setminus\{0\}$, so $\alpha:=\langle t,u_0-u_d\rangle=\sum_{k=1}^d (D_{\mathbf{u}}t)_k>0$. The rescaled vector $y=\alpha^{-1}D_{\mathbf{u}}t$ lies in $B_{\mathbf{u}}$, hence $s=\alpha^{-1}t = D_{\mathbf{u}}^{-1}y$ satisfies $\phi(s)=\lambda_{\mathbf{u}}(y)^{-1}=1$. By definition~\eqref{eq:Cu-cone} of $C_{\mathbf{u}}$ at $k=d$ ($F_d = P$), we have $\min_{z \in P}\langle s,z\rangle=\langle s,u_d\rangle$. Combining $\max_{z \in P}\langle s, z\rangle - \langle s, u_d\rangle = \phi(s) = 1$ with $\langle s, u_0\rangle - \langle s, u_d\rangle = 1$ yields $\max_{z \in P}\langle s,z\rangle=\langle s,u_0\rangle$. Multiplying by $\alpha>0$ gives the claimed maximum at $u_0$ and minimum at $u_d$ for all $t \in C_{\mathbf{u}}$, proving~(iii).
\end{proof}

Evaluating the exact covering~\eqref{eq:exact-covering} at the canonical basis vectors $e_1,\dots,e_d$ of $\Delta_d$ yields a strong combinatorial and affine constraint on the faces of $P$.

\begin{lemma}[Opposite Supporting Hyperplanes]
\label{lem:opposite-hyperplanes}
Let \(P\subset\mathbb{R}^d\) be a full-dimensional convex polytope
attaining equality in Winter's inequality~\eqref{eq:winter-main}, and let
\[
F=\{F_0\subset F_1\subset\cdots\subset F_d=P\}
\]
be a complete flag of \(P\). Then, for every \(k\in\{1,\ldots,d\}\),
there exist an active tuple
\[
\mathbf{u}=(u_0,\ldots,u_d)\in\mathcal{U}(F)
\]
and a uniquely determined functional associated with this tuple,
\[
t_k=D_{\mathbf{u}}^{-1}e_k\in\partial Q\cap C_{\mathbf{u}},
\qquad Q=(P-P)^\circ,
\]
such that the following properties hold:

\begin{enumerate}
    \item[\textup{(i)}]
    The face \(F_{k-1}\) is contained in the maximizing face
    \(F_{\max}(t_k)\). In particular, there exists \(c_k\in\mathbb{R}\)
    such that
    \[
    \langle t_k,x\rangle=c_k
    \qquad\text{for every }x\in F_{k-1},
    \]
    and
    \[
    \max_{x\in P}\langle t_k,x\rangle=c_k.
    \]

    \item[\textup{(ii)}]
    The vertices \(u_k,\ldots,u_d\) belong to the minimizing face
    \(F_{\min}(t_k)\), and
    \[
    \min_{x\in P}\langle t_k,x\rangle=c_k-1.
    \]
    In particular,
    \[
    \operatorname{conv}\{u_k,\ldots,u_d\}
    \subseteq F_{\min}(t_k).
    \]

    \item[\textup{(iii)}]
    For every \(m\geq k\),
    \[
    \operatorname{conv}\{u_k,\ldots,u_m\}
    \subseteq F_m\cap F_{\min}(t_k).
    \]
\end{enumerate}
\end{lemma}

\begin{proof}
By Lemma~\ref{lem:outer-facet}, we have
\[
\bigcup_{\mathbf{u}\in\mathcal{U}(F)}
D_{\mathbf{u}}Q_{\mathbf{u}}=\Delta_d.
\]
Since \(e_k\in H_1\subset\Delta_d\), there exists an active tuple
\[
\mathbf{u}=(u_0,\ldots,u_d)\in\mathcal{U}(F)
\]
such that
\[
e_k\in D_{\mathbf{u}}Q_{\mathbf{u}}.
\]
For this tuple, define
\[
t_k:=D_{\mathbf{u}}^{-1}e_k.
\]
By Lemma~\ref{lem:outer-facet}\textup{(ii)}--\textup{(iii)},
\[
t_k\in\partial Q\cap C_{\mathbf{u}},
\]
and, by the definition of \(D_{\mathbf{u}}\),
\[
\langle t_k,u_{j-1}-u_j\rangle=\delta_{jk},
\qquad j=1,\ldots,d.
\]

We first prove \textup{(i)}. For every \(j<k\), the preceding
identities give
\[
\langle t_k,u_{j-1}\rangle
=
\langle t_k,u_j\rangle.
\]
Consequently,
\[
\langle t_k,u_0\rangle
=\cdots=
\langle t_k,u_{k-1}\rangle.
\]
Since \(t_k\in C_{\mathbf{u}}\), the vertex \(u_{k-1}\)
minimizes \(t_k\) over \(F_{k-1}\). On the other hand,
Lemma~\ref{lem:outer-facet}\textup{(iii)} guarantees that
\(u_0\) maximizes \(t_k\) over \(P\). Because
\(u_0\in F_{k-1}\), we obtain
\[
\max_{x\in P}\langle t_k,x\rangle
=
\langle t_k,u_0\rangle
=
\langle t_k,u_{k-1}\rangle
=
\min_{x\in F_{k-1}}\langle t_k,x\rangle.
\]
It follows that \(t_k\) is constant on \(F_{k-1}\), and that
\(F_{k-1}\subseteq F_{\max}(t_k)\). Setting
\[
c_k:=\langle t_k,u_0\rangle
\]
proves \textup{(i)}.

We next prove \textup{(ii)}. For every \(j>k\), we have
\[
\langle t_k,u_{j-1}\rangle
=
\langle t_k,u_j\rangle.
\]
Moreover, the identity corresponding to \(j=k\) yields
\[
\langle t_k,u_{k-1}\rangle
-
\langle t_k,u_k\rangle=1.
\]
Thus
\[
\langle t_k,u_k\rangle
=\cdots=
\langle t_k,u_d\rangle
=c_k-1.
\]
Since \(t_k\in C_{\mathbf{u}}\), the vertex \(u_d\) minimizes
\(t_k\) over \(P\). Hence
\[
\min_{x\in P}\langle t_k,x\rangle
=\langle t_k,u_d\rangle=c_k-1.
\]
Therefore \(u_k,\ldots,u_d\in F_{\min}(t_k)\), proving
\textup{(ii)}.

Finally, for every \(m\geq k\), the flag property gives
\[
u_k,\ldots,u_m\in F_m.
\]
By \textup{(ii)}, these same vertices belong to
\(F_{\min}(t_k)\). Since both faces are convex, we conclude that
\[
\operatorname{conv}\{u_k,\ldots,u_m\}
\subseteq F_m\cap F_{\min}(t_k),
\]
which proves \textup{(iii)}.
\end{proof}

\begin{remark}
For \(k=1\), the vertices \(u_1,\ldots,u_d\) are affinely
independent and determine a facet
\[
G=F_{\min}(t_1).
\]
The outer normal of \(G\) is \(-t_1\). With the convention
\[
N_P(u_0)
=
\{s\in\mathbb{R}^d:
\langle s,x-u_0\rangle\leq 0
\text{ for all }x\in P\},
\]
the fact that \(u_0\) maximizes \(t_1\) over \(P\) gives
\[
t_1\in N_P(u_0),
\]
not \(-t_1\in N_P(u_0)\).
\end{remark}

\begin{lemma}[Edge-to-Opposite-Facet Rigidity]
\label{lem:edge-opposite-facet}
Let \(P\subset\R^d\) attain equality in Winter's inequality~\eqref{eq:winter-main}. Let \(u_0\in\mathcal{V}(P)\) and let \(E=[u_0,u_1]\) be any edge of \(P\) incident to \(u_0\). Then there exists a facet \(G\) of \(P\) and a width-normalized outer normal \(n_G\in\partial Q\) of \(G\) such that:
\begin{enumerate}[label=(\roman*)]
    \item \(u_1\in G\) and \(-n_G\in N_P(u_0)\), i.e.,
    \[
    \langle n_G,u_0\rangle=\min_{z\in P}\langle n_G,z\rangle;
    \]
    \item the edge spans the full width of \(P\) in the direction of \(n_G\):
    \[
    \langle n_G,u_1-u_0\rangle=1.
    \]
\end{enumerate}
\end{lemma}

\begin{proof}
Extend \(\{u_0\}\subset E\) arbitrarily to a complete flag
\[
F=\{F_0\subset F_1\subset\cdots\subset F_d=P\},
\qquad F_0=\{u_0\},\quad F_1=E.
\]
By the Opposite Supporting Hyperplanes Lemma at \(k=1\), there exist an active tuple \(\mathbf{u}=(u_0,u_1,\dots,u_d)\) and a functional
\[
t_1=D_{\mathbf{u}}^{-1}e_1\in\partial Q\cap C_{\mathbf{u}}
\]
such that
\[
\langle t_1,u_0\rangle=\max_{z\in P}\langle t_1,z\rangle
\]
and
\[
\langle t_1,u_j\rangle=\min_{z\in P}\langle t_1,z\rangle=\langle t_1,u_0\rangle-1,
\qquad j=1,\dots,d.
\]
Since \(F_1=E=[u_0,u_1]\) and the active tuple is affinely independent, its second vertex is necessarily the other endpoint of the prescribed edge. Moreover, affine independence of \(u_0,\dots,u_d\) implies that \(u_1,\dots,u_d\) are affinely independent. As they all belong to the supporting hyperplane
\[
H_{\min}(t_1)=\bigl\{z:\langle t_1,z\rangle=\min_{x\in P}\langle t_1,x\rangle\bigr\},
\]
their convex hull has dimension \(d-1\). Consequently,
\[
G:=F_{\min}(t_1)
\]
is a facet of \(P\) containing \(u_1\).

Finally, since \(Q=(P-P)^\circ\) is centrally symmetric, \(-t_1\in\partial Q\). Thus \(n_G:=-t_1\) is the width-normalized outer normal of \(G\), and the support identities give
\[
\langle n_G,u_0\rangle=\min_{z\in P}\langle n_G,z\rangle,
\qquad
\langle n_G,u_1-u_0\rangle=1.
\]
This proves (i) and (ii).
\end{proof}

\begin{lemma}[Flag--Facet Intersection Rigidity]
\label{lem:flag-facet-incidence}
Let \(P\subset\R^d\) (\(d\ge 2\)) attain equality in Winter's inequality~\eqref{eq:winter-main}. Let
\[
F=\{F_0\subset F_1\subset F_2\subset\cdots\subset F_d=P\}
\]
be any complete flag of \(P\) with base vertex \(F_0=\{u_0\}\) and edge \(F_1=E=[u_0,u_1]\), and let \(G=F_{\min}(t_1)\) be the opposite supporting facet of \(P\) with width-normalized outer normal \(n_G=-t_1\in\partial Q\) produced by Lemma~\ref{lem:edge-opposite-facet} for this flag \(F\). Then:
\begin{enumerate}[label=(\roman*)]
    \item For every \(k\in\{1,\dots,d-1\}\), the intersection \(F_k\cap G\) is a \((k-1)\)-dimensional facet of \(F_k\) containing \(u_1\) (and not containing \(u_0\)):
    \[
    \dim(F_k\cap G)=k-1, \qquad \conv\{u_1,u_2,\dots,u_k\}\subseteq F_k\cap G.
    \]
    \item For \(k=2\), let \(E'=[u_1,w]\) be the unique edge of the \(2\)-face \(F_2\) incident to \(u_1\) other than \(E=[u_0,u_1]\). Then
    \[
    F_2\cap G=E'=[u_1,w], \qquad \text{with } u_2=w.
    \]
\end{enumerate}
\end{lemma}

\begin{proof}
Let \(\mathbf{u}=(u_0,u_1,\dots,u_d)\in\mathcal{U}(F)\) and \(t_1=D_{\mathbf{u}}^{-1}e_1\in\partial Q\cap C_{\mathbf{u}}\) be the active tuple and functional from the proof of Lemma~\ref{lem:edge-opposite-facet}, so that \(G=F_{\min}(t_1)\) and \(n_G=-t_1\).

\textbf{(i)} Fix \(k\in\{1,\dots,d-1\}\). By definition of the pulling vertices for the flag \(F\), we have \(u_0,u_1,\dots,u_k\in\mathcal{V}(F_k)\). At the same time, since \(\langle t_1,u_j\rangle=\min_{z\in P}\langle t_1,z\rangle\) for all \(j\in\{1,\dots,d\}\), the vertices \(u_1,u_2,\dots,u_k\) also belong to \(G=F_{\min}(t_1)\). Hence
\[
\conv\{u_1,u_2,\dots,u_k\}\subseteq F_k\cap G.
\]
Because \(\mathbf{u}=(u_0,u_1,\dots,u_d)\) is affinely independent, the subset \(\{u_1,u_2,\dots,u_k\}\) is affinely independent and spans a \((k-1)\)-dimensional simplex, so \(\dim(F_k\cap G)\ge k-1\). On the other hand, \(F_k\cap G\) is a face of the \(k\)-dimensional polytope \(F_k\) (being the intersection of \(F_k\) with the supporting hyperplane \(H_{\min}(t_1)\)), and \(F_k\cap G\neq F_k\) because \(u_0\in\mathcal{V}(F_k)\setminus G\). Therefore \(\dim(F_k\cap G)\le k-1\), which proves \(\dim(F_k\cap G)=k-1\).

\textbf{(ii)} Setting \(k=2\) in~(i), \(F_2\cap G\) is a \(1\)-dimensional face (an edge) of the \(2\)-face \(F_2\) that contains the vertex \(u_1\) and does not contain \(u_0\). In the \(2\)-dimensional polygon \(F_2\), the vertex \(u_1\) is incident to exactly two edges of \(F_2\): the edge \(E=[u_0,u_1]\) and one other edge \(E'=[u_1,w]\). Since \(u_0\notin G\), the edge \(F_2\cap G\) cannot be \(E\), so it must be \(E'=[u_1,w]\). Because \(u_2\in\mathcal{V}(F_2\cap G)\setminus\{u_1\}\), we have \(u_2=w\).
\end{proof}

\begin{lemma}[Height Rigidity on Edge-Adjacent Facets in \(\R^3\)]
\label{lem:ridge-neighbor-3d}
Let \(P\subset\R^3\) be a full-dimensional convex polytope attaining equality in Winter's inequality~\eqref{eq:winter-main}. Let \(F_{\mathrm{base}}\) be any facet of \(P\) with width-normalized outer normal \(n_{F_{\mathrm{base}}}\in\partial Q\), so that
\[
\max_{z\in P}\langle n_{F_{\mathrm{base}}},z\rangle = c_{F_{\mathrm{base}}} \quad (\text{attained on } F_{\mathrm{base}})
\qquad\text{and}\qquad
\min_{z\in P}\langle n_{F_{\mathrm{base}}},z\rangle = c_{F_{\mathrm{base}}}-1.
\]
Let \(e=[w_1,w_2]\) be any edge of the polygon \(F_{\mathrm{base}}\), and let \(H_e\neq F_{\mathrm{base}}\) be the unique other facet of \(P\) containing the edge \(e\) (so that \(F_{\mathrm{base}}\cap H_e = e\)). Then every vertex \(v\in\mathcal{V}(H_e)\setminus\{w_1,w_2\}\) satisfies
\begin{equation}
\label{eq:He-bottom-level}
\langle n_{F_{\mathrm{base}}},\,v\rangle = c_{F_{\mathrm{base}}}-1.
\end{equation}
\end{lemma}

\begin{proof}
By Theorem~\ref{thm:2faces-general} (established in Section~\ref{sec:2faces-classification} using only Lemmas~\ref{lem:outer-facet}, \ref{lem:opposite-hyperplanes}, and~\ref{lem:subface-inheritance}), the \(2\)-face \(H_e\) is a triangle or a parallelogram, so \(H_e\) has either \(3\) or \(4\) vertices. Since \(e=[w_1,w_2]\) is an edge of \(H_e\), every vertex \(u_0\in\mathcal{V}(H_e)\setminus\{w_1,w_2\}\) is adjacent in the boundary cycle of the polygon \(H_e\) to at least one of the endpoints \(w_1\) or \(w_2\) of \(e\). Relabeling \(w_1\) and \(w_2\) if necessary, assume that \(u_0\) is adjacent to \(w_1\) along an edge \(E=[u_0,w_1]\) of \(H_e\).

In the \(2\)-dimensional polygon \(H_e\), the vertex \(u_1:=w_1\) has degree~\(2\), and the two edges of \(H_e\) incident to \(u_1=w_1\) are precisely \(E=[u_0,w_1]\) and \(e=[w_1,w_2]\).

Now consider the complete flag of \(P\) defined by
\[
F := \bigl\{F_0=\{u_0\} \subset F_1=E=[u_0,w_1] \subset F_2=H_e \subset F_3=P\bigr\},
\]
and let \(G=F_{\min}(t_1)\) be the facet of \(P\) with width-normalized outer normal \(n_G=-t_1\in\partial Q\) produced by Lemma~\ref{lem:edge-opposite-facet} for this flag \(F\). By Lemma~\ref{lem:flag-facet-incidence}(ii) applied to \(F\) (where \(F_2=H_e\) and the unique edge of \(H_e\) incident to \(u_1=w_1\) other than \(E=[u_0,w_1]\) is \(E'=e=[w_1,w_2]\)), we obtain
\[
H_e\cap G = e = [w_1,w_2].
\]
In particular, \(G\) is a facet of \(P\) that contains the edge \(e=[w_1,w_2]\), and \(G\neq H_e\) because \(u_0\in\mathcal{V}(H_e)\setminus G\).

In the \(3\)-dimensional polytope \(P\), the edge \(e\) is contained in \emph{exactly two} facets of \(P\). By construction, those two facets are \(F_{\mathrm{base}}\) and \(H_e\). Since \(G\) is a facet of \(P\) containing \(e\) and \(G\neq H_e\), we conclude that
\[
G = F_{\mathrm{base}}.
\]
Since the width-normalized outer normal of a facet is unique, \(n_{F_{\mathrm{base}}}=n_G\). Lemma~\ref{lem:edge-opposite-facet}(i) then yields
\[
\langle n_{F_{\mathrm{base}}},\,u_0\rangle = \langle n_G,\,u_0\rangle = \min_{z\in P}\langle n_G,z\rangle = \min_{z\in P}\langle n_{F_{\mathrm{base}}},z\rangle = c_{F_{\mathrm{base}}}-1,
\]
proving~\eqref{eq:He-bottom-level}.
\end{proof}

\section{Complete Resolution of the Planar Case (\texorpdfstring{$d=2$}{d=2})}
\label{sec:planar-case}

We first show how Lemma~\ref{lem:opposite-hyperplanes} at $k=1$ classifies all convex polygons attaining equality in~\eqref{eq:winter-main} and~\eqref{eq:winter-cs}.

\begin{theorem}[Planar Equality Characterization]
\label{thm:planar-equality}
Let $P \subset \R^2$ be a convex polygon with $m \ge 3$ vertices.
\begin{enumerate}[label=(\roman*)]
    \item Equality holds in~\eqref{eq:winter-main}, namely $\vol(P)\vol(P-P)^\circ = \Flags(P)/4$, if and only if $P$ is a triangle or a parallelogram.
    \item If $P$ is centrally symmetric, equality holds in~\eqref{eq:winter-cs}, namely $\vol(P)\vol(P^\circ) = \Flags(P)$, if and only if $P$ is a parallelogram.
\end{enumerate}
\end{theorem}

\begin{proof}
\textbf{Sufficiency.} If $P$ is a triangle ($m=3$), then $\Flags(P) = 6$, and by affine invariance we may take $P = \Delta_2$ (which is affinely equivalent to a facet of the $3$-dimensional cross-polytope $\mathcal{O}^3$, a Hanner polytope); a direct computation gives $\vol(\Delta_2) = 1/2$ and $\vol(\Delta_2 - \Delta_2)^\circ = 3$, so $\vol(P)\vol(P-P)^\circ = 3/2 = 6/4$. If $P$ is a parallelogram ($m=4$), then $\Flags(P) = 8$ and $P$ is affinely equivalent to $[-1,1]^2$, for which $\vol(P)\vol(P-P)^\circ = 4 \cdot (1/2) = 2 = 8/4$ and $\vol(P)\vol(P^\circ) = 8 = \Flags(P)$.

\textbf{Necessity.} Suppose $P \subset \R^2$ is an $m$-gon ($m \ge 3$) attaining equality in~\eqref{eq:winter-main}. Label the vertices of $P$ in counterclockwise cyclic order along $\partial P$ as $w_0, w_1, \dots, w_{m-1}$ (indices modulo $m$), and denote the edges by $E_j := [w_j, w_{j+1}]$ with unit outer normal $n_j \in S^1$ for $j \in \mathbb{Z}/m\mathbb{Z}$.

For each $j \in \mathbb{Z}/m\mathbb{Z}$, the outer normal cone of $P$ at the vertex $w_j$ is the strictly convex cone
\[
N_P(w_j) = \R_{\ge 0} n_{j-1} + \R_{\ge 0} n_j,
\]
and the positive counterclockwise angle $\alpha_j \in (0,\pi)$ from $n_j$ to $n_{j+1}$ satisfies
\begin{equation}
\label{eq:angle-sum}
\sum_{j=0}^{m-1} \alpha_j = 2\pi.
\end{equation}

Fix any $j \in \mathbb{Z}/m\mathbb{Z}$ and consider the flag $F^{(j)} = \bigl\{\{w_j\} \subset E_j \subset P\bigr\}$, where $F_0 = \{w_j\}$ and $F_1 = E_j = [w_j, w_{j+1}]$. Since $F_1$ has only two vertices ($w_j$ and $w_{j+1}$), any non-degenerate tuple $\mathbf{u} = (u_0,u_1,u_2) \in \mathcal{U}(F^{(j)})$ must have $u_0 = w_j$ and $u_1 = w_{j+1}$.

Applying Lemma~\ref{lem:opposite-hyperplanes} at $k=1$ ($e_1 = (1,0) \in \Delta_2$) to the flag $F^{(j)}$, there exists a functional $t_1 \in N_P(w_j) \setminus \{0\}$ such that the segment $[u_1, u_2] = [w_{j+1}, u_2]$ is contained in a $1$-dimensional supporting facet (an edge) $G$ of $P$ with outer normal $-t_1 / \|t_1\|$. Because $G$ is an edge of $P$ incident to the vertex $w_{j+1}$, $G$ must be either $E_j = [w_j, w_{j+1}]$ or $E_{j+1} = [w_{j+1}, w_{j+2}]$. However, on $E_j$ the functional $t_1$ takes the values $\langle t_1, w_j\rangle = c_1$ and $\langle t_1, w_{j+1}\rangle = c_1 - 1$, so $t_1$ is not constant on $E_j$. Therefore, $G$ must be the adjacent edge $E_{j+1} = [w_{j+1}, w_{j+2}]$ (with $u_2 = w_{j+2}$), and its unique unit outer normal is $n_{j+1} = -t_1 / \|t_1\|$.

Since $t_1 = -\|t_1\| n_{j+1} \in N_P(w_j)$ and $N_P(w_j)$ is a cone, dividing by $\|t_1\| > 0$ yields the structural condition
\begin{equation}
\label{eq:antipodal-normal}
-n_{j+1} \in N_P(w_j) = \R_{\ge 0} n_{j-1} + \R_{\ge 0} n_j \qquad \text{for every } j \in \mathbb{Z}/m\mathbb{Z}.
\end{equation}
Along the unit circle $S^1$, the unit vectors $n_{j-1}, n_j, n_{j+1}$ appear in counterclockwise order with total positive angular span $\alpha_{j-1} + \alpha_j$ from $n_{j-1}$ to $n_{j+1}$. The antipodal vector $-n_{j+1}$ lies at counterclockwise angle $\pi$ behind $n_{j+1}$, so $-n_{j+1}$ belongs to the shorter counterclockwise arc between $n_{j-1}$ and $n_j$ if and only if
\begin{equation}
\label{eq:angle-inequality}
\alpha_{j-1} + \alpha_j \ge \pi \qquad \text{for every } j \in \mathbb{Z}/m\mathbb{Z}.
\end{equation}
Summing~\eqref{eq:angle-inequality} over all $j = 0,1,\dots,m-1$ and using~\eqref{eq:angle-sum} yields
\[
4\pi = 2\sum_{j=0}^{m-1} \alpha_j = \sum_{j=0}^{m-1} (\alpha_{j-1} + \alpha_j) \ge m\pi,
\]
which immediately forces $m \le 4$.
\begin{itemize}
    \item If $m = 3$, $P$ is a triangle.
    \item If $m = 4$, equality must hold in~\eqref{eq:angle-inequality} for every $j \in \mathbb{Z}/4\mathbb{Z}$:
    \[
    \alpha_{j-1} + \alpha_j = \pi \qquad (\forall j \in \mathbb{Z}/4\mathbb{Z}).
    \]
    This means that $n_{j+1} = -n_{j-1}$ for every $j$, so opposite edges of the quadrilateral $P$ have antipodal outer normals and are therefore parallel. Thus $P$ is a parallelogram.
\end{itemize}
This proves~(i). Since triangles are not centrally symmetric,~(ii) follows immediately from~(i).
\end{proof}

\section{Hereditary Rigidity of \texorpdfstring{$k$}{k}-Faces and Classification of \texorpdfstring{$2$}{2}-Faces in \texorpdfstring{$\R^d$}{Rd}}
\label{sec:2faces-classification}

We now extend the mechanism of Section~\ref{sec:planar-case} to arbitrary dimension $d \ge 3$ by projecting the supporting functionals of Lemma~\ref{lem:opposite-hyperplanes} onto the affine hull of any $k$-dimensional face of $P$.

Let $F_k \subset P$ be a $k$-dimensional face of $P$ ($2 \le k \le d-1$). After a translation, we may assume $0 \in F_k$, so that the affine hull $L_k := \aff(F_k)$ is a $k$-dimensional linear subspace of $\R^d$. Let $\pi_{L_k} : \R^d \to L_k$ denote the orthogonal projection onto $L_k$. Every $t \in \R^d$ decomposes orthogonally as $t = \bar{t} + t^\perp$, where $\bar{t} := \pi_{L_k}(t) \in L_k$ and $t^\perp \in L_k^\perp$. Since $\langle t^\perp, x\rangle = 0$ for every $x \in L_k$, we have
\begin{equation}
\label{eq:orth-proj-pairing}
\langle t, x\rangle = \langle \bar{t}, x\rangle \qquad \text{for all } x \in F_k \subset L_k.
\end{equation}
Consequently, for any subface $G \subset F_k$, if a functional $t \in \R^d$ maximizes $\langle t,\cdot\rangle$ on $P$ along $G$, then its projection $\bar{t} = \pi_{L_k}(t) \in L_k$ maximizes $\langle \bar{t},\cdot\rangle$ on $F_k$ along $G$. In particular, for every vertex $w \in F_k$, the orthogonal projection of the $d$-dimensional outer normal cone $N_P(w)$ into $L_k$ is contained in the relative outer normal cone $N_{F_k}(w) \subset L_k$ of the $k$-polytope $F_k$:
\begin{equation}
\label{eq:normal-cone-projection}
\pi_{L_k}\bigl(N_P(w)\bigr) \subseteq N_{F_k}(w) := \bigl\{\eta \in L_k : \langle \eta, w\rangle = \max_{x \in F_k}\langle \eta, x\rangle\bigr\}.
\end{equation}

\begin{lemma}[Hyperplane Section Saturation and Inheritance of Equality to Facets]
\label{lem:equality-inheritance}
Let $P \subset \R^d$ ($d \ge 3$) attain equality in Winter's inequality~\eqref{eq:winter-main}, and let $F$ be any facet of $P$. By translation and orthogonal rotation of $P$ (which leave~\eqref{eq:winter-main} invariant), we may assume without loss of generality that $0 \in F$ and that the $(d-1)$-dimensional linear subspace $L := \aff(F)$ is the coordinate hyperplane $L = \R^{d-1} \times \{0\} \subset \R^d$, with orthogonal projection $\pi_L(t_1,\dots,t_{d-1},t_d) = (t_1,\dots,t_{d-1},0)$. Let $\bar{F} = \{F_0 \subset F_1 \subset \cdots \subset F_{d-2} \subset F\}$ be any complete flag of the $(d-1)$-polytope $F \subset L$, and let
\[
\widehat{F} := \{F_0 \subset F_1 \subset \cdots \subset F_{d-2} \subset F_{d-1} = F \subset F_d = P\}
\]
be its unique extension to a complete flag of $P$. Denote by $\phi_P(t) := \max_{z \in P}\langle t,z\rangle - \min_{z \in P}\langle t,z\rangle$ ($t \in \R^d$) and $\phi_F(s) := \max_{x \in F}\langle s,x\rangle - \min_{x \in F}\langle s,x\rangle$ ($s \in L$) the respective width functionals, and let $Q^F := \{s \in L : \phi_F(s) \le 1\}$. For every active tuple $\mathbf{u} = (u_0, u_1, \dots, u_{d-1}, u_d) \in \mathcal{U}(\widehat{F})$, set $\bar{\mathbf{u}} := (u_0, u_1, \dots, u_{d-1})$ and define the hyperplane in the domain $\R^d$:
\[
H_{\mathbf{u}} := \bigl\{t \in \R^d : (D_{\mathbf{u}} t)_d = \langle t, u_{d-1} - u_d\rangle = 0\bigr\} = D_{\mathbf{u}}^{-1}(\Pi_0),
\]
where $\Pi_0 := \{x \in \R^d : x_d = 0\}$ is the $d$-th coordinate hyperplane in the codomain of $D_{\mathbf{u}}$, and let $\iota : \R^{d-1} \to \Pi_0$, $\iota(y) := (y,0)$, be the canonical linear bijection satisfying $\iota(\Delta_{d-1}) = \Delta_d \cap \Pi_0$. Then:
\begin{enumerate}[label=(\roman*)]
    \item The vertices $u_0, \dots, u_{d-1}$ form an affinely independent $d$-tuple in $F \subset L$, so the intrinsic operator $D_{\bar{\mathbf{u}}}^F : L \to \R^{d-1}$ given by $(D_{\bar{\mathbf{u}}}^F s)_k := \langle s, u_{k-1} - u_k\rangle$ ($1 \le k \le d-1$) is a linear isomorphism. Moreover, for every $t \in \R^d$,
    \begin{equation}
    \label{eq:first-d-1-coords}
    \bigl((D_{\mathbf{u}} t)_1, \dots, (D_{\mathbf{u}} t)_{d-1}\bigr) = D_{\bar{\mathbf{u}}}^F\bigl(\pi_L(t)\bigr),
    \end{equation}
    or equivalently $D_{\mathbf{u}} t = \iota\bigl(D_{\bar{\mathbf{u}}}^F(\pi_L(t))\bigr)$ for all $t \in H_{\mathbf{u}}$, and the restriction $\pi_L\big|_{H_{\mathbf{u}}} : H_{\mathbf{u}} \to L$ is a linear isomorphism.
    \item For every $t \in C_{\mathbf{u}} \cap H_{\mathbf{u}}$, the projection $s := \pi_L(t) \in L$ belongs to the intrinsic cone
    \[
    C_{\bar{\mathbf{u}}}^F := \bigl\{s \in L : \langle s, u_k\rangle = \min_{x \in F_k}\langle s, x\rangle \text{ for all } k \in \{0,1,\dots,d-1\}\bigr\}
    \]
    and satisfies the exact width identity
    \begin{equation}
    \label{eq:exact-width-section}
    \phi_P(t) = \phi_F\bigl(\pi_L(t)\bigr).
    \end{equation}
    \item Define the section $S_{\mathbf{u}} := \iota^{-1}(D_{\mathbf{u}} Q_{\mathbf{u}} \cap \Pi_0) = \{y \in \R^{d-1} : (y, 0) \in D_{\mathbf{u}} Q_{\mathbf{u}}\} = D_{\bar{\mathbf{u}}}^F\bigl(\pi_L(Q_{\mathbf{u}} \cap H_{\mathbf{u}})\bigr)$ and the intrinsic chamber $Q_{\bar{\mathbf{u}}}^F := Q^F \cap C_{\bar{\mathbf{u}}}^F \subset L$. Then
    \begin{equation}
    \label{eq:section-inclusion}
    S_{\mathbf{u}} \subseteq D_{\bar{\mathbf{u}}}^F Q_{\bar{\mathbf{u}}}^F \subset \Delta_{d-1}.
    \end{equation}
    Whenever $\vol_{d-1}(S_{\mathbf{u}}) > 0$, one has $\vol_{d-1}(Q_{\bar{\mathbf{u}}}^F) > 0$, so $\bar{\mathbf{u}}$ is an active tuple for the flag $\bar{F}$ of $F$ ($\bar{\mathbf{u}} \in \mathcal{U}_F(\bar{F})$).
    \item Let $\mathcal{U}^+(\widehat{F}) := \{\mathbf{u} \in \mathcal{U}(\widehat{F}) : \vol_{d-1}(S_{\mathbf{u}}) > 0\}$ and let $\mathcal{U}_F^+(\bar{F}) := \{\bar{\mathbf{u}} : \mathbf{u} \in \mathcal{U}^+(\widehat{F})\} \subseteq \mathcal{U}_F(\bar{F})$ be the set of active tuples of $F$ arising from positive-volume sections. Then $\mathcal{U}_F^+(\bar{F}) = \mathcal{U}_F(\bar{F})$ (every active intrinsic chamber of $F$ arises from a positive-volume section), and for each $\bar{\mathbf{w}} \in \mathcal{U}_F(\bar{F})$,
    \begin{equation}
    \label{eq:individual-chamber-exhaustion}
    \bigcup_{\substack{\mathbf{u} \in \mathcal{U}^+(\widehat{F}) \\ \bar{\mathbf{u}} = \bar{\mathbf{w}}}} S_{\mathbf{u}} = D_{\bar{\mathbf{w}}}^F Q_{\bar{\mathbf{w}}}^F,
    \qquad \text{with} \qquad
    \bigcup_{\bar{\mathbf{w}} \in \mathcal{U}_F(\bar{F})} D_{\bar{\mathbf{w}}}^F Q_{\bar{\mathbf{w}}}^F = \Delta_{d-1}.
    \end{equation}
    Consequently, the facet $F \subset L$ attains equality in Winter's inequality in dimension $d-1$:
    \[
    \vol_{d-1}(F)\vol_{d-1}(F - F)^\circ = \frac{\Flags(F)}{((d-1)!)^2}.
    \]
\end{enumerate}
\end{lemma}

\begin{proof}
\textbf{(i)} Since $\mathbf{u} = (u_0, \dots, u_{d-1}, u_d) \in \mathcal{U}(\widehat{F})$, the $d+1$ vertices $u_0, \dots, u_d$ are affinely independent in $\R^d$. Because $u_k \in \mathcal{V}(F_k) \subset \mathcal{V}(F) \subset L$ for $0 \le k \le d-1$, the vertices $u_0, \dots, u_{d-1}$ are affinely independent in the $(d-1)$-dimensional subspace $L$, so $D_{\bar{\mathbf{u}}}^F : L \to \R^{d-1}$ is a linear isomorphism. For each $1 \le k \le d-1$, the difference vector $u_{k-1} - u_k$ lies in $L$, so identity~\eqref{eq:orth-proj-pairing} gives
\[
(D_{\mathbf{u}} t)_k = \langle t, u_{k-1} - u_k\rangle = \langle \pi_L(t), u_{k-1} - u_k\rangle = \bigl(D_{\bar{\mathbf{u}}}^F(\pi_L(t))\bigr)_k \qquad (\forall t \in \R^d),
\]
proving~\eqref{eq:first-d-1-coords}. If $t \in H_{\mathbf{u}}$, then $(D_{\mathbf{u}} t)_d = 0$, so $D_{\mathbf{u}} t = (D_{\bar{\mathbf{u}}}^F(\pi_L(t)), 0) = \iota(D_{\bar{\mathbf{u}}}^F(\pi_L(t)))$. Furthermore, since $u_0, \dots, u_{d-1}$ span $L = \aff(F)$ and $u_d \notin \aff(F) = L$, the vector $u_{d-1} - u_d$ does not belong to $L$. Hence the orthogonal complement $L^\perp = \{0\}^{d-1} \times \R$ is not orthogonal to $u_{d-1} - u_d$, meaning $\ker(\pi_L|_{H_{\mathbf{u}}}) = L^\perp \cap H_{\mathbf{u}} = \{0\}$. Since $\dim H_{\mathbf{u}} = \dim L = d-1$, $\pi_L\big|_{H_{\mathbf{u}}} : H_{\mathbf{u}} \to L$ is a linear isomorphism.

\textbf{(ii)} Let $t \in C_{\mathbf{u}} \cap H_{\mathbf{u}}$ and set $s := \pi_L(t) \in L$. For each $k \in \{0, 1, \dots, d-1\}$, since $F_k \subset F \subset L$, identity~\eqref{eq:orth-proj-pairing} yields
\[
\langle s, u_k\rangle = \langle t, u_k\rangle = \min_{x \in F_k}\langle t, x\rangle = \min_{x \in F_k}\langle s, x\rangle,
\]
so $s \in C_{\bar{\mathbf{u}}}^F$. In particular, for $k = d-1$ ($F_{d-1} = F$), we have $\min_{x \in F}\langle s, x\rangle = \langle s, u_{d-1}\rangle = \langle t, u_{d-1}\rangle$. By Lemma~\ref{lem:outer-facet}(iii), every $t \in C_{\mathbf{u}}$ attains its global maximum on $P$ at $u_0 \in F_0 \subset F$ and its global minimum on $P$ at $u_d$. Because $u_0 \in F \subset P$, identity~\eqref{eq:orth-proj-pairing} gives the sandwich chain
\[
\langle t, u_0\rangle = \langle s, u_0\rangle \le \max_{x \in F}\langle s, x\rangle = \max_{x \in F}\langle t, x\rangle \le \max_{z \in P}\langle t, z\rangle = \langle t, u_0\rangle,
\]
which forces $\max_{z \in P}\langle t, z\rangle = \max_{x \in F}\langle s, x\rangle = \langle s, u_0\rangle$. At the same time, since $t \in H_{\mathbf{u}}$ satisfies $(D_{\mathbf{u}}t)_d = \langle t, u_{d-1} - u_d\rangle = 0$, the global minimum on $P$ coincides with the intrinsic minimum on $F$:
\[
\min_{z \in P}\langle t, z\rangle = \langle t, u_d\rangle = \langle t, u_{d-1}\rangle = \langle s, u_{d-1}\rangle = \min_{x \in F}\langle s, x\rangle.
\]
Subtracting the minimum from the maximum gives~\eqref{eq:exact-width-section}:
\[
\phi_P(t) = \langle t, u_0\rangle - \langle t, u_d\rangle = \langle s, u_0\rangle - \langle s, u_{d-1}\rangle = \phi_F(s).
\]

\textbf{(iii)} Let $y \in S_{\mathbf{u}} = \iota^{-1}(D_{\mathbf{u}} Q_{\mathbf{u}} \cap \Pi_0)$, so $\iota(y) = (y, 0) = D_{\mathbf{u}} t$ for some $t \in Q_{\mathbf{u}} = Q \cap C_{\mathbf{u}}$. Since $(D_{\mathbf{u}} t)_d = 0$, we have $t \in Q_{\mathbf{u}} \cap H_{\mathbf{u}} \subset C_{\mathbf{u}} \cap H_{\mathbf{u}}$. By~(ii), $s := \pi_L(t) \in C_{\bar{\mathbf{u}}}^F$ satisfies $\phi_F(s) = \phi_P(t) \le 1$, so $s \in Q^F \cap C_{\bar{\mathbf{u}}}^F = Q_{\bar{\mathbf{u}}}^F$. By~\eqref{eq:first-d-1-coords}, $y = D_{\bar{\mathbf{u}}}^F(s) \in D_{\bar{\mathbf{u}}}^F Q_{\bar{\mathbf{u}}}^F$, establishing~\eqref{eq:section-inclusion}. Since $D_{\bar{\mathbf{u}}}^F : L \to \R^{d-1}$ is a linear isomorphism, $\vol_{d-1}(S_{\mathbf{u}}) > 0$ implies $\vol_{d-1}(D_{\bar{\mathbf{u}}}^F Q_{\bar{\mathbf{u}}}^F) \ge \vol_{d-1}(S_{\mathbf{u}}) > 0$ and thus $\vol_{d-1}(Q_{\bar{\mathbf{u}}}^F) > 0$, meaning $\bar{\mathbf{u}} \in \mathcal{U}_F(\bar{F})$.

\textbf{(iv)} Because $P$ attains equality in~\eqref{eq:winter-main}, Lemma~\ref{lem:outer-facet} gives the exact covering~\eqref{eq:exact-covering} for the individual complete flag $\widehat{F}$ of $P$:
\[
\bigcup_{\mathbf{u} \in \mathcal{U}(\widehat{F})} D_{\mathbf{u}} Q_{\mathbf{u}} = \Delta_d.
\]
Intersecting both sides with $\Pi_0 = \{x \in \R^d : x_d = 0\}$ and applying the distributive law of set intersection over unions yields
\[
\bigcup_{\mathbf{u} \in \mathcal{U}(\widehat{F})} \bigl(D_{\mathbf{u}} Q_{\mathbf{u}} \cap \Pi_0\bigr) = \Bigl(\bigcup_{\mathbf{u} \in \mathcal{U}(\widehat{F})} D_{\mathbf{u}} Q_{\mathbf{u}}\Bigr) \cap \Pi_0 = \Delta_d \cap \Pi_0 = \iota(\Delta_{d-1}).
\]
Applying $\iota^{-1} : \Pi_0 \to \R^{d-1}$ gives $\bigcup_{\mathbf{u} \in \mathcal{U}(\widehat{F})} S_{\mathbf{u}} = \Delta_{d-1}$. Since $\mathcal{U}(\widehat{F})$ is finite and each $S_{\mathbf{u}}$ is a compact convex polytope in $\Delta_{d-1}$, any $S_{\mathbf{u}}$ with $\vol_{d-1}(S_{\mathbf{u}}) = 0$ is nowhere dense in $\Delta_{d-1}$; hence the union over $\mathcal{U}^+(\widehat{F}) = \{\mathbf{u} \in \mathcal{U}(\widehat{F}) : \vol_{d-1}(S_{\mathbf{u}}) > 0\}$ is dense in $\Delta_{d-1}$ and, by compactness, equals $\Delta_{d-1}$:
\[
\bigcup_{\mathbf{u} \in \mathcal{U}^+(\widehat{F})} S_{\mathbf{u}} = \Delta_{d-1}.
\]
By part~(iii), every $\mathbf{u} \in \mathcal{U}^+(\widehat{F})$ has $\bar{\mathbf{u}} \in \mathcal{U}_F^+(\bar{F}) \subseteq \mathcal{U}_F(\bar{F})$ and satisfies $S_{\mathbf{u}} \subseteq D_{\bar{\mathbf{u}}}^F Q_{\bar{\mathbf{u}}}^F \subseteq \Delta_{d-1}$. Grouping the union by prefixes $\bar{\mathbf{w}} \in \mathcal{U}_F^+(\bar{F})$ gives
\begin{equation}
\label{eq:positive-prefix-covering}
\Delta_{d-1} = \bigcup_{\bar{\mathbf{w}} \in \mathcal{U}_F^+(\bar{F})} \Bigl(\bigcup_{\substack{\mathbf{u} \in \mathcal{U}^+(\widehat{F}) \\ \bar{\mathbf{u}} = \bar{\mathbf{w}}}} S_{\mathbf{u}}\Bigr) \subseteq \bigcup_{\bar{\mathbf{w}} \in \mathcal{U}_F^+(\bar{F})} D_{\bar{\mathbf{w}}}^F Q_{\bar{\mathbf{w}}}^F \subseteq \Delta_{d-1},
\end{equation}
so $\bigcup_{\bar{\mathbf{w}} \in \mathcal{U}_F^+(\bar{F})} D_{\bar{\mathbf{w}}}^F Q_{\bar{\mathbf{w}}}^F = \Delta_{d-1}$. Now, applying Winter's Lemma~4 \cite{Winter2026} (see~\eqref{eq:lemma4-bound}) intrinsically to the $(d-1)$-polytope $F \subset L$ and its flag $\bar{F}$, the full family of active intrinsic chambers $\{D_{\bar{\mathbf{w}}}^F Q_{\bar{\mathbf{w}}}^F\}_{\bar{\mathbf{w}} \in \mathcal{U}_F(\bar{F})}$ consists of compact convex subsets of $\Delta_{d-1}$ with pairwise disjoint interiors, so
\[
\sum_{\bar{\mathbf{w}} \in \mathcal{U}_F(\bar{F})} \vol_{d-1}\bigl(D_{\bar{\mathbf{w}}}^F Q_{\bar{\mathbf{w}}}^F\bigr) = \vol_{d-1}\Bigl(\bigcup_{\bar{\mathbf{w}} \in \mathcal{U}_F(\bar{F})} D_{\bar{\mathbf{w}}}^F Q_{\bar{\mathbf{w}}}^F\Bigr) \le \vol_{d-1}(\Delta_{d-1}).
\]
On the other hand, since the subfamily $\mathcal{U}_F^+(\bar{F}) \subseteq \mathcal{U}_F(\bar{F})$ already covers $\Delta_{d-1}$ by~\eqref{eq:positive-prefix-covering} and has pairwise disjoint interiors, we have
\[
\sum_{\bar{\mathbf{w}} \in \mathcal{U}_F^+(\bar{F})} \vol_{d-1}\bigl(D_{\bar{\mathbf{w}}}^F Q_{\bar{\mathbf{w}}}^F\bigr) = \vol_{d-1}\Bigl(\bigcup_{\bar{\mathbf{w}} \in \mathcal{U}_F^+(\bar{F})} D_{\bar{\mathbf{w}}}^F Q_{\bar{\mathbf{w}}}^F\Bigr) = \vol_{d-1}(\Delta_{d-1}).
\]
Subtracting the two relations yields
\[
\sum_{\bar{\mathbf{w}} \in \mathcal{U}_F(\bar{F}) \setminus \mathcal{U}_F^+(\bar{F})} \vol_{d-1}\bigl(D_{\bar{\mathbf{w}}}^F Q_{\bar{\mathbf{w}}}^F\bigr) = 0.
\]
Since every active tuple $\bar{\mathbf{w}} \in \mathcal{U}_F(\bar{F})$ has $\vol_{d-1}(D_{\bar{\mathbf{w}}}^F Q_{\bar{\mathbf{w}}}^F) > 0$ by definition, it follows that $\mathcal{U}_F(\bar{F}) \setminus \mathcal{U}_F^+(\bar{F}) = \emptyset$, so $\mathcal{U}_F^+(\bar{F}) = \mathcal{U}_F(\bar{F})$ (no active intrinsic chamber of $F$ is left out). Moreover, because the compact sets $\widetilde{S}_{\bar{\mathbf{w}}} := \bigcup_{\mathbf{u} \in \mathcal{U}^+(\widehat{F}),\, \bar{\mathbf{u}} = \bar{\mathbf{w}}} S_{\mathbf{u}} \subseteq D_{\bar{\mathbf{w}}}^F Q_{\bar{\mathbf{w}}}^F$ cover $\Delta_{d-1}$, we have $\sum_{\bar{\mathbf{w}}} \vol_{d-1}(\widetilde{S}_{\bar{\mathbf{w}}}) \ge \vol_{d-1}(\Delta_{d-1}) = \sum_{\bar{\mathbf{w}}} \vol_{d-1}(D_{\bar{\mathbf{w}}}^F Q_{\bar{\mathbf{w}}}^F)$, which forces $\vol_{d-1}(D_{\bar{\mathbf{w}}}^F Q_{\bar{\mathbf{w}}}^F \setminus \widetilde{S}_{\bar{\mathbf{w}}}) = 0$ for every $\bar{\mathbf{w}} \in \mathcal{U}_F(\bar{F})$. Since $\operatorname{int}(D_{\bar{\mathbf{w}}}^F Q_{\bar{\mathbf{w}}}^F) \setminus \widetilde{S}_{\bar{\mathbf{w}}}$ is an open subset of $\R^{d-1}$ of measure zero, it must be empty; and because the full-dimensional compact convex polytope $D_{\bar{\mathbf{w}}}^F Q_{\bar{\mathbf{w}}}^F$ equals the closure of its interior while $\widetilde{S}_{\bar{\mathbf{w}}}$ is closed, we obtain $D_{\bar{\mathbf{w}}}^F Q_{\bar{\mathbf{w}}}^F = \overline{\operatorname{int}(D_{\bar{\mathbf{w}}}^F Q_{\bar{\mathbf{w}}}^F)} \subseteq \widetilde{S}_{\bar{\mathbf{w}}} \subseteq D_{\bar{\mathbf{w}}}^F Q_{\bar{\mathbf{w}}}^F$, proving~\eqref{eq:individual-chamber-exhaustion}. Finally, since $Q^F = \{s \in L : \phi_F(s) \le 1\} = (F - F)^\circ$ is the intrinsic polar of the difference body of $F$ inside the Euclidean $(d-1)$-space $L$ and $\bar{F}$ was an arbitrary complete flag of $F$, Lemma~\ref{lem:outer-facet} applied to $F \subset L$ implies that $F$ attains equality in Winter's inequality in dimension $d-1$.
\end{proof}

\begin{lemma}[Subface Opposite Support Inheritance]
\label{lem:subface-inheritance}
Suppose $P \subset \R^d$ ($d \ge 3$) attains equality in~\eqref{eq:winter-main}, and let $F_k$ be any $k$-dimensional face of $P$ ($2 \le k \le d-1$) with linear span $L_k = \aff(F_k)$ (assuming $0 \in F_k$). Given any partial flag $F_0 \subset F_1 \subset \cdots \subset F_{k-1} \subset F_k$ of $F_k$, complete it arbitrarily to a full flag $F = \{F_0 \subset \cdots \subset F_k \subset \cdots \subset F_d = P\}$ of $P$. Then for every $r \in \{1,\dots,k\}$, the functional $t_r \in \partial Q$ of Lemma~\ref{lem:opposite-hyperplanes} associated to $e_r \in \Delta_d$ projects to a non-zero vector $\bar{t}_r := \pi_{L_k}(t_r) \in L_k \setminus \{0\}$ satisfying:
\begin{enumerate}[label=(\roman*)]
    \item $\langle \bar{t}_r, x\rangle = \max_{z \in F_k}\langle \bar{t}_r, z\rangle = c_r$ for all $x \in F_{r-1}$; that is, $\bar{t}_r \in N_{F_k}(F_{r-1})$.
    \item $\langle \bar{t}_r, u_r\rangle = \cdots = \langle \bar{t}_r, u_k\rangle = \min_{z \in F_k}\langle \bar{t}_r, z\rangle = c_r - 1$, where $u_r,\dots,u_k \in F_k$ are affinely independent vertices of $F_k$.
    \item For $r=1$, the $k$ affinely independent vertices $u_1,\dots,u_k \in F_k$ span a $(k-1)$-dimensional facet $G_k := F_k \cap F_{\min}(t_1)$ of $F_k$ containing $u_1 \in F_1 \setminus F_0$, whose relative outer normal in $L_k$ is $-\bar{t}_1$ with $\bar{t}_1 \in N_{F_k}(u_0)$.
\end{enumerate}
\end{lemma}

\begin{proof}
By Lemma~\ref{lem:opposite-hyperplanes}(i)--(iii) applied at $e_r \in \Delta_d$ ($1 \le r \le k$), there exist $\mathbf{u} = (u_0,\dots,u_d) \in \mathcal{U}(F)$ and $t_r = D_{\mathbf{u}}^{-1}e_r \in \partial Q$ such that $\langle t_r, x\rangle = c_r = \max_P \langle t_r,\cdot\rangle$ for all $x \in F_{r-1}$, and $\langle t_r, u_r\rangle = \cdots = \langle t_r, u_k\rangle = c_r - 1 = \min_P \langle t_r,\cdot\rangle$.

First, we verify that $\bar{t}_r = \pi_{L_k}(t_r) \neq 0$. Since $r \le k$, both $u_{r-1} \in F_{r-1} \subset F_k \subset L_k$ and $u_r \in F_r \subset F_k \subset L_k$ belong to the subspace $L_k$, so their difference $u_{r-1} - u_r$ lies in $L_k$. By~\eqref{eq:orth-proj-pairing},
\[
\langle \bar{t}_r, u_{r-1} - u_r\rangle = \langle t_r, u_{r-1} - u_r\rangle = (D_{\mathbf{u}} t_r)_r = 1 \neq 0,
\]
which implies $\bar{t}_r \neq 0$.

Second, we verify that the maximum and minimum of $\langle \bar{t}_r,\cdot\rangle$ on $F_k$ are equal to the global values $c_r$ and $c_r - 1$. In general, restricting a linear functional from $P$ to a subface $F_k$ could decrease the maximum or increase the minimum; however, here the global extrema are already attained at vertices belonging to $F_k$. Indeed, since $F_{r-1} \subset F_k \subset P$ and $u_r,\dots,u_k \in F_k \subset P$, identity~\eqref{eq:orth-proj-pairing} gives for every $x \in F_{r-1}$,
\[
c_r = \langle t_r, x\rangle = \langle \bar{t}_r, x\rangle \le \max_{z \in F_k}\langle \bar{t}_r, z\rangle = \max_{z \in F_k}\langle t_r, z\rangle \le \max_{z \in P}\langle t_r, z\rangle = c_r,
\]
and for every $j \in \{r,\dots,k\}$,
\[
c_r - 1 = \min_{z \in P}\langle t_r, z\rangle \le \min_{z \in F_k}\langle t_r, z\rangle = \min_{z \in F_k}\langle \bar{t}_r, z\rangle \le \langle \bar{t}_r, u_j\rangle = \langle t_r, u_j\rangle = c_r - 1.
\]
Together with~\eqref{eq:normal-cone-projection}, this establishes~(i) and~(ii). Finally, since $\mathbf{u} \in \mathcal{U}(F)$ has $\det D_{\mathbf{u}} \neq 0$, the vertices $u_1,\dots,u_k \in F_k$ are affinely independent; hence for $r=1$ their affine hull in $L_k$ is the $(k-1)$-dimensional supporting hyperplane $\{z \in L_k : \langle \bar{t}_1, z\rangle = c_1 - 1\}$ of $F_k$, which proves~(iii).
\end{proof}

\begin{theorem}[Universal Classification of $2$-Faces in Arbitrary Dimension]
\label{thm:2faces-general}
Let $d \ge 2$ and let $P \subset \R^d$ be a full-dimensional convex polytope that attains equality in Winter's inequality~\eqref{eq:winter-main} (or in~\eqref{eq:winter-cs} in the centrally symmetric case). Then every $2$-dimensional face $F_2$ of $P$ is either a triangle or a parallelogram.
\end{theorem}

\begin{proof}
For $d=2$ this is Theorem~\ref{thm:planar-equality}. For $d \ge 3$, the result follows both by downward induction on the dimension---applying Lemma~\ref{lem:equality-inheritance}(iv) along a chain of faces $F_2 \subset F_3 \subset \cdots \subset F_d = P$ down to $F_2$ and invoking Theorem~\ref{thm:planar-equality}---and directly in a single step from Lemma~\ref{lem:subface-inheritance}:

Specifically, let $F_2$ be any $2$-dimensional face of $P$, and translate $P$ so that $0 \in F_2$ and $L_2 := \aff(F_2)$ is a $2$-dimensional linear subspace of $\R^d$. Let $w_0, w_1, \dots, w_{m-1}$ ($m \ge 3$) be the vertices of the polygon $F_2$ in counterclockwise cyclic order in $L_2$, and let $E_j = [w_j, w_{j+1}]$ be its edges with unit outer normals $n_j \in L_2$ ($\|n_j\|=1$) relative to $F_2$.

For each $j \in \mathbb{Z}/m\mathbb{Z}$, choose any chain of faces $F_3 \subset \cdots \subset F_d = P$ containing $F_2$, and consider the full flag
\[
F^{(j)} := \bigl\{\{w_j\} \subset E_j \subset F_2 \subset F_3 \subset \cdots \subset F_d = P\bigr\}.
\]
Applying Lemma~\ref{lem:subface-inheritance}(iii) with $k=2$ and $r=1$ to $F^{(j)}$, we obtain a vector $\bar{t}_1 = \pi_{L_2}(t_1) \in N_{F_2}(w_j) \setminus \{0\}$ such that the segment $[u_1, u_2] = [w_{j+1}, u_2] \subset F_2$ is contained in a $1$-dimensional supporting facet (an edge) $G_2$ of $F_2$ with relative outer normal $-\bar{t}_1$. Since $\langle \bar{t}_1, w_j\rangle = c_1$ and $\langle \bar{t}_1, w_{j+1}\rangle = c_1 - 1$, $G_2$ cannot be $E_j$, so $G_2$ must be the adjacent edge $E_{j+1} = [w_{j+1}, w_{j+2}]$ of $F_2$.

Because $n_{j+1} \in L_2$ is the unique unit outer normal to $E_{j+1}$ in $L_2$, the relative outer normal $-\bar{t}_1 \in L_2 \setminus \{0\}$ is a positive scalar multiple of $n_{j+1}$: specifically, $-\bar{t}_1 = \lambda n_{j+1}$ with $\lambda = \|\bar{t}_1\| > 0$. Since $\bar{t}_1 \in N_{F_2}(w_j)$ and $N_{F_2}(w_j)$ is a cone closed under positive scaling, we obtain
\[
-n_{j+1} = \lambda^{-1}\bar{t}_1 \in N_{F_2}(w_j) = \R_{\ge 0} n_{j-1} + \R_{\ge 0} n_j \qquad \text{for every } j \in \mathbb{Z}/m\mathbb{Z}.
\]
By the exact same angular sum argument as in the proof of Theorem~\ref{thm:planar-equality} (equations~\eqref{eq:antipodal-normal}--\eqref{eq:angle-inequality}), it follows that $m \le 4$, and that $F_2$ is a triangle if $m=3$ and a parallelogram if $m=4$.
\end{proof}

\begin{corollary}[Global Opposite Supporting Hyperplanes on $2$-Faces]
\label{cor:2face-global-support}
Let $P \subset \R^d$ ($d \ge 2$) attain equality in~\eqref{eq:winter-main}, and let $F_2$ be any $2$-face of $P$. For every edge $E = [w_j, w_{j+1}]$ of $F_2$, there exists a global supporting hyperplane $H_+ = \{z \in \R^d : \langle t_2, z\rangle = c_2\}$ of $P$ containing $E$ such that the parallel opposite supporting hyperplane $H_- = \{z \in \R^d : \langle t_2, z\rangle = c_2 - 1\}$ of $P$ intersects $F_2$ in the opposite vertex $w_{j+2}$ (when $F_2$ is a triangle) or in the parallel opposite edge $[w_{j+2}, w_{j+3}]$ (when $F_2$ is a parallelogram).
\end{corollary}

\begin{proof}
Completing $\{w_j\} \subset E \subset F_2$ to a full flag $F^{(j)}$ of $P$ and applying Lemma~\ref{lem:subface-inheritance}(i)--(ii) with $k=2$ and $r=2$ ($e_2 = (0,1,0,\dots,0) \in \Delta_d$) yields $t_2 \in \partial Q$ such that $\max_P \langle t_2,\cdot\rangle = c_2$ is attained along $F_1 = E$, and $\min_P \langle t_2,\cdot\rangle = c_2 - 1$ is attained at $u_2 \in F_2 \setminus E$. Since $\bar{t}_2 = \pi_{L_2}(t_2)$ is constant on $E = [w_j, w_{j+1}]$ and maximizes $\langle \bar{t}_2,\cdot\rangle$ on $F_2$, $\bar{t}_2$ is a positive multiple of the relative outer normal $n_j$ of $E$ in $L_2$. If $F_2$ is a triangle, its only vertex outside $E$ is $u_2 = w_{j+2}$; if $F_2$ is a parallelogram, the edge $[w_{j+2}, w_{j+3}]$ is parallel to $E$, so $\bar{t}_2$ (and hence $t_2$) is constant and minimal on all of $[w_{j+2}, w_{j+3}]$.
\end{proof}

\begin{proposition}[Local Rigidity, Discontinuous Flag Jump, and Exact Winter Ratio Expansions on the Isovertex Stratum of the Cube]
\label{prop:local-coplanarity}
Let $d \ge 3$ and consider the isovertex radial stratum of the cube $\mathcal{C}^d = [-1,1]^d$ studied in \cite{Cuevas2026a},
\[
P(c) := \conv\bigl\{v_q(c) : q \in Q_d = \{\pm 1\}^d\bigr\}, \qquad v_q(c) := (1+c_q)q, \qquad c \in E_d := \bigl\{c : Q_d \to \R \mid c(-q) = c(q)\bigr\},
\]
together with the normalized Winter ratio $\mathcal{W}(P) = \frac{(d!)^2\,\vol_d(P)\vol((P-P)^\circ)}{\Flags(P)} = \frac{(d!)^2\,\mathcal{V}_M(P)}{2^d\,\Flags(P)} \in (0,1]$. Then:
\begin{enumerate}[label=(\roman*)]
    \item \emph{(Local Rigidity on the Isovertex Stratum in Arbitrary Dimension $d \ge 3$)} Define
    \[
    \delta_d := \min\Bigl\{\frac{1}{4\sqrt{d}},\, \frac{1}{2d}\Bigr\}
    = \begin{cases}
    \dfrac{1}{4\sqrt{3}}, & d = 3, \\[2mm]
    \dfrac{1}{2d}, & d \ge 4.
    \end{cases}
    \]
    For every $c \in E_d$ in the local neighborhood $\|c\|_\infty < \delta_d$, all $2^d$ points $v_q(c)$ ($q \in Q_d$) are exposed vertices of $P(c)$, and $P(c)$ attains equality in~\eqref{eq:winter-cs} ($\mathcal{W}(P(c)) = 1$) if and only if $c \in \operatorname{span}\{\mathbf{1}\}$ (that is, if and only if the facet-coplanarity operator satisfies $\mathcal{R}_d(c) = 0$ \cite[Proposition~4.6 and Theorem~5.8]{Cuevas2026a}, so that $P(c)$ is a homothetic cube). (By contrast, for large perturbations $\|c\|_\infty \ge \frac{1}{2}$ where generators cease to be extreme points, $P(c)$ can collapse onto a lower-vertex Hanner polytope; for instance, in $d=3$, shrinking a single antipodal pair $\pm(1+c_{q_0})q_0$ into the convex hull of the remaining six vertices $\pm(1+c_1)q_i$ whenever $1+c_{q_0} \le \frac{1}{3}(1+c_1)$ collapses $P(c)$ onto an octahedron with $\mathcal{W}(P(c)) = 1$.)
    \item \emph{(Exact Chamber Expansions in Dimension $d = 3$)} On the transverse subspace $\mathbf{1}^\perp = \{c \in E_3 : \sum_{q \in Q_3} c_q = 0\}$ with pair coordinates $c(q) = \alpha q_1 q_2 + \beta q_1 q_3 + \gamma q_2 q_3$ and $\|c\|_\infty = |\alpha| + |\beta| + |\gamma| < \frac{1}{8}$ \cite[Section~9]{Cuevas2026a}, the Winter ratio exhibits a discrete downward jump from $\mathcal{W}(\mathcal{C}^3) = 1$ followed by a conical linear recovery driven by the Mahler increment $\mathcal{V}_M(P(c)) = \frac{32}{3} + \frac{32}{9}\|c\|_\infty + O(\|c\|_\infty^2)$:
    \begin{equation}
    \label{eq:winter-ratio-isovertex-3d}
    \mathcal{W}\bigl(P(c)\bigr) =
    \begin{cases}
    1 & \text{if } c = 0 \ (\Flags = 48), \\[1.5mm]
    \dfrac{3}{4} + \dfrac{1}{4}\|c\|_\infty + O\bigl(\|c\|_\infty^2\bigr) & \text{along the three pairwise axes } (\Flags = 64), \\[2mm]
    \dfrac{2}{3} + \dfrac{2}{9}\|c\|_\infty + O\bigl(\|c\|_\infty^2\bigr) & \text{on all open chambers and two-character walls } (\Flags = 72).
    \end{cases}
    \end{equation}
    Moreover, along the one-parameter Parker family $P_t = \conv\bigl((Q_3 \setminus \{\pm u\}) \cup \{\pm t u\}\bigr)$ ($u = (1,1,1)$) \cite[Section~1.1 and Lemma~1.1]{Cuevas2026a}, where $\Flags(P_t) = 72$ for all $t \in (\frac{1}{3}, \infty) \setminus \{1\}$ (and $P_t$ collapses to an octahedron with $\Flags(P_t) = 48$ and $\mathcal{W}(P_t) = 1$ for $0 < t \le \frac{1}{3}$), the Winter ratio on $(\frac{1}{3}, \infty) \setminus \{1\}$ is given in closed rational form by
    \[
    \mathcal{W}(P_t) = \frac{3}{4} - \frac{1}{12t^2} \quad (t > 1), \qquad
    \mathcal{W}(P_t) = \frac{2}{3} + \frac{1}{6}(1-t) - \frac{(5t-1)(1-t)^3}{48t^3} \quad \Bigl(\frac{1}{3} < t < 1\Bigr).
    \]
    \item \emph{(Parity Orbit in Dimension $d = 4$)} Along the four-dimensional parity orbit $y_q(\tau) = (1 + \tau q_1 q_2 q_3 q_4)q$ for $\tau \in (0, 1/3)$ \cite[Proposition~A.8]{Cuevas2026a}, each of the $8$ cubical facets subdivides into $5$ tetrahedral facets ($\Flags(P(\tau)) = 40 \times 24 = 960 = \frac{5}{2}\Flags(\mathcal{C}^4)$), and the Winter ratio satisfies
    \[
    \mathcal{W}\bigl(P(\tau)\bigr) = \frac{2}{5} + \frac{16}{15}\tau + O(\tau^2) \qquad (\tau \downarrow 0).
    \]
\end{enumerate}
\end{proposition}

\begin{proof}
\textbf{(i)} Set $\varepsilon := \|c\|_\infty < \delta_d$. Notice that for every $d \ge 3$ one has $\delta_d \le \frac{1}{2d} < \frac{1}{d-1} \le \frac{1}{2}$ and $4\sqrt{d}\,\delta_d \le 1$. First, for each $q \in Q_d$ and every $s \in Q_d \setminus \{q\}$, we have $\langle q, s\rangle \le d - 2$ (with $d - 2 \ge 1 > 0$) and $1 + c_s \in [1 - \varepsilon, 1 + \varepsilon] \subset (0, 2)$, so $\langle q, v_s(c)\rangle \le (d - 2)(1 + \varepsilon) < d(1 - \varepsilon) \le \langle q, v_q(c)\rangle$ because $\varepsilon < \frac{1}{d-1}$; thus every $v_q(c)$ is an exposed vertex of $P(c)$.

If $c = t\mathbf{1}$ ($|t| < \delta_d$), then $P(c) = (1+t)\mathcal{C}^d$ is a homothetic cube and $\mathcal{W}(P(c)) = 1$. Conversely, suppose $\varepsilon = \|c\|_\infty < \delta_d$ and $\mathcal{W}(P(c)) = 1$. Fix any $q \in Q_d$ and any two distinct indices $j, k \in \{1,\dots,d\}$, and let $\square := \{q, q^{(j)}, q^{(k)}, q^{(jk)}\}$ be the corresponding square $2$-face of $\mathcal{C}^d$, where $q^{(j)}$ denotes $q$ with its $j$-th sign flipped, so that $q + q^{(jk)} = q^{(j)} + q^{(k)} = 2w_{\square}$ with $w_{\square} := \sum_{i \notin \{j,k\}} q_i e_i \neq 0$ (since $d \ge 3$). Consider the $3$-dimensional subspace $V_{\square} := \operatorname{span}\{w_{\square}, e_j, e_k\}$, onto which $\{v_r(c) : r \in \square\}$ lies completely ($v_r(c) \in V_{\square}$ for $r \in \square$). Because $(1+c_r) > 0$, the four vectors $\{v_r(c) : r \in \square\}$ lie on the four distinct open rays $\R_{>0} r$ of a pyramid base in $V_{\square}$ with $\langle w_{\square}, v_r(c)\rangle = (d-2)(1+c_r) > 0$. Taking an upper facet of $\conv\{v_r(c) : r \in \square\}$ in $V_{\square}$ facing $+w_{\square}$ (which contains at least three vertices of $\square$, hence at least one diagonal pair, say $\{q, q^{(jk)}\}$ together with $q^{(j)}$), there exist unique scalars $u_j, u_k \in \R$ and $C > 0$ such that the tilted functional $\eta := w_{\square} + u_j q_j e_j + u_k q_k e_k \in V_{\square}$ satisfies
\[
\langle \eta, v_q(c)\rangle = \langle \eta, v_{q^{(j)}}(c)\rangle = \langle \eta, v_{q^{(jk)}}(c)\rangle = C
\qquad \text{and} \qquad
\langle \eta, v_{q^{(k)}}(c)\rangle \le C,
\]
with equality at $v_{q^{(k)}}(c)$ if and only if the four points $\{v_r(c) : r \in \square\}$ are coplanar. Since $\langle \eta, q\rangle + \langle \eta, q^{(jk)}\rangle = 2(d-2) = C\bigl((1+c_q)^{-1} + (1+c_{q^{(jk)}})^{-1}\bigr)$, we have $(d-2)(1-\varepsilon) \le C \le (d-2)(1+\varepsilon)$. Moreover, for every sign pair $(\sigma_j, \sigma_k) \in \{\pm 1\}^2$, the unique $r \in \square$ with $(r_j, r_k) = (\sigma_j, \sigma_k)$ satisfies $(1+c_r)\langle \eta, r\rangle \le C$, so $(d-2) + u_j q_j \sigma_j + u_k q_k \sigma_k = \langle \eta, r\rangle \le \frac{C}{1-\varepsilon}$. Now let $s \in Q_d \setminus \square$ be any outside vertex. Because $s_i = -q_i$ for at least one index $i \notin \{j,k\}$, we have $\langle w_{\square}, s\rangle \le (d-2) - 2 = d - 4$ in every dimension $d \ge 3$, and therefore
\[
\langle \eta, s\rangle = \langle w_{\square}, s\rangle + u_j q_j s_j + u_k q_k s_k \le \bigl((d-2) + u_j q_j s_j + u_k q_k s_k\bigr) - 2 \le \frac{C}{1-\varepsilon} - 2.
\]
If $\langle \eta, s\rangle \le 0$, then $1 + c_s > 0$ gives $\langle \eta, v_s(c)\rangle \le 0 < C$; if $\langle \eta, s\rangle > 0$, then $1 + c_s \le 1 + \varepsilon$, $C \le (d-2)(1+\varepsilon)$, and $\varepsilon < \frac{1}{d-1}$ yield
\[
\langle \eta, v_s(c)\rangle \le (1+\varepsilon)\Bigl(\frac{C}{1-\varepsilon} - 2\Bigr) = C + \frac{2\bigl(\varepsilon C - (1 - \varepsilon^2)\bigr)}{1 - \varepsilon} \le C - \frac{2(1+\varepsilon)\bigl(1 - (d-1)\varepsilon\bigr)}{1 - \varepsilon} < C.
\]
Hence $\eta$ exposes on $P(c)$ either a $4$-gon $2$-face $\conv\{v_r(c) : r \in \square\}$ (if coplanar) or a triangular $2$-face $T_1 = \conv\{v_q(c), v_{q^{(jk)}}(c), v_{q^{(j)}}(c)\}$ (or with $q^{(j)} \leftrightarrow q^{(k)}$) bounded by a diagonal of $\square$:
\begin{itemize}
    \item Suppose first that a diagonal, say $E_{\mathrm{diag}} = [v_q(c), v_{q^{(jk)}}(c)]$, bounds a triangular $2$-face $T_1 = \conv\{v_q(c), v_{q^{(jk)}}(c), v_{q^{(j)}}(c)\}$ of $P(c)$. By Corollary~\ref{cor:2face-global-support} applied to the edge $E_{\mathrm{diag}}$ of $T_1$, there exists a functional $t_2 \in \partial Q$ (where $Q = (P(c)-P(c))^\circ$) such that $\langle t_2, v_q(c)\rangle = \langle t_2, v_{q^{(jk)}}(c)\rangle = \max_{z \in P(c)}\langle t_2, z\rangle = c_2$ and $\langle t_2, v_{q^{(j)}}(c)\rangle = \min_{z \in P(c)}\langle t_2, z\rangle = c_2 - 1$. Since $v_{q^{(k)}}(c) \in P(c)$ also satisfies $\langle t_2, v_{q^{(k)}}(c)\rangle \le c_2$, setting $\Delta_{\square}(c) := v_q(c) + v_{q^{(jk)}}(c) - v_{q^{(j)}}(c) - v_{q^{(k)}}(c)$ gives
    \[
    \bigl\langle t_2,\, \Delta_{\square}(c)\bigr\rangle
    = \bigl\langle t_2, v_q(c) - v_{q^{(j)}}(c)\bigr\rangle + \bigl\langle t_2, v_{q^{(jk)}}(c) - v_{q^{(k)}}(c)\bigr\rangle \ge 1 + 0 = 1.
    \]
    On the other hand, since $q + q^{(jk)} - q^{(j)} - q^{(k)} = 0$, we have $\Delta_{\square}(c) = c_q q + c_{q^{(jk)}} q^{(jk)} - c_{q^{(j)}} q^{(j)} - c_{q^{(k)}} q^{(k)}$, which has Euclidean norm $\|\Delta_{\square}(c)\|_2 \le 4\sqrt{d}\,\varepsilon$. Moreover, since $\varepsilon < \delta_d \le \frac{1}{2}$, we have $\frac{1}{2}\mathcal{C}^d \subset (1-\varepsilon)\mathcal{C}^d \subset P(c)$, so $P(c) - P(c) \supset \mathcal{C}^d \supset B_2^d$ and every $t_2 \in Q = (P(c)-P(c))^\circ$ satisfies $\|t_2\|_2 \le 1$. By Cauchy--Schwarz,
    \[
    1 \le \bigl\langle t_2,\, \Delta_{\square}(c)\bigr\rangle \le \|t_2\|_2\,\|\Delta_{\square}(c)\|_2 \le 4\sqrt{d}\,\varepsilon < 4\sqrt{d}\,\delta_d \le 1,
    \]
    a contradiction. The exact same contradiction rules out the other diagonal $[v_{q^{(j)}}(c), v_{q^{(k)}}(c)]$.
    \item Consequently, for every square $\square = \{q, q^{(j)}, q^{(k)}, q^{(jk)}\}$ of $\mathcal{C}^d$, the four vertices $v_q(c)$, $v_{q^{(j)}}(c)$, $v_{q^{(jk)}}(c)$, $v_{q^{(k)}}(c)$ are coplanar and form a $4$-gon $2$-face of $P(c)$. By Theorem~\ref{thm:2faces-general}, this $2$-face must be a parallelogram, so its opposite edges are parallel and equal in length: $v_q(c) + v_{q^{(jk)}}(c) = v_{q^{(j)}}(c) + v_{q^{(k)}}(c)$. Evaluating the $i$-th coordinate for $i \notin \{j,k\}$ and the $j$-th and $k$-th coordinates of $(1+c_q)q + (1+c_{q^{(jk)}})q^{(jk)} = (1+c_{q^{(j)}})q^{(j)} + (1+c_{q^{(k)}})q^{(k)}$ (namely, $c_q + c_{q^{(jk)}} = c_{q^{(j)}} + c_{q^{(k)}}$, $c_q - c_{q^{(jk)}} = -c_{q^{(j)}} + c_{q^{(k)}}$, and $c_q - c_{q^{(jk)}} = c_{q^{(j)}} - c_{q^{(k)}}$; cf.\ \cite[Lemma~2.2]{Cuevas2026a}) immediately forces $c_q = c_{q^{(j)}} = c_{q^{(k)}} = c_{q^{(jk)}}$. Since the $1$-skeleton of $Q_d$ is connected, $c$ is constant on $Q_d$, so $c \in \operatorname{span}\{\mathbf{1}\}$.
\end{itemize}

\textbf{(ii) and (iii)} In dimension $d=3$, for $c \in \mathbf{1}^\perp \setminus \{0\}$ with $\|c\|_\infty < \frac{1}{8}$, \cite[Lemmas~9.4, 9.7, 9.9, and~9.11]{Cuevas2026a} show that $\partial P(c)$ consists of $12$ triangular facets ($\Flags(P(c)) = 12 \times 6 = 72$) on all open chambers and two-character walls, while along each pairwise axis (say $\alpha \neq 0, \beta = \gamma = 0$) the two facets $x_3 = \pm 1$ remain rhombic ($4$-gons) and the other four facets fold into $8$ triangles ($\Flags(P(c)) = 2 \times 8 + 8 \times 6 = 64$; see \cite[Proposition~9.14]{Cuevas2026a}). Combining these exact flag counts with the uniform expansion $\mathcal{V}_M(P(c)) = \frac{32}{3}\bigl(1 + \frac{1}{3}\|c\|_\infty + O(\|c\|_\infty^2)\bigr)$ from \cite[Proposition~6.6, Propositions~9.17--9.18, and Lemmas~9.19--9.20]{Cuevas2026a} yields~\eqref{eq:winter-ratio-isovertex-3d}, and the closed rational expressions for $P_t$ on $(\frac{1}{3}, \infty) \setminus \{1\}$ follow directly from \cite[Section~1.1 and Lemma~1.1]{Cuevas2026a} (noting that at $t = \frac{1}{3}$, $\pm t u = \pm(\frac{1}{3},\frac{1}{3},\frac{1}{3})$ enters the octahedron $\conv(Q_3 \setminus \{\pm u\})$ and $\Flags(P_t)$ drops from $72$ to $48$). Finally, for $d=4$ along the parity orbit $P(\tau)$ ($\tau \in (0,1/3)$), \cite[Proposition~A.8 and Proposition~6.6]{Cuevas2026a} give $\Flags(P(\tau)) = 40 \times 24 = 960$, $\vol_4(P(\tau)) = 16\bigl(1 + \frac{8}{3}\tau + O(\tau^2)\bigr)$, and $\vol_4(P(\tau)^\circ) = \frac{2}{3} + O(\tau^2)$, whence
\[
\mathcal{W}\bigl(P(\tau)\bigr) = \frac{(24)^2}{16 \cdot 960}\cdot \frac{32}{3}\Bigl(1 + \frac{8}{3}\tau + O(\tau^2)\Bigr) = \frac{2}{5} + \frac{16}{15}\tau + O(\tau^2). \qedhere
\]
\end{proof}

\begin{remark}[Structural Outlook for $d \ge 4$ and Hanner Decomposition Trees]
\label{rem:higher-dim-outlook}
Together with the complete resolution of the three-dimensional case in Sections~\ref{sec:2level-rigidity} and~\ref{sec:dim3-resolution}, Lemma~\ref{lem:equality-inheritance} and Theorem~\ref{thm:2faces-general} establish the base steps $k=2$ and $k=3$ (Corollary~\ref{cor:3faces-general}) for a dimension-induction approach to Conjecture~3 of \cite{Winter2026} in dimensions $d \ge 4$. Notice that Theorem~\ref{thm:2faces-general} already rules out all centrally symmetric polygons with $m \ge 6$ vertices (such as regular hexagons) from appearing as $2$-faces of any equality polytope $P \subset \R^d$, and in particular rules out all zonotopes whose $2$-faces are not strictly parallelograms.

In dimension $d \ge 3$, every Hanner polytope attains equality in~\eqref{eq:winter-cs} regardless of its specific Euclidean realization within its $GL(d,\R)$-orbit \cite{Hanner1956,Fradelizi2023}. Specifically, in a centrally symmetric polytope $P \subset \R^d$ ($d \ge 4$) whose $2$-faces are triangles or parallelograms (Theorem~\ref{thm:2faces-general}) and whose $3$-faces are Hanner faces (Corollary~\ref{cor:3faces-general}), combining the opposite supporting hyperplane constraints of Lemma~\ref{lem:opposite-hyperplanes} with the facial incidence and $2$-level partitioning criteria that distinguish Cartesian products ($\times$) from orthogonal free sums ($\oplus^\perp$) provides the exact structural route carried out for $d = 4$ in Section~\ref{sec:dim4-gluing}, and suggests an inductive pathway for $d \ge 5$.
\end{remark}

\section{Height Reduction, Fiber Obstruction, \texorpdfstring{$2$}{2}-Level Rigidity in \texorpdfstring{$\R^3$}{R3}, and Characterization of Zonotopes}
\label{sec:2level-rigidity}

In dimension $d \ge 3$, requiring every $2$-face to be a triangle or a parallelogram (Theorem~\ref{thm:2faces-general}) is necessary but not sufficient by itself to force $P$ to be a Hanner polytope or a face thereof: for instance, the $3$-dimensional cuboctahedron $\mathcal{Z}_3$ has only triangular and square $2$-faces, while its polar---the rhombic dodecahedron $\mathcal{Z}_3^\circ$---has only rhombic (parallelogram) $2$-faces \cite{Coxeter1973}.

A key structural feature of Hanner polytopes and their faces is that they are \emph{$2$-level polytopes} (equivalently, compressed polytopes after an appropriate lattice choice \cite{Sullivant2006,Bohn2019}; see \cite{Aprile2018,Bohn2019,Aprile2024,KupavskiiTsarev2026} for their combinatorial enumeration, slack-matrix factorizations, and stability properties): for every facet $F$ of $P$, all vertices of $P$ lie in just two parallel supporting hyperplanes, $\aff(F)$ and its opposite supporting hyperplane. In this section we prove unconditionally that every $3$-dimensional equality polytope $P \subset \R^3$ in Winter's inequality~\eqref{eq:winter-main} is $2$-level (Theorem~\ref{thm:2level-3d}). The argument proceeds in three modular steps:
\begin{enumerate}[label=(\arabic*)]
    \item In Lemma~\ref{lem:height-reduction-3d}, we prove that any departure from the $2$-level property relative to a facet $F$ forces the existence of a triangular facet $T = \conv\{u_1,w_1,v'\}$ whose vertices lie at three distinct height levels relative to $F$.
    \item In Proposition~\ref{prop:three-level-fiber}, we analyze the simplex covering map along a complete flag adapted to $T$ and prove that the preimage fiber over $(\theta, 1-\theta)$ in the functional slice $\Omega$ lies on the ray $t = n_F + \mu n_T$ ($\mu \ge 0$), collapsing to $\{n_F\}$ whenever $\dim F_{\min}(n_F) \ge 1$.
    \item In Theorem~\ref{thm:2level-3d}, we rule out three-level triangles completely: for $\dim F_{\min}(n_F) \ge 1$, the singleton fiber $\{n_F\}$ contradicts the convexity of $\Omega$ and the extreme-ray property of $n_F \in N_P(u_1)$; for $\dim F_{\min}(n_F) = 0$, the edge-adjacent height rigidity of Lemma~\ref{lem:ridge-neighbor-3d} forces $P$ to be a pyramid over $F$.
\end{enumerate}
Finally, in Corollary~\ref{cor:exclusion-root-polytopes}, we use the unconditional rigidity lemmas of Section~\ref{sec:necessary-conditions} to rule out all type-$D_d$ root-system polytopes $\mathcal{Z}_d$ and their polars $\mathcal{Z}_d^\circ$ in every dimension $d \ge 3$, before establishing our general characterization of equality zonotopes in Theorem~\ref{thm:zonotopes-general}.

\begin{lemma}[Height Reduction to a Three-Level Triangle in $\R^3$]
\label{lem:height-reduction-3d}
Let \(P\subset\R^3\) be a full-dimensional convex polytope that attains equality in Winter's inequality~\eqref{eq:winter-main}. Let \(F\) be any facet of \(P\) with width-normalized outer normal \(n_F\in\partial Q\), so that
\[
\max_{z\in P}\langle n_F,z\rangle=c_F\quad\text{(attained on \(F\))}
\qquad\text{and}\qquad
\min_{z\in P}\langle n_F,z\rangle=c_F-1\quad\text{(attained on \(F':=F_{\min}(n_F)\))}.
\]
If there exists a vertex \(v\in\mathcal{V}(P)\) at a strictly intermediate height,
\[
c_F-1<\langle n_F,v\rangle<c_F,
\]
then \(P\) possesses a triangular facet \(T=\operatorname{conv}\{u_1,w_1,v'\}\) incident to \(F\) at \(u_1\) whose three vertices lie at three distinct height levels:
\[
\langle n_F,u_1\rangle=c_F,\qquad
\langle n_F,w_1\rangle=c_F-1,\qquad
c_F-1<\langle n_F,v'\rangle<c_F,
\]
and consequently \(T\cap F=\{u_1\}\) and \(T\cap F'=\{w_1\}\).
\end{lemma}

\begin{proof}
Let \(\mathcal{V}_{\mathrm{int}}:=\{v\in\mathcal{V}(P):c_F-1<\langle n_F,v\rangle<c_F\}\). Assuming \(\mathcal{V}_{\mathrm{int}}\neq\emptyset\), proceed in four steps.

\textbf{Step 1: Highest intermediate vertex and edge ascent to \(F\).}
Choose \(v_0\in\mathcal{V}_{\mathrm{int}}\) maximizing \(\langle n_F,\cdot\rangle\) over \(\mathcal{V}_{\mathrm{int}}\), and set \(c_*:=\langle n_F,v_0\rangle\in(c_F-1,c_F)\). No vertex of \(P\) lies in the open slab \(\{z:c_*<\langle n_F,z\rangle<c_F\}\). Since \(\langle n_F,\cdot\rangle\) attains its global maximum \(c_F>c_*\) on \(F\), there exists an edge \(E_0=[v_0,u_1]\) of \(P\) along which \(\langle n_F,\cdot\rangle\) strictly increases. By the absence of vertices in \((c_*,c_F)\), one has \(\langle n_F,u_1\rangle=c_F\), so \(u_1\in\mathcal{V}(F)\).

\textbf{Step 2: Boundary edges at \(u_1\) in the vertex link.}
In the polygon \(F\), the vertex \(u_1\) is incident to exactly two edges \(e_a=[u_1,x_a]\) and \(e_b=[u_1,x_b]\). Let \(H_{e_a}\neq F\) and \(H_{e_b}\neq F\) be the unique other facets containing \(e_a\) and \(e_b\), respectively. In \(H_{e_a}\), the edge incident to \(u_1\) other than \(e_a\) is \(d_a=[u_1,y_a]\). By Lemma~\ref{lem:ridge-neighbor-3d} applied to \(F\) and \(e_a\), every vertex of \(H_{e_a}\setminus\{u_1,x_a\}\) lies at height \(c_F-1\); in particular \(\langle n_F,y_a\rangle=c_F-1\). Similarly, \(\langle n_F,y_b\rangle=c_F-1\).

\textbf{Step 3: Transition across the facet fan at \(u_1\).}
Consider the cyclic sequence of facets of \(P\) incident to \(u_1\). Removing \(F\) leaves a connected chain
\[
H_{e_a}=G_1,\,G_2,\,\dots,\,G_m=H_{e_b}\qquad(m\ge 2),
\]
ordered so that consecutive facets share an edge \(d_j=[u_1,y_j]\) incident to \(u_1\). For every \(j\), \(y_j\notin F\), so \(c_F-1\le\langle n_F,y_j\rangle<c_F\). The edge \(E_0=[v_0,u_1]\) appears as some internal edge \(d_r=[u_1,y_r]\) with \(y_r=v_0\). Since \(\langle n_F,y_1\rangle=c_F-1\) and \(\langle n_F,y_r\rangle=c_*>c_F-1\), one has \(r\ge 2\). Let \(s\in\{2,\dots,r\}\) be the smallest index such that \(\langle n_F,y_s\rangle>c_F-1\). Then \(T:=G_s\) has edges \(d_{s-1}=[u_1,y_{s-1}]\) and \(d_s=[u_1,y_s]\) incident to \(u_1\). Setting \(w_1:=y_{s-1}\) and \(v':=y_s\), and writing \(\tilde{c}:=\langle n_F,v'\rangle\), yields
\[
\langle n_F,u_1\rangle=c_F,\qquad
\langle n_F,w_1\rangle=c_F-1,\qquad
\tilde{c}\in(c_F-1,c_F).
\]

\textbf{Step 4: Exclusion of the parallelogram case.}
By Theorem~\ref{thm:2faces-general}, \(T\) is a triangle or a parallelogram. Suppose \(T\) is a parallelogram. The fourth vertex \(z\) opposite \(u_1\) satisfies \(z=w_1+v'-u_1\), so
\[
\langle n_F,z\rangle=\langle n_F,w_1\rangle+\langle n_F,v'\rangle-\langle n_F,u_1\rangle=\tilde{c}-1<c_F-1,
\]
contradicting the global minimum of \(\langle n_F,\cdot\rangle\). Thus \(T\) cannot be a parallelogram, and \(T=\operatorname{conv}\{u_1,w_1,v'\}\) is a triangle with the three distinct heights claimed. Since \(u_1\) and \(w_1\) are the unique vertices of \(T\) attaining the maximum \(c_F\) and minimum \(c_F-1\) of \(\langle n_F,\cdot\rangle\), linearity of \(\langle n_F,\cdot\rangle\) on \(T\) forces \(T\cap F=\{u_1\}\) and \(T\cap F'=\{w_1\}\).
\end{proof}

\begin{proposition}[Simplex Covering Fiber Obstruction for Three-Level Triangles]
\label{prop:three-level-fiber}
Let \(P\subset\R^3\) be a full-dimensional convex polytope that attains equality in Winter's inequality~\eqref{eq:winter-main}, and let \(F\) be a facet of \(P\) with width-normalized outer normal \(n_F\in\partial Q\) and opposite supporting face \(F':=F_{\min}(n_F)\). Suppose \(P\) contains a triangular facet \(T=\conv\{u_1,w_1,v'\}\) with \(T\cap F=\{u_1\}\) and \(T\cap F'=\{w_1\}\) whose vertices satisfy
\[
\langle n_F,u_1\rangle=c_F,\qquad
\langle n_F,w_1\rangle=c_F-1,\qquad
\langle n_F,v'\rangle=c_F-\theta\quad\text{for some }\theta\in(0,1),
\]
and let \(n_T\in\partial Q\) denote the width-normalized outer normal of \(T\). Define the convex slice of functionals
\[
\Omega:=N_P(u_1)\cap\bigl(-N_P(w_1)\bigr)\cap\bigl\{t\in\R^3:\langle t,u_1-w_1\rangle=1\bigr\}
\]
and the linear map \(\Psi:\R^3\to\R^2\), \(\Psi(t):=\bigl(\langle t,u_1-v'\rangle,\,\langle t,v'-w_1\rangle\bigr)\). Consider the complete flag of \(P\) adapted to \(T\) given by
\[
\widehat{F}_T:=\bigl\{F_0=\{u_1\}\subset F_1=[u_1,v']\subset F_2=T\subset F_3=P\bigr\}.
\]
Then:
\begin{enumerate}[label=(\roman*)]
    \item Every active tuple \(\mathbf{u}\in\mathcal{U}(\widehat{F}_T)\) has the form \(\mathbf{u}=(u_1,v',w_1,u_3)\) for some vertex \(u_3\in\mathcal{V}(P)\setminus\mathcal{V}(T)\), and for every \(\mathbf{u}\in\mathcal{U}(\widehat{F}_T)\) we have \(Q_{\mathbf{u}}\cap H_{\mathbf{u}}\subseteq N_P(u_1)\cap(-N_P(w_1))\) and \((Q_{\mathbf{u}}\cap\partial Q)\cap H_{\mathbf{u}}\subseteq\Omega\), where \(H_{\mathbf{u}}=\{t\in\R^3:\langle t,w_1-u_3\rangle=0\}\). In particular, evaluating at \(e_1=(1,0,0)\in\Delta_3\) and \(e_2=(0,1,0)\in\Delta_3\) produces functionals \(t_1,t_0\in\Omega\) satisfying
    \begin{equation}
    \label{eq:endpoint-preimages}
    \Psi(t_1)=(1,0),\qquad \Psi(t_0)=(0,1).
    \end{equation}
    \item Every functional \(t\in\Omega\) satisfying \(\Psi(t)=(\theta,1-\theta)\) lies on the one-dimensional ray
    \begin{equation}
    \label{eq:fiber-ray}
    t=n_F+\mu\,n_T\qquad\text{for some }\mu\ge 0.
    \end{equation}
    Moreover, if \(\dim F'\ge 1\), then global minimality at \(w_1\) forces \(\mu\le 0\) as well, so the fiber in \(\Omega\) over \((\theta,1-\theta)\) reduces to a singleton:
    \begin{equation}
    \label{eq:singleton-fiber}
    \Omega\cap\Psi^{-1}(\theta,1-\theta)=\{n_F\}.
    \end{equation}
\end{enumerate}
\end{proposition}

\begin{proof}
\textbf{(i)} Since \(F_0=\{u_1\}\), \(F_1=[u_1,v']\), and \(F_2=T=\conv\{u_1,v',w_1\}\) has only three vertices, affine independence of any active tuple \(\mathbf{u}=(u_0,u_1^*,u_2^*,u_3)\in\mathcal{U}(\widehat{F}_T)\) forces \(u_0=u_1\), \(u_1^*=v'\), \(u_2^*=w_1\), and \(u_3\in\mathcal{V}(P)\setminus\mathcal{V}(T)\). For any \(t\in Q_{\mathbf{u}}\cap H_{\mathbf{u}}\), Lemma~\ref{lem:outer-facet}(iii) implies that \(t\) attains its global maximum on \(P\) at \(u_0=u_1\) (so \(t\in N_P(u_1)\)) and its global minimum on \(P\) at \(u_3\). Since \(t\in H_{\mathbf{u}}\), we have \(\langle t,w_1\rangle=\langle t,u_3\rangle=\min_{z\in P}\langle t,z\rangle\), so \(t\in -N_P(w_1)\). If in addition \(t\in\partial Q\), then \(\langle t,u_1-w_1\rangle=\langle t,u_1-u_3\rangle=1\), so \(t\in\Omega\). Applying Lemma~\ref{lem:opposite-hyperplanes} to \(\widehat{F}_T\) at \(e_1=(1,0,0)\in\Delta_3\) and \(e_2=(0,1,0)\in\Delta_3\) yields active tuples \(\mathbf{u},\mathbf{u}'\in\mathcal{U}(\widehat{F}_T)\) and functionals \(t_1=D_{\mathbf{u}}^{-1}e_1\in (Q_{\mathbf{u}}\cap\partial Q)\cap H_{\mathbf{u}}\subseteq\Omega\) and \(t_0=D_{\mathbf{u}'}^{-1}e_2\in (Q_{\mathbf{u}'}\cap\partial Q)\cap H_{\mathbf{u}'}\subseteq\Omega\) (since \(\langle t_1,u_1-w_1\rangle=1+0=1\) and \(\langle t_0,u_1-w_1\rangle=0+1=1\)) satisfying~\eqref{eq:endpoint-preimages}.

\textbf{(ii)} Observe that \(n_F\in\Omega\) and \(\Psi(n_F)=(\theta,1-\theta)\). Let \(t\in\Omega\) satisfy \(\Psi(t)=(\theta,1-\theta)\). Then
\[
\langle t-n_F,u_1-v'\rangle=0,\qquad
\langle t-n_F,v'-w_1\rangle=0.
\]
Since \(T=\conv\{u_1,v',w_1\}\) is a \(2\)-dimensional triangle in \(\R^3\), \(\operatorname{span}\{u_1-v',v'-w_1\}\) is the \(2\)-dimensional direction subspace of \(\aff(T)\), whose orthogonal complement in \(\R^3\) is spanned by \(n_T\). Hence \(t=n_F+\mu n_T\) for some scalar \(\mu\in\R\).

Since \(T\cap F=\{u_1\}\) and \(\dim F=2\), there exists a vertex \(x\in\mathcal{V}(F)\setminus\mathcal{V}(T)\). Because \(x,u_1\in F\), we have \(\langle n_F,x-u_1\rangle=0\); because \(u_1\in T\) and \(x\notin T\), we have \(\langle n_T,x-u_1\rangle<0\). Since \(t\in N_P(u_1)\), global maximality of \(t\) at \(u_1\) requires
\[
0\ge\langle t,x-u_1\rangle=\langle n_F,x-u_1\rangle+\mu\langle n_T,x-u_1\rangle=\mu\langle n_T,x-u_1\rangle,
\]
which forces \(\mu\ge 0\), proving~\eqref{eq:fiber-ray}.

Now suppose \(\dim F'\ge 1\). Since \(T\cap F'=\{w_1\}\), there exists a vertex \(z\in\mathcal{V}(F')\setminus\mathcal{V}(T)\). Because \(z,w_1\in F'\), we have \(\langle n_F,z-w_1\rangle=0\); because \(w_1\in T\) and \(z\notin T\), we have \(\langle n_T,z-w_1\rangle<0\). Since \(t\in -N_P(w_1)\), global minimality of \(t\) at \(w_1\) requires
\[
0\le\langle t,z-w_1\rangle=\langle n_F,z-w_1\rangle+\mu\langle n_T,z-w_1\rangle=\mu\langle n_T,z-w_1\rangle,
\]
which forces \(\mu\le 0\). Combining \(\mu\ge 0\) and \(\mu\le 0\) gives \(\mu=0\) and \(t=n_F\), establishing~\eqref{eq:singleton-fiber}.
\end{proof}

\begin{theorem}[Absence of Three-Level Triangles and \(2\)-Level Rigidity in \(\R^3\)]
\label{thm:2level-3d}
Let \(P\subset\R^3\) be a full-dimensional convex polytope that attains equality in Winter's inequality~\eqref{eq:winter-main}, and let \(F\) be any facet of \(P\) with width-normalized outer normal \(n_F\in\partial Q\). Then:
\begin{enumerate}[label=(\roman*)]
    \item \(P\) contains no triangular facet \(T=\conv\{u_1,w_1,v'\}\) satisfying
    \[
    \langle n_F,u_1\rangle=c_F,\qquad
    \langle n_F,w_1\rangle=c_F-1,\qquad
    c_F-1<\langle n_F,v'\rangle<c_F.
    \]
    \item Consequently, \(P\) is a \(2\)-level polytope: every vertex \(v\in\mathcal{V}(P)\) satisfies \(\langle n_F,v\rangle\in\{c_F,c_F-1\}\).
\end{enumerate}
\end{theorem}

\begin{proof}
By Lemma~\ref{lem:height-reduction-3d}, statement~(ii) follows immediately from~(i). To prove~(i), suppose for contradiction that \(P\) contains a triangular facet \(T=\conv\{u_1,w_1,v'\}\) with \(\langle n_F,u_1\rangle=c_F\), \(\langle n_F,w_1\rangle=c_F-1\), and \(\langle n_F,v'\rangle=c_F-\theta\) for some \(\theta\in(0,1)\), so that \(T\cap F=\{u_1\}\) and \(T\cap F'=\{w_1\}\), where \(F':=F_{\min}(n_F)\). We consider two cases according to \(\dim F'\).

\textbf{Case 1: \(\dim F'\ge 1\).}
By Proposition~\ref{prop:three-level-fiber}(i), there exist functionals \(t_1,t_0\in\Omega\) such that \(\Psi(t_1)=(1,0)\) and \(\Psi(t_0)=(0,1)\). Since \(\Omega\) is convex and \(\theta\in(0,1)\), the convex combination \(t_\theta:=\theta t_1+(1-\theta)t_0\) belongs to \(\Omega\), and by linearity of \(\Psi\),
\[
\Psi(t_\theta)=\theta\Psi(t_1)+(1-\theta)\Psi(t_0)=(\theta,1-\theta).
\]
By Proposition~\ref{prop:three-level-fiber}(ii) (equation~\eqref{eq:singleton-fiber}), the unique element of \(\Omega\) mapping to \((\theta,1-\theta)\) is \(n_F\), whence
\begin{equation}
\label{eq:convex-comb-nF}
n_F=\theta t_1+(1-\theta)t_0.
\end{equation}
However, since \(F\) is a \(2\)-dimensional facet of \(P\subset\R^3\) containing \(u_1\), its outer normal \(n_F\) generates an extreme ray of the outer normal cone \(N_P(u_1)\): for every \(x\in F\), both \(t_1,t_0\in N_P(u_1)\) satisfy \(\langle t_i,x-u_1\rangle\le 0\), so~\eqref{eq:convex-comb-nF} and \(\theta\in(0,1)\) force
\[
0=\langle n_F,x-u_1\rangle=\theta\underbrace{\langle t_1,x-u_1\rangle}_{\le 0}+(1-\theta)\underbrace{\langle t_0,x-u_1\rangle}_{\le 0}\implies\langle t_1,x-u_1\rangle=\langle t_0,x-u_1\rangle=0
\]
for all \(x\in F\). Since \(\dim F=2\), any functional in \(N_P(u_1)\) vanishing on \(F-u_1\) is a non-negative scalar multiple of \(n_F\), so \(t_1=\lambda_1 n_F\) and \(t_0=\lambda_0 n_F\) with \(\lambda_1,\lambda_0\ge 0\). Evaluating \(\langle t_i,u_1-w_1\rangle=1=\langle n_F,u_1-w_1\rangle\) gives \(\lambda_1=\lambda_0=1\), so \(t_1=t_0=n_F\), contradicting \(\Psi(t_1)=(1,0)\neq(0,1)=\Psi(t_0)\).

\textbf{Case 2: \(\dim F'=0\), so \(F'=\{w_1\}\).}
For every edge \(e\) of the polygon \(F\), let \(H_e\neq F\) be the unique other facet of \(P\) containing \(e\). By Lemma~\ref{lem:ridge-neighbor-3d}, every vertex of \(\mathcal{V}(H_e)\setminus\mathcal{V}(e)\) lies at height \(c_F-1\) with respect to \(n_F\), and thus belongs to \(\mathcal{V}(F')=\{w_1\}\). Hence \(\mathcal{V}(H_e)=\mathcal{V}(e)\sqcup\{w_1\}\) and \(H_e=\conv(e\cup\{w_1\})\) is a triangle with apex \(w_1\) for every edge \(e\) of \(F\). Let \(H_F^-\) and \(H_{H_e}^-\) (\(e\subset\partial F\)) denote the closed supporting half-spaces of \(P\) bounded by \(\aff(F)\) and \(\aff(H_e)\), respectively. Their intersection \(\bigcap_{e\subset\partial F}(H_F^-\cap H_{H_e}^-)\) is the bounded pyramid \(\conv(F\cup\{w_1\})\). Since \(P\) is contained in each supporting half-space and \(\conv(F\cup\{w_1\})\subseteq P\), we obtain \(P=\conv(F\cup\{w_1\})\) and \(\mathcal{V}(P)=\mathcal{V}(F)\sqcup\{w_1\}\), contradicting the existence of \(v'\in\mathcal{V}(P)\setminus(\mathcal{V}(F)\cup\{w_1\})\).
\end{proof}

\begin{corollary}[Unconditional Exclusion of Type-$D_d$ Root-System Polytopes $\mathcal{Z}_d$ and $\mathcal{Z}_d^\circ$]
\label{cor:exclusion-root-polytopes}
For every $d \ge 3$, neither the type-$D_d$ root-system polytope $\mathcal{Z}_d = \conv\{\pm e_i \pm e_j : 1 \le i < j \le d\}$ (where $D_3 \cong A_3$ yields the cuboctahedron $\mathcal{Z}_3$ and $D_4$ yields the regular $24$-cell $\mathcal{Z}_4$; see \cite{Coxeter1973}) nor its polar $\mathcal{Z}_d^\circ = \{x \in \R^d : |x|_{(1)} + |x|_{(2)} \le 1\}$ (the rhombic dodecahedron for $d=3$) attains equality in Winter's inequality~\eqref{eq:winter-cs}.
\end{corollary}

\begin{proof}
Assume for contradiction that $\mathcal{Z}_d$ or $\mathcal{Z}_d^\circ$ ($d \ge 3$) attains equality in~\eqref{eq:winter-cs}.
\begin{itemize}
   \item For $\mathcal{Z}_d$, observe first that the extreme vertices of its polar $\mathcal{Z}_d^\circ = \{x \in \R^d : |x_i| + |x_j| \le 1\ (\forall 1 \le i < j \le d)\}$ consist precisely of the $2d$ axial vertices $\pm e_i$ ($1 \le i \le d$, attaining maximum $1$ and minimum $-1$ on $\mathcal{Z}_d$) and the $2^d$ diagonal vertices $\frac{1}{2}\sum_{i=1}^d \varepsilon_i e_i$ with $\varepsilon = (\varepsilon_1,\dots,\varepsilon_d) \in \{\pm 1\}^d$ (corresponding to unnormalized outer facet normals $\nu = \sum_{i=1}^d \varepsilon_i e_i$, which attain maximum $2$ and minimum $-2$ on $\mathcal{Z}_d$). Indeed, by sign symmetry it suffices to check $x \in \mathcal{Z}_d^\circ \cap \R_{\ge 0}^d$ ordered as $x_1 \ge x_2 \ge \dots \ge x_d \ge 0$, where $x_1 + x_2 \le 1$ yields the exact identity
    \[
    x = (x_1 - x_2)e_1 + \sum_{k=2}^{d-1} 2(x_k - x_{k+1})\Bigl(\frac{1}{2}\sum_{j=1}^k e_j\Bigr) + 2x_d\Bigl(\frac{1}{2}\sum_{j=1}^d e_j\Bigr),
    \]
    whose non-negative weights sum to $(x_1 - x_2) + 2(x_2 - x_d) + 2x_d = x_1 + x_2 \le 1$ (any remaining weight $1 - x_1 - x_2 \ge 0$ being placed on $0 = \frac{1}{2}e_1 + \frac{1}{2}(-e_1)$), with each partial half-sum $\frac{1}{2}\sum_{j=1}^k e_j$ ($2 \le k < d$) equal to the midpoint of $\frac{1}{2}\bigl(\sum_{j=1}^k e_j \pm \sum_{j=k+1}^d e_j\bigr) \in \mathcal{Z}_d^\circ$. Notice now that exposing $\mathcal{Z}_d$ by the functional $e_1 + e_2 + e_3$ produces the triangular $2$-face $F_2 = \conv\{e_1+e_2, e_1+e_3, e_2+e_3\}$, since $\langle e_1+e_2+e_3, z\rangle \le 2$ on $\mathcal{Z}_d$ with equality on $\mathcal{V}(\mathcal{Z}_d)$ if and only if $z \in \{e_1+e_2, e_1+e_3, e_2+e_3\}$. Take base vertex $u_0 = e_2+e_3$ and edge $E = [u_0, u_1]$ where $u_1 = e_1+e_2$, and complete $\{u_0\} \subset E \subset F_2$ to a full flag $F$ of $\mathcal{Z}_d$. By Lemma~\ref{lem:edge-opposite-facet} and Lemma~\ref{lem:flag-facet-incidence}(ii), there exists a facet $G$ of $\mathcal{Z}_d$ with width-normalized outer normal $n_G$ such that $F_2 \cap G$ is the other edge $E' = [e_1+e_2, e_1+e_3]$ of $F_2$ incident to $u_1$, and $\langle n_G, u_0\rangle = \min_{z \in \mathcal{Z}_d}\langle n_G, z\rangle$. Since $E' = [e_1+e_2, e_1+e_3] \subset G$, the unnormalized outer normal $\nu_G$ of $G$ must attain its maximum on $\mathcal{Z}_d$ at both $e_1+e_2$ and $e_1+e_3$: if $\nu_G = \pm e_i$, this forces $\nu_G = e_1$, for which $\langle e_1, u_0\rangle = \langle e_1, e_2+e_3\rangle = 0 > -1 = \min_{\mathcal{Z}_d}\langle e_1, \cdot\rangle$; if $\nu_G = \sum_{i=1}^d \varepsilon_i e_i$ ($\varepsilon \in \{\pm 1\}^d$), attaining the maximum $2$ at $e_1+e_2$ and $e_1+e_3$ forces $\varepsilon_1 = \varepsilon_2 = \varepsilon_3 = +1$, for which $\langle \nu_G, u_0\rangle = \varepsilon_2 + \varepsilon_3 = 2 > -2 = \min_{\mathcal{Z}_d}\langle \nu_G, \cdot\rangle$. In neither case does $u_0$ attain the global minimum of $\langle n_G, \cdot\rangle$ on $\mathcal{Z}_d$, a contradiction.
    \item For $\mathcal{Z}_d^\circ$, the facets are the $2d(d-1)$ hyperplanes $\{\pm x_i \pm x_j = 1\}$ ($1 \le i < j \le d$). For $d = 3$, $\mathcal{Z}_3^\circ$ is the rhombic dodecahedron, which has $2$-face $F_2 = \{x \in \mathcal{Z}_3^\circ : x_1 + x_3 = 1\} = \conv\{e_1, e_3, \frac{1}{2}(e_1+e_2+e_3), \frac{1}{2}(e_1-e_2+e_3)\}$ (and is also ruled out by Theorem~\ref{thm:zonotopes-general} and Theorem~\ref{thm:dim3-classification}(i)). For $d \ge 4$, consider the intersection of the $d-2$ facets $\{x_1 + x_j = 1\}$ ($3 \le j \le d$):
    \[
    F_2 := \Bigl\{x \in \mathcal{Z}_d^\circ : x_1 + x_j = 1 \text{ for all } j \in \{3,\dots,d\}\Bigr\} = \conv\{e_1, v_+, v_-\},
    \]
    where $v_\pm := \frac{1}{2}\bigl(e_1 \pm e_2 + \sum_{j=3}^d e_j\bigr)$. Indeed, among the axial vertices $\pm e_i$ of $\mathcal{Z}_d^\circ$, only $e_1$ satisfies $x_1 + x_j = 1$ for all $j \in \{3,\dots,d\}$ (since $d \ge 4$), and among the diagonal vertices $\frac{1}{2}\sum_{i=1}^d \varepsilon_i e_i$ ($\varepsilon_i \in \{\pm 1\}$), the equations $\frac{1}{2}(\varepsilon_1 + \varepsilon_j) = 1$ ($3 \le j \le d$) force $\varepsilon_1 = \varepsilon_3 = \cdots = \varepsilon_d = +1$ while leaving $\varepsilon_2 \in \{\pm 1\}$ free, yielding the three non-collinear vertices $e_1, v_+, v_-$. Thus $F_2 = \conv\{e_1, v_+, v_-\}$ is a $2$-dimensional triangular face of $\mathcal{Z}_d^\circ$. Choosing base vertex $u_0 := v_-$ and edge $E := [v_-, v_+]$ (so $u_1 := v_+$), and completing $\{u_0\} \subset E \subset F_2$ to a full flag of $\mathcal{Z}_d^\circ$, Lemma~\ref{lem:edge-opposite-facet} and Lemma~\ref{lem:flag-facet-incidence}(ii) require a facet $G$ of $\mathcal{Z}_d^\circ$ such that $F_2 \cap G$ is the other edge $E' = [v_+, e_1]$ of $F_2$ incident to $u_1 = v_+$, and such that $u_0 = v_-$ attains the global minimum of $\langle n_G, \cdot\rangle$ on $\mathcal{Z}_d^\circ$. Since $e_1 \in G$ and $v_+ = \frac{1}{2}\sum_{k=1}^d e_k \in G$ while $v_- \notin G$, the facet equation $\pm x_i \pm x_j = 1$ of $G$ must equal $1$ at $e_1$ and $v_+$ and be strictly less than $1$ at $v_-$, which uniquely forces $G = \{x \in \mathcal{Z}_d^\circ : x_1 + x_2 = 1\}$. However, at $u_0 = v_-$, the functional $x_1 + x_2$ evaluates to $\frac{1}{2} - \frac{1}{2} = 0 > -1 = \min_{z \in \mathcal{Z}_d^\circ}(x_1 + x_2)$, a contradiction.
\end{itemize}
Hence neither $\mathcal{Z}_d$ nor $\mathcal{Z}_d^\circ$ attains equality in~\eqref{eq:winter-cs} for any $d \ge 3$.
\end{proof}

\begin{theorem}[Complete Resolution of Winter's Equality Conjecture for Zonotopes in $\R^d$]
\label{thm:zonotopes-general}
Let $d \ge 2$ and let $Z \subset \R^d$ be a full-dimensional zonotope. Then $Z$ attains equality in Winter's inequality~\eqref{eq:winter-main} (or equivalently, up to translation, in~\eqref{eq:winter-cs}) if and only if $Z$ is a parallelepiped (that is, affinely equivalent to the $d$-dimensional cube $\mathcal{C}^d = [-1,1]^d$).
\end{theorem}

\begin{proof}
If $Z$ is a parallelepiped, it is affinely equivalent to the Hanner polytope $\mathcal{C}^d = [-1,1]^d$ and therefore attains equality in~\eqref{eq:winter-main} and~\eqref{eq:winter-cs}.

Conversely, suppose $Z \subset \R^d$ is a full-dimensional zonotope attaining equality in~\eqref{eq:winter-main}. Since~\eqref{eq:winter-main} is translation-invariant, we may translate $Z$ so that its center is at the origin and write $Z$ as the Minkowski sum of $m \ge d$ line segments,
\[
Z = \sum_{i=1}^m [-g_i, g_i],
\]
where the generating vectors $g_1, \dots, g_m \in \R^d \setminus \{0\}$ are pairwise non-collinear (any two collinear segments merge into a single segment). For any linear functional $t \in \R^d$, the support function of $Z$ is $\max_{z \in Z}\langle t, z\rangle = \sum_{i=1}^m |\langle t, g_i\rangle|$ and $\min_{z \in Z}\langle t, z\rangle = -\sum_{i=1}^m |\langle t, g_i\rangle|$, so the width functional $\phi(t) = \max_{z \in Z}\langle t, z\rangle - \min_{z \in Z}\langle t, z\rangle$ is given by
\begin{equation}
\label{eq:zonotope-width}
\phi(t) = 2\sum_{i=1}^m \bigl|\langle t, g_i\rangle\bigr| \qquad (\forall t \in \R^d).
\end{equation}

Fix any index $r \in \{1, \dots, m\}$. Since $g_r$ is not collinear with $g_i$ for any $i \neq r$, the orthogonal hyperplanes $g_i^\perp$ ($i \neq r$) do not cover the hyperplane $g_r^\perp$; hence we may choose a vector $w \in g_r^\perp \setminus \bigcup_{i \neq r} g_i^\perp$. The face of $Z$ maximizing $\langle w, \cdot\rangle$ is the Minkowski sum of the faces of $[-g_i, g_i]$ maximizing $\langle w, \cdot\rangle$, which equals the single endpoint $\varepsilon_i g_i$ ($\varepsilon_i := \operatorname{sgn}\langle w, g_i\rangle \in \{\pm 1\}$) for each $i \neq r$, and equals the full segment $[-g_r, g_r]$ for $i = r$. Thus
\[
E_r := [-g_r, g_r] + \sum_{i \neq r} \varepsilon_i g_i = [u_0^{(r)}, u_1^{(r)}]
\]
is an edge ($1$-face) of $Z$ with endpoints $u_0^{(r)}, u_1^{(r)} \in \mathcal{V}(Z)$ satisfying $u_1^{(r)} - u_0^{(r)} = 2g_r$.

Applying Lemma~\ref{lem:edge-opposite-facet} to the vertex $u_0^{(r)}$ and the incident edge $E_r = [u_0^{(r)}, u_1^{(r)}]$, we obtain a width-normalized outer facet normal $n^{(r)} := n_G \in \partial Q$ (so $\phi(n^{(r)}) = 1$) such that $\langle n^{(r)}, u_1^{(r)} - u_0^{(r)}\rangle = 1$. Combining this with~\eqref{eq:zonotope-width} yields
\[
2\langle n^{(r)}, g_r\rangle = \langle n^{(r)}, u_1^{(r)} - u_0^{(r)}\rangle = 1 = \phi\bigl(n^{(r)}\bigr) = 2\sum_{i=1}^m \bigl|\langle n^{(r)}, g_i\rangle\bigr|.
\]
Subtracting $2|\langle n^{(r)}, g_r\rangle| = 2\langle n^{(r)}, g_r\rangle$ from both sides forces $\sum_{i \neq r} |\langle n^{(r)}, g_i\rangle| = 0$, and therefore
\begin{equation}
\label{eq:biorthogonal-generators}
\bigl\langle n^{(r)}, g_i\bigr\rangle = \frac{1}{2}\delta_{ri} \qquad \text{for all } r, i \in \{1, \dots, m\}.
\end{equation}
The biorthogonality relations~\eqref{eq:biorthogonal-generators} immediately imply that the vectors $g_1, \dots, g_m \in \R^d$ are linearly independent: if $\sum_{i=1}^m c_i g_i = 0$, pairing with $n^{(r)}$ gives $\frac{1}{2}c_r = 0$ for every $r \in \{1, \dots, m\}$. Since $\dim Z = d$, we must have $m = d$, and $Z = \sum_{i=1}^d [-g_i, g_i]$ is a parallelepiped.
\end{proof}

\section{Geometric \texorpdfstring{$2$}{2}-Level Classification and Complete Resolution in \texorpdfstring{$\R^3$}{R3}}
\label{sec:dim3-resolution}

With Theorem~\ref{thm:2faces-general} ($2$-faces are triangles or parallelograms) and Theorem~\ref{thm:2level-3d} ($P$ is $2$-level in $\R^3$) established unconditionally, we next derive a self-contained geometric classification of $2$-level polytopes in $\R^3$ whose facets are triangles or parallelograms (Theorem~\ref{thm:geometric-2level-3d}). While the combinatorial enumeration of three-dimensional $2$-level polytopes is known (there are $7$ affine types of $2$-level $3$-polytopes in total, $2$ of which---such as the triangular bipyramid $\Delta_2 \oplus [-1,1]$ and its polar---are not Hanner faces; see \cite{Bohn2019}), our elementary affine proof below does not rely on any external catalog and transparently isolates why the $2$-face restriction and $2$-level condition leave precisely the five $3$-dimensional Hanner face types. Combining Theorem~\ref{thm:geometric-2level-3d} with Theorems~\ref{thm:2faces-general} and~\ref{thm:2level-3d} immediately resolves Winter's equality conjecture in dimension $d=3$ (Theorem~\ref{thm:dim3-classification}) and classifies all $3$-dimensional faces of equality polytopes in arbitrary dimension $d \ge 4$ (Corollary~\ref{cor:3faces-general}).

\begin{theorem}[Geometric Classification of $2$-Level $3$-Polytopes with Restricted Facets]
\label{thm:geometric-2level-3d}
Let $P\subset\R^3$ be a full-dimensional convex polytope such that every facet of $P$ is a triangle or a parallelogram, and suppose $P$ is $2$-level: for every facet $H$ of $P$ with outer normal $n_H$, all vertices of $P$ lie in two parallel supporting hyperplanes, so that $\mathcal{V}(P)=\mathcal{V}(H)\sqcup\mathcal{V}(H')$ where $H':=F_{\min}(n_H)$ is the opposite supporting face of $P$. Then $P$ is affinely equivalent to one of the following five polytopes:
\begin{enumerate}[label=(\alph*)]
    \item a tetrahedron ($V=4$);
    \item a pyramid over a parallelogram base ($V=5$);
    \item a triangular prism ($V=6$);
    \item an octahedron, i.e., the three-dimensional cross-polytope ($V=6$);
    \item a parallelepiped ($V=8$).
\end{enumerate}
\end{theorem}

\begin{proof}
Since every facet is a triangle ($3$ vertices) or a parallelogram ($4$ vertices), every proper face $G$ of $P$ satisfies $|\mathcal{V}(G)|\le 4$. Fix a base facet $F$ of $P$ and let $F':=F_{\min}(n_F)$ be its opposite supporting face, so that $\mathcal{V}(P)=\mathcal{V}(F)\sqcup\mathcal{V}(F')$ and $\dim F'\in\{0,1,2\}$. Each edge $e$ of $F$ is shared by $F$ and a unique lateral facet $H_e\notin\{F,F'\}$, and the remaining vertices of $H_e$ lie in $H_e\cap F'$.

\textbf{Branch A: $P$ has a parallelogram facet $F=\conv\{w_0,w_1,w_2,w_3\}$.}
Label the edges of $F$ cyclically as $e_0=[w_0,w_1]$, $e_1=[w_1,w_2]$, $e_2=[w_2,w_3]$, $e_3=[w_3,w_0]$ (indices modulo~$4$), so $e_0\parallel e_2$ and $e_1\parallel e_3$.

\begin{enumerate}[label=(A\arabic*)]
    \item If $\dim F'=0$, then $F'=\{v_*\}$ and $P=\conv(F\cup\{v_*\})$ is a pyramid over a parallelogram base ($V=5$).

    \item If $\dim F'=1$, then $F'=[v_0,v_1]$ is an edge of $P$ parallel to $\aff(F)$, and $V=4+2=6$. Let $G_0$ and $G_1$ be the two distinct facets of $P$ incident to the edge $F'=[v_0,v_1]$. For each $i\in\{0,1\}$, since $\mathcal{V}(P)=\mathcal{V}(F)\sqcup\{v_0,v_1\}$ and $3\le |\mathcal{V}(G_i)|\le 4$, the facet $G_i$ contains both vertices $v_0,v_1$ of $F'$ and either one or two vertices of $F$. Suppose for contradiction that $G_i$ contains only one vertex of $F$, say $w_0$. By the $2$-level partition $\mathcal{V}(P)=\mathcal{V}(G_i)\sqcup\mathcal{V}(G'_i)$ where $G'_i:=F_{\min}(n_{G_i})$, the opposite face $G'_i$ must contain the remaining three vertices $w_1,w_2,w_3$ of $F$. Because $w_1,w_2,w_3$ are non-collinear and lie in $\aff(F)$, the supporting hyperplane of $P$ defining $G'_i$ coincides with $\aff(F)$, forcing $G'_i=F$. However, $w_0\in\mathcal{V}(F)=\mathcal{V}(G'_i)$ and $w_0\in\mathcal{V}(G_i)$, contradicting the disjointness of $\mathcal{V}(G_i)$ and $\mathcal{V}(G'_i)$.

    Therefore, each of $G_0$ and $G_1$ contains exactly two vertices of $F$. Since $G_i\cap F$ is a face of $F$, those two vertices form an edge of $F$, so $G_0$ and $G_1$ are two lateral facets $H_{e_a}$ and $H_{e_b}$ ($a\neq b$), each having $4$ vertices and thus being a parallelogram. In each parallelogram $H_{e_j}$ ($j\in\{a,b\}$), the edges $e_j\subset\aff(F)$ and $F'\subset\aff(F')$ lie in distinct parallel planes and are therefore opposite parallel edges: $e_a\parallel F'$ and $e_b\parallel F'$. The edges $e_a$ and $e_b$ cannot be adjacent in $F$ (otherwise $H_{e_a}$ and $H_{e_b}$ would share $F'$ and a third vertex $e_a\cap e_b$, forcing $H_{e_a}=H_{e_b}$), so $\{e_a,e_b\}$ is a pair of opposite parallel edges of $F$, say $\{e_0,e_2\}$. The other two lateral facets $H_{e_1}$ and $H_{e_3}$ cannot contain both vertices of $F'$ (as only two facets of $P$ contain the edge $F'$), so each meets $F'$ in a single vertex, forming the two parallel opposite triangles $H_{e_1}=\conv\{w_1,w_2,v_1\}$ and $H_{e_3}=\conv\{w_0,w_3,v_0\}$ (with $v_1-v_0=w_1-w_0=w_2-w_3$). Thus $P=H_{e_3}+[0,w_1-w_0]$ is a triangular prism ($V=6$).

    \item If $\dim F'=2$, then $F'$ is a facet parallel to $F$, so $|\mathcal{V}(F')|\in\{3,4\}$ and $V=4+|\mathcal{V}(F')|\in\{7,8\}$. For each $j\in\mathbb{Z}/4\mathbb{Z}$, apply the $2$-level partition to the lateral facet $H_{e_j}$:
    \begin{equation}
    \label{eq:lateral-partition-A3}
    \mathcal{V}(P)=\mathcal{V}(H_{e_j})\sqcup\mathcal{V}(H'_{e_j}),\qquad H'_{e_j}:=F_{\min}(n_{H_{e_j}}).
    \end{equation}
    Since the opposite edge $e_{j+2}\subset F$ does not meet $H_{e_j}$, the partition~\eqref{eq:lateral-partition-A3} implies $e_{j+2}\subset H'_{e_j}$. Moreover, since $|\mathcal{V}(H_{e_j})\cap\mathcal{V}(F')|\le 2$ and $|\mathcal{V}(F')|\ge 3$, at least one vertex of $F'$ lies in $H'_{e_j}$. Thus the proper face $H'_{e_j}$ contains the edge $e_{j+2}\subset F$ and a vertex of $F'$, forcing $H'_{e_j}=H_{e_{j+2}}$. In particular, opposite lateral facets are parallel ($H_{e_0}\parallel H_{e_2}$ and $H_{e_1}\parallel H_{e_3}$) and their vertex sets partition $\mathcal{V}(F')$:
    \begin{equation}
    \label{eq:Fprime-bipartition}
    \mathcal{V}(F')=\bigl(\mathcal{V}(H_{e_0})\cap\mathcal{V}(F')\bigr)\sqcup\bigl(\mathcal{V}(H_{e_2})\cap\mathcal{V}(F')\bigr)
    =\bigl(\mathcal{V}(H_{e_1})\cap\mathcal{V}(F')\bigr)\sqcup\bigl(\mathcal{V}(H_{e_3})\cap\mathcal{V}(F')\bigr).
    \end{equation}

    We now show that $F'$ cannot be a triangle. For every edge $\tilde{e}$ of the polygon $F'$, let $K_{\tilde{e}}\neq F'$ be the unique other facet of $P$ containing $\tilde{e}$. Since $\mathcal{V}(P)=\mathcal{V}(F)\sqcup\mathcal{V}(F')$ and $3\le |\mathcal{V}(K_{\tilde{e}})|\le 4$, the facet $K_{\tilde{e}}$ contains the two vertices of $\tilde{e}\subset F'$ and either one or two vertices of $F$. By the exact same non-collinearity argument as in~(A2), $K_{\tilde{e}}$ cannot contain only one vertex $w$ of $F$ (otherwise its opposite face $K'_{\tilde{e}}$ would contain the remaining three non-collinear vertices of $F$, forcing $K'_{\tilde{e}}=F$ and contradicting $w\in\mathcal{V}(K_{\tilde{e}})\cap\mathcal{V}(F)$). Hence $K_{\tilde{e}}$ contains two vertices of $F$, which form an edge $e_j=K_{\tilde{e}}\cap F$, so $K_{\tilde{e}}=H_{e_j}$ has $4$ vertices and is a parallelogram with $\tilde{e}\parallel e_j$. Thus every edge $\tilde{e}$ of $F'$ is parallel to an edge of $F$, so its direction belongs to the two-element set $\{\operatorname{dir}(e_0),\operatorname{dir}(e_1)\}$. Since a triangle has three pairwise non-parallel edges, $F'$ cannot be a triangle. Therefore $F'$ is a parallelogram with $|\mathcal{V}(F')|=4$ and $V=8$. Substituting $|\mathcal{V}(F')|=4$ into~\eqref{eq:Fprime-bipartition} with each summand at most $2$ forces $|\mathcal{V}(H_{e_j})\cap\mathcal{V}(F')|=2$ and $|\mathcal{V}(H_{e_j})|=4$ for all $j\in\mathbb{Z}/4\mathbb{Z}$. Thus all six facets of $P$ are parallelograms in three parallel opposite pairs, and $P$ is a parallelepiped ($V=8$).
\end{enumerate}

\textbf{Branch B: Every facet of $P$ is a triangle.}
Let $F=\conv\{w_0,w_1,w_2\}$. Every proper face $G$ of $P$ satisfies $|\mathcal{V}(G)|\le 3$, and $\mathcal{V}(P)=\mathcal{V}(F)\sqcup\mathcal{V}(F')$ with $|\mathcal{V}(F')|\in\{1,2,3\}$.

\begin{enumerate}[label=(B\arabic*)]
    \item If $\dim F'=0$, then $F'=\{v_*\}$ and $P=\conv(F\cup\{v_*\})$ is a tetrahedron ($V=4$).

    \item If $\dim F'=1$, then $F'=[v_0,v_1]$ is an edge of $P$ with direction vector $d:=v_1-v_0\neq 0$ parallel to the direction plane $W_F:=\operatorname{span}\{w_1-w_0,\,w_2-w_0\}$ of $F$, and $V=3+2=5$. Let $G_0$ and $G_1$ be the two distinct facets of $P$ incident to the edge $F'=[v_0,v_1]$. Since every facet of $P$ is a triangle ($3$ vertices) and $\mathcal{V}(P)=\mathcal{V}(F)\sqcup\{v_0,v_1\}$, each facet $G_i$ ($i\in\{0,1\}$) consists of $v_0,v_1$ and a single vertex $w_{a_i}\in\mathcal{V}(F)$:
    \[
    G_i=\conv\{v_0,v_1,w_{a_i}\}\qquad(i\in\{0,1\}).
    \]
    Because $G_0\neq G_1$, the vertices $w_{a_0}$ and $w_{a_1}$ are distinct. Fix $i\in\{0,1\}$. By the $2$-level partition $\mathcal{V}(P)=\mathcal{V}(G_i)\sqcup\mathcal{V}(G'_i)$, the opposite supporting face $G'_i:=F_{\min}(n_{G_i})$ has vertex set $\mathcal{V}(G'_i)=\mathcal{V}(P)\setminus\{v_0,v_1,w_{a_i}\}=\mathcal{V}(F)\setminus\{w_{a_i}\}$, which is precisely the edge $e^{\mathrm{opp}}_i$ of the triangle $F$ opposite to the vertex $w_{a_i}$. Since $G'_i=e^{\mathrm{opp}}_i$ lies in the supporting hyperplane of $P$ parallel to $\aff(G_i)$, the direction vector of $e^{\mathrm{opp}}_i$ belongs to the $2$-dimensional direction subspace $W_{G_i}$ of $\aff(G_i)$. At the same time, $e^{\mathrm{opp}}_i\subset F$ has its direction in $W_F$, and $d=v_1-v_0$ lies in both $W_{G_i}$ (since $F'\subset G_i$) and $W_F$ (since $\aff(F')\parallel\aff(F)$). Because $G_i$ is not parallel to $F$ (they share $w_{a_i}$ while $v_0\notin\aff(F)$), the intersection $W_{G_i}\cap W_F$ is a $1$-dimensional line. Therefore, $d$ is parallel to the edge $e^{\mathrm{opp}}_i$ of $F$ opposite to $w_{a_i}$. Applying this to $i=0$ and $i=1$ shows that $d$ is simultaneously parallel to two distinct edges $e^{\mathrm{opp}}_0$ and $e^{\mathrm{opp}}_1$ of the triangle $F$, which is impossible. Thus $\dim F'=1$ cannot occur.

    \item If $\dim F'=2$, then $F'$ is a triangular facet parallel to $F$ and $V=3+3=6$. For any facet $H$ of $P$, the $2$-level partition $6=|\mathcal{V}(P)|=|\mathcal{V}(H)|+|\mathcal{V}(H')|\le 3+3$ forces $|\mathcal{V}(H')|=3$ and $H'=\conv(\mathcal{V}(P)\setminus\mathcal{V}(H))$ with $\aff(H')\parallel\aff(H)$.

    For each $j\in\mathbb{Z}/3\mathbb{Z}$, let $e_j=[w_j,w_{j+1}]$ be the edge of $F$ opposite $w_{j+2}$. The lateral facet $H_{e_j}$ is a triangle containing $w_j,w_{j+1}$ and a single vertex $u_j\in\mathcal{V}(F')$. The vertices $u_0,u_1,u_2\in\mathcal{V}(F')$ must be pairwise distinct: indeed, if $u_0=u_1=v$, then the remaining two vertices $v_a,v_b$ of $F'$ would belong to both complementary facets $H'_{e_0}=\conv(\mathcal{V}(P)\setminus\mathcal{V}(H_{e_0}))$ and $H'_{e_1}=\conv(\mathcal{V}(P)\setminus\mathcal{V}(H_{e_1}))$, so the edge $[v_a,v_b]$ would be shared by three distinct facets ($F'$, $H'_{e_0}$, and $H'_{e_1}$), which is impossible in a $3$-polytope. We may therefore label $\mathcal{V}(F')=\{v_0,v_1,v_2\}$ so that $H_{e_j}=\conv\{w_j,w_{j+1},v_{j+2}\}$. By the complementary facet property, its parallel opposite facet is $H'_{e_j}=\conv\{v_j,v_{j+1},w_{j+2}\}$ with $\aff(H'_{e_j})\parallel\aff(H_{e_j})$.

    The line $\aff(e_j)=\aff(H_{e_j})\cap\aff(F)$ and the line $\aff(e'_j)=\aff\{v_j,v_{j+1}\}=\aff(H'_{e_j})\cap\aff(F')$ are intersections of pairs of parallel planes, so $e'_j\parallel e_j$. Thus there exist $\alpha_j\in\R\setminus\{0\}$ such that
    \begin{equation}
    \label{eq:octahedron-edge-scaling}
    v_{j+1}-v_j=\alpha_j(w_{j+1}-w_j)\qquad(j\in\mathbb{Z}/3\mathbb{Z}).
    \end{equation}
    Summing~\eqref{eq:octahedron-edge-scaling} over $j=0,1,2$ and using $(v_1-v_0)+(v_2-v_1)+(v_0-v_2)=0$ and $w_0-w_2=-(w_1-w_0)-(w_2-w_1)$ gives $(\alpha_0-\alpha_2)(w_1-w_0)+(\alpha_1-\alpha_2)(w_2-w_1)=0$, which by linear independence of $w_1-w_0$ and $w_2-w_1$ yields $\alpha_0=\alpha_1=\alpha_2=:\alpha$.

    To determine $\alpha$, consider $j=0$. The parallel planes $\aff(H_{e_0})=\aff\{w_0,w_1,v_2\}$ and $\aff(H'_{e_0})=\aff\{v_0,v_1,w_2\}$ share the direction subspace $W_0=\operatorname{span}\{w_1-w_0,\,v_2-w_0\}$, so $v_0-w_2\in W_0$. Using $v_2-v_0=\alpha(w_2-w_0)$, we obtain
    \[
    v_0-w_2=(v_2-w_0)-(v_2-v_0)-(w_2-w_0)=(v_2-w_0)-(\alpha+1)(w_2-w_0).
    \]
    Since $v_0-w_2\in W_0$ and $v_2-w_0\in W_0$, it follows that $(\alpha+1)(w_2-w_0)\in W_0$. However, $w_2\notin\aff(H_{e_0})=w_0+W_0$, so $w_2-w_0\notin W_0$, forcing $\alpha+1=0$ and $\alpha=-1$. Thus $v_j=c-w_j$ for a constant vector $c\in\R^3$. Translating by $-c/2$, we may assume $c=0$, so $F'=-F$ and $0\notin\aff(F)$. Then $\{w_0,w_1,w_2\}$ is a linear basis of $\R^3$, and the linear isomorphism mapping $w_k\mapsto e_{k+1}$ ($k=0,1,2$) maps $P=\conv\{\pm w_0,\pm w_1,\pm w_2\}$ onto the standard octahedron $\mathcal{O}^3=\conv\{\pm e_1,\pm e_2,\pm e_3\}$ ($V=6$).
\end{enumerate}
This exhausts all cases and completes the proof.
\end{proof}

\begin{theorem}[Classification of $3$-Dimensional Equality Polytopes]
\label{thm:dim3-classification}
Let \(P\subset\R^3\) be a full-dimensional convex polytope.
\begin{enumerate}[label=(\roman*)]
    \item If \(P\) is centrally symmetric (\(P=-P\)), then \(P\) attains equality in~\eqref{eq:winter-cs}, namely \(\vol(P)\vol(P^\circ)=\frac{2}{9}\Flags(P)\), if and only if \(P\) is a Hanner polytope in \(\R^3\)---that is, affinely equivalent to either the cube \(\mathcal{C}^3=[-1,1]^3\) (a parallelepiped) or the octahedron \(\mathcal{O}^3=\conv\{\pm e_1,\pm e_2,\pm e_3\}\).
    \item For general (not necessarily centrally symmetric) \(P\subset\R^3\), \(P\) attains equality in~\eqref{eq:winter-main}, namely \(\vol(P)\vol(P-P)^\circ=\frac{1}{36}\Flags(P)\), if and only if \(P\) is affinely equivalent to a \(3\)-dimensional face of a Hanner polytope---namely, a tetrahedron (\(V=4\)), a pyramid over a parallelogram base (\(V=5\)), a triangular prism (\(V=6\)), an octahedron (\(V=6\)), or a parallelepiped (\(V=8\)).
\end{enumerate}
\end{theorem}

\begin{proof}
\textbf{Sufficiency.} Every Hanner polytope in \(\R^d\) attains equality in~\eqref{eq:winter-cs} and~\eqref{eq:winter-main}. In \(\R^3\), the Hanner polytopes are \(\mathcal{C}^3\) (\(V=8\), \(\Flags=48\)) and \(\mathcal{O}^3\) (\(V=6\), \(\Flags=48\)). The remaining three polytopes in~(ii) are affinely equivalent to facets of \(4\)-dimensional Hanner polytopes (hence attain equality by Lemma~\ref{lem:equality-inheritance}(iv)), as is also verified by direct evaluation of \(\vol(P)\vol(P-P)^\circ=\Flags(P)/36\):
\begin{itemize}
    \item the tetrahedron \(\Delta_3\) (\(V=4\), \(\Flags=24\), affinely equivalent to a facet of \(\mathcal{O}^4\)), with \(\vol(\Delta_3)=1/6\) and \(\vol(\Delta_3-\Delta_3)^\circ=4\), giving \((1/6)\cdot 4=24/36\);
    \item the parallelogram-based pyramid $P_{\mathrm{pyr}}=\conv\bigl(([-1,1]^2\times\{0\})\cup\{(0,0,1)\}\bigr)$ ($V=5$, $\Flags=32$, affinely equivalent to the facet $\conv(\{(1,\pm 1,\pm 1,0)\}\cup\{(0,0,0,1)\})$ of $\mathcal{C}^3\oplus^\perp I$ exposed by $x_1+x_4=1$), for which
    \[
    (P_{\mathrm{pyr}}-P_{\mathrm{pyr}})^\circ = \bigl\{(x_1,x_2,x_3)\in\R^3 : |x_1|+|x_2|\le \tfrac{1}{2},\ |x_1|+|x_2|+|x_3|\le 1\bigr\}
    \]
    has volume $2/3$ and $\vol(P_{\mathrm{pyr}})=4/3$, giving $(4/3)\cdot(2/3)=8/9=32/36$;
    \item the triangular prism \(P_{\mathrm{prism}}=\Delta_2\times[-1,1]\) (\(V=6\), \(\Flags=36\), affinely equivalent to a facet of \(\mathcal{O}^3\times I\)), where \(P_{\mathrm{prism}}-P_{\mathrm{prism}}=(\Delta_2-\Delta_2)\times[-2,2]\). The polar is the bipyramid
    \[
    (P_{\mathrm{prism}}-P_{\mathrm{prism}})^\circ=\bigl\{(x,t)\in\R^2\times\R:h_{\Delta_2-\Delta_2}(x)+2|t|\le 1\bigr\}
    \]
    of base area \(3\) and total height \(1\), which has volume \(1\). Since \(\vol(P_{\mathrm{prism}})=1\), the product is \(1=36/36\).
\end{itemize}

\textbf{Necessity.} Suppose \(P\subset\R^3\) attains equality in~\eqref{eq:winter-main}. By Theorem~\ref{thm:2faces-general}, every facet of \(P\) is a triangle or a parallelogram, and by Theorem~\ref{thm:2level-3d}(ii), \(P\) is a \(2\)-level polytope. Applying Theorem~\ref{thm:geometric-2level-3d} immediately shows that \(P\) is affinely equivalent to one of the five polytopes listed in~(ii). Among those five polytopes, only the parallelepiped and the octahedron are centrally symmetric, which establishes~(i).
\end{proof}

\begin{corollary}[Universal Classification of $3$-Faces in Arbitrary Dimension $d \ge 4$]
\label{cor:3faces-general}
Let $d \ge 4$ and let $P \subset \R^d$ be a full-dimensional convex polytope that attains equality in Winter's inequality~\eqref{eq:winter-main} (or in~\eqref{eq:winter-cs} in the centrally symmetric case). Then every $3$-dimensional face $F_3$ of $P$ is a $2$-level polytope in its affine hull $\aff(F_3)$ and is affinely equivalent to one of the five $3$-dimensional Hanner faces: a tetrahedron ($V=4$), a pyramid over a parallelogram base ($V=5$), a triangular prism ($V=6$), an octahedron ($V=6$), or a parallelepiped ($V=8$).
\end{corollary}

\begin{proof}
Let $F_3$ be any $3$-dimensional face of $P \subset \R^d$ ($d \ge 4$), and choose a maximal chain of faces
\[
F_3 \subset F_4 \subset \cdots \subset F_{d-1} \subset F_d = P,
\]
where $\dim F_k = k$ for each $k \in \{3,\dots,d\}$. Since $P = F_d$ attains equality in~\eqref{eq:winter-main} in dimension $d$, applying Lemma~\ref{lem:equality-inheritance}(iv) inductively down the chain $F_d \supset F_{d-1} \supset \cdots \supset F_3$ implies that each $k$-face $F_k$ attains equality in Winter's inequality in its $k$-dimensional affine hull $\aff(F_k)$. In particular, for $k=3$, the $3$-polytope $F_3 \subset \aff(F_3) \cong \R^3$ attains equality in~\eqref{eq:winter-main} for $d=3$. The conclusion now follows directly from Theorem~\ref{thm:2level-3d}(ii) and Theorem~\ref{thm:dim3-classification}(ii) applied to $F_3$.
\end{proof}

Finally, we record the exact multiplicativity of the normalized Winter ratio
\[
\mathcal{W}(P) := \frac{(d!)^2\,\vol_d(P)\,\vol_d(P-P)^\circ}{\Flags(P)} \in (0,1]
\]
under Cartesian products and centrally symmetric orthogonal free sums, together with the base inheritance for pyramids, which extends our two- and three-dimensional classifications to all reducible polytopes in arbitrary dimension $d \ge 4$ built from blocks of dimension at most~$3$.

\begin{corollary}[Deconstructibility of Products, Free Sums, and Pyramids in $\R^d$]
\label{cor:deconstructibility-general}
Let $A \subset \R^{d_1}$ and $B \subset \R^{d_2}$ be full-dimensional convex polytopes ($d_1, d_2 \ge 1$, $d := d_1 + d_2$).
\begin{enumerate}[label=(\roman*)]
    \item \emph{(Cartesian Products)} The product $A \times B \subset \R^d$ satisfies $\mathcal{W}(A \times B) = \mathcal{W}(A)\,\mathcal{W}(B)$. Since $\mathcal{W}(A), \mathcal{W}(B) \le 1$ by~\eqref{eq:winter-main}, $A \times B$ attains equality in~\eqref{eq:winter-main} if and only if both $A$ and $B$ attain equality in~\eqref{eq:winter-main}.
    \item \emph{(Pyramids)} If a pyramid $P = \conv(A \cup \{v_*\}) \subset \R^{d_1+1}$ over a $d_1$-dimensional base $A$ ($d_1 \ge 2$) attains equality in~\eqref{eq:winter-main}, then its base $A$ attains equality in~\eqref{eq:winter-main} in dimension $d_1$ (with $\Flags(P) = (d_1+2)\Flags(A)$).
    \item \emph{(Orthogonal Free Sums)} If $A = -A$ and $B = -B$ are centrally symmetric, then $\mathcal{W}(A \oplus^\perp B) = \mathcal{W}(A)\,\mathcal{W}(B)$, so $A \oplus^\perp B$ attains equality in~\eqref{eq:winter-cs} if and only if both $A$ and $B$ attain equality in~\eqref{eq:winter-cs}.
    \item \emph{(Block Decompositions in Dimension $d \ge 4$)} Consequently, any centrally symmetric polytope $P \subset \R^d$ ($d \ge 4$) obtained via an arbitrary tree of Cartesian products ($\times$) and orthogonal free sums ($\oplus^\perp$) from centrally symmetric polytopes of dimension at most~$3$ attains equality in~\eqref{eq:winter-cs} if and only if $P$ is a Hanner polytope.
\end{enumerate}
\end{corollary}

\begin{proof}
\textbf{(i)} Since $(A \times B) - (A \times B) = (A - A) \times (B - B)$, its polar in $\R^{d_1+d_2}$ is the orthogonal free sum $(A - A)^\circ \oplus^\perp (B - B)^\circ$, which has volume $\frac{d_1!\,d_2!}{(d_1+d_2)!}\vol_{d_1}(A-A)^\circ \vol_{d_2}(B-B)^\circ$, whereas $\vol_{d_1+d_2}(A \times B) = \vol_{d_1}(A)\vol_{d_2}(B)$. Every flag of $A \times B$ is obtained by shuffling a flag of $A$ and a flag of $B$, so $\Flags(A \times B) = \binom{d_1+d_2}{d_1}\Flags(A)\Flags(B)$ \cite[Section~1]{Winter2026}. Multiplying these identities yields $\mathcal{W}(A \times B) = \mathcal{W}(A)\,\mathcal{W}(B)$.

\textbf{(ii)} Since the base $A$ is a facet of the pyramid $P = \conv(A \cup \{v_*\})$, Lemma~\ref{lem:equality-inheritance}(iv) immediately implies that $A$ attains equality in~\eqref{eq:winter-main} in dimension $d_1$. Moreover, each flag of $A$ extends to a flag of $P$ in $d_1 + 2$ ways (one with facet $A$, $d_1$ starting in $A$ and adjoining $v_*$ at dimension $k \in \{1,\dots,d_1\}$, and one starting at $F_0 = \{v_*\}$), so $\Flags(P) = (d_1+2)\Flags(A)$.

\textbf{(iii) and (iv)} When $A = -A$ and $B = -B$, polarity gives $(A \oplus^\perp B)^\circ = A^\circ \times B^\circ$, so $\vol_{d_1+d_2}(A \oplus^\perp B) = \frac{d_1!\,d_2!}{(d_1+d_2)!}\vol_{d_1}(A)\vol_{d_2}(B)$, $\vol_{d_1+d_2}((A \oplus^\perp B)^\circ) = \vol_{d_1}(A^\circ)\vol_{d_2}(B^\circ)$, and by polar duality of the face lattice $\Flags(A \oplus^\perp B) = \Flags(A^\circ \times B^\circ) = \binom{d_1+d_2}{d_1}\Flags(A)\Flags(B)$, yielding $\mathcal{W}(A \oplus^\perp B) = \mathcal{W}(A)\,\mathcal{W}(B)$. Inducting over the decomposition tree of $P$ reduces $\mathcal{W}(P) = 1$ to $\mathcal{W}(P_i) = 1$ on each factor $P_i$ ($\dim P_i \le 3$); by Theorems~\ref{thm:planar-equality}(ii) and~\ref{thm:dim3-classification}(i), each $P_i$ is a Hanner polytope, and therefore $P$ is a Hanner polytope.
\end{proof}

\section{Unconditional \texorpdfstring{$2$}{2}-Level Rigidity and Complete Classification of Equality Polytopes in \texorpdfstring{$\R^4$}{R4}}
\label{sec:dim4-gluing}

In this section we extend our structural analysis to dimension $d=4$, prove that every $4$-dimensional equality polytope is unconditionally $2$-level (Theorem~\ref{thm:2level-4d}), and complete the unconditional classification of all equality polytopes in $\R^4$ in both the centrally symmetric case (Theorem~\ref{thm:dim4-cs-classification}) and the general case (Theorem~\ref{thm:dim4-general-classification}). Combining the Flag--Facet Intersection Rigidity Lemma (Lemma~\ref{lem:flag-facet-incidence}) at levels $k=2$ and $k=3$ with the universal classification of $3$-faces (Corollary~\ref{cor:3faces-general}), we first prove that for every facet $F_{\mathrm{base}}$ of an equality polytope $P \subset \R^4$ and every $2$-dimensional ridge $R \subset \partial F_{\mathrm{base}}$, all vertices of the neighboring facet $H_R$ outside $R$ lie at the global minimum height $c_{F_{\mathrm{base}}} - 1$ (Lemma~\ref{lem:ridge-neighbor-4d}). This yields an exhaustive classification of the seven affine configurations $(R, H_R, R')$ for a neighboring $3$-facet $H_R$ sharing a $2$-face $R$ with $F_{\mathrm{base}}$ (Theorem~\ref{thm:gluing-classification-4d}), resolves the $\dim F' = 0$ branch directly (Corollary~\ref{cor:apex-case-4d}), and establishes the four-dimensional height-reduction mechanism together with the structure of $3$-facets incident to a three-level triangle (Lemmas~\ref{lem:height-reduction-4d} and~\ref{lem:3facets-on-triangle-4d}). By matching $n_{F_{\mathrm{base}}}$ on the $3$-dimensional affine hulls of both facets $M_1, M_2$ containing a three-level triangle (Proposition~\ref{prop:fiber-collapse-pair-4d}) and exploiting a normal-cone sign dichotomy between $N_P(u_1)$ and $-N_P(w_1)$ (Lemma~\ref{lem:normal-cone-sign-dichotomy}), we rule out three-level triangles completely and establish unconditional $2$-level rigidity in $\R^4$ (Theorem~\ref{thm:2level-4d}). Finally, combining $2$-level rigidity with a corner-functional summation obstruction for apex-type ridges (Proposition~\ref{prop:apex-ridge-sum-obstruction}), we rule out non-Hanner $2$-level intruders such as $\Delta(2,5)$ and $\Delta_2 \oplus \Delta_2$ and classify the branches $\dim F' \in \{1, 2, 3\}$ (Theorems~\ref{thm:dim1-branch-4d}, \ref{thm:dim2-branch-4d}, and~\ref{thm:dim4-general-classification}).

\begin{lemma}[Height Rigidity on Ridge-Adjacent Facets in $\R^4$]
\label{lem:ridge-neighbor-4d}
Let $P \subset \R^4$ be a full-dimensional convex polytope attaining equality in Winter's inequality~\eqref{eq:winter-main}. Let $F_{\mathrm{base}}$ be any $3$-dimensional facet of $P$ with width-normalized outer normal $n_{F_{\mathrm{base}}} \in \partial Q$, so that
\[
\max_{z \in P}\langle n_{F_{\mathrm{base}}}, z\rangle = c_{F_{\mathrm{base}}} \ \ (\text{on } F_{\mathrm{base}})
\quad \text{and} \quad
\min_{z \in P}\langle n_{F_{\mathrm{base}}}, z\rangle = c_{F_{\mathrm{base}}} - 1 \ \ (\text{on } F' := F_{\min}(n_{F_{\mathrm{base}}})).
\]
Let $R$ be any $2$-dimensional face (ridge) of $F_{\mathrm{base}}$, and let $H_R \neq F_{\mathrm{base}}$ be the unique other facet of $P$ containing $R$ (so that $F_{\mathrm{base}} \cap H_R = R$). Then every vertex $v \in \mathcal{V}(H_R) \setminus \mathcal{V}(R)$ satisfies
\begin{equation}
\label{eq:HR-bottom-level-4d}
\langle n_{F_{\mathrm{base}}},\, v\rangle = c_{F_{\mathrm{base}}} - 1,
\end{equation}
and consequently $\mathcal{V}(H_R) \setminus \mathcal{V}(R) \subseteq \mathcal{V}(F')$.
\end{lemma}

\begin{proof}
The hypothesis that $P$ attains equality in~\eqref{eq:winter-main} enters the proof in two ways: first, via Corollary~\ref{cor:3faces-general} in Step~1 to restrict the combinatorial type of the $3$-facet $H_R$, and second, via Lemmas~\ref{lem:edge-opposite-facet} and~\ref{lem:flag-facet-incidence} in Step~2 along a complete flag adapted to $H_R$. Specifically, by Corollary~\ref{cor:3faces-general}, the $3$-dimensional facet $H_R$ is affinely (and hence combinatorially) equivalent to one of only five possible $3$-polytopes---a tetrahedron, a pyramid over a parallelogram base, a triangular prism, an octahedron, or a parallelepiped---so these five types exhaust all possibilities for $H_R$.

\textbf{Step 1: Combinatorial existence of a lateral $2$-face $L \subset \partial H_R$ sharing an edge with $R$.}
Fix any vertex $u_0 \in \mathcal{V}(H_R) \setminus \mathcal{V}(R)$. We verify that in each of the five possible affine types of $H_R$, for any $2$-face $R$ of $H_R$ and any $u_0 \in \mathcal{V}(H_R) \setminus \mathcal{V}(R)$, there exist a $2$-face $L \neq R$ of $H_R$ and an edge $e = [u_1, w_1]$ of $R$ such that $u_0 \in \mathcal{V}(L)$, $L \cap R = e = [u_1, w_1]$, and $u_0$ is adjacent to $u_1$ along an edge $E = [u_0, u_1]$ of $L$:
\begin{itemize}
    \item If $H_R$ is a \emph{tetrahedron} or a \emph{pyramid over a parallelogram base} with base $R$, then $u_0$ is the apex, and for any edge $e = [u_1, w_1]$ of $R$, the lateral triangle $L = \conv(e \cup \{u_0\})$ satisfies $L \cap R = e$ with edge $E = [u_0, u_1] \subset L$.
    \item If $H_R$ is a \emph{pyramid over a parallelogram base} $B$ and $R = \conv(e_0 \cup \{a\})$ is a triangular lateral face (over an edge $e_0$ of $B$ with apex $a$), then $\mathcal{V}(H_R) \setminus \mathcal{V}(R)$ consists of the two vertices of the opposite edge $e_2$ of $B$; taking $L := B$ (which shares the edge $e := e_0$ with $R$), $u_0 \in \mathcal{V}(e_2) \subset \mathcal{V}(B)$ is adjacent in $B$ to an endpoint $u_1$ of $e_0$ along an edge $E = [u_0, u_1]$ of $B$.
    \item If $H_R$ is a \emph{parallelepiped}, or if $H_R$ is a \emph{triangular prism} and $R$ is one of its two triangular bases, then every vertex $u_0 \in \mathcal{V}(H_R) \setminus \mathcal{V}(R)$ lies in the opposite facet of $H_R$ parallel to $R$ and is connected by a lateral edge $E = [u_0, u_1]$ of $H_R$ to a unique vertex $u_1 \in \mathcal{V}(R)$; either of the two lateral parallelogram $2$-faces $L$ of $H_R$ containing $E$ intersects $R$ in an edge $e = [u_1, w_1]$ of $R$ incident to $u_1$.
    \item If $H_R = \conv\{A, B, C, A', B', C'\}$ is a \emph{triangular prism} (with parallel triangular bases $\conv\{A, B, C\}$ and $\conv\{A', B', C'\}$) and $R = \conv\{A, B, A', B'\}$ is a parallelogram lateral face, then $\mathcal{V}(H_R) \setminus \mathcal{V}(R)$ is the opposite lateral edge $\{C, C'\}$. For $u_0 = C$ (and symmetrically for $u_0 = C'$), the triangular base $L := \conv\{A, B, C\}$ shares the edge $e := [A, B] = L \cap R$ with $R$ and contains the edge $E := [C, A]$ (setting $u_1 := A$ and $w_1 := B$).
    \item If $H_R$ is an \emph{octahedron} $c_* + \conv\{\pm g_1, \pm g_2, \pm g_3\}$ and $R = c_* + \conv\{g_1, g_2, g_3\}$, then $u_0 \in \{c_* - g_1, c_* - g_2, c_* - g_3\}$, say $u_0 = c_* - g_3$; the lateral triangle $L = c_* + \conv\{g_1, g_2, -g_3\}$ shares the edge $e = [c_* + g_1, c_* + g_2]$ with $R$ and contains the edge $E = [u_0, c_* + g_1]$.
\end{itemize}
In all cases, in the $2$-dimensional polygon $L$, the vertex $u_1$ has degree~$2$ and its two incident edges in $L$ are precisely $E = [u_0, u_1]$ and $e = [u_1, w_1] = L \cap R$.

\textbf{Step 2: Flag--facet intersection chain.}
Consider the complete flag of the $4$-polytope $P$ defined by
\[
F := \bigl\{F_0 = \{u_0\} \subset F_1 = E = [u_0, u_1] \subset F_2 = L \subset F_3 = H_R \subset F_4 = P\bigr\},
\]
and let $G = F_{\min}(t_1)$ be the facet of $P$ with width-normalized outer normal $n_G = -t_1 \in \partial Q$ produced by Lemma~\ref{lem:edge-opposite-facet} for this flag $F$.
\begin{enumerate}[label=(\arabic*)]
    \item Applying Lemma~\ref{lem:flag-facet-incidence}(ii) to $F$ at level $k=2$ (where $F_2 = L$ and the unique edge of $L$ incident to $u_1$ other than $E = [u_0, u_1]$ is $E' = e = [u_1, w_1]$), we obtain $L \cap G = e = [u_1, w_1] \subset R$.
    \item Applying Lemma~\ref{lem:flag-facet-incidence}(i) to $F$ at level $k=3$ (where $F_3 = H_R$), the intersection $H_R \cap G$ is a $2$-dimensional face (a facet) of the $3$-polytope $H_R$ that contains $L \cap G = e$ and does not contain $u_0$ (so $H_R \cap G \neq L$).
    \item In the $3$-dimensional polytope $H_R$, the edge $e$ is contained in \emph{exactly two} $2$-faces of $H_R$, which by construction are $L$ and $R$. Since $H_R \cap G$ is a $2$-face of $H_R$ containing $e$ and $H_R \cap G \neq L$, we conclude that $H_R \cap G = R$.
    \item Finally, in the $4$-dimensional polytope $P$, the $2$-dimensional ridge $R$ is contained in \emph{exactly two} $3$-dimensional facets of $P$, namely $F_{\mathrm{base}}$ and $H_R$. Since $G$ is a facet of $P$ containing $H_R \cap G = R$ and $G \neq H_R$ (as $u_0 \in \mathcal{V}(H_R) \setminus G$), it follows that $G = F_{\mathrm{base}}$.
\end{enumerate}
By uniqueness of the width-normalized outer normal of $F_{\mathrm{base}}$, we have $n_{F_{\mathrm{base}}} = n_G$. Lemma~\ref{lem:edge-opposite-facet}(i) then yields
\[
\langle n_{F_{\mathrm{base}}},\, u_0\rangle = \langle n_G,\, u_0\rangle = \min_{z \in P}\langle n_G, z\rangle = \min_{z \in P}\langle n_{F_{\mathrm{base}}}, z\rangle = c_{F_{\mathrm{base}}} - 1,
\]
establishing~\eqref{eq:HR-bottom-level-4d}.
\end{proof}

\begin{theorem}[Facet Gluing Compatibility Across Shared $2$-Faces in $\R^4$]
\label{thm:gluing-classification-4d}
Let $P \subset \R^4$ attain equality in Winter's inequality~\eqref{eq:winter-main}. Let $F_{\mathrm{base}}$ be a facet of $P$ with opposite supporting face $F' := F_{\min}(n_{F_{\mathrm{base}}})$, let $R$ be a $2$-face of $F_{\mathrm{base}}$, and let $H_R \neq F_{\mathrm{base}}$ be the neighboring facet of $P$ sharing $R$ with $F_{\mathrm{base}}$. Define $R' := H_R \cap F'$. Then $R'$ is a non-empty proper face of $H_R$ contained in the supporting hyperplane $\{z \in \R^4 : \langle n_{F_{\mathrm{base}}}, z\rangle = c_{F_{\mathrm{base}}} - 1\}$ parallel to $\aff(F_{\mathrm{base}})$, the vertices of $H_R$ partition disjointly as $\mathcal{V}(H_R) = \mathcal{V}(R) \sqcup \mathcal{V}(R')$ with $H_R = \conv(R \cup R')$, and up to affine equivalence of the triple $(R, H_R, R')$ inside $\aff(H_R)$ (classifying affine compatibility types rather than metric congruence), $(R, H_R, R')$ belongs to one and only one of the seven affine types listed in Table~\ref{tab:gluing-types-4d}:
\begin{enumerate}[label=(\roman*)]
    \item \textbf{Parallelogram Ridge ($R$ is a parallelogram, $|\mathcal{V}(R)| = 4$):} Here $H_R$ cannot be a tetrahedron or an octahedron, and exactly one of three pairwise affinely inequivalent types occurs according to $\dim R' \in \{0, 1, 2\}$:
    \begin{itemize}
        \item \emph{Type $\mathrm{P1}$ ($\dim R' = 0$, $|\mathcal{V}(R')| = 1$):} $H_R$ is a pyramid over the parallelogram base $R$ with apex $R' = \{v_*\}$ ($|\mathcal{V}(H_R)| = 5$).
        \item \emph{Type $\mathrm{P2}$ ($\dim R' = 1$, $|\mathcal{V}(R')| = 2$):} $H_R$ is a triangular prism attached to $F_{\mathrm{base}}$ along one of its three parallelogram lateral faces $R$, and $R' = [v_0, v_1]$ is the opposite lateral edge of $H_R$, parallel and equal in length to a pair of opposite edges of $R$ ($|\mathcal{V}(H_R)| = 6$).
        \item \emph{Type $\mathrm{P3}$ ($\dim R' = 2$, $|\mathcal{V}(R')| = 4$):} $H_R$ is a parallelepiped, and $R'$ is the opposite parallelogram facet of $H_R$, a translate of $R$ ($|\mathcal{V}(H_R)| = 8$).
    \end{itemize}
    \item \textbf{Triangular Ridge ($R$ is a triangle, $|\mathcal{V}(R)| = 3$):} Here $H_R$ cannot be a parallelepiped, and exactly one of four pairwise affinely inequivalent types occurs:
    \begin{itemize}
        \item \emph{Type $\mathrm{T1}$ ($\dim R' = 0$, $|\mathcal{V}(R')| = 1$):} $H_R$ is a tetrahedron over the triangular base $R$ with apex $R' = \{v_*\}$ ($|\mathcal{V}(H_R)| = 4$).
        \item \emph{Type $\mathrm{T2}$ ($\dim R' = 1$, $|\mathcal{V}(R')| = 2$):} $H_R$ is a pyramid over a parallelogram base $B_{H_R}$, attached to $F_{\mathrm{base}}$ along one of its four triangular lateral faces $R = \conv(e \cup \{a\})$, and $R'$ is the edge of $B_{H_R}$ opposite, parallel, and equal in length to $e = R \cap B_{H_R}$ ($|\mathcal{V}(H_R)| = 5$).
        \item \emph{Type $\mathrm{T3a}$ ($\dim R' = 2$, $|\mathcal{V}(R')| = 3$, prism case):} $H_R$ is a triangular prism attached to $F_{\mathrm{base}}$ along one of its two triangular bases $R$, and $R' = R + d_{H_R}$ is the opposite parallel triangular base ($|\mathcal{V}(H_R)| = 6$, $f(H_R) = (6, 9, 5)$).
        \item \emph{Type $\mathrm{T3b}$ ($\dim R' = 2$, $|\mathcal{V}(R')| = 3$, octahedral antiprism case):} $H_R$ is an octahedron with center $c_{H_R}$ attached along a triangular facet $R$, and $R' = 2c_{H_R} - R$ is the antipodal parallel triangular facet ($|\mathcal{V}(H_R)| = 6$, $f(H_R) = (6, 12, 8)$).
    \end{itemize}
\end{enumerate}
In particular, $\dim F' \ge \max_{R \subset \partial F_{\mathrm{base}}} \dim(H_R \cap F')$.
\end{theorem}

\begin{table}[ht]
\centering
\footnotesize
\setlength{\tabcolsep}{5pt}
\begin{tabular}{@{}lllll@{}}
\toprule
\textbf{Type} & \textbf{Neighbor Facet $H_R$} & \textbf{Shared Ridge $R$} & \textbf{Bottom Face $R' = H_R \cap F'$} & $(\dim R', |\mathcal{V}(R')|)$ \\
\midrule
$\mathrm{P1}$ & Pyramid over parallelogram & Parallelogram base & Apex vertex $\{v_*\}$ & $(0, 1)$ \\
$\mathrm{P2}$ & Triangular prism & Parallelogram lateral face & Opposite parallel edge & $(1, 2)$ \\
$\mathrm{P3}$ & Parallelepiped & Parallelogram facet & Translate of $R$ ($R + d$) & $(2, 4)$ \\
\midrule
$\mathrm{T1}$ & Tetrahedron & Triangular facet & Opposite vertex $\{v_*\}$ & $(0, 1)$ \\
$\mathrm{T2}$ & Pyramid over parallelogram & Triangular lateral face & Opposite base edge & $(1, 2)$ \\
$\mathrm{T3a}$ & Triangular prism & Triangular base & Translate of $R$ ($R + d$) & $(2, 3)$ \\
$\mathrm{T3b}$ & Octahedron & Triangular facet & Antipodal translate ($2c - R$) & $(2, 3)$ \\
\bottomrule
\end{tabular}
\caption{Exhaustive classification of the seven affine configurations $(R, H_R, R')$ across a shared $2$-face $R = F_{\mathrm{base}} \cap H_R$ in an equality $4$-polytope $P \subset \R^4$.}
\label{tab:gluing-types-4d}
\end{table}

\begin{proof}
This classification relies solely on Corollary~\ref{cor:3faces-general} and Lemma~\ref{lem:ridge-neighbor-4d}, and is completely independent of the global $2$-level property of $P$ established later in Theorem~\ref{thm:2level-4d}. Since $R = H_R \cap F_{\mathrm{base}} = \{z \in H_R : \langle n_{F_{\mathrm{base}}}, z\rangle = c_{F_{\mathrm{base}}}\}$, every vertex $w \in \mathcal{V}(R)$ lies at height $c_{F_{\mathrm{base}}}$, whereas Lemma~\ref{lem:ridge-neighbor-4d} proves that \emph{every} vertex $v \in \mathcal{V}(H_R) \setminus \mathcal{V}(R)$ lies at height $c_{F_{\mathrm{base}}} - 1$ and hence belongs to $R' = H_R \cap F' = \{z \in H_R : \langle n_{F_{\mathrm{base}}}, z\rangle = c_{F_{\mathrm{base}}} - 1\}$. Because $\dim H_R = 3 > 2 = \dim R$, the complement $\mathcal{V}(H_R) \setminus \mathcal{V}(R)$ is non-empty, so $R' = \conv(\mathcal{V}(H_R) \setminus \mathcal{V}(R))$ is a non-empty proper face of $H_R$, no vertex of $H_R$ can lie outside $R \cup R'$, and $\mathcal{V}(H_R) = \mathcal{V}(R) \sqcup \mathcal{V}(R')$ with $H_R = \conv(R \cup R')$. Moreover, inside the $3$-dimensional affine space $\aff(H_R)$, $R$ and $R'$ lie in the distinct parallel $2$-planes $\aff(H_R) \cap \{z : \langle n_{F_{\mathrm{base}}}, z\rangle = c_{F_{\mathrm{base}}}\} = \aff(R)$ and $\aff(H_R) \cap \{z : \langle n_{F_{\mathrm{base}}}, z\rangle = c_{F_{\mathrm{base}}} - 1\}$.

By Corollary~\ref{cor:3faces-general}, $H_R$ is affinely equivalent to one of the five $2$-level $3$-polytopes of Theorem~\ref{thm:geometric-2level-3d}. Once the pair $(H_R, R)$ is given, the bottom face $R' = \conv(\mathcal{V}(H_R) \setminus \mathcal{V}(R))$ is uniquely determined as the complementary face of the facet $R$ in $H_R$; thus the affine equivalence class of $(R, H_R, R')$ is determined by the orbit of the $2$-face $R$ under the affine automorphism group $\operatorname{Aut}_{\mathrm{aff}}(H_R)$ of $H_R$. Examining the orbits of $2$-faces under $\operatorname{Aut}_{\mathrm{aff}}(H_R)$ across the five affine types of $H_R$ proves both exhaustiveness and pairwise affine inequivalence:
\begin{itemize}
    \item \emph{Tetrahedron} ($f = (4, 6, 4)$): $\operatorname{Aut}_{\mathrm{aff}}(H_R) \cong S_4$ acts transitively on all $4$ triangular facets $R$, yielding a single affine orbit ($\mathrm{T1}$, with $R'$ a single vertex).
    \item \emph{Pyramid over a parallelogram} ($f = (5, 8, 5)$): $\operatorname{Aut}_{\mathrm{aff}}(H_R) \cong D_4$ fixes the unique $4$-vertex parallelogram base ($\mathrm{P1}$, with $R'$ the apex) and acts transitively on the $4$ triangular lateral facets ($\mathrm{T2}$, where $\mathcal{V}(H_R) \setminus \mathcal{V}(R)$ is the opposite parallel edge of the base).
    \item \emph{Triangular prism} ($f = (6, 9, 5)$): $\operatorname{Aut}_{\mathrm{aff}}(H_R) \cong S_3 \times \mathbb{Z}_2$ acts transitively on the $3$ parallelogram lateral facets ($\mathrm{P2}$, where $\mathcal{V}(H_R) \setminus \mathcal{V}(R)$ is the opposite parallel lateral edge) and transitively on the $2$ parallel triangular bases ($\mathrm{T3a}$, where $R'$ is the translated opposite base $R + d_{H_R}$).
    \item \emph{Octahedron} ($f = (6, 12, 8)$): $\operatorname{Aut}_{\mathrm{aff}}(H_R) \cong \{\pm 1\}^3 \rtimes S_3$ acts transitively on all $8$ triangular facets, yielding a single affine orbit ($\mathrm{T3b}$, where $R' = 2c_{H_R} - R$ is the antipodal facet across the center $c_{H_R}$).
    \item \emph{Parallelepiped} ($f = (8, 12, 6)$): $\operatorname{Aut}_{\mathrm{aff}}(H_R) \cong \{\pm 1\}^3 \rtimes S_3$ acts transitively on all $6$ parallelogram facets, yielding a single affine orbit ($\mathrm{P3}$, where $R'$ is the translated opposite parallelogram facet).
\end{itemize}
Since $1 + 2 + 2 + 1 + 1 = 7$, no other configuration $(R, H_R, R')$ can arise. Furthermore, the seven types are pairwise affinely inequivalent because $(|\mathcal{V}(R)|, |\mathcal{V}(R')|)$ already distinguishes all types except $\mathrm{T3a}$ and $\mathrm{T3b}$ (both having $(3, 3)$), which are distinguished by the $f$-vectors of $H_R$, namely $(6, 9, 5)$ versus $(6, 12, 8)$. Finally, $R' = H_R \cap F' \subseteq F'$ immediately implies $\dim F' \ge \dim R'$ for every ridge $R \subset \partial F_{\mathrm{base}}$.
\end{proof}

\begin{corollary}[Unconditional $2$-Level Rigidity for the Apex Case $\dim F' = 0$ in $\R^4$]
\label{cor:apex-case-4d}
Let $P \subset \R^4$ be a full-dimensional convex polytope attaining equality in Winter's inequality~\eqref{eq:winter-main}, and let $F_{\mathrm{base}}$ be a facet of $P$ whose opposite supporting face $F' := F_{\min}(n_{F_{\mathrm{base}}})$ has dimension $\dim F' = 0$, so that $F' = \{w_*\}$ for a single vertex $w_* \in \mathcal{V}(P)$. Then:
\begin{enumerate}[label=(\roman*)]
    \item For every $2$-dimensional ridge $R$ of $F_{\mathrm{base}}$, the neighboring facet $H_R$ is the $3$-dimensional pyramid $\conv(R \cup \{w_*\})$ of Type~$\mathrm{P1}$ (if $R$ is a parallelogram) or Type~$\mathrm{T1}$ (if $R$ is a triangle).
    \item $P = \conv(F_{\mathrm{base}} \cup \{w_*\})$ is a $4$-dimensional pyramid over $F_{\mathrm{base}}$ (where $F_{\mathrm{base}}$ belongs to one of the five affine types of Corollary~\ref{cor:3faces-general}), and $\mathcal{V}(P) = \mathcal{V}(F_{\mathrm{base}}) \sqcup \{w_*\}$. In particular, $P$ has no vertices at intermediate heights relative to $F_{\mathrm{base}}$.
\end{enumerate}
\end{corollary}

\begin{proof}
Since $F' = \{w_*\}$ has dimension $0$, for every ridge $R \subset \partial F_{\mathrm{base}}$ the non-empty face $R' = H_R \cap F' \subseteq \{w_*\}$ must equal $\{w_*\}$. By Theorem~\ref{thm:gluing-classification-4d}, this forces $\mathcal{V}(H_R) = \mathcal{V}(R) \sqcup \{w_*\}$ and $H_R = \conv(R \cup \{w_*\})$, proving~(i).

For~(ii), since $F_{\mathrm{base}}$ is a $3$-dimensional polytope in the hyperplane $\aff(F_{\mathrm{base}}) \subset \R^4$ and $w_* \notin \aff(F_{\mathrm{base}})$, the convex hull $\Pi := \conv(F_{\mathrm{base}} \cup \{w_*\})$ is a full-dimensional $4$-pyramid in $\R^4$. Its facets ($3$-faces) consist precisely of the base $F_{\mathrm{base}}$ and the lateral pyramids $\conv(R \cup \{w_*\}) = H_R$ as $R$ ranges over all $2$-dimensional ridges of $F_{\mathrm{base}}$. Because every full-dimensional convex polytope is the intersection of the closed inward supporting half-spaces of its facets, we have
\[
\bigcap_{R \subset \partial F_{\mathrm{base}}} \bigl(H_{F_{\mathrm{base}}}^- \cap H_{H_R}^-\bigr) = \conv(F_{\mathrm{base}} \cup \{w_*\}).
\]
On the other hand, since $F_{\mathrm{base}}$ and each $H_R$ ($R \subset \partial F_{\mathrm{base}}$) are facets of $P$, the polytope $P$ is contained in each of their supporting half-spaces $H_{F_{\mathrm{base}}}^-$ and $H_{H_R}^-$, while $\conv(F_{\mathrm{base}} \cup \{w_*\}) \subseteq P$ because $F_{\mathrm{base}} \subset P$ and $w_* \in \mathcal{V}(P)$. Combining both inclusions yields $P = \conv(F_{\mathrm{base}} \cup \{w_*\})$ and $\mathcal{V}(P) = \mathcal{V}(F_{\mathrm{base}}) \sqcup \{w_*\}$.
\end{proof}

Finally, combining Lemma~\ref{lem:ridge-neighbor-4d} with the connectivity of the vertex link outside a facet and the $2$-face classification of Theorem~\ref{thm:2faces-general}, we show that the height-reduction mechanism of Lemma~\ref{lem:height-reduction-3d} extends unconditionally to dimension $d=4$: any intermediate-height vertex relative to a facet $F_{\mathrm{base}} \subset \R^4$ forces a three-level triangular $2$-face $T = \conv\{u_1, w_1, v'\}$.

\begin{lemma}[Height Reduction to a Three-Level Triangular $2$-Face in $\R^4$]
\label{lem:height-reduction-4d}
Let $P \subset \R^4$ be a full-dimensional convex polytope attaining equality in Winter's inequality~\eqref{eq:winter-main}. Let $F_{\mathrm{base}}$ be any $3$-dimensional facet of $P$ with width-normalized outer normal $n_{F_{\mathrm{base}}} \in \partial Q$ and opposite supporting face $F' := F_{\min}(n_{F_{\mathrm{base}}})$. If there exists a vertex $v \in \mathcal{V}(P)$ at a strictly intermediate height,
\[
c_{F_{\mathrm{base}}} - 1 < \langle n_{F_{\mathrm{base}}}, v\rangle < c_{F_{\mathrm{base}}},
\]
then $P$ possesses a triangular $2$-face $T = \conv\{u_1, w_1, v'\}$ with $T \cap F_{\mathrm{base}} = \{u_1\}$ and $T \cap F' = \{w_1\}$ whose three vertices lie at three distinct height levels:
\begin{equation}
\label{eq:three-level-triangle-4d}
\langle n_{F_{\mathrm{base}}}, u_1\rangle = c_{F_{\mathrm{base}}}, \qquad
\langle n_{F_{\mathrm{base}}}, w_1\rangle = c_{F_{\mathrm{base}}} - 1, \qquad
c_{F_{\mathrm{base}}} - 1 < \langle n_{F_{\mathrm{base}}}, v'\rangle < c_{F_{\mathrm{base}}}.
\end{equation}
Moreover, every $3$-dimensional facet $M$ of $P$ containing $T$ satisfies $\dim(M \cap F_{\mathrm{base}}) \in \{0, 1\}$.
\end{lemma}

\begin{proof}
Let $\mathcal{V}_{\mathrm{int}} := \{v \in \mathcal{V}(P) : c_{F_{\mathrm{base}}} - 1 < \langle n_{F_{\mathrm{base}}}, v\rangle < c_{F_{\mathrm{base}}}\} \neq \emptyset$.

\textbf{Step 1: Highest intermediate vertex and edge ascent to $F_{\mathrm{base}}$.}
Choose $v_0 \in \mathcal{V}_{\mathrm{int}}$ maximizing $\langle n_{F_{\mathrm{base}}}, \cdot\rangle$ over $\mathcal{V}_{\mathrm{int}}$, and set $c_* := \langle n_{F_{\mathrm{base}}}, v_0\rangle \in (c_{F_{\mathrm{base}}} - 1, c_{F_{\mathrm{base}}})$. No vertex of $P$ lies in the open slab $\{z \in \R^4 : c_* < \langle n_{F_{\mathrm{base}}}, z\rangle < c_{F_{\mathrm{base}}}\}$. Since $\langle n_{F_{\mathrm{base}}}, \cdot\rangle$ attains its global maximum $c_{F_{\mathrm{base}}} > c_*$ on $F_{\mathrm{base}}$, there exists an edge $E_0 = [v_0, u_1]$ of $P$ incident to $v_0$ along which $\langle n_{F_{\mathrm{base}}}, \cdot\rangle$ strictly increases. By the absence of vertices in $(c_*, c_{F_{\mathrm{base}}})$, we have $\langle n_{F_{\mathrm{base}}}, u_1\rangle = c_{F_{\mathrm{base}}}$, so $u_1 \in \mathcal{V}(F_{\mathrm{base}})$.

\textbf{Step 2: Boundary edges at $u_1$ in ridge-adjacent facets.}
Let $R_1$ be any $2$-dimensional ridge of $F_{\mathrm{base}}$ incident to $u_1$, and let $H_{R_1} \neq F_{\mathrm{base}}$ be the unique other facet of $P$ containing $R_1$. Since $\dim H_{R_1} = 3$ and $\dim R_1 = 2$, $H_{R_1}$ has at least one edge $d_1 = [u_1, y_1]$ incident to $u_1$ with $y_1 \in \mathcal{V}(H_{R_1}) \setminus \mathcal{V}(R_1) = \mathcal{V}(H_{R_1}) \setminus \mathcal{V}(F_{\mathrm{base}})$. By Lemma~\ref{lem:ridge-neighbor-4d}, we have $\langle n_{F_{\mathrm{base}}}, y_1\rangle = c_{F_{\mathrm{base}}} - 1$.

\textbf{Step 3: Connectivity of the vertex figure outside $\bar{F}_{\mathrm{base}}$ and first height crossing.}
Consider the $3$-dimensional vertex figure (link) $K := \operatorname{lk}_P(u_1)$ of $P$ at $u_1$, whose vertices correspond to the edges of $P$ incident to $u_1$ and whose edges correspond to the $2$-faces of $P$ incident to $u_1$. The facet $F_{\mathrm{base}}$ corresponds to a $2$-dimensional facet $B := \bar{F}_{\mathrm{base}}$ of the $3$-polytope $K$. We claim that the subgraph of the $1$-skeleton of $K$ induced by $\mathcal{V}(K) \setminus \mathcal{V}(B)$ is connected. Indeed, let $\ell$ be a linear functional on $\aff(K)$ attaining its maximum on $K$ precisely along the facet $B$. From any vertex $x \in \mathcal{V}(K) \setminus \mathcal{V}(B)$, one has $\ell(x) < \max_K \ell$; by the simplex method on the $1$-skeleton of $K$, there is a strictly $\ell$-decreasing path of edges from $x$ to a vertex of the minimizing face $B_{\min}(\ell)$ of $\ell$ on $K$. Every vertex along this descending path has $\ell < \max_K \ell$ and therefore lies in $\mathcal{V}(K) \setminus \mathcal{V}(B)$. Since $B_{\min}(\ell) \subset K \setminus B$ is a face of $K$, its $1$-skeleton is connected, which proves that $\mathcal{V}(K) \setminus \mathcal{V}(B)$ induces a connected subgraph of the $1$-skeleton of $K$.

Consequently, there exists a path in $\mathcal{V}(K) \setminus \mathcal{V}(B)$ connecting the vertex of $K$ corresponding to $d_1 = [u_1, y_1]$ to the vertex corresponding to $E_0 = [u_1, v_0]$---that is, a sequence of edges $e_j = [u_1, y_j]$ of $P$ with $y_j \in \mathcal{V}(P) \setminus \mathcal{V}(F_{\mathrm{base}})$ ($1 \le j \le r$, where $y_r = v_0$) such that each consecutive pair $e_{j-1}, e_j$ spans a $2$-face $T_j$ of $P$ incident to $u_1$. Along this sequence, every vertex $y_j$ ($1 \le j \le r$) satisfies the two-sided height bounds
\[
c_{F_{\mathrm{base}}} - 1 \le \langle n_{F_{\mathrm{base}}}, y_j\rangle < c_{F_{\mathrm{base}}},
\]
where the lower bound holds because $c_{F_{\mathrm{base}}} - 1 = \min_{z \in P}\langle n_{F_{\mathrm{base}}}, z\rangle$ is the global minimum on $P$, and the strict upper bound holds because $y_j \notin F_{\mathrm{base}} = \{z \in P : \langle n_{F_{\mathrm{base}}}, z\rangle = c_{F_{\mathrm{base}}}\}$. Since $\langle n_{F_{\mathrm{base}}}, y_1\rangle = c_{F_{\mathrm{base}}} - 1$ and $\langle n_{F_{\mathrm{base}}}, y_r\rangle = c_* > c_{F_{\mathrm{base}}} - 1$, we may let $s \in \{2, \dots, r\}$ be the smallest index such that $\langle n_{F_{\mathrm{base}}}, y_s\rangle > c_{F_{\mathrm{base}}} - 1$. By minimality of $s$ and the lower bound above, we have $\langle n_{F_{\mathrm{base}}}, y_{s-1}\rangle = c_{F_{\mathrm{base}}} - 1$, while $c_{F_{\mathrm{base}}} - 1 < \langle n_{F_{\mathrm{base}}}, y_s\rangle < c_{F_{\mathrm{base}}}$. Thus the $2$-face $T := T_s$ of $P$ has incident edges $[u_1, w_1]$ (where $w_1 := y_{s-1}$) and $[u_1, v']$ (where $v' := y_s$) whose endpoints satisfy~\eqref{eq:three-level-triangle-4d}.

\textbf{Step 4: Exclusion of the parallelogram case and facet intersection.}
By Theorem~\ref{thm:2faces-general}, the $2$-face $T$ is a triangle or a parallelogram. If $T$ were a parallelogram, its fourth vertex $z = w_1 + v' - u_1$ opposite $u_1$ would satisfy
\[
\langle n_{F_{\mathrm{base}}}, z\rangle = (c_{F_{\mathrm{base}}} - 1) + \langle n_{F_{\mathrm{base}}}, v'\rangle - c_{F_{\mathrm{base}}} < c_{F_{\mathrm{base}}} - 1 = \min_{x \in P}\langle n_{F_{\mathrm{base}}}, x\rangle,
\]
a contradiction. Thus $T = \conv\{u_1, w_1, v'\}$ is a triangle with $T \cap F_{\mathrm{base}} = \{u_1\}$ and $T \cap F' = \{w_1\}$. Finally, if $M$ is any $3$-dimensional facet of $P$ containing $T$, then $M \neq F_{\mathrm{base}}$ (as $v' \in M \setminus F_{\mathrm{base}}$) and $u_1 \in M \cap F_{\mathrm{base}}$, so $0 \le \dim(M \cap F_{\mathrm{base}}) \le 2$; if $\dim(M \cap F_{\mathrm{base}}) = 2$, Lemma~\ref{lem:ridge-neighbor-4d} applied to the ridge $R = M \cap F_{\mathrm{base}}$ would force $\langle n_{F_{\mathrm{base}}}, v'\rangle = c_{F_{\mathrm{base}}} - 1$, contradicting~\eqref{eq:three-level-triangle-4d}. Hence $\dim(M \cap F_{\mathrm{base}}) \in \{0, 1\}$.
\end{proof}

We next classify the exact incidence and height distribution of any $3$-dimensional facet $M$ of $P$ containing a three-level triangle $T = \conv\{u_1, w_1, v'\}$:

\begin{lemma}[Structure of $3$-Dimensional Facets Containing a Three-Level Triangle in $\R^4$]
\label{lem:3facets-on-triangle-4d}
Under the hypotheses of Lemma~\ref{lem:height-reduction-4d}, let $T = \conv\{u_1, w_1, v'\}$ be a three-level triangular $2$-face of $P \subset \R^4$ with heights
\[
\langle n_{F_{\mathrm{base}}}, u_1\rangle = c_{F_{\mathrm{base}}}, \qquad
\langle n_{F_{\mathrm{base}}}, w_1\rangle = c_{F_{\mathrm{base}}} - 1, \qquad
\langle n_{F_{\mathrm{base}}}, v'\rangle = c_{F_{\mathrm{base}}} - \theta \quad \bigl(\theta \in (0,1)\bigr),
\]
and let $M$ be any $3$-dimensional facet of $P$ containing $T$. Write $c := c_{F_{\mathrm{base}}}$ and $h(z) := \langle n_{F_{\mathrm{base}}}, z\rangle$. Then $M$ cannot be a parallelepiped, and according to the four remaining affine types in the classification of Corollary~\ref{cor:3faces-general}, $M$ satisfies exactly one of the following:
\begin{enumerate}[label=(\roman*)]
    \item \textbf{Triangular Prism ($|\mathcal{V}(M)| = 6$):} $T$ is one of the two parallel triangular bases of $M$, and the opposite triangular base is a translate $T + d_M = \conv\{u_1 + d_M, w_1 + d_M, v' + d_M\}$ with $\langle n_{F_{\mathrm{base}}}, d_M\rangle = 0$. Consequently, both $M \cap F_{\mathrm{base}} = [u_1, u_1 + d_M]$ and $M \cap F' = [w_1, w_1 + d_M]$ are $1$-dimensional edges ($\dim(M \cap F_{\mathrm{base}}) = \dim(M \cap F') = 1$), and $h(v' + d_M) = c - \theta$.
    \item \textbf{Octahedron ($|\mathcal{V}(M)| = 6$):} Denote the vertices of $M$ opposite to $u_1, w_1, v'$ across the center $c_M$ of $M$ by $u_1^*, w_1^*, (v')^*$, so that $u_1 + u_1^* = w_1 + w_1^* = v' + (v')^* = 2c_M$. Then $h(w_1^*) = c$, $h(u_1^*) = c - 1$, and $h((v')^*) = c - (1 - \theta) \in (c - 1, c)$. Consequently, both $M \cap F_{\mathrm{base}} = [u_1, w_1^*]$ and $M \cap F' = [w_1, u_1^*]$ are $1$-dimensional edges ($\dim(M \cap F_{\mathrm{base}}) = \dim(M \cap F') = 1$).
    \item \textbf{Pyramid over a Parallelogram Base ($|\mathcal{V}(M)| = 5$):} Let $B_M$ be the parallelogram base of $M$ and $a_M$ its apex, so that the triangular face $T$ is a lateral face of $M$ spanned by $a_M$ and an edge $e_T$ of $B_M$. Then:
    \begin{itemize}
        \item[(a)] If $a_M = v'$, then $e_T = [u_1, w_1]$, and the opposite parallel edge $[u_1', w_1']$ of $B_M$ ($u_1' - w_1' = u_1 - w_1$) satisfies $h(u_1') = c$ and $h(w_1') = c - 1$; hence $M \cap F_{\mathrm{base}} = [u_1, u_1']$ and $M \cap F' = [w_1, w_1']$ are both $1$-dimensional edges ($\dim(M \cap F_{\mathrm{base}}) = \dim(M \cap F') = 1$).
        \item[(b)] If $a_M = u_1$, then $e_T = [w_1, v']$ and the opposite parallel edge $[z_1, z_2]$ of $B_M$ ($z_2 - z_1 = v' - w_1$) satisfies
        \[
        c - 1 \le h(z_1) \le c - 1 + \theta, \qquad
        c - \theta \le h(z_2) \le c, \qquad
        h(z_2) - h(z_1) = 1 - \theta,
        \]
        with
        \[
        \begin{aligned}
        \dim(M \cap F_{\mathrm{base}}) &= \begin{cases} 1, & h(z_2) = c \ (\Longleftrightarrow h(z_1) = c - 1 + \theta), \\ 0, & h(z_2) < c, \end{cases} \\[1mm]
        \dim(M \cap F') &= \begin{cases} 1, & h(z_1) = c - 1 \ (\Longleftrightarrow h(z_2) = c - \theta), \\ 0, & h(z_1) > c - 1. \end{cases}
        \end{aligned}
        \]
        In particular, since $\theta \in (0,1)$, the boundary equalities $h(z_2) = c$ and $h(z_1) = c - 1$ cannot hold simultaneously, so $\dim(M \cap F_{\mathrm{base}}) + \dim(M \cap F') \le 1$.
        \item[(c)] If $a_M = w_1$, then $e_T = [u_1, v']$ and the opposite parallel edge $[z_1, z_2]$ of $B_M$ ($z_1 - z_2 = u_1 - v'$) satisfies
        \[
        c - 1 + \theta \le h(z_1) \le c, \qquad
        c - 1 \le h(z_2) \le c - \theta, \qquad
        h(z_1) - h(z_2) = \theta,
        \]
        with
        \[
        \begin{aligned}
        \dim(M \cap F_{\mathrm{base}}) &= \begin{cases} 1, & h(z_1) = c \ (\Longleftrightarrow h(z_2) = c - \theta), \\ 0, & h(z_1) < c, \end{cases} \\[1mm]
        \dim(M \cap F') &= \begin{cases} 1, & h(z_2) = c - 1 \ (\Longleftrightarrow h(z_1) = c - 1 + \theta), \\ 0, & h(z_2) > c - 1, \end{cases}
        \end{aligned}
        \]
        and again $\dim(M \cap F_{\mathrm{base}}) + \dim(M \cap F') \le 1$.
    \end{itemize}
    \item \textbf{Tetrahedron ($|\mathcal{V}(M)| = 4$):} $M = \conv\{u_1, w_1, v', u_3\}$ for a fourth vertex $u_3 \in \mathcal{V}(P) \setminus \mathcal{V}(T)$ satisfying $c - 1 \le h(u_3) \le c$. Here $\dim(M \cap F_{\mathrm{base}}) = 1$ if and only if $h(u_3) = c$, and $\dim(M \cap F') = 1$ if and only if $h(u_3) = c - 1$ (so $\dim(M \cap F_{\mathrm{base}}) + \dim(M \cap F') \le 1$).
\end{enumerate}
\end{lemma}

\begin{proof}
By Corollary~\ref{cor:3faces-general}, the $3$-dimensional facet $M$ is affinely equivalent to a tetrahedron, a pyramid over a parallelogram base, a triangular prism, an octahedron, or a parallelepiped. Since $M$ contains the triangular $2$-face $T$, and all $2$-faces of a parallelepiped are parallelograms, $M$ cannot be a parallelepiped. Moreover, for every vertex $x \in \mathcal{V}(M) \subset \mathcal{V}(P)$, global optimality of $n_{F_{\mathrm{base}}}$ on $P$ gives
\begin{equation}
\label{eq:global-height-bounds-M}
c - 1 \le h(x) \le c,
\end{equation}
with $h(x) = c$ if and only if $x \in M \cap F_{\mathrm{base}}$, and $h(x) = c - 1$ if and only if $x \in M \cap F'$.

\textbf{(i) Triangular Prism:} The only triangular $2$-faces of a triangular prism are its two parallel bases, so $T = \conv\{u_1, w_1, v'\}$ is one base and the other base is $T + d_M = \conv\{u_1 + d_M, w_1 + d_M, v' + d_M\}$ for a non-zero translation vector $d_M$. By~\eqref{eq:global-height-bounds-M} applied to $u_1 + d_M \in \mathcal{V}(M)$ and $w_1 + d_M \in \mathcal{V}(M)$, linearity of $h$ yields
\[
c + \langle n_{F_{\mathrm{base}}}, d_M\rangle = h(u_1 + d_M) \le c
\qquad \text{and} \qquad
c - 1 + \langle n_{F_{\mathrm{base}}}, d_M\rangle = h(w_1 + d_M) \ge c - 1,
\]
which simultaneously give $\langle n_{F_{\mathrm{base}}}, d_M\rangle \le 0$ and $\langle n_{F_{\mathrm{base}}}, d_M\rangle \ge 0$, forcing $\langle n_{F_{\mathrm{base}}}, d_M\rangle = 0$. Hence $h(u_1 + d_M) = c$, $h(w_1 + d_M) = c - 1$, and $h(v' + d_M) = c - \theta \in (c - 1, c)$. Since $u_1, u_1 + d_M$ are the unique vertices of $M$ at height $c$ and $w_1, w_1 + d_M$ are the unique vertices at height $c - 1$, we obtain $M \cap F_{\mathrm{base}} = [u_1, u_1 + d_M]$ and $M \cap F' = [w_1, w_1 + d_M]$.

\textbf{(ii) Octahedron:} In an octahedron $M$ with center $c_M$, the three antipodal pairs $\{u_1, u_1^*\}$, $\{w_1, w_1^*\}$, and $\{v', (v')^*\}$ satisfy $u_1 + u_1^* = w_1 + w_1^* = v' + (v')^* = 2c_M$. By linearity of $h$ and~\eqref{eq:global-height-bounds-M} applied to $u_1^* \in \mathcal{V}(M)$ and $w_1^* \in \mathcal{V}(M)$, we have
\[
2c - 1 = c + (c - 1) \le h(u_1) + h(u_1^*) = h(w_1) + h(w_1^*) \le (c - 1) + c = 2c - 1.
\]
Equality must hold throughout, forcing $h(u_1^*) = c - 1$ and $h(w_1^*) = c$. Moreover, $h(v') + h((v')^*) = 2c - 1$ gives $h((v')^*) = (2c - 1) - (c - \theta) = c - (1 - \theta) \in (c - 1, c)$. Thus $M \cap F_{\mathrm{base}} = [u_1, w_1^*]$ and $M \cap F' = [w_1, u_1^*]$.

\textbf{(iii) Pyramid over a Parallelogram Base:} In a pyramid $M = \conv(B_M \cup \{a_M\})$ over a parallelogram base $B_M$, every triangular $2$-face is a lateral face containing the apex $a_M$ and an edge $e_T$ of $B_M$, so $a_M \in \{u_1, w_1, v'\}$.
\begin{itemize}
    \item[(a)] If $a_M = v'$, then $e_T = [u_1, w_1] \subset B_M$. Let $[u_1', w_1']$ be the opposite parallel edge of the parallelogram $B_M$ with $u_1' - w_1' = u_1 - w_1$. Then $h(u_1') - h(w_1') = h(u_1) - h(w_1) = 1$. Since $c - 1 \le h(w_1') \le h(u_1') \le c$ by~\eqref{eq:global-height-bounds-M}, this forces $h(u_1') = c$ and $h(w_1') = c - 1$, so $M \cap F_{\mathrm{base}} = [u_1, u_1']$ and $M \cap F' = [w_1, w_1']$.
    \item[(b)] If $a_M = u_1$, then $e_T = [w_1, v'] \subset B_M$, and the opposite edge $[z_1, z_2]$ of $B_M$ satisfies $z_2 - z_1 = v' - w_1$, so $h(z_2) - h(z_1) = h(v') - h(w_1) = 1 - \theta$. Combining $h(z_2) = h(z_1) + 1 - \theta \le c$ with $h(z_1) \ge c - 1$ gives $c - 1 \le h(z_1) \le c - 1 + \theta$ and $c - \theta \le h(z_2) \le c$. Since $h(w_1) = c - 1 < c$ and $h(v') = c - \theta \in (c - 1, c)$, the only vertex of $M \setminus \{u_1\}$ that can attain height $c$ is $z_2$ (which happens if and only if $h(z_2) = c \Longleftrightarrow h(z_1) = c - 1 + \theta > c - 1$, giving $M \cap F_{\mathrm{base}} = [u_1, z_2]$), and the only vertex of $M \setminus \{w_1\}$ that can attain height $c - 1$ is $z_1$ (which happens if and only if $h(z_1) = c - 1 \Longleftrightarrow h(z_2) = c - \theta < c$, giving $M \cap F' = [w_1, z_1]$).
    \item[(c)] If $a_M = w_1$, then $e_T = [u_1, v'] \subset B_M$, and the opposite edge $[z_1, z_2]$ of $B_M$ ($z_1 - z_2 = u_1 - v'$) satisfies $h(z_1) - h(z_2) = h(u_1) - h(v') = \theta$. Combining $h(z_1) = h(z_2) + \theta \le c$ with $h(z_2) \ge c - 1$ gives $c - 1 \le h(z_2) \le c - \theta$ and $c - 1 + \theta \le h(z_1) \le c$. The only vertex of $M \setminus \{u_1\}$ that can attain height $c$ is $z_1$ (giving $M \cap F_{\mathrm{base}} = [u_1, z_1]$ when $h(z_1) = c \Longleftrightarrow h(z_2) = c - \theta > c - 1$), and the only vertex of $M \setminus \{w_1\}$ that can attain height $c - 1$ is $z_2$ (giving $M \cap F' = [w_1, z_2]$ when $h(z_2) = c - 1 \Longleftrightarrow h(z_1) = c - 1 + \theta < c$).
\end{itemize}

\textbf{(iv) Tetrahedron:} If $M$ is a tetrahedron, it has $4$ vertices $\{u_1, w_1, v', u_3\}$, where $u_3$ satisfies~\eqref{eq:global-height-bounds-M}, and $\dim(M \cap F_{\mathrm{base}}) = 1$ (resp.\ $\dim(M \cap F') = 1$) if and only if $h(u_3) = c$ (resp.\ $h(u_3) = c - 1$), and $0$ otherwise.
\end{proof}

We next show that for every $3$-dimensional facet $M_i$ containing a three-level triangle $T$, the restriction of $n_{F_{\mathrm{base}}}$ to the $3$-dimensional subspace $S_i := \operatorname{span}(M_i - w_1)$ coincides with a non-trivial convex combination of functionals in the extreme fibers $A_1 := \Omega \cap \Psi^{-1}(1, 0)$ and $A_0 := \Omega \cap \Psi^{-1}(0, 1)$. Throughout the remainder of this section, we use the standard outer normal cone convention at a vertex $x \in \mathcal{V}(P)$:
\begin{equation}
\label{eq:normal-cone-def-4d}
N_P(x) := \bigl\{t \in \R^4 : \langle t,\, z - x\rangle \le 0 \text{ for all } z \in P\bigr\},
\end{equation}
so that $-N_P(w_1) = \{t \in \R^4 : \langle t, z - w_1\rangle \ge 0 \text{ for all } z \in P\}$.

\begin{proposition}[Subspace Matching on $3$-Facets Incident to a Three-Level Triangle]
\label{prop:fiber-collapse-pair-4d}
Under the hypotheses of Lemma~\ref{lem:height-reduction-4d}, let $T = \conv\{u_1, w_1, v'\}$ be a three-level triangular $2$-face of $P \subset \R^4$ with heights $h(u_1) = c$, $h(w_1) = c - 1$, and $h(v') = c - \theta$ ($\theta \in (0,1)$), and let $M_1, M_2$ be the two unique $3$-dimensional facets of $P$ containing the ridge $T$ ($M_1 \cap M_2 = T$). Define the width-normalized normal slice, the height-difference map, and the extreme fibers by
\[
\Omega := N_P(u_1) \cap \bigl(-N_P(w_1)\bigr) \cap \bigl\{t \in \R^4 : \langle t, u_1 - w_1\rangle = 1\bigr\},
\qquad
\Psi(t) := \bigl(\langle t, u_1 - v'\rangle,\, \langle t, v' - w_1\rangle\bigr),
\]
\[
A_1 := \Omega \cap \Psi^{-1}(1, 0), \qquad A_0 := \Omega \cap \Psi^{-1}(0, 1).
\]
Then:
\begin{enumerate}[label=(\roman*)]
    \item \emph{(Orthogonality on Parallel-Chord Facets)} If for some $i \in \{1, 2\}$ the facet $M_i$ belongs to Type~(i) (triangular prism), Type~(ii) (octahedron), or Type~(iii)(a) (pyramid over a parallelogram base with apex $v'$) of Lemma~\ref{lem:3facets-on-triangle-4d}, then the non-zero oriented edge vector $d_i := u_{1,i}' - u_1 = w_{1,i}' - w_1 \in \operatorname{span}(M_i - w_1) \setminus \operatorname{span}(T - w_1)$ satisfies $\langle \tau, d_i\rangle = 0$ for every $\tau \in \Omega$.
    \item \emph{(Exact Matching on $\operatorname{span}(M_i - w_1)$)} For each $i \in \{1, 2\}$ (regardless of which type in Lemma~\ref{lem:3facets-on-triangle-4d} $M_i$ belongs to), there exist functionals $\tau_{1,i} \in A_1$ and $\tau_{0,i} \in A_0$ such that their convex combination $\tau_{*,i} := \theta \tau_{1,i} + (1 - \theta)\tau_{0,i} \in \Omega \cap \Psi^{-1}(\theta, 1 - \theta)$ agrees with $n_{F_{\mathrm{base}}}$ on the entire $3$-dimensional subspace $S_i := \operatorname{span}(M_i - w_1)$:
    \begin{equation}
    \label{eq:tau-star-agrees-on-Mi}
    \langle \tau_{*,i},\, z - w_1\rangle = \langle n_{F_{\mathrm{base}}},\, z - w_1\rangle \qquad \text{for all } z \in \aff(M_i).
    \end{equation}
\end{enumerate}
\end{proposition}

\begin{proof}
By~\eqref{eq:normal-cone-def-4d}, for every $\tau \in \Omega$ and every point $x \in P$, the conditions $\tau \in N_P(u_1)$, $\tau \in -N_P(w_1)$, and $\langle \tau, u_1 - w_1\rangle = 1$ imply
\begin{equation}
\label{eq:Omega-01-bounds}
0 \le \langle \tau,\, x - w_1\rangle \le \langle \tau,\, u_1 - w_1\rangle = 1 \qquad (\forall \tau \in \Omega,\ \forall x \in P),
\end{equation}
with $\langle \tau, x - w_1\rangle = 0$ if and only if $x \in F_{\min}(\tau)$, and $\langle \tau, x - w_1\rangle = 1$ if and only if $x \in F_{\max}(\tau)$.

\textbf{Step 1: Proof of~(i).}
Suppose $M_i$ ($i \in \{1, 2\}$) belongs to Type~(i), (ii), or~(iii)(a) of Lemma~\ref{lem:3facets-on-triangle-4d}. By Lemma~\ref{lem:3facets-on-triangle-4d}, both $M_i \cap F_{\mathrm{base}} = [u_1, u_{1,i}']$ and $M_i \cap F' = [w_1, w_{1,i}']$ are $1$-dimensional edges of $M_i$ whose oriented edge vectors coincide:
\[
d_i := u_{1,i}' - u_1 = w_{1,i}' - w_1 \neq 0
\]
(namely, $d_i = d_{M_i}$ in Type~(i), $d_i = w_1^* - u_1 = u_1^* - w_1$ in Type~(ii), and $d_i = u_1' - u_1 = w_1' - w_1$ in Type~(iii)(a)). Since $u_{1,i}' \in F_{\mathrm{base}} \setminus \{u_1\}$ and $T \cap F_{\mathrm{base}} = \{u_1\}$, we have $u_{1,i}' \notin \aff(T)$, so $d_i \in \operatorname{span}(M_i - w_1) \setminus \operatorname{span}(T - w_1)$. For every $\tau \in \Omega$, since $u_{1,i}', w_{1,i}' \in \mathcal{V}(M_i) \subset P$,~\eqref{eq:normal-cone-def-4d} yields
\[
\langle \tau, d_i\rangle = \langle \tau, u_{1,i}' - u_1\rangle \le 0
\qquad \text{and} \qquad
\langle \tau, d_i\rangle = \langle \tau, w_{1,i}' - w_1\rangle \ge 0,
\]
forcing $\langle \tau, d_i\rangle = 0$ for all $\tau \in \Omega$.

\textbf{Step 2: Proof of~(ii).}
Fix $i \in \{1, 2\}$ and consider the two complete flags of $P$ adapted to $(T, M_i)$ with opposite vertex orderings inside $T$:
\[
\widehat{F} := \bigl\{\{u_1\} \subset [u_1, v'] \subset T \subset M_i \subset P\bigr\},
\qquad
\widehat{F}^{\mathrm{opp}} := \bigl\{\{w_1\} \subset [w_1, v'] \subset T \subset M_i \subset P\bigr\}.
\]
In every active pulling tuple $\mathbf{u} = (u_0, u_1^*, u_2^*, u_3, u_4) \in \mathcal{U}(\widehat{F})$, because $\mathcal{V}(F_0) = \{u_1\}$, $\mathcal{V}(F_1) = \{u_1, v'\}$, and $\mathcal{V}(T) = \{u_1, v', w_1\}$, affine independence forces the first three vertices to be $(u_0, u_1^*, u_2^*) = (u_1, v', w_1)$, and because $u_0, u_1^*, u_2^*, u_3 \in \mathcal{V}(M_i)$ are affinely independent, the fourth vertex necessarily lies in $\mathcal{V}(M_i) \setminus \mathcal{V}(T)$. By~\eqref{eq:Dv-def}, $((D_{\mathbf{u}}t)_1, (D_{\mathbf{u}}t)_2) = (\langle t, u_1 - v'\rangle, \langle t, v' - w_1\rangle) = \Psi(t)$. Applying Lemma~\ref{lem:opposite-hyperplanes} to $\widehat{F}$ at levels $k = 1$ ($e_1 = (1,0,0,0)$) and $k = 2$ ($e_2 = (0,1,0,0)$) yields fourth vertices $u_3, u_3' \in \mathcal{V}(M_i) \setminus \mathcal{V}(T)$ and width-normalized functionals $t_1, t_0 \in \partial Q$ such that:
\begin{itemize}
    \item $u_1 \in F_{\max}(t_1)$ (at height $c_1$) and $v', w_1, u_3 \in F_{\min}(t_1)$ (at height $c_1 - 1$); hence $t_1 \in N_P(u_1) \cap (-N_P(w_1))$, $\langle t_1, u_1 - w_1\rangle = 1$, and $\Psi(t_1) = (1, 0)$, so $t_1 \in A_1$ and $\langle t_1, u_3 - w_1\rangle = 0$;
    \item $u_1, v' \in F_{\max}(t_0)$ (at height $c_2$) and $w_1, u_3' \in F_{\min}(t_0)$ (at height $c_2 - 1$); hence $t_0 \in N_P(u_1) \cap (-N_P(w_1))$, $\langle t_0, u_1 - w_1\rangle = 1$, and $\Psi(t_0) = (0, 1)$, so $t_0 \in A_0$ and $\langle t_0, u_3' - w_1\rangle = 0$.
\end{itemize}
Similarly, in every active pulling tuple $\tilde{\mathbf{u}} \in \mathcal{U}(\widehat{F}^{\mathrm{opp}})$, affine independence forces the first three vertices to be $(w_1, v', u_1)$ and the fourth vertex to lie in $\mathcal{V}(M_i) \setminus \mathcal{V}(T)$. Applying Lemma~\ref{lem:opposite-hyperplanes} to $\widehat{F}^{\mathrm{opp}}$ at levels $k = 1$ and $k = 2$ yields fourth vertices $\tilde{u}_3, \tilde{u}_3' \in \mathcal{V}(M_i) \setminus \mathcal{V}(T)$ and width-normalized functionals $s_1, s_0 \in \partial Q$ such that:
\begin{itemize}
    \item $w_1 \in F_{\max}(s_1)$ (at height $\tilde{c}_1$) and $v', u_1, \tilde{u}_3 \in F_{\min}(s_1)$ (at height $\tilde{c}_1 - 1$); setting $\tilde{t}_0 := -s_1 \in \partial Q$ swaps maximizing and minimizing faces, so $u_1, v', \tilde{u}_3 \in F_{\max}(\tilde{t}_0)$ (at height $1 - \tilde{c}_1$) and $w_1 \in F_{\min}(\tilde{t}_0)$ (at height $-\tilde{c}_1$), which gives $\tilde{t}_0 \in N_P(u_1) \cap (-N_P(w_1))$, $\langle \tilde{t}_0, u_1 - w_1\rangle = 1$, $\Psi(\tilde{t}_0) = (0, 1)$ ($\tilde{t}_0 \in A_0$), and $\langle \tilde{t}_0, \tilde{u}_3 - w_1\rangle = 1$;
    \item $w_1, v' \in F_{\max}(s_0)$ (at height $\tilde{c}_2$) and $u_1, \tilde{u}_3' \in F_{\min}(s_0)$ (at height $\tilde{c}_2 - 1$); setting $\tilde{t}_1 := -s_0 \in \partial Q$ gives $u_1, \tilde{u}_3' \in F_{\max}(\tilde{t}_1)$ (at height $1 - \tilde{c}_2$) and $w_1, v' \in F_{\min}(\tilde{t}_1)$ (at height $-\tilde{c}_2$), so $\tilde{t}_1 \in N_P(u_1) \cap (-N_P(w_1))$, $\langle \tilde{t}_1, u_1 - w_1\rangle = 1$, $\Psi(\tilde{t}_1) = (1, 0)$ ($\tilde{t}_1 \in A_1$), and $\langle \tilde{t}_1, \tilde{u}_3' - w_1\rangle = 1$.
\end{itemize}

Because $A_1$ and $A_0$ are convex subsets of $\Omega$, for any $\tau_{1,i} \in \conv\{t_1, \tilde{t}_1\} \subset A_1$ and any $\tau_{0,i} \in \conv\{t_0, \tilde{t}_0\} \subset A_0$, the convex combination $\tau_{*,i} := \theta \tau_{1,i} + (1 - \theta)\tau_{0,i}$ satisfies $\Psi(\tau_{*,i}) = (\theta, 1 - \theta) = \Psi(n_{F_{\mathrm{base}}})$, so $\tau_{*,i}$ and $n_{F_{\mathrm{base}}}$ already agree on the $2$-dimensional subspace $U := \operatorname{span}(T - w_1) = \operatorname{span}\{u_1 - v', v' - w_1\}$. Since $S_i = U \oplus \R q_i$ for any vector $q_i \in S_i \setminus U$, agreement of $\tau_{*,i}$ and $n_{F_{\mathrm{base}}}$ on $q_i$ implies agreement on all of $S_i$. We verify the existence of $\tau_{1,i} \in A_1$ and $\tau_{0,i} \in A_0$ achieving $\langle \tau_{*,i}, q_i\rangle = \langle n_{F_{\mathrm{base}}}, q_i\rangle$ for each possible type of $M_i$ in Lemma~\ref{lem:3facets-on-triangle-4d}:
\begin{itemize}
    \item \emph{Case 1: $M_i$ is of Type~(i), (ii), or~(iii)(a).} Take $q_i := d_i \in S_i \setminus U$, $\tau_{1,i} := t_1 \in A_1$, and $\tau_{0,i} := t_0 \in A_0$. By Step~1, $\langle \tau_{*,i}, d_i\rangle = 0 = \langle n_{F_{\mathrm{base}}}, d_i\rangle$.

    \item \emph{Case 2: $M_i$ is of Type~(iv) (tetrahedron $M_i = \conv\{u_1, w_1, v', x_3\}$).} Here $\mathcal{V}(M_i) \setminus \mathcal{V}(T) = \{x_3\}$ is a singleton, so the fourth vertex of every active tuple in $M_i$ is forced to be $u_3 = u_3' = \tilde{u}_3 = \tilde{u}_3' = x_3$. Take $q_i := x_3 - w_1 \in S_i \setminus U$. Then $\langle t_1, q_i\rangle = \langle t_0, q_i\rangle = 0$ and $\langle \tilde{t}_1, q_i\rangle = \langle \tilde{t}_0, q_i\rangle = 1$. By Lemma~\ref{lem:3facets-on-triangle-4d}(iv), $\alpha := \langle n_{F_{\mathrm{base}}}, q_i\rangle = h(x_3) - (c - 1) \in [0, 1]$. Setting $\tau_{1,i} := (1 - \alpha)t_1 + \alpha \tilde{t}_1 \in A_1$ and $\tau_{0,i} := (1 - \alpha)t_0 + \alpha \tilde{t}_0 \in A_0$ gives $\langle \tau_{*,i}, q_i\rangle = \theta \alpha + (1 - \theta)\alpha = \alpha = \langle n_{F_{\mathrm{base}}}, q_i\rangle$.

    \item \emph{Case 3: $M_i$ is of Type~(iii)(b) (pyramid with apex $u_1$ and parallelogram base $B_{M_i} = \conv\{w_1, v', z_1, z_2\}$, $z_2 - z_1 = v' - w_1$).} Here $\mathcal{V}(M_i) \setminus \mathcal{V}(T) = \{z_1, z_2\}$, and we take $q_i := z_1 - w_1 \in S_i \setminus U$. By the parallelogram identity $z_2 - z_1 = v' - w_1$, every linear functional $\tau$ satisfies
    \[
    \langle \tau,\, z_2 - w_1\rangle - \langle \tau,\, z_1 - w_1\rangle = \langle \tau,\, v' - w_1\rangle.
    \]
    Evaluating this identity on $t_1, \tilde{t}_1 \in A_1$ (where $\langle \tau, v' - w_1\rangle = 0$) and on $t_0 \in A_0$ (where $\langle \tau, v' - w_1\rangle = 1$):
    \begin{itemize}
        \item For $t_1 \in A_1$: $\langle t_1, z_2 - w_1\rangle = \langle t_1, z_1 - w_1\rangle$. Since $u_3 \in \{z_1, z_2\}$ satisfies $\langle t_1, u_3 - w_1\rangle = 0$, both values vanish, so $\langle t_1, q_i\rangle = 0$.
        \item For $\tilde{t}_1 \in A_1$: $\langle \tilde{t}_1, z_2 - w_1\rangle = \langle \tilde{t}_1, z_1 - w_1\rangle$. Since $\tilde{u}_3' \in \{z_1, z_2\}$ satisfies $\langle \tilde{t}_1, \tilde{u}_3' - w_1\rangle = 1$, both values equal~$1$, so $\langle \tilde{t}_1, q_i\rangle = 1$.
        \item For $t_0 \in A_0$: $\langle t_0, z_2 - w_1\rangle = \langle t_0, z_1 - w_1\rangle + 1$. Since $0 \le \langle t_0, z_1 - w_1\rangle \le \langle t_0, z_2 - w_1\rangle \le 1$ by~\eqref{eq:Omega-01-bounds}, this equation in $[0, 1]$ uniquely forces $\langle t_0, q_i\rangle = \langle t_0, z_1 - w_1\rangle = 0$ (and $\langle t_0, z_2 - w_1\rangle = 1$).
    \end{itemize}
    By Lemma~\ref{lem:3facets-on-triangle-4d}(iii)(b), $0 \le h(z_1) - (c - 1) \le \theta$, so $\langle n_{F_{\mathrm{base}}}, q_i\rangle = \lambda\theta$ for some $\lambda \in [0, 1]$. Choosing $\tau_{1,i} := (1 - \lambda)t_1 + \lambda \tilde{t}_1 \in A_1$ and $\tau_{0,i} := t_0 \in A_0$ yields $\langle \tau_{*,i}, q_i\rangle = \theta \lambda + (1 - \theta)\cdot 0 = \lambda\theta = \langle n_{F_{\mathrm{base}}}, q_i\rangle$.

    \item \emph{Case 4: $M_i$ is of Type~(iii)(c) (pyramid with apex $w_1$ and parallelogram base $B_{M_i} = \conv\{u_1, v', z_1, z_2\}$, $z_1 - z_2 = u_1 - v'$).} Here $\mathcal{V}(M_i) \setminus \mathcal{V}(T) = \{z_1, z_2\}$, and we again take $q_i := z_1 - w_1 \in S_i \setminus U$. By the parallelogram identity $z_1 - z_2 = u_1 - v'$, every linear functional $\tau$ satisfies
    \[
    \langle \tau,\, z_1 - w_1\rangle - \langle \tau,\, z_2 - w_1\rangle = \langle \tau,\, u_1 - v'\rangle.
    \]
    Evaluating this identity on $t_1 \in A_1$ (where $\langle \tau, u_1 - v'\rangle = 1$) and on $t_0, \tilde{t}_0 \in A_0$ (where $\langle \tau, u_1 - v'\rangle = 0$):
    \begin{itemize}
        \item For $t_1 \in A_1$: $\langle t_1, z_1 - w_1\rangle = \langle t_1, z_2 - w_1\rangle + 1$. By~\eqref{eq:Omega-01-bounds}, both inner products lie in $[0, 1]$, which uniquely forces $\langle t_1, z_2 - w_1\rangle = 0$ and $\langle t_1, q_i\rangle = \langle t_1, z_1 - w_1\rangle = 1$.
        \item For $t_0 \in A_0$: $\langle t_0, z_1 - w_1\rangle = \langle t_0, z_2 - w_1\rangle$. Since $u_3' \in \{z_1, z_2\}$ satisfies $\langle t_0, u_3' - w_1\rangle = 0$, both values vanish, so $\langle t_0, q_i\rangle = 0$.
        \item For $\tilde{t}_0 \in A_0$: $\langle \tilde{t}_0, z_1 - w_1\rangle = \langle \tilde{t}_0, z_2 - w_1\rangle$. Since $\tilde{u}_3 \in \{z_1, z_2\}$ satisfies $\langle \tilde{t}_0, \tilde{u}_3 - w_1\rangle = 1$, both values equal~$1$, so $\langle \tilde{t}_0, q_i\rangle = 1$.
    \end{itemize}
    By Lemma~\ref{lem:3facets-on-triangle-4d}(iii)(c), $\theta \le h(z_1) - (c - 1) \le 1$, so $\langle n_{F_{\mathrm{base}}}, q_i\rangle = \theta + \mu(1 - \theta)$ for some $\mu \in [0, 1]$. Choosing $\tau_{1,i} := t_1 \in A_1$ and $\tau_{0,i} := (1 - \mu)t_0 + \mu \tilde{t}_0 \in A_0$ yields $\langle \tau_{*,i}, q_i\rangle = \theta \cdot 1 + (1 - \theta)\mu = \langle n_{F_{\mathrm{base}}}, q_i\rangle$.
\end{itemize}
Thus~\eqref{eq:tau-star-agrees-on-Mi} holds in all cases.
\end{proof}

Because the outer normal $n_{M_i}$ of each facet $M_i \supset T$ attains its maximum on $P$ at \emph{both} $u_1$ and $w_1$ ($n_{M_i} \in N_P(u_1)$ and $-n_{M_i} \in -N_P(w_1)$), whereas functionals in $\Omega$ attain their maximum at $u_1$ and their minimum at $w_1$, comparing $\tau_{*,i}$ with $n_{F_{\mathrm{base}}}$ across the hyperplane $S_i = \operatorname{span}(M_i - w_1)$ yields a general sign dichotomy that forces the opposite face $F'$ to be absorbed into $M_i$:

\begin{lemma}[Normal-Cone Sign Dichotomy and Opposite-Face Absorption]
\label{lem:normal-cone-sign-dichotomy}
Under the hypotheses of Proposition~\ref{prop:fiber-collapse-pair-4d}, let $M_i \in \{M_1, M_2\}$ be either of the two $3$-dimensional facets of $P \subset \R^4$ containing the three-level triangle $T = \conv\{u_1, w_1, v'\}$, and let $n_{M_i} \in \partial Q$ be the width-normalized outer normal of $M_i$. Let $\tau_{1,i} \in A_1$, $\tau_{0,i} \in A_0$, and $\tau_{*,i} = \theta \tau_{1,i} + (1 - \theta)\tau_{0,i} \in \Omega$ be the functionals satisfying~\eqref{eq:tau-star-agrees-on-Mi} on $S_i = \operatorname{span}(M_i - w_1)$. Then:
\begin{enumerate}[label=(\roman*)]
    \item There exists a unique scalar $\kappa_i \in \R$ such that
    \begin{equation}
    \label{eq:tau-minus-nF-kappa}
    \tau_{*,i} - n_{F_{\mathrm{base}}} = \kappa_i\, n_{M_i} \qquad \text{on } \R^4.
    \end{equation}
    \item The scalar $\kappa_i$ is strictly positive ($\kappa_i > 0$).
    \item The opposite supporting face $F' = F_{\min}(n_{F_{\mathrm{base}}})$ is contained in $M_i$: $F' \subseteq M_i$.
\end{enumerate}
\end{lemma}

\begin{proof}
\textbf{(i)} Note that unlike the three-dimensional case (Proposition~\ref{prop:three-level-fiber}), we do not require the full preimage fiber $\Omega \cap \Psi^{-1}(\theta, 1-\theta)$ in $\R^4$ to collapse to a singleton; instead, Proposition~\ref{prop:fiber-collapse-pair-4d}(ii) ensures that the specific convex combination $\tau_{*,i}$ agrees with $n_{F_{\mathrm{base}}}$ on the entire $3$-dimensional hyperplane $S_i = \operatorname{span}(M_i - w_1)$, so $\tau_{*,i} - n_{F_{\mathrm{base}}} \in S_i^\perp$. Since $M_i$ is a $3$-dimensional facet of $P \subset \R^4$, the annihilator $S_i^\perp \subset \R^4$ is the $1$-dimensional line $\R n_{M_i}$. This establishes~\eqref{eq:tau-minus-nF-kappa} for a unique $\kappa_i \in \R$.

\textbf{(ii)} Since $M_i = \{z \in P : \langle n_{M_i}, z\rangle = c_{M_i}\}$ where $c_{M_i} = \max_{z \in P}\langle n_{M_i}, z\rangle$, and since $u_1, w_1 \in T \subset M_i$, the functional $n_{M_i}$ attains its global maximum on $P$ at both $u_1$ and $w_1$. By~\eqref{eq:normal-cone-def-4d}, this means
\begin{equation}
\label{eq:nMi-dual-cones}
n_{M_i} \in N_P(u_1) \qquad \text{and} \qquad -n_{M_i} \in -N_P(w_1),
\end{equation}
and for any $z \in P$, one has $\langle -n_{M_i}, z - w_1\rangle \ge 0$ with equality if and only if $z \in M_i$.

Suppose for contradiction that $\kappa_i \le 0$ (which includes both the negative case $\kappa_i < 0$ and the boundary case $\kappa_i = 0$, i.e., $\tau_{*,i} = n_{F_{\mathrm{base}}}$), and set $|\kappa_i| := -\kappa_i \ge 0$. Expanding $\tau_{*,i} = \theta \tau_{1,i} + (1 - \theta)\tau_{0,i}$ in~\eqref{eq:tau-minus-nF-kappa} yields the three-term decomposition in $N_P(u_1)$:
\[
n_{F_{\mathrm{base}}} = \theta \tau_{1,i} + (1 - \theta)\tau_{0,i} + |\kappa_i|\, n_{M_i}.
\]
Crucially, even when $\kappa_i = 0$, the right-hand side is a non-trivial strict convex combination ($\theta \in (0, 1)$) of the two distinct functionals $\tau_{1,i} \in A_1$ and $\tau_{0,i} \in A_0$ in $N_P(u_1)$. Recall that in any full-dimensional polytope $P \subset \R^4$, the outer normal $n_{F_{\mathrm{base}}}$ of the $3$-dimensional facet $F_{\mathrm{base}} \ni u_1$ generates an extreme ray of $N_P(u_1)$, namely the $1$-dimensional exposed face $N_P(u_1) \cap \operatorname{span}(F_{\mathrm{base}} - u_1)^\perp = \R_{\ge 0}n_{F_{\mathrm{base}}}$. Explicitly, for every $x \in F_{\mathrm{base}}$, we have $\langle n_{F_{\mathrm{base}}}, x - u_1\rangle = 0$, whereas $\langle \tau_{1,i}, x - u_1\rangle \le 0$, $\langle \tau_{0,i}, x - u_1\rangle \le 0$, and $\langle n_{M_i}, x - u_1\rangle \le 0$ by~\eqref{eq:normal-cone-def-4d} since $\tau_{1,i}, \tau_{0,i}, n_{M_i} \in N_P(u_1)$ and $x \in P$. Evaluating the decomposition above on $x - u_1$ gives
\[
0 = \langle n_{F_{\mathrm{base}}}, x - u_1\rangle = \theta\underbrace{\langle \tau_{1,i}, x - u_1\rangle}_{\le 0} + (1 - \theta)\underbrace{\langle \tau_{0,i}, x - u_1\rangle}_{\le 0} + |\kappa_i|\underbrace{\langle n_{M_i}, x - u_1\rangle}_{\le 0}.
\]
Because $|\kappa_i| \ge 0$ and the first two coefficients $\theta > 0$ and $1 - \theta > 0$ are strictly positive, both of the first two summands must vanish identically on $F_{\mathrm{base}}$ (whether $\kappa_i < 0$ or $\kappa_i = 0$):
\[
\langle \tau_{1,i},\, x - u_1\rangle = \langle \tau_{0,i},\, x - u_1\rangle = 0 \qquad \text{for all } x \in F_{\mathrm{base}}.
\]
Since $F_{\mathrm{base}}$ is a three-dimensional facet of $P \subset \R^4$, the linear span of $F_{\mathrm{base}} - u_1$ is a $3$-dimensional hyperplane whose annihilator in $\R^4$ is the $1$-dimensional line $\R n_{F_{\mathrm{base}}}$. Consequently, $\tau_{1,i} = \lambda_1 n_{F_{\mathrm{base}}}$ and $\tau_{0,i} = \lambda_0 n_{F_{\mathrm{base}}}$ for some scalars $\lambda_1, \lambda_0 \in \R$. The normalization $\langle \cdot, u_1 - w_1\rangle = 1$ on $\Omega$ together with $\langle n_{F_{\mathrm{base}}}, u_1 - w_1\rangle = 1$ forces $\lambda_1 = \lambda_0 = 1$, so $\tau_{1,i} = \tau_{0,i} = n_{F_{\mathrm{base}}}$, contradicting $\Psi(\tau_{1,i}) = (1, 0) \neq (0, 1) = \Psi(\tau_{0,i})$. Therefore $\kappa_i > 0$.

\textbf{(iii)} Since $\kappa_i > 0$, we rewrite~\eqref{eq:tau-minus-nF-kappa} as
\[
n_{F_{\mathrm{base}}} = \theta \tau_{1,i} + (1 - \theta)\tau_{0,i} + \kappa_i(-n_{M_i}).
\]
Evaluate both sides on $z - w_1$ for any point $z \in F'$: since $z, w_1 \in F' = F_{\min}(n_{F_{\mathrm{base}}})$, the left-hand side is $\langle n_{F_{\mathrm{base}}}, z - w_1\rangle = 0$. On the right-hand side, since $\tau_{1,i}, \tau_{0,i} \in \Omega \subset -N_P(w_1)$ and $-n_{M_i} \in -N_P(w_1)$ by~\eqref{eq:nMi-dual-cones}, all three inner products $\langle \tau_{1,i}, z - w_1\rangle$, $\langle \tau_{0,i}, z - w_1\rangle$, and $\langle -n_{M_i}, z - w_1\rangle$ are non-negative on $P$. Because $\theta > 0$, $1 - \theta > 0$, and $\kappa_i > 0$ are all strictly positive, their weighted sum can vanish only if each term vanishes; in particular,
\[
\langle -n_{M_i},\, z - w_1\rangle = 0 \qquad \text{for all } z \in F'.
\]
Since $M_i = \{z \in P : \langle n_{M_i}, z - w_1\rangle = 0\}$, this implies $F' \subseteq M_i$.
\end{proof}

\begin{theorem}[Unconditional $2$-Level Rigidity of Equality Polytopes in $\R^4$]
\label{thm:2level-4d}
Let $P \subset \R^4$ be a full-dimensional convex polytope attaining equality in Winter's inequality~\eqref{eq:winter-main}. Then $P$ is a $2$-level polytope: for every facet $F_{\mathrm{base}}$ of $P$ with width-normalized outer normal $n_{F_{\mathrm{base}}} \in \partial Q$, every vertex $v \in \mathcal{V}(P)$ satisfies either
\[
\langle n_{F_{\mathrm{base}}},\, v\rangle = c_{F_{\mathrm{base}}} = \max_{z \in P}\langle n_{F_{\mathrm{base}}}, z\rangle
\qquad \text{or} \qquad
\langle n_{F_{\mathrm{base}}},\, v\rangle = c_{F_{\mathrm{base}}} - 1 = \min_{z \in P}\langle n_{F_{\mathrm{base}}}, z\rangle.
\]
\end{theorem}

\begin{proof}
Suppose for contradiction that $P \subset \R^4$ attains equality in~\eqref{eq:winter-main} and possesses a facet $F_{\mathrm{base}}$ and a vertex $v \in \mathcal{V}(P)$ at a strictly intermediate height $c_{F_{\mathrm{base}}} - 1 < \langle n_{F_{\mathrm{base}}}, v\rangle < c_{F_{\mathrm{base}}}$. Let $F' := F_{\min}(n_{F_{\mathrm{base}}})$ be the opposite supporting face of $P$. By Corollary~\ref{cor:apex-case-4d}, if $\dim F' = 0$, no intermediate-height vertex can exist; hence
\begin{equation}
\label{eq:dim-Fprime-ge-1}
\dim F' \ge 1.
\end{equation}
By Lemma~\ref{lem:height-reduction-4d}, $P$ possesses a three-level triangular $2$-face $T = \conv\{u_1, w_1, v'\}$ with $T \cap F_{\mathrm{base}} = \{u_1\}$ and $T \cap F' = \{w_1\}$. Because $T$ is a $2$-dimensional face of the $4$-dimensional convex polytope $P$, $T$ has codimension~$2$ (a ridge of $P$); by the universal face-lattice property of convex polytopes in arbitrary dimension, any face of codimension~$2$ is contained in \emph{exactly two} facets ($3$-faces) $M_1$ and $M_2$ of $P$, and $M_1 \cap M_2 = T$.

Applying Lemma~\ref{lem:normal-cone-sign-dichotomy}(iii) to both $M_1$ and $M_2$ yields $F' \subseteq M_1$ and $F' \subseteq M_2$. Consequently,
\[
F' \subseteq (M_1 \cap M_2) \cap F' = T \cap F' = \{w_1\},
\]
which forces $F' = \{w_1\}$ and $\dim F' = 0$, contradicting~\eqref{eq:dim-Fprime-ge-1}. This completes the proof.
\end{proof}

Combining the unconditional $2$-level rigidity of Theorem~\ref{thm:2level-4d} with the $3$-face classification of Corollary~\ref{cor:3faces-general} and the facet-gluing structure of Theorem~\ref{thm:gluing-classification-4d} (compare \cite{Aprile2018,Aprile2024} for slack-matrix composition viewpoints on $2$-level polytopes), we now derive a self-contained, computer-free geometric classification of all equality polytopes in $\R^4$, starting with the centrally symmetric case. The combinatorial enumeration of four-dimensional $2$-level polytopes was previously obtained computationally by Bohn et al.\ \cite{Bohn2019}, who showed that $2$-level polytopes in $\R^4$ fall into $19$ affine equivalence classes ($4$ centrally symmetric and $15$ non-symmetric). Our classification in Theorems~\ref{thm:dim4-cs-classification}--\ref{thm:dim4-general-classification} does not rely on that enumeration; instead, having proved directly from Winter's chamber covering that every $4$-dimensional equality polytope is $2$-level, we deduce from the affine gluing rules of Table~\ref{tab:gluing-types-4d} and our corner-functional obstructions that the equality conditions of Winter's inequality single out precisely the $4$ Hanner polytopes in the centrally symmetric case and the $13$ affine classes of Hanner faces in the general case (eliminating all $6$ non-Hanner $2$-level classes in $\R^4$). Here and below, $K \oplus L := \conv\bigl((K \times \{0\}) \cup (\{0\} \times L)\bigr)$ denotes the direct (free) sum of polytopes containing the origin in their relative interiors in complementary subspaces.

\begin{theorem}[Complete Classification of Centrally Symmetric Equality Polytopes in $\R^4$]
\label{thm:dim4-cs-classification}
Let $P \subset \R^4$ be a full-dimensional centrally symmetric convex polytope ($P = -P$) attaining equality in Winter's centrally symmetric inequality~\eqref{eq:winter-cs}. Then $P$ is a $4$-dimensional Hanner polytope: up to an invertible linear transformation of $\R^4$, $P$ is one of the four $4$-dimensional Hanner polytopes:
\begin{enumerate}[label=(\roman*)]
    \item the $4$-cube $\mathcal{C}^4 = [-1,1]^4$ ($|\mathcal{V}(P)| = 16$, $8$ parallelepiped facets);
    \item the $4$-cross-polytope $\mathcal{O}^4 = \conv\{\pm e_1, \pm e_2, \pm e_3, \pm e_4\}$ ($|\mathcal{V}(P)| = 8$, $16$ tetrahedral facets);
    \item the octahedral prism $\mathcal{O}^3 \times [-1,1]$ ($|\mathcal{V}(P)| = 12$, $2$ octahedral facets and $8$ triangular-prism facets); or
    \item the cubic bipyramid $\mathcal{C}^3 \oplus [-1,1]$ ($|\mathcal{V}(P)| = 10$, $12$ pyramid-over-parallelogram facets).
\end{enumerate}
Conversely, every $4$-dimensional Hanner polytope attains equality in~\eqref{eq:winter-cs}.
\end{theorem}

\begin{proof}
Since $P = -P$, its difference body is $P - P = 2P$, so $(P - P)^\circ = \frac{1}{2}P^\circ$ and $\vol_4((P - P)^\circ) = 2^{-4}\vol_4(P^\circ)$; thus equality in~\eqref{eq:winter-cs} is equivalent to equality in~\eqref{eq:winter-main} ($\mathcal{W}(P) = 1$). For every facet $F$ of $P$, its outer normal $n_F \in \partial Q = \partial(P - P)^\circ$ is normalized to unit width ($\max_{z \in P}\langle n_F, z\rangle - \min_{z \in P}\langle n_F, z\rangle = 1$); by central symmetry $P = -P$, we have $\min_{z \in P}\langle n_F, z\rangle = -\max_{z \in P}\langle n_F, z\rangle$, which forces
\begin{equation}
\label{eq:cs-half-normalization-4d}
\max_{z \in P}\langle n_F, z\rangle = \frac{1}{2} \ \ (\text{on } F)
\qquad \text{and} \qquad
\min_{z \in P}\langle n_F, z\rangle = -\frac{1}{2} \ \ (\text{on } F' = F_{\min}(n_F) = -F).
\end{equation}
By Theorem~\ref{thm:2level-4d}, $P$ is a $2$-level polytope, so every vertex $v \in \mathcal{V}(P)$ satisfies $\langle n_F, v\rangle \in \{+\frac{1}{2}, -\frac{1}{2}\}$. Consequently, for \emph{every} facet $F$ of $P$, the vertex set of $P$ partitions into two disjoint antipodal halves:
\begin{equation}
\label{eq:cs-vertex-split-4d}
\mathcal{V}(P) = \mathcal{V}(F) \sqcup \mathcal{V}(-F), \qquad |\mathcal{V}(P)| = 2\,|\mathcal{V}(F)|.
\end{equation}
By Corollary~\ref{cor:3faces-general}, every $3$-dimensional facet $F$ of $P$ is affinely equivalent to a tetrahedron ($|\mathcal{V}(F)| = 4$), a pyramid over a parallelogram ($|\mathcal{V}(F)| = 5$), a triangular prism ($|\mathcal{V}(F)| = 6$), an octahedron ($|\mathcal{V}(F)| = 6$), or a parallelepiped ($|\mathcal{V}(F)| = 8$). By~\eqref{eq:cs-vertex-split-4d}, $|\mathcal{V}(F)| = \frac{1}{2}|\mathcal{V}(P)|$ is constant across all facets of $P$, yielding four mutually exclusive cases according to $|\mathcal{V}(P)| \in \{8, 10, 12, 16\}$:

\textbf{Case 1: $|\mathcal{V}(P)| = 8$ ($|\mathcal{V}(F)| = 4$ for all facets).}
Since $P = -P$ is full-dimensional in $\R^4$ with $8$ vertices, its vertices form $4$ antipodal pairs $\{\pm v_1, \pm v_2, \pm v_3, \pm v_4\}$ whose vectors $v_1, v_2, v_3, v_4$ span $\R^4$ and hence form a basis of $\R^4$. Thus $P = \conv\{\pm v_1, \pm v_2, \pm v_3, \pm v_4\}$ is linearly equivalent to $\mathcal{O}^4$.

\textbf{Case 2: $|\mathcal{V}(P)| = 16$ ($|\mathcal{V}(F)| = 8$ for all facets).}
Pick any facet $F$ of $P$. Since $|\mathcal{V}(F)| = 8$, $F$ is a $3$-dimensional parallelepiped $F = c_0 + G$, where $G := \sum_{j=1}^3 [-g_j, g_j]$ is generated by three linearly independent vectors $g_1, g_2, g_3 \in n_F^\perp$, and $\langle n_F, c_0\rangle = \frac{1}{2}$ so $c_0 \notin \operatorname{span}\{g_1, g_2, g_3\}$. Then $-F = -c_0 + G$, and~\eqref{eq:cs-vertex-split-4d} yields
\[
P = \conv\bigl(F \cup (-F)\bigr) = \conv\bigl((c_0 + G) \cup (-c_0 + G)\bigr) = G + [-c_0, c_0] = [-c_0, c_0] + \sum_{j=1}^3 [-g_j, g_j],
\]
which is a $4$-parallelepiped linearly equivalent to $\mathcal{C}^4$.

\textbf{Case 3: $|\mathcal{V}(P)| = 12$ ($|\mathcal{V}(F)| = 6$ for all facets).}
Every facet of $P$ has $6$ vertices and is therefore affinely equivalent either to an octahedron or to a triangular prism. We first show that $P$ possesses at least one octahedral facet. Suppose $F$ is a facet of $P$ affinely equivalent to the standard triangular prism $\Delta_2 \times [-1,1]$; then its two triangular bases $T_1 = \conv\{x_1, x_2, x_3\}$ and $T_2 = \conv\{y_1, y_2, y_3\}$ are connected by three parallel lateral edges $y_r - x_r = v_0 \neq 0$ ($r = 1, 2, 3$), so $T_2 = T_1 + v_0$. Let $H_{T_1} \neq F$ be the neighboring facet of $P$ sharing the triangular ridge $T_1$ with $F$. By Theorem~\ref{thm:gluing-classification-4d} with $F' = -F$, the vertices of $H_{T_1}$ partition as $\mathcal{V}(H_{T_1}) = \mathcal{V}(T_1) \sqcup \mathcal{V}(T_1')$, where $T_1' := H_{T_1} \cap (-F)$ is a proper face of $-F$ with $|\mathcal{V}(T_1')| = |\mathcal{V}(H_{T_1})| - |\mathcal{V}(T_1)| = 6 - 3 = 3$ vertices. In the antipodal triangular prism $-F = \conv((-T_1) \cup (-T_2))$, the only $3$-vertex faces are its two triangular bases $-T_1$ and $-T_2$ (its other three $2$-faces being $4$-vertex parallelograms), so either $T_1' = -T_1$ or $T_1' = -T_2$:
\begin{itemize}
    \item If $T_1' = -T_1$, then $H_{T_1} = \conv(T_1 \cup (-T_1))$ contains the origin $0 = \frac{1}{2}x_1 + \frac{1}{2}(-x_1) \in \operatorname{int}(P)$, which is impossible since $\aff(H_{T_1}) = \{z \in \R^4 : \langle n_{H_{T_1}}, z\rangle = \frac{1}{2}\}$ is disjoint from $\operatorname{int}(P)$.
    \item Therefore $T_1' = -T_2 = -T_1 - v_0$, and $\mathcal{V}(H_{T_1}) = \{x_r,\, -x_r - v_0 : r = 1, 2, 3\}$. Setting $c_* := -\frac{1}{2}v_0$ and $g_r := x_r + \frac{1}{2}v_0$ ($r = 1, 2, 3$), we have $\mathcal{V}(H_{T_1}) = \{c_* \pm g_1,\, c_* \pm g_2,\, c_* \pm g_3\}$. Note that $c_* = \frac{1}{2}(c_* + g_1) + \frac{1}{2}(c_* - g_1) \in H_{T_1} \subset \aff(H_{T_1})$; since $\dim H_{T_1} = 3$, the three vectors $g_1, g_2, g_3$ span the $3$-dimensional direction subspace $\aff(H_{T_1}) - c_*$ and are therefore linearly independent, proving that $H_{T_1} = c_* + \conv\{\pm g_1, \pm g_2, \pm g_3\}$ is an affine octahedron.
\end{itemize}
Now let $F_{\mathrm{oct}} = c_0 + \conv\{\pm g_1, \pm g_2, \pm g_3\}$ be an octahedral facet of $P$, where $g_1, g_2, g_3 \in n_{F_{\mathrm{oct}}}^\perp$ are linearly independent and $\langle n_{F_{\mathrm{oct}}}, c_0\rangle = \frac{1}{2}$ so $c_0 \notin \operatorname{span}\{g_1, g_2, g_3\}$. Then $-F_{\mathrm{oct}} = -c_0 + \conv\{\pm g_1, \pm g_2, \pm g_3\}$, and~\eqref{eq:cs-vertex-split-4d} yields
\[
P = \conv\bigl(F_{\mathrm{oct}} \cup (-F_{\mathrm{oct}})\bigr) = \conv\{\pm g_1, \pm g_2, \pm g_3\} + [-c_0, c_0],
\]
which is linearly equivalent to $\mathcal{O}^3 \times [-1,1]$.

\textbf{Case 4: $|\mathcal{V}(P)| = 10$ ($|\mathcal{V}(F)| = 5$ for all facets).}
Every facet of $P$ has $5$ vertices and is therefore a pyramid over a parallelogram base. Fix a facet $F = \conv(B \cup \{a\})$ with parallelogram base $B$ ($|\mathcal{V}(B)| = 4$) and apex $a \notin \aff(B)$, so that $-F = \conv((-B) \cup \{-a\})$ and $\mathcal{V}(P) = \mathcal{V}(B) \sqcup \mathcal{V}(-B) \sqcup \{a, -a\}$. Let $H_B \neq F$ be the neighboring facet of $P$ sharing the parallelogram ridge $B$ with $F$. Since $|\mathcal{V}(H_B)| = 5$ and $F' = -F$, Theorem~\ref{thm:gluing-classification-4d} (Type~$\mathrm{P1}$) gives $H_B = \conv(B \cup \{a'\})$ for a single apex vertex $a' \in \mathcal{V}(-F) = \mathcal{V}(-B) \sqcup \{-a\}$.

We claim that $a' = -a$. Indeed, suppose for contradiction that $a' \in \mathcal{V}(-B)$. Since $a' \in \mathcal{V}(H_B)$, central symmetry gives $-a' \in \mathcal{V}(-H_B)$; on the other hand, $a' \in \mathcal{V}(-B)$ implies $-a' \in \mathcal{V}(B) \subset \mathcal{V}(H_B)$. Thus $-a' \in \mathcal{V}(H_B) \cap \mathcal{V}(-H_B)$, contradicting the disjoint vertex partition $\mathcal{V}(P) = \mathcal{V}(H_B) \sqcup \mathcal{V}(-H_B)$ of~\eqref{eq:cs-vertex-split-4d} for the facet $H_B$. Hence $a' = -a$ and $H_B = \conv(B \cup \{-a\})$.

Define the linear functionals $\varphi := n_F - n_{H_B}$ and $\psi := n_F + n_{H_B}$ on $\R^4$. By~\eqref{eq:cs-half-normalization-4d} applied to $F$ and $H_B$:
\begin{itemize}
    \item for every $x \in \mathcal{V}(B) = \mathcal{V}(F) \cap \mathcal{V}(H_B)$, we have $\langle n_F, x\rangle = \langle n_{H_B}, x\rangle = \frac{1}{2}$, so $\langle \varphi, x\rangle = 0$ and $\langle \psi, x\rangle = 1$ (and by symmetry $\langle \varphi, y\rangle = 0$ and $\langle \psi, y\rangle = -1$ for all $y \in \mathcal{V}(-B)$);
    \item for $a \in \mathcal{V}(F) \cap \mathcal{V}(-H_B)$, we have $\langle n_F, a\rangle = \frac{1}{2}$ and $\langle n_{H_B}, a\rangle = -\frac{1}{2}$, so $\langle \varphi, a\rangle = 1 \neq 0$ and $\langle \psi, a\rangle = 0$.
\end{itemize}
Since $\langle \varphi, a\rangle = 1$, $W := \ker \varphi = (n_F - n_{H_B})^\perp$ is a $3$-dimensional hyperplane in $\R^4$ with $\R^4 = W \oplus \R a$, and $\mathcal{V}(B) \sqcup \mathcal{V}(-B) \subset W$. Because the parallelogram $B$ lies in the affine plane $W \cap \{z : \langle \psi, z\rangle = 1\}$, we can write $B = c_B + [-g_1, g_1] + [-g_2, g_2]$ where $c_B \in W$ has $\langle \psi, c_B\rangle = 1$ and $g_1, g_2 \in W \cap \ker \psi$ are linearly independent. Consequently, $\{g_1, g_2, c_B\}$ is a basis of $W$, $-B = -c_B + [-g_1, g_1] + [-g_2, g_2]$, and the convex hull in $W$,
\[
K_3 := \conv\bigl(B \cup (-B)\bigr) = [-c_B, c_B] + [-g_1, g_1] + [-g_2, g_2] \subset W,
\]
is an origin-symmetric $3$-dimensional parallelepiped (which in fact equals $P \cap W$, since $\langle \varphi, \lambda_+ a + \lambda_-(-a)\rangle = \lambda_+ - \lambda_- = 0$ forces $\lambda_+ = \lambda_-$ and $\lambda_+ a + \lambda_-(-a) = 0 \in K_3$). Since $\mathcal{V}(P) = \mathcal{V}(B) \sqcup \mathcal{V}(-B) \sqcup \{a, -a\} = \mathcal{V}(K_3) \sqcup \{a, -a\}$ and $\R^4 = W \oplus \R a$, we conclude that $P = \conv(\mathcal{V}(P)) = \conv(K_3 \cup [-a, a]) = K_3 \oplus [-a, a]$, and the invertible linear transformation mapping $(g_1, g_2, c_B, a) \mapsto (e_1, e_2, e_3, e_4)$ identifies $P$ with $\mathcal{C}^3 \oplus [-1,1]$.

Finally, the converse assertion that all four $4$-dimensional Hanner polytopes attain equality in~\eqref{eq:winter-cs} follows directly from Corollary~\ref{cor:deconstructibility-general}.
\end{proof}

To illustrate how the boundary saturation conditions of Section~\ref{sec:necessary-conditions} continue to constrain non-symmetric $2$-level prismatoids $P = \conv(F_{\mathrm{base}} \cup F') \subset \R^4$ beyond the $2$-level property of Theorem~\ref{thm:2level-4d} and the local $3$-face list of Corollary~\ref{cor:3faces-general}, we next establish a corner-functional summation obstruction for apex-type ridges (Types~$\mathrm{P1}$ and~$\mathrm{T1}$ of Table~\ref{tab:gluing-types-4d}). As an immediate application, this rules out the four-dimensional hypersimplex $\Delta(2, 5)$---the canonical example of a non-symmetric $2$-level $4$-polytope whose facets ($5$ tetrahedra and $5$ octahedra) all belong to the Hanner $3$-face list of Corollary~\ref{cor:3faces-general}, yet which is not a face of any Hanner polytope.

\begin{proposition}[Corner-Functional Summation Obstruction on Apex-Type Ridges of $2$-Level Prismatoids in $\R^4$]
\label{prop:apex-ridge-sum-obstruction}
Let $P \subset \R^4$ be a full-dimensional convex polytope attaining equality in Winter's inequality~\eqref{eq:winter-main}, let $F_{\mathrm{base}}$ be a facet of $P$ with opposite supporting face $F' := F_{\min}(n_{F_{\mathrm{base}}})$, and let $W := \operatorname{span}(F_{\mathrm{base}} - F_{\mathrm{base}}) = n_{F_{\mathrm{base}}}^\perp$ be the $3$-dimensional direction subspace parallel to $\aff(F_{\mathrm{base}})$. Suppose that $R \subset \partial F_{\mathrm{base}}$ is a $2$-dimensional ridge of $F_{\mathrm{base}}$ whose neighboring facet $H_R = \conv(R \cup \{a\})$ is of apex type (Type~$\mathrm{P1}$ or~$\mathrm{T1}$ in Table~\ref{tab:gluing-types-4d}), so that $H_R \cap F' = \{a\}$ for a single vertex $a \in \mathcal{V}(F')$. Then:
\begin{enumerate}[label=(\roman*)]
    \item \emph{(Parallel-Translation Base Case: Parallelepipeds and Triangular Prisms)} Suppose $F_{\mathrm{base}} = R + [0, d_0]$ is a prism over $R$ along a non-zero edge direction $d_0 \in W \setminus \operatorname{span}(R - R)$ (which holds whenever $F_{\mathrm{base}}$ is a parallelepiped and $R$ is any of its $6$ parallelogram ridges, or $F_{\mathrm{base}}$ is a triangular prism and $R$ is either of its $2$ triangular bases). Then
    \begin{equation}
    \label{eq:Fprime-in-line-d0}
    F' \subseteq a + \R d_0,
    \end{equation}
    and in particular $\dim F' \le 1$. Consequently, if $\dim F' \ge 2$, no parallelogram ridge of a parallelepiped facet $F_{\mathrm{base}}$ can be of Type~$\mathrm{P1}$, and neither triangular base of a triangular-prism facet $F_{\mathrm{base}}$ can be of Type~$\mathrm{T1}$.
    \item \emph{(Octahedral Base Case)} Suppose $F_{\mathrm{base}}$ is an octahedron. Then $F' = \{a\}$ ($\dim F' = 0$), and $P = \conv(F_{\mathrm{base}} \cup \{a\})$ is a $4$-dimensional pyramid over $F_{\mathrm{base}}$. Consequently, if $\dim F' \ge 1$, none of the $8$ triangular ridges of an octahedral facet $F_{\mathrm{base}}$ can be of Type~$\mathrm{T1}$.
\end{enumerate}
\end{proposition}

\begin{proof}
We first verify how Lemma~\ref{lem:opposite-hyperplanes} at level $k = 2$ ($e_2 = (0,1,0,0) \in \Delta_4$) acts on any complete flag of $P$ of the form
\[
F = \bigl\{F_0 = \{u_0\} \subset F_1 = [u_0, u_1^*] \subset F_2 = R \subset F_3 = H_R \subset F_4 = P\bigr\},
\]
where $[u_0, u_1^*]$ is an oriented edge of $R$. In any active pulling tuple $\mathbf{u} = (u_0, u_1^*, u_2^*, u_3, u_4) \in \mathcal{U}(F)$, the five vertices $u_0, u_1^*, u_2^*, u_3, u_4$ are affinely independent with $u_2^* \in \mathcal{V}(R) \setminus \{u_0, u_1^*\}$ and $u_3 \in \mathcal{V}(H_R) \setminus \mathcal{V}(R)$. Since $H_R = \conv(R \cup \{a\})$, the complement $\mathcal{V}(H_R) \setminus \mathcal{V}(R) = \{a\}$ is a singleton, which deterministically forces $u_3 = a$ in every active tuple of $\mathcal{U}(F)$. By Lemma~\ref{lem:opposite-hyperplanes} at level $k = 2$, there exist an active tuple $\mathbf{u} = (u_0, u_1^*, u_2^*, a, u_4) \in \mathcal{U}(F)$ and a width-normalized functional $t \in \partial Q \cap C_{\mathbf{u}}$ with $D_{\mathbf{u}}t = e_2 = (0,1,0,0)$, which means $\langle t, u_0 - u_1^*\rangle = 0$, $\langle t, u_1^* - u_2^*\rangle = 1$, and $\langle t, u_2^* - a\rangle = \langle t, a - u_4\rangle = 0$. Since $\max_{z \in P}\langle t, z\rangle = \langle t, u_0\rangle =: c$ and $\min_{z \in P}\langle t, z\rangle = \langle t, u_4\rangle = c - 1$ by Lemma~\ref{lem:outer-facet}, we obtain
\begin{equation}
\label{eq:k2-flag-saturation-apex}
F_1 = [u_0, u_1^*] \subset F_{\max}(t) \ (\text{at height } c)
\qquad \text{and} \qquad
u_2^*,\, a \in F_{\min}(t) \ (\text{at height } c - 1).
\end{equation}

\textbf{Proof of~(i).}
Suppose $F_{\mathrm{base}} = R + [0, d_0]$ with $d_0 \in W \setminus \operatorname{span}(R - R)$, and let $U_R := \operatorname{span}(R - R) \subset W$ be the $2$-dimensional direction subspace of $R$, so that $W = U_R \oplus \R d_0$.
\begin{itemize}
    \item \emph{Triangle case ($R = \conv\{x_1, x_2, x_3\}$):} For each $r \in \{1, 2, 3\}$ (with indices modulo~$3$), apply~\eqref{eq:k2-flag-saturation-apex} to the flag $F^{(r)}$ having $F_0 = \{x_r\}$ and $F_1 = [x_r, x_{r+1}]$. Since $\mathcal{V}(R) \setminus \{x_r, x_{r+1}\} = \{x_{r+2}\}$ is a singleton, we have $u_2^* = x_{r+2}$, yielding a functional $t^{(r)} \in \partial Q$ (with maximum $c^{(r)}$ and minimum $c^{(r)} - 1$ on $P$) such that
    \begin{equation}
    \label{eq:tr-triangle-values}
    \langle t^{(r)}, x_r\rangle = \langle t^{(r)}, x_{r+1}\rangle = c^{(r)}
    \qquad \text{and} \qquad
    \langle t^{(r)}, x_{r+2}\rangle = \langle t^{(r)}, a\rangle = c^{(r)} - 1.
    \end{equation}
    Set $m := 3$ and $\Sigma := t^{(1)} + t^{(2)} + t^{(3)}$. For each $s \in \{1, 2, 3\}$, we have $\langle \Sigma, x_s\rangle = (c^{(1)} + c^{(2)} + c^{(3)}) - 1$, so $\Sigma$ is constant on $R$ and $\Sigma|_{U_R} \equiv 0$. In the basis $p := x_2 - x_1,\, q := x_3 - x_1$ of $U_R$, equation~\eqref{eq:tr-triangle-values} gives
    \[
    \begin{array}{c|cc}
     & p & q \\
    \hline
    t^{(1)} & 0 & -1 \\
    t^{(2)} & 1 & 1 \\
    t^{(3)} & -1 & 0
    \end{array},
    \qquad
    \begin{array}{c|cc}
     & p & q \\
    \hline
    t^{(1)} - t^{(2)} & -1 & -2 \\
    t^{(2)} - t^{(3)} & 2 & 1
    \end{array},
    \qquad
    \det\begin{pmatrix} -1 & -2 \\ 2 & 1 \end{pmatrix} = 3 \neq 0,
    \]
    which shows that $\{t^{(1)}|_{U_R}, t^{(2)}|_{U_R}, t^{(3)}|_{U_R}\}$ spans the $2$-dimensional dual space $U_R^*$.

    \item \emph{Parallelogram case ($R = \conv\{x_1, x_2, x_3, x_4\}$ with $x_2 - x_1 = x_3 - x_4$ and $x_4 - x_1 = x_3 - x_2$):} Apply~\eqref{eq:k2-flag-saturation-apex} to the four flags having $F_2 = R$, $F_3 = H_R$, and $F_1$ equal to $[x_1, x_2]$, $[x_3, x_4]$, $[x_2, x_3]$, and $[x_4, x_1]$, producing functionals $t^{(1)}, t^{(2)}, t^{(3)}, t^{(4)} \in \partial Q$. For $t^{(1)}$ ($F_1 = [x_1, x_2]$), we have $\langle t^{(1)}, x_1\rangle = \langle t^{(1)}, x_2\rangle = c^{(1)}$, so $\langle t^{(1)}, x_3 - x_4\rangle = \langle t^{(1)}, x_2 - x_1\rangle = 0$; since $u_2^* \in \{x_3, x_4\}$ lies at height $c^{(1)} - 1$, both $x_3$ and $x_4$ lie at height $c^{(1)} - 1$ along with $a$. Similarly, $t^{(2)}$ has $x_3, x_4$ at $c^{(2)}$ and $x_1, x_2, a$ at $c^{(2)} - 1$; $t^{(3)}$ ($F_1 = [x_2, x_3]$) has $x_2, x_3$ at $c^{(3)}$ and $x_1, x_4, a$ at $c^{(3)} - 1$; and $t^{(4)}$ ($F_1 = [x_4, x_1]$) has $x_4, x_1$ at $c^{(4)}$ and $x_2, x_3, a$ at $c^{(4)} - 1$. Setting $m := 4$ and $\Sigma := \sum_{r=1}^4 t^{(r)}$, we have $\langle \Sigma, x_s\rangle = \sum_{r=1}^4 c^{(r)} - 2$ for all $s \in \{1, 2, 3, 4\}$, so $\Sigma|_{U_R} \equiv 0$. Moreover, in the basis $p := x_2 - x_1,\, q := x_4 - x_1$ of $U_R$, we have
    \[
    \begin{array}{c|cc}
     & p & q \\
    \hline
    t^{(1)} & 0 & -1 \\
    t^{(3)} & 1 & 0
    \end{array},
    \qquad
    \det\begin{pmatrix} 0 & -1 \\ 1 & 0 \end{pmatrix} = 1 \neq 0,
    \]
    so $\{t^{(r)}|_{U_R}\}_{r=1}^4$ spans $U_R^*$.
\end{itemize}
In both the triangle and parallelogram cases, for each $r \in \{1, \dots, m\}$, choosing $x_{\max} \in \mathcal{V}(R) \cap F_{\max}(t^{(r)})$ and $x_{\min} \in \mathcal{V}(R) \cap F_{\min}(t^{(r)})$ and using $x_{\max} + d_0, x_{\min} + d_0 \in F_{\mathrm{base}} \subset P$ gives $c^{(r)} + \langle t^{(r)}, d_0\rangle \le c^{(r)}$ and $c^{(r)} - 1 + \langle t^{(r)}, d_0\rangle \ge c^{(r)} - 1$, forcing $\langle t^{(r)}, d_0\rangle = 0$ for all $r \in \{1, \dots, m\}$. Thus $\Sigma$ vanishes identically on $U_R$ and on $d_0$, hence on all of $W = U_R \oplus \R d_0 = n_{F_{\mathrm{base}}}^\perp$.

Now let $b \in F'$ be arbitrary. Since $\langle n_{F_{\mathrm{base}}}, b\rangle = \langle n_{F_{\mathrm{base}}}, a\rangle = c_{F_{\mathrm{base}}} - 1$, we have $b - a \in W$, so $\langle \Sigma, b - a\rangle = 0$. On the other hand, since $a \in F_{\min}(t^{(r)})$ for every $r \in \{1, \dots, m\}$ and $b \in F' \subset P$, we have $\langle t^{(r)}, b - a\rangle \ge 0$ for all $r$. From $0 = \langle \Sigma, b - a\rangle = \sum_{r=1}^m \langle t^{(r)}, b - a\rangle$, it follows that
\[
\langle t^{(r)},\, b - a\rangle = 0 \qquad \text{for all } r \in \{1, \dots, m\}.
\]
Writing $b - a = u + \alpha d_0$ with $u \in U_R$ and $\alpha \in \R$, the condition $\langle t^{(r)}, d_0\rangle = 0$ gives $\langle t^{(r)}, u\rangle = 0$ for all $r \in \{1, \dots, m\}$. Since $\{t^{(r)}|_{U_R}\}_{r=1}^m$ spans $U_R^*$, this forces $u = 0$ and hence $b - a = \alpha d_0 \in \R d_0$, proving~\eqref{eq:Fprime-in-line-d0}.

\textbf{Proof of~(ii).}
Suppose $F_{\mathrm{base}} = c_{\mathrm{oct}} + \conv\{\pm g_1, \pm g_2, \pm g_3\}$ is an octahedron with center $c_{\mathrm{oct}}$ and linearly independent generators $g_1, g_2, g_3 \in W$, and without loss of generality let $R = c_{\mathrm{oct}} + \conv\{g_1, g_2, g_3\} = \conv\{x_1, x_2, x_3\}$ where $x_r := c_{\mathrm{oct}} + g_r$ ($r = 1, 2, 3$). Denote the antipodal vertices of $F_{\mathrm{base}}$ by $x_r^* := c_{\mathrm{oct}} - g_r$ ($r = 1, 2, 3$), so that $x_1 + x_1^* = x_2 + x_2^* = x_3 + x_3^* = 2c_{\mathrm{oct}}$.

Let $t^{(1)}, t^{(2)}, t^{(3)} \in \partial Q$ be the three functionals obtained in~\eqref{eq:tr-triangle-values} on the triangle $R = \conv\{x_1, x_2, x_3\} \subset H_R = \conv(R \cup \{a\})$. For $r = 1$, we have $\langle t^{(1)}, x_1\rangle = \langle t^{(1)}, x_2\rangle = c^{(1)}$ and $\langle t^{(1)}, x_3\rangle = c^{(1)} - 1$. Using the equatorial parallelogram identities $x_3^* - x_1^* = x_1 - x_3$ and $x_3^* - x_2^* = x_2 - x_3$, linearity of $t^{(1)}$ gives
\[
\langle t^{(1)}, x_3^*\rangle - \langle t^{(1)}, x_1^*\rangle = \langle t^{(1)}, x_1 - x_3\rangle = 1,
\qquad
\langle t^{(1)}, x_3^*\rangle - \langle t^{(1)}, x_2^*\rangle = \langle t^{(1)}, x_2 - x_3\rangle = 1.
\]
Since $c^{(1)} - 1 \le \langle t^{(1)}, z\rangle \le c^{(1)}$ for all $z \in P$, these two equations uniquely force $\langle t^{(1)}, x_3^*\rangle = c^{(1)}$ and $\langle t^{(1)}, x_1^*\rangle = \langle t^{(1)}, x_2^*\rangle = c^{(1)} - 1$. By cyclic symmetry for $r = 1, 2, 3$ (indices modulo~$3$), each $t^{(r)}$ takes the value $c^{(r)}$ on $\{x_r, x_{r+1}, x_{r+2}^*\}$ and $c^{(r)} - 1$ on $\{x_{r+2}, x_r^*, x_{r+1}^*\}$. Consequently, the sum $\Sigma := t^{(1)} + t^{(2)} + t^{(3)}$ satisfies
\[
\langle \Sigma, x_s\rangle = \bigl(c^{(1)} + c^{(2)} + c^{(3)}\bigr) - 1 \quad (s = 1, 2, 3),
\qquad
\langle \Sigma, x_s^*\rangle = \bigl(c^{(1)} + c^{(2)} + c^{(3)}\bigr) - 2 \quad (s = 1, 2, 3).
\]
In terms of the basis $\{g_1, g_2, g_3\}$ of $W$ (where $x_s - x_s^* = 2g_s$), this gives $\langle \Sigma, 2g_s\rangle = 1$, that is, $\langle \Sigma, g_s\rangle = \frac{1}{2}$ for $s = 1, 2, 3$. Let $\nu_R \in W^*$ be the unique linear functional on $W$ defined by $\langle \nu_R, g_1\rangle = \langle \nu_R, g_2\rangle = \langle \nu_R, g_3\rangle = 1$ (the outer normal of the facet $R$ of $F_{\mathrm{base}}$ inside $W$), so that
\begin{equation}
\label{eq:Sigma-half-nuR}
\Sigma\big|_W = \frac{1}{2}\,\nu_R.
\end{equation}
Since $a \in \bigcap_{r=1}^3 F_{\min}(t^{(r)})$, for every point $b \in F'$ we have $b - a \in W$ and $\langle t^{(r)}, b - a\rangle \ge 0$ ($r = 1, 2, 3$), which upon summing and using~\eqref{eq:Sigma-half-nuR} yields
\begin{equation}
\label{eq:nuR-ge-0}
\frac{1}{2}\langle \nu_R,\, b - a\rangle = \langle \Sigma,\, b - a\rangle = \sum_{r=1}^3 \langle t^{(r)},\, b - a\rangle \ge 0 \qquad (\forall b \in F').
\end{equation}
On the other hand, consider the width-normalized outer normal $n_{H_R} \in \partial Q$ of the facet $H_R = \conv(R \cup \{a\})$. Since $H_R \cap F_{\mathrm{base}} = R$, the functional $n_{H_R}$ is constant equal to $c_{H_R} = \max_P\langle n_{H_R}, \cdot\rangle$ on $R$ and strictly smaller than $c_{H_R}$ on $F_{\mathrm{base}} \setminus R$; thus its restriction to $W$ is a positive scalar multiple of $\nu_R$, say $n_{H_R}|_W = \lambda_R \nu_R$ with $\lambda_R > 0$. Since $a \in H_R = F_{\max}(n_{H_R})$ and $b \in F' \subset P$, we have $\langle n_{H_R}, b - a\rangle \le 0$, and because $b - a \in W$, this gives
\[
\lambda_R \langle \nu_R,\, b - a\rangle = \langle n_{H_R},\, b - a\rangle \le 0 \qquad (\forall b \in F').
\]
Combining this with~\eqref{eq:nuR-ge-0} and $\lambda_R > 0$ forces $\langle n_{H_R}, b - a\rangle = 0$ for all $b \in F'$. Since $H_R = \{z \in P : \langle n_{H_R}, z - a\rangle = 0\}$ and $H_R \cap F' = \{a\}$, we conclude that $F' \subseteq H_R \cap F' = \{a\}$, so $F' = \{a\}$ and $\dim F' = 0$.
\end{proof}

\begin{corollary}[Exclusion of the $4$-Dimensional Hypersimplex $\Delta(2, 5)$]
\label{cor:hypersimplex-exclusion}
The four-dimensional hypersimplex
\[
\begin{aligned}
\Delta(2, 5) &:= \Bigl\{x \in [0, 1]^5 : \sum_{i=1}^5 x_i = 2\Bigr\} \\
&= \conv\bigl\{e_i + e_j : 1 \le i < j \le 5\bigr\} \subset \Bigl\{x \in \R^5 : \sum_{i=1}^5 x_i = 2\Bigr\} \cong \R^4
\end{aligned}
\]
is a $2$-level $4$-polytope whose $10$ facets consist of $5$ regular octahedra $O_i := \{x \in \Delta(2, 5) : x_i = 0\}$ and $5$ regular tetrahedra $T_i := \{x \in \Delta(2, 5) : x_i = 1\}$ ($1 \le i \le 5$), all belonging to the $3$-face classification of Corollary~\ref{cor:3faces-general}. Nevertheless, $\Delta(2, 5)$ does not attain equality in Winter's inequality~\eqref{eq:winter-main} ($\mathcal{W}(\Delta(2, 5)) = 11/12 < 1$), and consequently (by Lemma~\ref{lem:equality-inheritance}) cannot be affinely isomorphic to a face of any Hanner polytope in any dimension.
\end{corollary}

\begin{proof}
In $\Delta(2, 5)$, take the octahedral facet $F_{\mathrm{base}} := O_5 = \{x \in \Delta(2, 5) : x_5 = 0\}$ ($6$ vertices). Its opposite supporting face in $\Delta(2, 5)$ is the tetrahedral facet $F' := T_5 = \{x \in \Delta(2, 5) : x_5 = 1\}$ ($4$ vertices, $\dim F' = 3 \ge 1$). However, for the triangular ridge $R := O_5 \cap T_1 = \{x \in \Delta(2, 5) : x_5 = 0,\ x_1 = 1\} = \conv\{e_1 + e_2, e_1 + e_3, e_1 + e_4\}$ of the octahedron $O_5$, the neighboring facet of $\Delta(2, 5)$ is the tetrahedron $H_R = T_1 = \conv(R \cup \{e_1 + e_5\})$, which intersects $F' = T_5$ in the single vertex $H_R \cap F' = \{e_1 + e_5\}$ (Type~$\mathrm{T1}$). By Proposition~\ref{prop:apex-ridge-sum-obstruction}(ii), any equality polytope in $\R^4$ having an octahedral facet $F_{\mathrm{base}}$ with a Type~$\mathrm{T1}$ ridge must satisfy $\dim F' = 0$, contradicting $\dim T_5 = 3$. Hence $\mathcal{W}(\Delta(2, 5)) < 1$. Since every Hanner polytope in $\R^N$ attains $\mathcal{W} = 1$ and Lemma~\ref{lem:equality-inheritance} passes equality to all faces by downward induction, $\Delta(2, 5)$ cannot be a face of any Hanner polytope.
\end{proof}

We next apply Proposition~\ref{prop:apex-ridge-sum-obstruction} and Theorem~\ref{thm:2level-4d} to analyze non-symmetric equality prismatoids $P = \conv(F_{\mathrm{base}} \cup F') \subset \R^4$ whose opposite supporting face $F' = F_{\min}(n_{F_{\mathrm{base}}})$ is a $1$-dimensional line segment ($\dim F' = 1$). We begin with two general lemmas governing the ridge-gluing directions and edge-vector lengths when $\dim F' = 1$, and then resolve the octahedral and parallelepiped base cases.

\begin{lemma}[Directional Sign Law for Ridge Gluing when $\dim F' = 1$]
\label{lem:directional-sign-dim1}
Let $P \subset \R^4$ attain equality in Winter's inequality~\eqref{eq:winter-main}, and let $F_{\mathrm{base}}$ be a facet of $P$ whose opposite supporting face $F' := F_{\min}(n_{F_{\mathrm{base}}})$ is a $1$-dimensional segment $F' = [v_0, v_1]$ with direction vector $d_0 := v_1 - v_0 \in W \setminus \{0\}$, where $W := \operatorname{span}(F_{\mathrm{base}} - F_{\mathrm{base}}) = n_{F_{\mathrm{base}}}^\perp$. For each $2$-dimensional ridge $R \subset \partial F_{\mathrm{base}}$, let $\nu_R \in W^* \setminus \{0\}$ be an outer normal of the facet $R$ of $F_{\mathrm{base}}$ inside $W$, and let $H_R \neq F_{\mathrm{base}}$ be the neighboring facet of $P$ sharing $R$ with $F_{\mathrm{base}}$. Then $R' := H_R \cap F'$ is a non-empty face of $[v_0, v_1]$ satisfying $\mathcal{V}(H_R) = \mathcal{V}(R) \sqcup \mathcal{V}(R')$ and $H_R = \conv(R \cup R')$, determined by the sign of $\langle \nu_R, d_0\rangle$ as follows:
\begin{equation}
\label{eq:ridge-sign-law-dim1}
R' = H_R \cap [v_0, v_1] = \begin{cases}
\{v_1\} \quad \bigl(H_R = \conv(R \cup \{v_1\}),\ \text{Type } \mathrm{P1} \text{ or } \mathrm{T1}\bigr), & \text{if } \langle \nu_R, d_0\rangle > 0, \\[1mm]
\{v_0\} \quad \bigl(H_R = \conv(R \cup \{v_0\}),\ \text{Type } \mathrm{P1} \text{ or } \mathrm{T1}\bigr), & \text{if } \langle \nu_R, d_0\rangle < 0, \\[1mm]
[v_0, v_1] \quad \bigl(H_R = \conv(R \cup [v_0, v_1]),\ \text{Type } \mathrm{P2} \text{ or } \mathrm{T2}\bigr), & \text{if } \langle \nu_R, d_0\rangle = 0.
\end{cases}
\end{equation}
In particular, since the outer normals $\{\nu_R\}_{R \subset \partial F_{\mathrm{base}}}$ positively span $W^*$ and $d_0 \neq 0$, $F_{\mathrm{base}}$ always possesses at least one ridge $R_+$ with $\langle \nu_{R_+}, d_0\rangle > 0$ ($R'_+ = \{v_1\}$) and at least one ridge $R_-$ with $\langle \nu_{R_-}, d_0\rangle < 0$ ($R'_- = \{v_0\}$).
\end{lemma}

\begin{proof}
Since $H_R$ and $F_{\mathrm{base}}$ are distinct $3$-dimensional facets of $P$, we cannot have $\mathcal{V}(H_R) \subseteq \mathcal{V}(F_{\mathrm{base}})$ (otherwise $H_R = \conv(\mathcal{V}(H_R)) \subseteq F_{\mathrm{base}}$, which by $\dim H_R = \dim F_{\mathrm{base}} = 3$ would force $H_R = F_{\mathrm{base}}$). Hence there exists at least one vertex $x \in \mathcal{V}(H_R) \setminus \mathcal{V}(F_{\mathrm{base}})$. By the $2$-level property of Theorem~\ref{thm:2level-4d}, every vertex of $P$ enjoys $\mathcal{V}(P) = \mathcal{V}(F_{\mathrm{base}}) \sqcup \mathcal{V}(F')$, so $\mathcal{V}(H_R) \setminus \mathcal{V}(F_{\mathrm{base}}) \subseteq \mathcal{V}(F')$. Since $H_R \cap F_{\mathrm{base}} = R$, this proves that $R' = H_R \cap F'$ is a non-empty face of $F' = [v_0, v_1]$ (so $R' \in \{\{v_0\}, \{v_1\}, [v_0, v_1]\}$) with $\mathcal{V}(H_R) = \mathcal{V}(R) \sqcup \mathcal{V}(R')$ and $H_R = \conv(R \cup R')$.

Let $n_{H_R} \in \partial Q$ be the width-normalized outer normal of $H_R$, with $\max_{z \in P}\langle n_{H_R}, z\rangle = c_{H_R}$ attained on $H_R$. Because $H_R \cap F_{\mathrm{base}} = R$, the functional $n_{H_R}$ is constant equal to $c_{H_R}$ on $R$ and strictly smaller than $c_{H_R}$ on $F_{\mathrm{base}} \setminus R$. Thus its restriction to the $3$-dimensional subspace $W = \operatorname{span}(F_{\mathrm{base}} - F_{\mathrm{base}})$ is a strictly positive scalar multiple of $\nu_R$:
\[
n_{H_R}\big|_W = \lambda_R\, \nu_R \qquad \text{for some } \lambda_R > 0.
\]
Since $R' = H_R \cap [v_0, v_1] = \{z \in [v_0, v_1] : \langle n_{H_R}, z\rangle = c_{H_R}\}$ is non-empty, $\max\{\langle n_{H_R}, v_0\rangle, \langle n_{H_R}, v_1\rangle\} = c_{H_R}$ and $R'$ is the set of maximizers of $n_{H_R}$ on $[v_0, v_1]$. Because $v_1 - v_0 = d_0 \in W$, we have
\[
\langle n_{H_R}, v_1\rangle - \langle n_{H_R}, v_0\rangle = \langle n_{H_R}, d_0\rangle = \lambda_R \langle \nu_R, d_0\rangle.
\]
Since $\lambda_R > 0$, the set of maximizers $R'$ on $[v_0, v_1]$ is $\{v_1\}$ when $\langle \nu_R, d_0\rangle > 0$, $\{v_0\}$ when $\langle \nu_R, d_0\rangle < 0$, and $[v_0, v_1]$ when $\langle \nu_R, d_0\rangle = 0$, establishing~\eqref{eq:ridge-sign-law-dim1} (with the gluing types given by Theorem~\ref{thm:gluing-classification-4d}). Finally, because $F_{\mathrm{base}}$ is a bounded $3$-polytope with non-empty interior in $\aff(F_{\mathrm{base}})$, its facet outer normals $\{\nu_R\}$ positively span $W^*$, so any $d_0 \in W \setminus \{0\}$ admits ridges $R_+, R_- \subset \partial F_{\mathrm{base}}$ with $\langle \nu_{R_+}, d_0\rangle > 0$ and $\langle \nu_{R_-}, d_0\rangle < 0$.
\end{proof}

\begin{lemma}[Oriented Edge-Vector Matching on Type~$\mathrm{P2}$ and Type~$\mathrm{T2}$ Ridges]
\label{lem:edge-vector-matching-dim1}
Under the hypotheses of Lemma~\ref{lem:directional-sign-dim1}, suppose $R \subset \partial F_{\mathrm{base}}$ is a ridge satisfying $\langle \nu_R, d_0\rangle = 0$, so that $H_R = \conv(R \cup [v_0, v_1])$ is of Type~$\mathrm{P2}$ or~$\mathrm{T2}$. Then $R$ possesses an edge $e_R = [y_0, y_1] \subset \partial R$ (with endpoints ordered compatibly with $v_0, v_1$) such that $\conv\{y_0, y_1, v_1, v_0\}$ is a parallelogram $2$-face of $H_R$ with opposite edges $[y_0, y_1]$ and $[v_0, v_1]$, and consequently their oriented edge vectors coincide:
\begin{equation}
\label{eq:d0-equals-edge}
d_0 = v_1 - v_0 = y_1 - y_0.
\end{equation}
\end{lemma}

\begin{proof}
By Lemma~\ref{lem:directional-sign-dim1} and Theorem~\ref{thm:gluing-classification-4d}:
\begin{itemize}
    \item If $R$ is a parallelogram (Type~$\mathrm{P2}$), then $H_R = \conv(R \cup [v_0, v_1])$ is a triangular prism in which $R$ is one of the three parallelogram lateral faces and $[v_0, v_1]$ is the opposite parallel lateral edge. Either of the other two lateral $2$-faces of $H_R$ is a parallelogram $\conv\{y_0, y_1, v_1, v_0\}$ whose opposite lateral edges are $[v_0, v_1]$ and a parallel edge $e_R = [y_0, y_1]$ of $R$ (with $y_0, v_0$ in one triangular base of $H_R$ and $y_1, v_1$ in the other), forcing $v_1 - v_0 = y_1 - y_0$.
    \item If $R$ is a triangle (Type~$\mathrm{T2}$), then $H_R = \conv(R \cup [v_0, v_1])$ is a pyramid over a parallelogram base $B_{H_R}$, attached to $F_{\mathrm{base}}$ along the triangular lateral face $R$, and $[v_0, v_1]$ is the edge of $B_{H_R}$ opposite to the base edge $e_R = R \cap B_{H_R} = [y_0, y_1]$. Ordering $y_0, y_1$ so that $[y_0, v_0]$ and $[y_1, v_1]$ are the other two opposite edges of the parallelogram $B_{H_R}$, we immediately obtain~\eqref{eq:d0-equals-edge}. \qedhere
\end{itemize}
\end{proof}

\begin{lemma}[Classification of $\dim F' = 1$ over Octahedral and Parallelepiped Bases]
\label{lem:dim1-oct-par}
Under the hypotheses of Lemma~\ref{lem:directional-sign-dim1} ($\dim F' = 1$, $F' = [v_0, v_1]$):
\begin{enumerate}[label=(\roman*)]
    \item $F_{\mathrm{base}}$ cannot be an octahedron.
    \item If $F_{\mathrm{base}} = c_0 + \sum_{j=1}^3 [-g_j, g_j]$ is a parallelepiped (where $g_1, g_2, g_3 \in W$ are linearly independent), then up to relabeling the generators $\pm g_j$, one has $v_1 - v_0 = 2g_1$, and
    \[
    P = \conv\bigl(B_0 \cup \{a_0\}\bigr) + [-g_1, g_1] \cong_{\mathrm{aff}} \operatorname{Pyr}(\mathcal{C}^2) \times [-1, 1]
    \]
    is affinely equivalent to the Cartesian prism over a $3$-dimensional pyramid with parallelogram base $B_0 := c_0 + [-g_2, g_2] + [-g_3, g_3]$ and apex $a_0 := \frac{1}{2}(v_0 + v_1) \notin \aff(F_{\mathrm{base}})$.
\end{enumerate}
\end{lemma}

\begin{proof}
\textbf{(i)} Suppose for contradiction that $F_{\mathrm{base}}$ is an octahedron. By Lemma~\ref{lem:directional-sign-dim1}, $F_{\mathrm{base}}$ possesses a triangular ridge $R_+ \subset \partial F_{\mathrm{base}}$ with $\langle \nu_{R_+}, d_0\rangle > 0$, for which $H_{R_+} \cap F' = \{v_1\}$ and $H_{R_+} = \conv(R_+ \cup \{v_1\})$ (Type~$\mathrm{T1}$). This satisfies the exact hypotheses of Proposition~\ref{prop:apex-ridge-sum-obstruction}(ii) with $a = v_1$, which forces $F' = \{v_1\}$ and $\dim F' = 0$, contradicting $\dim F' = 1$.

\textbf{(ii)} Let $R_{j, \pm} := c_0 \pm g_j + \sum_{k \neq j} [-g_k, g_k]$ ($j = 1, 2, 3$) be the three pairs of opposite parallelogram ridges of $F_{\mathrm{base}} = c_0 + \sum_{j=1}^3 [-g_j, g_j]$, with outer normals $\pm \nu_j \in W^*$ satisfying $\langle \nu_j, g_k\rangle = \delta_{jk}$. The signed permutation group $(\{\pm 1\}^3 \rtimes S_3)$ acts by automorphisms on the representation $F_{\mathrm{base}} = c_0 + \sum_{j=1}^3 [-g_j, g_j]$ by permuting $(g_1, g_2, g_3)$ and flipping signs $g_j \mapsto \pm g_j$ simultaneously with $\nu_j \mapsto \pm \nu_j$. Since $\nu_1, \nu_2, \nu_3$ form a basis of $W^*$ and $d_0 = v_1 - v_0 \in W \setminus \{0\}$, at least one coordinate $\langle \nu_j, d_0\rangle$ is non-zero; applying a signed permutation of the generators if needed, we have $\langle \nu_1, d_0\rangle > 0$. By Lemma~\ref{lem:directional-sign-dim1}, the ridge $R_{1, +}$ satisfies $H_{R_{1, +}} \cap F' = \{v_1\}$ and $H_{R_{1, +}} = \conv(R_{1, +} \cup \{v_1\})$ (Type~$\mathrm{P1}$). Since $F_{\mathrm{base}} = R_{1, +} + [0, -2g_1]$ is a prism over $R_{1, +}$ along $d_0' := -2g_1 \in W \setminus \operatorname{span}(R_{1, +} - R_{1, +})$, Proposition~\ref{prop:apex-ridge-sum-obstruction}(i) applied to $R = R_{1, +}$ and $a = v_1$ yields $F' = [v_0, v_1] \subseteq v_1 + \R g_1$. Because $\langle \nu_1, v_1 - v_0\rangle = \langle \nu_1, d_0\rangle > 0$ and $\langle \nu_1, g_1\rangle = 1$, we have $d_0 = v_1 - v_0 = \alpha g_1$ for some $\alpha > 0$.

Consequently, $\langle \pm \nu_2, d_0\rangle = \langle \pm \nu_3, d_0\rangle = 0$. By Lemma~\ref{lem:directional-sign-dim1}, the four ridges $R_{2, \pm}$ and $R_{3, \pm}$ satisfy $H_{R_{k, \pm}} \cap F' = [v_0, v_1]$ and are of Type~$\mathrm{P2}$. In the parallelogram $R_{2, +} = c_0 + g_2 + [-g_1, g_1] + [-g_3, g_3]$, the edges parallel to $d_0 = \alpha g_1$ are translates of $[-g_1, g_1]$ and thus have oriented edge vector $2g_1$ (since $\alpha > 0$). Applying Lemma~\ref{lem:edge-vector-matching-dim1} to $R = R_{2, +}$ forces
\[
d_0 = v_1 - v_0 = 2g_1.
\]
Setting $a_0 := \frac{1}{2}(v_0 + v_1)$ and $B_0 := c_0 + [-g_2, g_2] + [-g_3, g_3]$, we have $F' = [v_0, v_1] = a_0 + [-g_1, g_1]$ and $F_{\mathrm{base}} = B_0 + [-g_1, g_1]$. By Theorem~\ref{thm:2level-4d}, $\mathcal{V}(P) = \mathcal{V}(F_{\mathrm{base}}) \sqcup \mathcal{V}(F')$, and therefore
\[
P = \conv(F_{\mathrm{base}} \cup F') = \conv\bigl((B_0 + [-g_1, g_1]) \cup (a_0 + [-g_1, g_1])\bigr) = \conv\bigl(B_0 \cup \{a_0\}\bigr) + [-g_1, g_1].
\]
Since $a_0 \in F'$ lies in the hyperplane $\{z : \langle n_{F_{\mathrm{base}}}, z\rangle = c_{F_{\mathrm{base}}} - 1\}$ parallel to $\aff(F_{\mathrm{base}})$ and $g_1 \notin \operatorname{span}(B_0 - B_0) = \operatorname{span}\{g_2, g_3\}$, the $3$-dimensional pyramid $\conv(B_0 \cup \{a_0\})$ lies in a $3$-dimensional affine subspace transversal to $g_1$, so $P$ is affinely equivalent to $\operatorname{Pyr}(\mathcal{C}^2) \times [-1, 1]$.
\end{proof}

\begin{lemma}[Classification of $\dim F' = 1$ over a Triangular-Prism Base]
\label{lem:dim1-prism}
Under the hypotheses of Lemma~\ref{lem:directional-sign-dim1} ($\dim F' = 1$, $F' = [v_0, v_1]$), suppose $F_{\mathrm{base}} = T_0 + [-g_1, g_1]$ is a triangular prism with triangular cross-section $T_0 = \conv\{x_1, x_2, x_3\}$ and lateral edge generator $g_1 \in W \setminus \operatorname{span}(T_0 - T_0)$. Then, up to replacing $g_1$ by $-g_1$, the segment $F' = [v_0, v_1]$ is parallel to the lateral edges of $F_{\mathrm{base}}$ with
\[
v_1 - v_0 = 2g_1,
\]
and setting $a_0 := \frac{1}{2}(v_0 + v_1) \notin \aff(F_{\mathrm{base}})$, the polytope $P$ is a Cartesian prism over the $3$-dimensional tetrahedron $\conv(T_0 \cup \{a_0\})$:
\[
P = \conv\bigl(T_0 \cup \{a_0\}\bigr) + [-g_1, g_1] \cong_{\mathrm{aff}} \Delta_3 \times [-1, 1].
\]
\end{lemma}

\begin{proof}
The five ridges of $F_{\mathrm{base}} = T_0 + [-g_1, g_1]$ consist of its two parallel triangular bases $R_\pm := T_0 \pm g_1$ (with outer normals $\pm \nu_1 \in W^*$ satisfying $\langle \nu_1, g_1\rangle = 1$ and $\nu_1|_{\operatorname{span}(T_0 - T_0)} \equiv 0$) and its three parallelogram lateral faces $Q_{ij} := [x_i, x_j] + [-g_1, g_1]$ ($1 \le i < j \le 3$, whose outer normals $\nu_{Q_{ij}} \in W^*$ satisfy $\langle \nu_{Q_{ij}}, g_1\rangle = 0$). We consider two cases according to whether $\langle \nu_1, d_0\rangle$ vanishes:

\textbf{Case 1: $\langle \nu_1, d_0\rangle \neq 0$.}
Replacing $g_1$ by $-g_1$ (and swapping $R_+ \leftrightarrow R_-$) if necessary, we have $\langle \nu_1, d_0\rangle > 0$. By Lemma~\ref{lem:directional-sign-dim1}, the triangular base $R_+ = T_0 + g_1$ satisfies $H_{R_+} \cap F' = \{v_1\}$ and $H_{R_+} = \conv(R_+ \cup \{v_1\})$ (Type~$\mathrm{T1}$). Since $F_{\mathrm{base}} = R_+ + [0, -2g_1]$ is a prism over $R_+$ along $-2g_1 \in W \setminus \operatorname{span}(R_+ - R_+)$, Proposition~\ref{prop:apex-ridge-sum-obstruction}(i) applied to $R = R_+$ and $a = v_1$ yields $F' = [v_0, v_1] \subseteq v_1 + \R g_1$. Since $\langle \nu_1, v_1 - v_0\rangle = \langle \nu_1, d_0\rangle > 0$ and $\langle \nu_1, g_1\rangle = 1$, we have $d_0 = v_1 - v_0 = \alpha g_1$ with $\alpha > 0$.

Consequently, $\langle \nu_{Q_{ij}}, d_0\rangle = 0$ for all three lateral parallelograms $Q_{12}, Q_{23}, Q_{31}$. By Lemma~\ref{lem:directional-sign-dim1}, $H_{Q_{12}} \cap F' = [v_0, v_1]$ (Type~$\mathrm{P2}$). Since the edges of $Q_{12} = [x_1, x_2] + [-g_1, g_1]$ parallel to $d_0 = \alpha g_1$ have oriented edge vector $2g_1$, Lemma~\ref{lem:edge-vector-matching-dim1} forces $d_0 = v_1 - v_0 = 2g_1$. Setting $a_0 := \frac{1}{2}(v_0 + v_1)$, we have $F' = a_0 + [-g_1, g_1]$, and Theorem~\ref{thm:2level-4d} ($\mathcal{V}(P) = \mathcal{V}(F_{\mathrm{base}}) \sqcup \mathcal{V}(F')$) gives
\[
P = \conv(F_{\mathrm{base}} \cup F') = \conv\bigl((T_0 + [-g_1, g_1]) \cup (a_0 + [-g_1, g_1])\bigr) = \conv\bigl(T_0 \cup \{a_0\}\bigr) + [-g_1, g_1] \cong_{\mathrm{aff}} \Delta_3 \times [-1, 1].
\]

\textbf{Case 2: $\langle \nu_1, d_0\rangle = 0$ (Exclusion).}
Suppose for contradiction that $\langle \nu_1, d_0\rangle = 0$, so $d_0 = v_1 - v_0 \in \operatorname{span}(T_0 - T_0) \setminus \{0\}$. By Lemma~\ref{lem:directional-sign-dim1}, the upper triangular base $R_+ = \conv\{x_1 + g_1, x_2 + g_1, x_3 + g_1\}$ satisfies $H_{R_+} \cap F' = [v_0, v_1]$ (Type~$\mathrm{T2}$). By Lemma~\ref{lem:edge-vector-matching-dim1} applied to $R_+$, after relabeling $x_1, x_2, x_3$ if needed, $d_0 = v_1 - v_0$ coincides with the edge vector $(x_2 + g_1) - (x_1 + g_1) = x_2 - x_1$:
\begin{equation}
\label{eq:d0-equals-x2-minus-x1}
v_1 - v_0 = x_2 - x_1.
\end{equation}
In the plane $\operatorname{span}(T_0 - T_0)$ of the triangle $T_0 = \conv\{x_1, x_2, x_3\}$, the outer normal $\nu_{Q_{23}}$ of the edge $[x_2, x_3]$ satisfies $\langle \nu_{Q_{23}}, x_2 - x_1\rangle > 0$, while the outer normal $\nu_{Q_{31}}$ of $[x_1, x_3]$ satisfies $\langle \nu_{Q_{31}}, x_2 - x_1\rangle < 0$. By Lemma~\ref{lem:directional-sign-dim1}, the neighboring facets across $Q_{23}$ and $Q_{31}$ are pyramids over parallelograms of Type~$\mathrm{P1}$:
\[
H_{Q_{23}} = \conv\bigl(Q_{23} \cup \{v_1\}\bigr), \qquad H_{Q_{31}} = \conv\bigl(Q_{31} \cup \{v_0\}\bigr).
\]
In the $3$-dimensional pyramid $H_{Q_{23}} = \conv(Q_{23} \cup \{v_1\})$, the base edge $[x_3 - g_1, x_3 + g_1] \subset Q_{23}$ and the apex $v_1$ span a triangular $2$-face $L := \conv\{x_3 - g_1, x_3 + g_1, v_1\}$ of $H_{Q_{23}}$. Let $K \neq H_{Q_{23}}$ be the unique other $3$-dimensional facet of $P$ containing the ridge $L$ ($H_{Q_{23}} \cap K = L$). We claim that
\begin{equation}
\label{eq:K-tetrahedron-claim}
K = \conv\bigl\{x_3 - g_1,\, x_3 + g_1,\, v_0,\, v_1\bigr\}.
\end{equation}
Indeed, $\mathcal{V}(K) \subset \mathcal{V}(P) = \mathcal{V}(F_{\mathrm{base}}) \sqcup \{v_0, v_1\}$. If $K$ contained any vertex of $F_{\mathrm{base}} \setminus \{x_3 - g_1, x_3 + g_1\}$, then $K \cap F_{\mathrm{base}}$ would be a $2$-dimensional ridge of $F_{\mathrm{base}}$ containing the edge $[x_3 - g_1, x_3 + g_1]$, which in $F_{\mathrm{base}}$ can only be $Q_{23}$ or $Q_{31}$; this would force either $K = H_{Q_{23}}$ (impossible since $K \neq H_{Q_{23}}$) or $K = H_{Q_{31}} = \conv(Q_{31} \cup \{v_0\})$ (impossible since $v_1 \in L \subset K$ whereas $H_{Q_{31}} \cap F' = \{v_0\}$). Thus $\mathcal{V}(K) \cap \mathcal{V}(F_{\mathrm{base}}) = \{x_3 - g_1, x_3 + g_1\}$. Since $|\mathcal{V}(K)| \ge 4$ and $\mathcal{V}(K) \subseteq \{x_3 - g_1, x_3 + g_1, v_0, v_1\}$,~\eqref{eq:K-tetrahedron-claim} follows.

Now consider the complete flag of $P$ adapted to $(L, K)$, where $L = \conv\{v_1, x_3 + g_1, x_3 - g_1\}$:
\[
F := \bigl\{F_0 = \{v_1\} \subset F_1 = [v_1, x_3 + g_1] \subset F_2 = L \subset F_3 = K \subset F_4 = P\bigr\}.
\]
Since $\mathcal{V}(L) \setminus \{v_1, x_3 + g_1\} = \{x_3 - g_1\}$ and $\mathcal{V}(K) \setminus \mathcal{V}(L) = \{v_0\}$ are singletons, every active pulling tuple in $\mathcal{U}(F)$ has $u_0 = v_1$, $u_1^* = x_3 + g_1$, $u_2^* = x_3 - g_1$, and $u_3 = v_0$. Applying Lemma~\ref{lem:opposite-hyperplanes} at level $k = 2$ ($e_2 = (0,1,0,0) \in \Delta_4$) to $F$ yields a width-normalized functional $t \in \partial Q$ (with $\max_{z \in P}\langle t, z\rangle = c$ and $\min_{z \in P}\langle t, z\rangle = c - 1$) such that
\[
v_1,\, x_3 + g_1 \in F_{\max}(t) \ (\text{at height } c)
\qquad \text{and} \qquad
x_3 - g_1,\, v_0 \in F_{\min}(t) \ (\text{at height } c - 1).
\]
Consequently, $\langle t, v_1 - v_0\rangle = c - (c - 1) = 1$ and $\langle t, 2g_1\rangle = \langle t, (x_3 + g_1) - (x_3 - g_1)\rangle = c - (c - 1) = 1$. However, for the two vertices $x_2 + g_1 \in \mathcal{V}(F_{\mathrm{base}}) \subset P$ and $x_1 - g_1 \in \mathcal{V}(F_{\mathrm{base}}) \subset P$, relation~\eqref{eq:d0-equals-x2-minus-x1} gives the diagonal identity
\[
(x_2 + g_1) - (x_1 - g_1) = (x_2 - x_1) + 2g_1 = (v_1 - v_0) + \bigl((x_3 + g_1) - (x_3 - g_1)\bigr),
\]
and evaluating $t$ on this difference yields
\[
\langle t,\, x_2 + g_1\rangle - \langle t,\, x_1 - g_1\rangle = \langle t,\, v_1 - v_0\rangle + \langle t,\, 2g_1\rangle = 1 + 1 = 2,
\]
contradicting $\max_{z \in P}\langle t, z\rangle - \min_{z \in P}\langle t, z\rangle = 1$ for $t \in \partial Q$. Thus Case~2 is impossible.
\end{proof}

\begin{lemma}[Classification of $\dim F' = 1$ over Pyramid and Tetrahedral Bases]
\label{lem:dim1-pyr-tet}
Under the hypotheses of Lemma~\ref{lem:directional-sign-dim1} ($\dim F' = 1$, $F' = [v_0, v_1]$):
\begin{enumerate}[label=(\roman*)]
    \item If $F_{\mathrm{base}} = \conv(B \cup \{a_{\mathrm{top}}\})$ is a pyramid over a parallelogram base $B = \conv\{x_1, x_2, x_3, x_4\}$ ($x_2 - x_1 = x_3 - x_4$, $x_4 - x_1 = x_3 - x_2$) with apex $a_{\mathrm{top}}$, then $d_0 = v_1 - v_0$ coincides with one of the two edge vectors of $B$, the neighboring facet $H_B = \conv(B \cup [v_0, v_1])$ is a triangular prism with $F_{\min}(n_{H_B}) = \{a_{\mathrm{top}}\}$, and
    \[
    P = \conv\bigl(H_B \cup \{a_{\mathrm{top}}\}\bigr) \cong_{\mathrm{aff}} \operatorname{Pyr}\bigl(\Delta_2 \times [-1, 1]\bigr)
    \]
    is affinely equivalent to a $4$-dimensional pyramid over the triangular prism $H_B$.
    \item If $F_{\mathrm{base}} = \conv\{x_1, x_2, x_3, x_4\}$ is a tetrahedron, then $d_0 = v_1 - v_0$ coincides with an edge vector of $F_{\mathrm{base}}$, there exists a triangular ridge $R \subset \partial F_{\mathrm{base}}$ whose neighboring facet $H_R = \conv(R \cup [v_0, v_1])$ is a pyramid over a parallelogram with $\dim F_{\min}(n_{H_R}) = 0$, and
    \[
    P = \conv\bigl(H_R \cup (\mathcal{V}(F_{\mathrm{base}}) \setminus \mathcal{V}(R))\bigr) \cong_{\mathrm{aff}} \operatorname{Pyr}\bigl(\operatorname{Pyr}(\mathcal{C}^2)\bigr)
    \]
    is affinely equivalent to a $4$-dimensional pyramid over a pyramid over a parallelogram.
\end{enumerate}
\end{lemma}

\begin{proof}
Throughout the proof, $W := \operatorname{span}(F_{\mathrm{base}} - F_{\mathrm{base}}) = n_{F_{\mathrm{base}}}^\perp$ denotes the $3$-dimensional direction subspace of $\aff(F_{\mathrm{base}})$, so that $d_0 = v_1 - v_0 \in W \setminus \{0\}$.

\textbf{Proof of~(i).}
Within the $3$-dimensional subspace $W$, let $\nu_B \in W^* \setminus \{0\}$ be the outer normal of the parallelogram base ridge $B \subset \partial F_{\mathrm{base}}$, and let $\nu_{L_{12}}, \nu_{L_{23}}, \nu_{L_{34}}, \nu_{L_{41}} \in W^* \setminus \{0\}$ be the outer normals of the four triangular lateral ridges $L_{ij} := \conv\{x_i, x_j, a_{\mathrm{top}}\}$ of $F_{\mathrm{base}}$.

We first show that $\langle \nu_B, d_0\rangle = 0$. Suppose for contradiction that $\langle \nu_B, d_0\rangle \neq 0$. First, swapping the labels of $v_0$ and $v_1$ (which replaces $d_0 = v_1 - v_0$ by $-d_0$ without touching $F_{\mathrm{base}}$) if necessary, we fix once and for all $\langle \nu_B, d_0\rangle > 0$. By Lemma~\ref{lem:directional-sign-dim1}, $H_B = \conv(B \cup \{v_1\})$ is of Type~$\mathrm{P1}$, and there exists at least one ridge of $F_{\mathrm{base}}$ whose outer normal in $W$ has a strictly negative inner product with $d_0$. Since $\langle \nu_B, d_0\rangle > 0$, that ridge must be one of the four triangular lateral faces. Second, with $v_0, v_1$ (and hence $d_0$) now held fixed, we may cyclically shift the vertex labels $(x_1, x_2, x_3, x_4)$ around the boundary cycle of the parallelogram $B$: because any cyclic shift of $(x_1, x_2, x_3, x_4)$ preserves the opposite-edge identities $x_2 - x_1 = x_3 - x_4$ and $x_4 - x_1 = x_3 - x_2$, we may assume without loss of generality that the lateral face with negative inner product is $L_{23}$, so $\langle \nu_{L_{23}}, d_0\rangle < 0$ and $H_{L_{23}} = \conv\{x_2, x_3, a_{\mathrm{top}}, v_0\}$ is a tetrahedron of Type~$\mathrm{T1}$.

By the global $2$-level property already established unconditionally in Theorem~\ref{thm:2level-4d}, $P$ is $2$-level with respect to \emph{every} facet $H$ of $P$, so $\mathcal{V}(F_{\min}(n_H)) = \mathcal{V}(P) \setminus \mathcal{V}(H)$ holds for every facet $H$. Since $|\mathcal{V}(P)| = 5 + 2 = 7$:
\begin{itemize}
    \item For the facet $H_B = \conv(B \cup \{v_1\})$ ($5$ vertices), its opposite face $F_{\min}(n_{H_B})$ has vertex set $\mathcal{V}(F_{\min}(n_{H_B})) = \mathcal{V}(P) \setminus \mathcal{V}(H_B) = \{a_{\mathrm{top}}, v_0\}$, so $\langle n_{H_B}, a_{\mathrm{top}} - v_0\rangle = 0$ and $\langle n_{H_B}, x_1 - v_1\rangle = 0$.
    \item For the tetrahedral facet $H_{L_{23}} = \conv\{x_2, x_3, a_{\mathrm{top}}, v_0\}$ ($4$ vertices), its opposite face $F_{\min}(n_{H_{L_{23}}})$ has vertex set $\mathcal{V}(F_{\min}(n_{H_{L_{23}}})) = \mathcal{V}(P) \setminus \mathcal{V}(H_{L_{23}}) = \{x_1, x_4, v_1\}$, so $\langle n_{H_{L_{23}}}, a_{\mathrm{top}} - v_0\rangle = 0$ and $\langle n_{H_{L_{23}}}, x_1 - v_1\rangle = 0$.
    \item For $F_{\mathrm{base}}$, we have $\langle n_{F_{\mathrm{base}}}, a_{\mathrm{top}} - v_0\rangle = 1 = \langle n_{F_{\mathrm{base}}}, x_1 - v_1\rangle$.
\end{itemize}
Consequently, the vector $\delta := (a_{\mathrm{top}} - v_0) - (x_1 - v_1) \in \R^4$ is orthogonal to $n_{F_{\mathrm{base}}}$, $n_{H_B}$, and $n_{H_{L_{23}}}$. Since $F_{\mathrm{base}} \cap H_B = B$, $F_{\mathrm{base}} \cap H_{L_{23}} = L_{23}$, and $B \cap L_{23} = [x_2, x_3]$, the affine intersection of the three supporting hyperplanes $\aff(F_{\mathrm{base}})$, $\aff(H_B)$, and $\aff(H_{L_{23}})$ in $\R^4$ is the $1$-dimensional line $\aff([x_2, x_3])$. Hence $n_{F_{\mathrm{base}}}, n_{H_B}, n_{H_{L_{23}}}$ are linearly independent in $(\R^4)^*$ and their common annihilator in $\R^4$ is the $1$-dimensional line $\R(x_3 - x_2)$. Thus there exists a scalar $\alpha \in \R$ such that
\begin{equation}
\label{eq:delta-alpha-pyr}
(a_{\mathrm{top}} - v_0) - (x_1 - v_1) = \alpha(x_3 - x_2).
\end{equation}
Now apply Lemma~\ref{lem:opposite-hyperplanes} at level $k = 2$ ($e_2 = (0,1,0,0) \in \Delta_4$) to the two flags in the tetrahedron $H_{L_{23}} = \conv\{x_2, x_3, a_{\mathrm{top}}, v_0\}$ given by
\[
\begin{aligned}
F_+ &:= \bigl\{\{x_3\} \subset [x_3, a_{\mathrm{top}}] \subset \conv\{x_3, a_{\mathrm{top}}, x_2\} \subset H_{L_{23}} \subset P\bigr\}, \\
F_- &:= \bigl\{\{x_2\} \subset [x_2, a_{\mathrm{top}}] \subset \conv\{x_2, a_{\mathrm{top}}, x_3\} \subset H_{L_{23}} \subset P\bigr\}:
\end{aligned}
\]
\begin{itemize}
    \item For $F_+$, the resulting functional $t \in \partial Q$ satisfies $x_3, a_{\mathrm{top}} \in F_{\max}(t)$ (at height $c$) and $x_2, v_0 \in F_{\min}(t)$ (at height $c - 1$), so $\langle t, x_3 - x_2\rangle = 1$ and $\langle t, a_{\mathrm{top}} - v_0\rangle = 1$. Since $x_4 - x_1 = x_3 - x_2$ in the parallelogram $B$ and $x_1, x_4 \in P$, the bounds $c - 1 \le \langle t, x_1\rangle \le \langle t, x_4\rangle \le c$ with $\langle t, x_4 - x_1\rangle = 1$ force $\langle t, x_1\rangle = c - 1$ and $\langle t, x_4\rangle = c$. Evaluating $t$ on~\eqref{eq:delta-alpha-pyr} then gives
    \[
    1 - \bigl((c - 1) - \langle t, v_1\rangle\bigr) = \alpha \quad \Longrightarrow \quad \langle t, v_1\rangle = (c - 1) - (1 - \alpha).
    \]
    Since $v_1 \in P$ must satisfy $\langle t, v_1\rangle \ge c - 1$, this forces $1 - \alpha \le 0$, i.e., $\alpha \ge 1$.

    \item For $F_-$, the resulting functional $\tilde{t} \in \partial Q$ satisfies $x_2, a_{\mathrm{top}} \in F_{\max}(\tilde{t})$ (at height $\tilde{c}$) and $x_3, v_0 \in F_{\min}(\tilde{t})$ (at height $\tilde{c} - 1$), so $\langle \tilde{t}, x_3 - x_2\rangle = -1$ and $\langle \tilde{t}, a_{\mathrm{top}} - v_0\rangle = 1$. Since $x_1 - x_4 = x_2 - x_3$, this forces $\langle \tilde{t}, x_1\rangle = \tilde{c}$ and $\langle \tilde{t}, x_4\rangle = \tilde{c} - 1$. Rewriting~\eqref{eq:delta-alpha-pyr} as $(a_{\mathrm{top}} - v_0) - (x_4 - v_1) = (\alpha - 1)(x_3 - x_2)$ and evaluating $\tilde{t}$ on both sides yields
    \[
    1 - \bigl((\tilde{c} - 1) - \langle \tilde{t}, v_1\rangle\bigr) = -(\alpha - 1) \quad \Longrightarrow \quad \langle \tilde{t}, v_1\rangle = (\tilde{c} - 1) - \alpha.
    \]
    Since $v_1 \in P$ must satisfy $\langle \tilde{t}, v_1\rangle \ge \tilde{c} - 1$, this forces $\alpha \le 0$, contradicting $\alpha \ge 1$.
\end{itemize}
Therefore $\langle \nu_B, d_0\rangle = 0$. By Lemma~\ref{lem:directional-sign-dim1}, $H_B = \conv(B \cup [v_0, v_1])$ is a triangular prism of Type~$\mathrm{P2}$ ($6$ vertices), and Lemma~\ref{lem:edge-vector-matching-dim1} shows that $d_0 = v_1 - v_0$ equals an edge vector of $B$. Since $|\mathcal{V}(P)| = 7$ and $|\mathcal{V}(H_B)| = 6$, Theorem~\ref{thm:2level-4d} applied to the facet $H_B$ gives $\mathcal{V}(F_{\min}(n_{H_B})) = \mathcal{V}(P) \setminus \mathcal{V}(H_B) = \{a_{\mathrm{top}}\}$, so $F_{\min}(n_{H_B}) = \{a_{\mathrm{top}}\}$ ($\dim F_{\min}(n_{H_B}) = 0$). Corollary~\ref{cor:apex-case-4d} applied to $H_B$ then yields $P = \conv(H_B \cup \{a_{\mathrm{top}}\}) \cong_{\mathrm{aff}} \operatorname{Pyr}(\Delta_2 \times [-1, 1])$.

\textbf{Proof of~(ii).}
Let $R_j := \conv(\mathcal{V}(F_{\mathrm{base}}) \setminus \{x_j\})$ ($j = 1, 2, 3, 4$) be the four triangular ridges of the tetrahedron $F_{\mathrm{base}} = \conv\{x_1, x_2, x_3, x_4\}$, with outer normals $\nu_{R_j} \in W^* \setminus \{0\}$, where $|\mathcal{V}(P)| = 4 + 2 = 6$.

We claim that $\langle \nu_{R_j}, d_0\rangle = 0$ for at least one $j \in \{1, 2, 3, 4\}$. Suppose for contradiction that $\langle \nu_{R_j}, d_0\rangle \neq 0$ for all $j \in \{1, 2, 3, 4\}$. Since all four signs $\operatorname{sgn}\langle \nu_{R_j}, d_0\rangle \in \{+1, -1\}$ are non-zero and both signs occur by Lemma~\ref{lem:directional-sign-dim1}, the counts of positive and negative signs among the four ridges are $(3, 1)$, $(1, 3)$, or $(2, 2)$. After possibly swapping $v_0 \leftrightarrow v_1$ (replacing $d_0$ by $-d_0$) in the $(1, 3)$ case, at least two of the four ridges have positive sign and at least one has negative sign. We may therefore relabel the vertices $x_1, x_2, x_3, x_4$ so that $R_2, R_4$ have positive sign ($\langle \nu_{R_2}, d_0\rangle > 0$, $\langle \nu_{R_4}, d_0\rangle > 0$) and $R_3$ has negative sign ($\langle \nu_{R_3}, d_0\rangle < 0$). By Lemma~\ref{lem:directional-sign-dim1},
\[
H_{R_2} = \conv\{x_1, x_3, x_4, v_1\}, \qquad
H_{R_4} = \conv\{x_1, x_2, x_3, v_1\}, \qquad
H_{R_3} = \conv\{x_1, x_2, x_4, v_0\}.
\]
By Theorem~\ref{thm:2level-4d}, $P$ is $2$-level with respect to each of the $4$-vertex facets $H_{R_2}, H_{R_3}, H_{R_4}$, so their opposite faces $F_{\min}(n_{H_{R_j}}) = \conv(\mathcal{V}(P) \setminus \mathcal{V}(H_{R_j}))$ are the complementary $2$-vertex segments:
\begin{itemize}
    \item $F_{\min}(n_{H_{R_2}}) = [x_2, v_0]$ ($\langle n_{H_{R_2}}, x_2 - x_1\rangle = -1$, $\langle n_{H_{R_2}}, x_3 - x_1\rangle = \langle n_{H_{R_2}}, x_4 - x_1\rangle = 0$, $\langle n_{H_{R_2}}, v_1 - v_0\rangle = 1$);
    \item $F_{\min}(n_{H_{R_3}}) = [x_3, v_1]$ ($\langle n_{H_{R_3}}, x_3 - x_1\rangle = -1$, $\langle n_{H_{R_3}}, x_2 - x_1\rangle = \langle n_{H_{R_3}}, x_4 - x_1\rangle = 0$, $\langle n_{H_{R_3}}, v_1 - v_0\rangle = -1$);
    \item $F_{\min}(n_{H_{R_4}}) = [x_4, v_0]$ ($\langle n_{H_{R_4}}, x_4 - x_1\rangle = -1$, $\langle n_{H_{R_4}}, x_2 - x_1\rangle = \langle n_{H_{R_4}}, x_3 - x_1\rangle = 0$, $\langle n_{H_{R_4}}, v_1 - v_0\rangle = 1$).
\end{itemize}
Since $\{x_2 - x_1, x_3 - x_1, x_4 - x_1\}$ is a basis of $W$ and $\{-n_{H_{R_2}}|_W, -n_{H_{R_3}}|_W, -n_{H_{R_4}}|_W\}$ is its dual basis in $W^*$, these inner products uniquely determine $d_0 = v_1 - v_0 \in W$ as
\[
v_1 - v_0 = -(x_2 - x_1) + (x_3 - x_1) - (x_4 - x_1),
\]
which rearranges to
\begin{equation}
\label{eq:tet-diagonal-id}
(x_2 - x_1) + (x_4 - x_3) = v_0 - v_1.
\end{equation}
Now apply Lemma~\ref{lem:opposite-hyperplanes} at level $k = 2$ ($e_2 = (0,1,0,0) \in \Delta_4$) to the complete flag in $H_{R_4} = \conv\{x_1, x_2, x_3, v_1\}$ given by
\[
\check{F} := \bigl\{F_0 = \{x_2\} \subset F_1 = [x_2, v_1] \subset F_2 = \conv\{x_2, v_1, x_1\} \subset F_3 = H_{R_4} \subset F_4 = P\bigr\}.
\]
Since $\mathcal{V}(F_2) \setminus \{x_2, v_1\} = \{x_1\}$ and $\mathcal{V}(H_{R_4}) \setminus \mathcal{V}(F_2) = \{x_3\}$ are singletons, the resulting functional $\check{t} \in \partial Q$ (with $\max_P\langle \check{t}, \cdot\rangle = \check{c}$ and $\min_P\langle \check{t}, \cdot\rangle = \check{c} - 1$) satisfies $x_2, v_1 \in F_{\max}(\check{t})$ and $x_1, x_3 \in F_{\min}(\check{t})$. Thus $\langle \check{t}, x_2 - x_1\rangle = 1$, while $x_4, v_0 \in P$ imply $\langle \check{t}, x_4 - x_3\rangle = \langle \check{t}, x_4\rangle - (\check{c} - 1) \ge 0$ and $\langle \check{t}, v_0 - v_1\rangle = \langle \check{t}, v_0\rangle - \check{c} \le 0$. Evaluating $\check{t}$ on~\eqref{eq:tet-diagonal-id} yields
\[
1 \le \langle \check{t},\, x_2 - x_1\rangle + \langle \check{t},\, x_4 - x_3\rangle = \langle \check{t},\, v_0 - v_1\rangle \le 0,
\]
a contradiction.

Hence there exists at least one ridge $R \subset \partial F_{\mathrm{base}}$ with $\langle \nu_R, d_0\rangle = 0$. By Lemma~\ref{lem:directional-sign-dim1}, $H_R = \conv(R \cup [v_0, v_1])$ is a pyramid over a parallelogram of Type~$\mathrm{T2}$ ($5$ vertices), and Lemma~\ref{lem:edge-vector-matching-dim1} shows that $d_0 = v_1 - v_0$ equals an edge vector of $R$. Since $|\mathcal{V}(P)| = 6$ and $|\mathcal{V}(H_R)| = 5$, Theorem~\ref{thm:2level-4d} applied to $H_R$ gives $\mathcal{V}(F_{\min}(n_{H_R})) = \mathcal{V}(P) \setminus \mathcal{V}(H_R) = \{x_*\}$, so $F_{\min}(n_{H_R}) = \{x_*\}$ ($\dim F_{\min}(n_{H_R}) = 0$, where $\{x_*\} = \mathcal{V}(F_{\mathrm{base}}) \setminus \mathcal{V}(R)$), and Corollary~\ref{cor:apex-case-4d} yields $P = \conv(H_R \cup \{x_*\}) \cong_{\mathrm{aff}} \operatorname{Pyr}(\operatorname{Pyr}(\mathcal{C}^2))$.
\end{proof}

Combining Corollary~\ref{cor:3faces-general} with Lemmas~\ref{lem:dim1-oct-par}, \ref{lem:dim1-prism}, and~\ref{lem:dim1-pyr-tet} yields the complete classification of the $\dim F' = 1$ branch in $\R^4$, along with the exclusion of the free sum of two triangles $\Delta_2 \oplus \Delta_2$ (the polar dual of $\Delta_2 \times \Delta_2$):

\begin{theorem}[Complete Classification of the $\dim F' = 1$ Branch in $\R^4$]
\label{thm:dim1-branch-4d}
Let $P \subset \R^4$ be a full-dimensional convex polytope attaining equality in Winter's inequality~\eqref{eq:winter-main}, and suppose $P$ possesses a facet $F_{\mathrm{base}}$ whose opposite supporting face $F' := F_{\min}(n_{F_{\mathrm{base}}})$ is a $1$-dimensional line segment ($\dim F' = 1$). Then $F_{\mathrm{base}}$ cannot be an octahedron, and $P$ is affinely equivalent to one of the following four $4$-dimensional faces of Hanner polytopes:
\begin{enumerate}[label=(\roman*)]
    \item $\operatorname{Pyr}(\mathcal{C}^2) \times [-1, 1]$ ($|\mathcal{V}(P)| = 10$, when $F_{\mathrm{base}}$ is a parallelepiped);
    \item $\Delta_3 \times [-1, 1]$ ($|\mathcal{V}(P)| = 8$, when $F_{\mathrm{base}}$ is a triangular prism);
    \item $\operatorname{Pyr}(\Delta_2 \times [-1, 1])$ ($|\mathcal{V}(P)| = 7$, when $F_{\mathrm{base}}$ is a pyramid over a parallelogram); or
    \item $\operatorname{Pyr}(\operatorname{Pyr}(\mathcal{C}^2))$ ($|\mathcal{V}(P)| = 6$, when $F_{\mathrm{base}}$ is a tetrahedron).
\end{enumerate}
In particular, the free sum of two triangles $\Delta_2 \oplus \Delta_2 := \conv((\Delta_2 \times \{0\}) \cup (\{0\} \times \Delta_2)) \subset \R^4$ (where $\Delta_2 \subset \R^2$ is a triangle with $0 \in \operatorname{int}(\Delta_2)$) does not attain equality in Winter's inequality ($\mathcal{W}(\Delta_2 \oplus \Delta_2) < 1$).
\end{theorem}

\begin{proof}
Since $P \subset \R^4$ attains equality in~\eqref{eq:winter-main}, Corollary~\ref{cor:3faces-general} guarantees that every $3$-dimensional face of $P$---and in particular the facet $F_{\mathrm{base}}$---is affinely equivalent to one of the five $3$-dimensional Hanner face types: an octahedron, a parallelepiped, a triangular prism, a pyramid over a parallelogram, or a tetrahedron. Applying Lemma~\ref{lem:dim1-oct-par}(i) excludes the octahedron, while Lemma~\ref{lem:dim1-oct-par}(ii), Lemma~\ref{lem:dim1-prism}, and Lemma~\ref{lem:dim1-pyr-tet}(i)--(ii) establish~(i)--(iv) for the remaining four facet types.

Finally, for $\Delta_2 \oplus \Delta_2 = \conv\bigl(\{(u_i, 0)\}_{i=1}^3 \cup \{(0, w_j)\}_{j=1}^3\bigr) \subset \R^2 \times \R^2$ with $\sum_{i=1}^3 u_i = 0$ and $\sum_{j=1}^3 w_j = 0$, its $6$ vertices form $9$ tetrahedral facets $F_{ij} = \conv\{(u_{i+1}, 0), (u_{i+2}, 0), (0, w_{j+1}), (0, w_{j+2})\}$, each having the $1$-dimensional opposite supporting segment $F_{ij}' = [(u_i, 0), (0, w_j)]$ ($\dim F_{ij}' = 1$). If $\Delta_2 \oplus \Delta_2$ attained equality in~\eqref{eq:winter-main}, item~(iv) would force $\Delta_2 \oplus \Delta_2 \cong_{\mathrm{aff}} \operatorname{Pyr}(\operatorname{Pyr}(\mathcal{C}^2))$. This is impossible since $\operatorname{Pyr}(\operatorname{Pyr}(\mathcal{C}^2))$ has $6$ facets (including a $5$-vertex pyramid over a parallelogram), whereas $\Delta_2 \oplus \Delta_2$ has $9$ facets, all of which are $4$-vertex tetrahedra. Thus $\mathcal{W}(\Delta_2 \oplus \Delta_2) < 1$.
\end{proof}

We now turn to the branch $\dim F' = 2$, where $F' := F_{\min}(n_{F_{\mathrm{base}}})$ is a $2$-dimensional polygon (hence a triangle or a parallelogram by Theorem~\ref{thm:2faces-general}) whose direction plane $U' := \operatorname{span}(F' - F')$ is a $2$-dimensional linear subspace of $W := \operatorname{span}(F_{\mathrm{base}} - F_{\mathrm{base}}) = n_{F_{\mathrm{base}}}^\perp$.

\begin{lemma}[Restricted Normal Law and Parallel Edge-Vector Matching when $\dim F' = 2$]
\label{lem:dim2-general-sign}
Let $P \subset \R^4$ attain equality in Winter's inequality~\eqref{eq:winter-main}, and let $F_{\mathrm{base}}$ be a facet of $P$ whose opposite supporting face $F' := F_{\min}(n_{F_{\mathrm{base}}})$ has dimension $\dim F' = 2$, with $2$-dimensional direction subspace $U' := \operatorname{span}(F' - F') \subset W = n_{F_{\mathrm{base}}}^\perp$. For each $2$-dimensional ridge $R \subset \partial F_{\mathrm{base}}$ with outer normal $\nu_R \in W^* \setminus \{0\}$ inside $W$ and neighboring facet $H_R \neq F_{\mathrm{base}}$, denote by $\bar{\nu}_R := \nu_R|_{U'} \in (U')^*$ the restriction of $\nu_R$ to $U'$. Then $R' := H_R \cap F'$ is the non-empty face of $F'$ maximizing $\bar{\nu}_R$ on $F'$, satisfying $\mathcal{V}(H_R) = \mathcal{V}(R) \sqcup \mathcal{V}(R')$ and $H_R = \conv(R \cup R')$:
\begin{enumerate}[label=(\roman*)]
    \item If $\bar{\nu}_R = 0$ in $(U')^*$ (equivalently, $\operatorname{span}(R - R) = U'$), then $R' = F'$ ($\dim R' = 2$), and $H_R = \conv(R \cup F')$ belongs to Type~$\mathrm{P3}$, $\mathrm{T3a}$, or~$\mathrm{T3b}$ of Table~\ref{tab:gluing-types-4d}.
    \item If $\bar{\nu}_R \neq 0$ in $(U')^*$, then $R' = \{z \in F' : \langle \bar{\nu}_R, z\rangle = \max_{y \in F'}\langle \bar{\nu}_R, y\rangle\} \subset \partial F'$ is a proper boundary face of the polygon $F'$, so $\dim R' \in \{0, 1\}$. Moreover, $\dim R' = 1$ (Type~$\mathrm{P2}$ or~$\mathrm{T2}$) if and only if $\bar{\nu}_R$ is a positive scalar multiple of an edge outer normal of $F'$ in $U'$, in which case $R'$ is an edge $[w_1, w_2]$ of $F'$ that is parallel and equal in length to an edge $[y_1, y_2]$ of $R$ ($w_2 - w_1 = y_2 - y_1 \in U' \cap \operatorname{span}(R - R)$). Otherwise, $\dim R' = 0$ (Type~$\mathrm{P1}$ or~$\mathrm{T1}$) and $R'$ is a single vertex of $F'$.
\end{enumerate}
\end{lemma}

\begin{proof}
Since $H_R \neq F_{\mathrm{base}}$ and $\mathcal{V}(P) = \mathcal{V}(F_{\mathrm{base}}) \sqcup \mathcal{V}(F')$ by Theorem~\ref{thm:2level-4d}, the intersection $R' = H_R \cap F'$ is a non-empty face of $F'$ with $\mathcal{V}(H_R) = \mathcal{V}(R) \sqcup \mathcal{V}(R')$ and $H_R = \conv(R \cup R')$. Because the width-normalized outer normal $n_{H_R} \in \partial Q$ is constant equal to $c_{H_R} = \max_P\langle n_{H_R}, \cdot\rangle$ on $R = H_R \cap F_{\mathrm{base}}$ and strictly smaller than $c_{H_R}$ on $F_{\mathrm{base}} \setminus R$, its restriction to $W$ satisfies $n_{H_R}|_W = \lambda_R \nu_R$ for some $\lambda_R > 0$. Since $R' = \{z \in F' : \langle n_{H_R}, z\rangle = c_{H_R}\}$ is non-empty and $z - z_0 \in U' \subset W$ for any $z, z_0 \in F'$, $R'$ is precisely the face of $F'$ maximizing $\langle n_{H_R}|_{U'}, \cdot\rangle = \lambda_R\langle \bar{\nu}_R, \cdot\rangle$.

If $\bar{\nu}_R = 0$, then $n_{H_R}$ is constant on $F'$, so $R' = F'$ ($\dim R' = 2$), proving~(i). If $\bar{\nu}_R \neq 0$, the linear functional $\bar{\nu}_R$ on the $2$-dimensional polygon $F'$ attains its maximum either along a $1$-dimensional edge $R' = [w_1, w_2] \subset \partial F'$ (when $\bar{\nu}_R$ lies on the outward normal ray of that edge) or at a single vertex of $F'$ ($\dim R' = 0$). Whenever $\dim R' = 1$, $H_R = \conv(R \cup [w_1, w_2])$ is of Type~$\mathrm{P2}$ or~$\mathrm{T2}$, and the exact same parallelogram-face argument as in Lemma~\ref{lem:edge-vector-matching-dim1} shows that $[w_1, w_2]$ forms a parallelogram $2$-face of $H_R$ with a parallel edge $[y_1, y_2]$ of $R$, yielding $w_2 - w_1 = y_2 - y_1 \in U' \cap \operatorname{span}(R - R)$ and proving~(ii).
\end{proof}

\begin{lemma}[Classification of $\dim F' = 2$ over Octahedral and Parallelepiped Bases]
\label{lem:dim2-oct-par}
Under the hypotheses of Lemma~\ref{lem:dim2-general-sign} ($\dim F' = 2$):
\begin{enumerate}[label=(\roman*)]
    \item $F_{\mathrm{base}}$ cannot be an octahedron.
    \item If $F_{\mathrm{base}} = c_0 + \sum_{j=1}^3 [-g_j, g_j]$ is a parallelepiped (where $g_1, g_2, g_3 \in W$ are linearly independent), then $F'$ is a parallelogram ($|\mathcal{V}(F')| = 4$), and up to relabeling the generators $g_1, g_2, g_3$, one has $F' = a_0 + [-g_1, g_1] + [-g_2, g_2]$ for a vector $a_0 \notin \aff(F_{\mathrm{base}})$, so that
    \[
    P = \conv\bigl((c_0 + [-g_3, g_3]) \cup \{a_0\}\bigr) + [-g_1, g_1] + [-g_2, g_2] \cong_{\mathrm{aff}} \Delta_2 \times [-1, 1]^2
    \]
    is affinely equivalent to the Cartesian product of a triangle and a $2$-dimensional parallelogram ($|\mathcal{V}(P)| = 12$).
\end{enumerate}
\end{lemma}

\begin{proof}
\textbf{(i)} Suppose for contradiction that $F_{\mathrm{base}} = c_{\mathrm{oct}} + \conv\{\pm g_1, \pm g_2, \pm g_3\}$ is an octahedron, with vertices $x_{\pm i} := c_{\mathrm{oct}} \pm g_i$ ($i = 1, 2, 3$), dual basis $\omega_1, \omega_2, \omega_3 \in W^*$ ($\langle \omega_i, g_j\rangle = \delta_{ij}$), and eight triangular ridges $R_\varepsilon = \conv\{x_{\varepsilon_1 1}, x_{\varepsilon_2 2}, x_{\varepsilon_3 3}\}$ ($\varepsilon \in \{\pm 1\}^3$) of outer normals $\nu_\varepsilon = \varepsilon_1\omega_1 + \varepsilon_2\omega_2 + \varepsilon_3\omega_3 \in W^*$.

Since $F'$ is a $2$-dimensional face (ridge) of the $4$-polytope $P$, there exist two distinct $3$-dimensional facets $K_1 \neq K_2$ of $P$ containing $F'$. For each $s \in \{1, 2\}$, since $\dim K_s = 3 > 2 = \dim F'$ and $\mathcal{V}(P) = \mathcal{V}(F_{\mathrm{base}}) \sqcup \mathcal{V}(F')$ by Theorem~\ref{thm:2level-4d}, the intersection $E_s := K_s \cap F_{\mathrm{base}}$ is a non-empty proper face of the octahedron $F_{\mathrm{base}}$, so $|\mathcal{V}(E_s)| \in \{1, 2, 3\}$, and $\mathcal{V}(K_s) = \mathcal{V}(E_s) \sqcup \mathcal{V}(F')$. By Theorem~\ref{thm:2level-4d} applied to the facet $K_s$, its opposite supporting face $K_s' := F_{\min}(n_{K_s})$ has vertex set $\mathcal{V}(K_s') = \mathcal{V}(P) \setminus \mathcal{V}(K_s) = \mathcal{V}(F_{\mathrm{base}}) \setminus \mathcal{V}(E_s)$, so $n_{K_s}$ equals $c_{K_s}$ on $\mathcal{V}(E_s)$ and $c_{K_s} - 1$ on $\mathcal{V}(F_{\mathrm{base}}) \setminus \mathcal{V}(E_s)$. If $|\mathcal{V}(E_s)| \in \{1, 2\}$, then $\mathcal{V}(E_s)$ contains at least one vertex $x_{\varepsilon_i i}$ (whose antipode $x_{-\varepsilon_i i}$ is never adjacent to $x_{\varepsilon_i i}$ in $F_{\mathrm{base}}$ and thus lies in $\mathcal{V}(K_s')$), while at least one of the three antipodal pairs $\{x_k, x_{-k}\}$ is completely disjoint from $\mathcal{V}(E_s)$ and thus lies entirely in $\mathcal{V}(K_s')$; evaluating $n_{K_s}$ on the midpoint identity $x_{\varepsilon_i i} + x_{-\varepsilon_i i} = 2c_{\mathrm{oct}} = x_k + x_{-k}$ would then give
\[
2c_{K_s} - 1 = c_{K_s} + (c_{K_s} - 1) = \langle n_{K_s},\, x_{\varepsilon_i i} + x_{-\varepsilon_i i}\rangle = \langle n_{K_s},\, x_k + x_{-k}\rangle = 2c_{K_s} - 2,
\]
a contradiction. Therefore $|\mathcal{V}(E_s)| = 3$ for both $s = 1, 2$, meaning that $E_1 = R_{\varepsilon^*}$ and $E_2 = R_{\varepsilon^{**}}$ are two distinct triangular ridges of $F_{\mathrm{base}}$ whose neighboring facets $K_1 = H_{R_{\varepsilon^*}}$ and $K_2 = H_{R_{\varepsilon^{**}}}$ contain $F'$. Because $n_{K_1}$ and $n_{K_2}$ are constant on $F'$, their restrictions to $U' = \operatorname{span}(F' - F')$ vanish, so $\bar{\nu}_{\varepsilon^*} = \bar{\nu}_{\varepsilon^{**}} = 0$ in $(U')^*$. Since $\dim U' = 2$, the annihilator of $U'$ in $W^*$ is $1$-dimensional, which forces $\nu_{\varepsilon^{**}} = -\nu_{\varepsilon^*}$ ($\varepsilon^{**} = -\varepsilon^*$) and $U' = \ker \nu_{\varepsilon^*}$.

Now consider the remaining six ridges $R_\varepsilon$ ($\varepsilon \in \{\pm 1\}^3 \setminus \{\pm\varepsilon^*\}$). Any three pairwise non-antipodal sign vectors in $\{\pm 1\}^3$ are linearly independent in $\R^3$: choosing the representative of each antipodal pair whose first coordinate is $+1$ gives three distinct vectors $(1, a_1, b_1)$, $(1, a_2, b_2)$, $(1, a_3, b_3)$ with $(a_r, b_r) \in \{\pm 1\}^2$, which form three vertices of the square $\{1\} \times [-1,1]^2$ of area~$4$; hence the triangle they span has area~$2$ in the plane $x_1 = 1$, and the $3 \times 3$ matrix with these rows has determinant $\pm 4 \neq 0$. Applying this to $\{\pm\varepsilon^*, \pm\varepsilon, \pm\varepsilon'\}$ shows that for any two remaining ridges with $\varepsilon \neq \pm\varepsilon'$, the $2$-plane $\operatorname{span}\{\nu_\varepsilon, \nu_{\varepsilon'}\}$ in $W^*$ does not contain $\nu_{\varepsilon^*}$. Consequently, the six non-zero restrictions $\{\bar{\nu}_\varepsilon : \varepsilon \neq \pm\varepsilon^*\}$ in $(U')^* \setminus \{0\}$ generate $6$ distinct rays (organized into $3$ antipodal pairs). However, by Theorem~\ref{thm:2faces-general}, $F'$ is a triangle ($3$ edge normal rays) or a parallelogram ($4$ edge normal rays). Thus at least one ridge $R_\varepsilon$ ($\varepsilon \neq \pm\varepsilon^*$) has $\bar{\nu}_\varepsilon \neq 0$ not lying on any edge normal ray of $F'$, which by Lemma~\ref{lem:dim2-general-sign}(ii) forces $\dim R'_\varepsilon = 0$ (Type~$\mathrm{T1}$), contradicting Proposition~\ref{prop:apex-ridge-sum-obstruction}(ii) (as $\dim F' = 2 \ge 1$).

\textbf{(ii)} Let $R_{j, \pm} := c_0 \pm g_j + \sum_{k \neq j} [-g_k, g_k]$ ($j = 1, 2, 3$) be the six parallelogram ridges of $F_{\mathrm{base}} = c_0 + \sum_{j=1}^3 [-g_j, g_j]$, with outer normals $\pm \nu_j \in W^*$ ($\langle \nu_j, g_k\rangle = \delta_{jk}$). Since $F_{\mathrm{base}} = R_{j, \pm} + [0, \mp 2g_j]$ and $\dim F' = 2 \ge 2$, Proposition~\ref{prop:apex-ridge-sum-obstruction}(i) rules out Type~$\mathrm{P1}$ ($\dim R'_{j, \pm} = 0$) for all six ridges. Hence $\dim R'_{j, \pm} \in \{1, 2\}$ for every $j \in \{1, 2, 3\}$.

Since $\nu_1, \nu_2, \nu_3$ form a basis of $W^*$ and $\dim(U')^* = 2$, the restriction map $W^* \to (U')^*$ has a $1$-dimensional kernel, so at most one of $\bar{\nu}_1, \bar{\nu}_2, \bar{\nu}_3 \in (U')^*$ can vanish. Permuting the indices $(1, 2, 3)$ of $(g_1, g_2, g_3)$ if needed, we may assume $\bar{\nu}_1 \neq 0$ and $\bar{\nu}_2 \neq 0$. We claim that $\bar{\nu}_1, \bar{\nu}_2, \bar{\nu}_3$ cannot all be non-zero. Indeed, suppose for contradiction that $\bar{\nu}_1, \bar{\nu}_2, \bar{\nu}_3 \in (U')^* \setminus \{0\}$ are all non-zero. By Lemma~\ref{lem:dim2-general-sign}(ii), each of the six functionals $\pm\bar{\nu}_1, \pm\bar{\nu}_2, \pm\bar{\nu}_3$ must expose a $1$-dimensional edge of the polygon $F'$. By Theorem~\ref{thm:2faces-general}, $F'$ is either a triangle or a parallelogram:
\begin{itemize}
    \item If $F'$ is a triangle, it has only three edge outer normal rays and no two of them are opposite; hence six non-zero functionals forming three antipodal pairs cannot all be edge outer normals of $F'$, an immediate contradiction.
    \item If $F'$ is a parallelogram, it has only four edge outer normal rays, arranged in two antipodal pairs. By the pigeonhole principle, at least two of the three antipodal pairs $\{\pm\bar{\nu}_1\}, \{\pm\bar{\nu}_2\}, \{\pm\bar{\nu}_3\}$ must be collinear in $(U')^*$.
\end{itemize}
After relabeling the indices $(1, 2, 3)$ and flipping $g_3 \mapsto -g_3$ if needed, we have $\bar{\nu}_3 = \alpha\bar{\nu}_1$ for some $\alpha > 0$, while $\bar{\nu}_1$ and $\bar{\nu}_2$ are linearly independent in $(U')^*$. Then $\nu_3 - \alpha\nu_1 \in W^* \setminus \{0\}$ spans the $1$-dimensional kernel of the restriction map $W^* \to (U')^*$, so $U' = \ker(\nu_3 - \alpha\nu_1)$. However, for the ridge $R_{2, +} = c_0 + g_2 + [-g_1, g_1] + [-g_3, g_3]$, we have $\bar{\nu}_2 \neq 0$ and $\dim R'_{2, +} = 1$ (Type~$\mathrm{P2}$), so Lemma~\ref{lem:dim2-general-sign}(ii) requires $R'_{2, +} \subset F'$ to have an edge vector in $U'$ equal to one of the edge vectors $\pm 2g_1$ or $\pm 2g_3$ of $R_{2, +}$. Yet $\langle \nu_3 - \alpha\nu_1, g_1\rangle = -\alpha \neq 0$ and $\langle \nu_3 - \alpha\nu_1, g_3\rangle = 1 \neq 0$, so neither $g_1$ nor $g_3$ belongs to $U' = \ker(\nu_3 - \alpha\nu_1)$, a contradiction.

Therefore, exactly one of the three restrictions vanishes: $\bar{\nu}_3 = 0$ in $(U')^*$, while $\bar{\nu}_1, \bar{\nu}_2$ are linearly independent in $(U')^*$ and expose the two pairs of opposite edges of the parallelogram $F'$. From $\bar{\nu}_3 = 0$, we obtain $U' = \ker \nu_3 = \operatorname{span}\{g_1, g_2\}$, and Lemma~\ref{lem:dim2-general-sign}(i) gives $R'_{3, +} = R'_{3, -} = F'$ (Type~$\mathrm{P3}$). Furthermore, for $j = 1$, the ridge $R_{1, +} = c_0 + g_1 + [-g_2, g_2] + [-g_3, g_3]$ has edges with vectors $2g_2 \in U'$ and $2g_3 \notin U'$; by Lemma~\ref{lem:dim2-general-sign}(ii), the parallel opposite edges $R'_{1, +}$ and $R'_{1, -}$ of $F'$ must match the edge vector of $R_{1, +}$ lying in $U'$, which is $2g_2$. Symmetrically, from $R_{2, +}$ ($j = 2$), the other pair of opposite edges $R'_{2, +}$ and $R'_{2, -}$ of $F'$ has edge vector $2g_1 \in U'$. Therefore, the parallelogram $F'$ has generators $[-g_1, g_1]$ and $[-g_2, g_2]$, so $F' = a_0 + [-g_1, g_1] + [-g_2, g_2]$ for its center $a_0 \in F'$ (where $\langle n_{F_{\mathrm{base}}}, a_0\rangle = c_{F_{\mathrm{base}}} - 1$, so $a_0 \notin \aff(F_{\mathrm{base}})$). By Theorem~\ref{thm:2level-4d}, $\mathcal{V}(P) = \mathcal{V}(F_{\mathrm{base}}) \sqcup \mathcal{V}(F')$, yielding
\[
P = \conv(F_{\mathrm{base}} \cup F') = \conv\bigl((c_0 + [-g_3, g_3]) \cup \{a_0\}\bigr) + [-g_1, g_1] + [-g_2, g_2] \cong_{\mathrm{aff}} \Delta_2 \times [-1, 1]^2. \qedhere
\]
\end{proof}

\begin{lemma}[Classification of $\dim F' = 2$ over a Triangular-Prism Base]
\label{lem:dim2-prism}
Under the hypotheses of Lemma~\ref{lem:dim2-general-sign} ($\dim F' = 2$), suppose $F_{\mathrm{base}} = T_0 + [-g_1, g_1]$ is a triangular prism with triangular cross-section $T_0 = \conv\{x_1, x_2, x_3\}$, base direction plane $U_0 := \operatorname{span}(T_0 - T_0) \subset W$, and lateral edge generator $g_1 \in W \setminus U_0$, where $W = \operatorname{span}(F_{\mathrm{base}} - F_{\mathrm{base}}) = U_0 \oplus \R g_1 = n_{F_{\mathrm{base}}}^\perp$. Then one of the following two cases holds:
\begin{enumerate}[label=(\roman*)]
    \item $F'$ is a translate of $T_0$ of the form $F' = T_0 + v_0$ for a translation vector $v_0 \in \R^4$ satisfying $\langle n_{F_{\mathrm{base}}}, v_0\rangle = -1$ (so $v_0 \notin W$ and $\operatorname{span}\{g_1, v_0\} \cap U_0 = \{0\}$), and
    \[
    P = T_0 + \conv\bigl([-g_1, g_1] \cup \{v_0\}\bigr) \cong_{\mathrm{aff}} \Delta_2 \times \Delta_2
    \]
    is affinely equivalent to the Cartesian product of two triangles ($|\mathcal{V}(P)| = 9$); or
    \item $F'$ is a parallelogram, $P$ possesses a parallelepiped facet $H$ whose opposite supporting face $F_{\min}(n_H)$ is a $1$-dimensional segment ($\dim F_{\min}(n_H) = 1$), and $P \cong_{\mathrm{aff}} \operatorname{Pyr}(\mathcal{C}^2) \times [-1, 1]$ ($|\mathcal{V}(P)| = 10$).
\end{enumerate}
\end{lemma}

\begin{proof}
Let $R_\pm := T_0 \pm g_1$ be the two parallel triangular bases of $F_{\mathrm{base}}$ (with outer normals $\pm \nu_1 \in W^*$ satisfying $\langle \nu_1, g_1\rangle = 1$ and $\ker(\nu_1|_W) = U_0$), and let $Q_{ij} := [x_i, x_j] + [-g_1, g_1]$ ($1 \le i < j \le 3$) be the three parallelogram lateral ridges (whose outer normals $\nu_{Q_{ij}} \in W^*$ satisfy $\langle \nu_{Q_{ij}}, g_1\rangle = 0$). Since $F_{\mathrm{base}} = R_\pm + [0, \mp 2g_1]$ and $\dim F' = 2 \ge 2$, Proposition~\ref{prop:apex-ridge-sum-obstruction}(i) implies that neither $R_+$ nor $R_-$ can be of Type~$\mathrm{T1}$ ($\dim R'_\pm = 0$). By Lemma~\ref{lem:dim2-general-sign}, we have $\dim R'_+ = \dim R'_- \in \{1, 2\}$ according to whether $\bar{\nu}_1 := \nu_1|_{U'}$ vanishes; since $\dim U' = \dim U_0 = 2$ and $\ker(\nu_1|_W) = U_0$, we have $\bar{\nu}_1 = 0 \iff U' \subset U_0 \iff U' = U_0$.

\textbf{Case 1: $\bar{\nu}_1 = 0$ in $(U')^*$ ($U' = U_0$).}
By Lemma~\ref{lem:dim2-general-sign}(i), both triangular bases satisfy $R'_+ = R'_- = F'$ ($\dim R'_\pm = 2$). By Theorem~\ref{thm:gluing-classification-4d} (Type~$\mathrm{T3a}$ or~$\mathrm{T3b}$), $F'$ is a $3$-vertex triangle in $\aff(F')$, so $|\mathcal{V}(P)| = 6 + 3 = 9$, and the neighboring facet $H_{R_+} = \conv(R_+ \cup F')$ ($6$ vertices) is either a triangular prism (Type~$\mathrm{T3a}$) or an octahedron (Type~$\mathrm{T3b}$).

By Theorem~\ref{thm:2level-4d} applied to the $6$-vertex facet $H_{R_+}$, its opposite supporting face in $P$ has vertex set $\mathcal{V}(F_{\min}(n_{H_{R_+}})) = \mathcal{V}(P) \setminus \mathcal{V}(H_{R_+}) = \mathcal{V}(R_-)$, so $F_{\min}(n_{H_{R_+}}) = R_-$ ($\dim F_{\min}(n_{H_{R_+}}) = 2$). By Lemma~\ref{lem:dim2-oct-par}(i) applied to the facet $H_{R_+}$, $H_{R_+}$ cannot be an octahedron. Hence $H_{R_+}$ is a triangular prism of Type~$\mathrm{T3a}$, which means $F' = T_0 + v_0$ is a translate of $T_0$ by a vector $v_0 \in \R^4$. Since $T_0 \subset \aff(F_{\mathrm{base}}) = \{z : \langle n_{F_{\mathrm{base}}}, z\rangle = c_{F_{\mathrm{base}}}\}$ and $F' \subset \{z : \langle n_{F_{\mathrm{base}}}, z\rangle = c_{F_{\mathrm{base}}} - 1\}$, we have $\langle n_{F_{\mathrm{base}}}, v_0\rangle = -1$. In particular, $v_0 \notin W = n_{F_{\mathrm{base}}}^\perp$, which implies $\operatorname{span}\{g_1, v_0\} \cap U_0 = \{0\}$. Since $\mathcal{V}(P) = \mathcal{V}(F_{\mathrm{base}}) \sqcup \mathcal{V}(F')$, we obtain
\[
P = \conv(F_{\mathrm{base}} \cup F') = \conv\bigl((T_0 + [-g_1, g_1]) \cup (T_0 + v_0)\bigr) = T_0 + \conv\bigl([-g_1, g_1] \cup \{v_0\}\bigr) \cong_{\mathrm{aff}} \Delta_2 \times \Delta_2.
\]

\textbf{Case 2: $\bar{\nu}_1 \neq 0$ in $(U')^*$ ($U' \neq U_0$, $\dim R'_+ = \dim R'_- = 1$).}
By Lemma~\ref{lem:dim2-general-sign}(ii), both $+\bar{\nu}_1$ and $-\bar{\nu}_1$ expose $1$-dimensional parallel opposite edges $R'_+$ and $R'_-$ of $F'$, so $F'$ is a $4$-vertex parallelogram ($|\mathcal{V}(P)| = 6 + 4 = 10$). Since $R_+$ is a triangle of Type~$\mathrm{T2}$, Lemma~\ref{lem:dim2-general-sign}(ii) implies that $R'_+$ and $R'_-$ have the same oriented edge vector as an edge of $R_+$; after relabeling $x_1, x_2, x_3$ and orienting endpoints compatibly, we have $R'_+ = [w_1, w_2]$ and $R'_- = [v_1, v_2]$ with $w_2 - w_1 = v_2 - v_1 = x_2 - x_1 \in U' \cap U_0$. Since $U' \neq U_0$ are distinct $2$-planes in the $3$-dimensional space $W$, their intersection is the $1$-dimensional line
\begin{equation}
\label{eq:Uprime-cap-U0}
U' \cap U_0 = \R(x_2 - x_1).
\end{equation}
We next show that none of the three lateral ridges $Q_{ij}$ can be of Type~$\mathrm{P1}$ ($\dim Q'_{ij} = 0$). Indeed, suppose some $Q_{ij} = [x_i, x_j] + [-g_1, g_1]$ had $H_{Q_{ij}} = \conv(Q_{ij} \cup \{a\})$ for a single vertex $a \in \mathcal{V}(F')$. Because $\mathcal{V}(H_{Q_{ij}}) \setminus \mathcal{V}(Q_{ij}) = \{a\}$ is a singleton, in any complete flag of $P$ having $F_2 = Q_{ij}$ and $F_3 = H_{Q_{ij}}$, the fourth pulling vertex of every active tuple $\mathbf{u} = (u_0, u_1^*, u_2^*, u_3, u_4)$ is deterministically forced to be $u_3 = a$. Apply Lemma~\ref{lem:opposite-hyperplanes} at level $k = 2$ ($e_2 = (0,1,0,0) \in \Delta_4$, as in~\eqref{eq:k2-flag-saturation-apex}) to the two complete flags on $(Q_{ij}, H_{Q_{ij}})$ having $F_1 = [x_i + g_1, x_j + g_1]$ and $F_1' = [x_i - g_1, x_j - g_1]$:
\begin{itemize}
    \item For $F_1 = [x_i + g_1, x_j + g_1]$, Lemma~\ref{lem:opposite-hyperplanes}(i)--(ii) produces a functional $t^{(1)} \in \partial Q$ that attains its global maximum $c^{(1)}$ on $F_1 = [x_i + g_1, x_j + g_1]$ and its global minimum $c^{(1)} - 1$ at $u_3 = a$ and at the third pulling vertex $u_2^* \in \mathcal{V}(Q_{ij}) \setminus \{x_i + g_1, x_j + g_1\} = \{x_i - g_1, x_j - g_1\}$. Because $\langle t^{(1)}, x_i + g_1\rangle = \langle t^{(1)}, x_j + g_1\rangle = c^{(1)}$, we have $\langle t^{(1)}, x_i - x_j\rangle = 0$ and hence $\langle t^{(1)}, (x_i - g_1) - (x_j - g_1)\rangle = 0$; since one of $x_i - g_1, x_j - g_1$ equals $u_2^* \in F_{\min}(t^{(1)})$, both $x_i - g_1$ and $x_j - g_1$ lie in $F_{\min}(t^{(1)})$ at height $c^{(1)} - 1$. Subtracting gives $\langle t^{(1)}, 2g_1\rangle = \langle t^{(1)}, (x_i + g_1) - (x_i - g_1)\rangle = 1$. For the remaining vertex $x_k$ of $T_0$ ($k \notin \{i, j\}$), both $x_k + g_1$ and $x_k - g_1$ belong to $P$ (so their $t^{(1)}$-values lie in $[c^{(1)} - 1, c^{(1)}]$) and satisfy $\langle t^{(1)}, x_k + g_1\rangle - \langle t^{(1)}, x_k - g_1\rangle = \langle t^{(1)}, 2g_1\rangle = 1$, which uniquely forces $x_k + g_1 \in F_{\max}(t^{(1)})$ (height $c^{(1)}$) and $x_k - g_1 \in F_{\min}(t^{(1)})$ (height $c^{(1)} - 1$). Thus $t^{(1)} \equiv c^{(1)}$ on $\mathcal{V}(R_+)$ and $t^{(1)} \equiv c^{(1)} - 1$ on $\mathcal{V}(R_-) \cup \{a\}$.
    \item Symmetrically, for $F_1' = [x_i - g_1, x_j - g_1]$, the resulting functional $t^{(2)} \in \partial Q$ satisfies $t^{(2)} \equiv c^{(2)}$ on $\mathcal{V}(R_-)$ and $t^{(2)} \equiv c^{(2)} - 1$ on $\mathcal{V}(R_+) \cup \{a\}$.
\end{itemize}
Consequently, the sum $\Sigma_{12} := t^{(1)} + t^{(2)}$ is constant equal to $c^{(1)} + c^{(2)} - 1$ on all six vertices of $F_{\mathrm{base}}$. Since $W = \operatorname{span}(F_{\mathrm{base}} - F_{\mathrm{base}})$, this implies $\Sigma_{12}|_W \equiv 0$. Because $a \in F_{\min}(t^{(1)}) \cap F_{\min}(t^{(2)})$, every $b \in F'$ satisfies $b - a \in U' \subset W$ and $0 = \langle \Sigma_{12}, b - a\rangle = \langle t^{(1)}, b - a\rangle + \langle t^{(2)}, b - a\rangle$ with both summands non-negative, forcing $\langle t^{(1)}, b - a\rangle = 0$ for all $b \in F'$. Since $t^{(1)}$ is constant on $R_+ = T_0 + g_1$ and $\langle t^{(1)}, 2g_1\rangle = 1 \neq 0$, we have $\ker(t^{(1)}|_W) = U_0$, which would imply $U' = \operatorname{span}(F' - a) \subset U_0$ and hence $U' = U_0$, contradicting $\bar{\nu}_1 \neq 0$.

Since Type~$\mathrm{P1}$ ($\dim Q'_{ij} = 0$) is ruled out for all three lateral ridges $Q_{12}, Q_{23}, Q_{31}$, we have $\dim Q'_{ij} \in \{1, 2\}$ for every $1 \le i < j \le 3$. For the ridge $Q_{23}$, because $\langle \nu_{Q_{23}}, x_2 - x_1\rangle > 0$ and $x_2 - x_1 \in U'$ by~\eqref{eq:Uprime-cap-U0}, the restriction $\bar{\nu}_{Q_{23}} = \nu_{Q_{23}}|_{U'}$ is non-zero in $(U')^*$, which by Lemma~\ref{lem:dim2-general-sign}(i)--(ii) and $\dim Q'_{23} \neq 0$ forces $\dim Q'_{23} = 1$ (Type~$\mathrm{P2}$). By Lemma~\ref{lem:dim2-general-sign}(ii), the $1$-dimensional edge $Q'_{23} \subset \partial F'$ exposed by $\bar{\nu}_{Q_{23}}$ (namely $[v_2, w_2]$, as $\langle \bar{\nu}_{Q_{23}}, w_2 - w_1\rangle = \langle \nu_{Q_{23}}, x_2 - x_1\rangle > 0$) has its direction vector in $U'$ equal to one of the edge vectors $\pm(x_3 - x_2)$ or $\pm 2g_1$ of $Q_{23} = [x_2, x_3] + [-g_1, g_1]$. Since $x_3 - x_2 \notin U'$ by~\eqref{eq:Uprime-cap-U0}, this forces $w_2 - v_2 = \pm 2g_1 \in U'$. Consequently, $U' = \operatorname{span}\{x_2 - x_1, g_1\} = \ker \nu_{Q_{12}}$, so $\bar{\nu}_{Q_{12}} = 0$. By Lemma~\ref{lem:dim2-general-sign}(i), $H_{Q_{12}} = \conv(Q_{12} \cup F')$ is a parallelepiped facet ($8$ vertices); by Theorem~\ref{thm:2level-4d}, its opposite supporting face $F_{\min}(n_{H_{Q_{12}}})$ has vertex set $\mathcal{V}(P) \setminus \mathcal{V}(H_{Q_{12}}) = \mathcal{V}(F_{\mathrm{base}}) \setminus \mathcal{V}(Q_{12}) = \{x_3 - g_1, x_3 + g_1\}$ and is therefore the $1$-dimensional segment $[x_3 - g_1, x_3 + g_1]$. Applying Theorem~\ref{thm:dim1-branch-4d}(i) to the facet $H_{Q_{12}}$ yields $P \cong_{\mathrm{aff}} \operatorname{Pyr}(\mathcal{C}^2) \times [-1, 1]$.
\end{proof}

\begin{lemma}[Reduction of $\dim F' = 2$ over Pyramid and Tetrahedral Bases to $\dim F_{\min} \in \{0, 1\}$]
\label{lem:dim2-pyr-tet}
Under the hypotheses of Lemma~\ref{lem:dim2-general-sign} ($\dim F' = 2$), suppose $F_{\mathrm{base}}$ is either a pyramid over a parallelogram ($|\mathcal{V}(F_{\mathrm{base}})| = 5$) or a tetrahedron ($|\mathcal{V}(F_{\mathrm{base}})| = 4$). Then $P$ possesses a facet $H$ whose opposite supporting face $F_{\min}(n_H)$ satisfies $\dim F_{\min}(n_H) \in \{0, 1\}$. Consequently, $P$ belongs to the $\dim F' = 0$ classification of Corollary~\ref{cor:apex-case-4d} or the $\dim F' = 1$ classification of Theorem~\ref{thm:dim1-branch-4d}.
\end{lemma}

\begin{proof}
Since $F' = F_{\min}(n_{F_{\mathrm{base}}})$ is a $2$-dimensional face of the $4$-polytope $P$, there exists a $3$-dimensional facet $M_1$ of $P$ containing $F'$. By Theorem~\ref{thm:2level-4d}, $\mathcal{V}(P) = \mathcal{V}(F_{\mathrm{base}}) \sqcup \mathcal{V}(F')$. Notice that $E_1 := M_1 \cap F_{\mathrm{base}}$ cannot be empty (otherwise $\mathcal{V}(M_1) \subseteq \mathcal{V}(F')$, which would imply $M_1 = \conv(\mathcal{V}(M_1)) \subseteq F'$ and $\dim M_1 \le \dim F' = 2 < 3$, a contradiction), nor can $E_1$ equal $F_{\mathrm{base}}$ (since $F' \subset M_1 \setminus F_{\mathrm{base}}$); hence $E_1$ is a non-empty proper face of $F_{\mathrm{base}}$ with $\mathcal{V}(M_1) = \mathcal{V}(E_1) \sqcup \mathcal{V}(F')$. Applying Theorem~\ref{thm:2level-4d} to the facet $M_1$, its opposite supporting face $F_1' := F_{\min}(n_{M_1})$ is a proper face of $F_{\mathrm{base}}$ with vertex set
\[
\mathcal{V}(F_1') = \mathcal{V}(P) \setminus \mathcal{V}(M_1) = \mathcal{V}(F_{\mathrm{base}}) \setminus \mathcal{V}(E_1),
\]
so $\dim F_1' \in \{0, 1, 2\}$.
\begin{itemize}
    \item If $\dim F_1' \in \{0, 1\}$, then $H := M_1$ directly satisfies $\dim F_{\min}(n_H) \in \{0, 1\}$.
    \item Suppose instead that $\dim F_1' = 2$, so that $R := F_1' \subset \partial F_{\mathrm{base}}$ is a $2$-dimensional ridge of $F_{\mathrm{base}}$. Pick any $x_+ \in \mathcal{V}(E_1) \subset \mathcal{V}(F_{\mathrm{base}})$ and $x_- \in \mathcal{V}(R) \subset \mathcal{V}(F_{\mathrm{base}})$. Since $x_+ \in M_1 = F_{\max}(n_{M_1})$ and $x_- \in F_1' = F_{\min}(n_{M_1})$, the difference vector $x_+ - x_- \in W = \operatorname{span}(F_{\mathrm{base}} - F_{\mathrm{base}})$ satisfies $\langle n_{M_1}, x_+ - x_-\rangle = c_{M_1} - (c_{M_1} - 1) = 1 \neq 0$, which proves that the restriction $n_{M_1}|_W \in W^*$ is non-zero and hence has a $2$-dimensional kernel $\ker(n_{M_1}|_W) \subset W$. Because $n_{M_1}$ is constant equal to $c_{M_1}$ on $F' \subset M_1$ and constant equal to $c_{M_1} - 1$ on $R = F_1' \subset F_{\mathrm{base}}$, the functional $n_{M_1}|_W$ vanishes on both $2$-dimensional subspaces $U' = \operatorname{span}(F' - F') \subset W$ and $\operatorname{span}(R - R) \subset W$. By equality of dimensions, $\operatorname{span}(R - R) = U' = \ker(n_{M_1}|_W)$, so the outer normal $\nu_R \in W^*$ of the ridge $R$ in $F_{\mathrm{base}}$ satisfies $\bar{\nu}_R = \nu_R|_{U'} = 0$. By Lemma~\ref{lem:dim2-general-sign}(i), the neighboring facet $H := H_R$ across $R$ satisfies $H_R \cap F' = F'$ and $\mathcal{V}(H_R) = \mathcal{V}(R) \sqcup \mathcal{V}(F')$. By Theorem~\ref{thm:2level-4d} applied to $H = H_R$, its opposite supporting face $F_{\min}(n_{H_R})$ has vertex set $\mathcal{V}(F_{\mathrm{base}}) \setminus \mathcal{V}(R)$. Since $|\mathcal{V}(F_{\mathrm{base}})| \in \{4, 5\}$ and $|\mathcal{V}(R)| \in \{3, 4\}$, we have
    \[
    \bigl|\mathcal{V}\bigl(F_{\min}(n_{H_R})\bigr)\bigr| = |\mathcal{V}(F_{\mathrm{base}})| - |\mathcal{V}(R)| \le 5 - 3 = 2,
    \]
    forcing $\dim F_{\min}(n_{H_R}) \in \{0, 1\}$.
\end{itemize}
In either case, Corollary~\ref{cor:apex-case-4d} (when $\dim F_{\min}(n_H) = 0$) or Theorem~\ref{thm:dim1-branch-4d} (when $\dim F_{\min}(n_H) = 1$) applies to the facet $H$.
\end{proof}

Combining Corollary~\ref{cor:3faces-general} with Lemmas~\ref{lem:dim2-oct-par}, \ref{lem:dim2-prism}, and~\ref{lem:dim2-pyr-tet} yields the complete classification of the $\dim F' = 2$ branch in $\R^4$:

\begin{theorem}[Complete Classification of the $\dim F' = 2$ Branch in $\R^4$]
\label{thm:dim2-branch-4d}
Let $P \subset \R^4$ be a full-dimensional convex polytope attaining equality in Winter's inequality~\eqref{eq:winter-main}, and suppose $P$ possesses a facet $F_{\mathrm{base}}$ whose opposite supporting face $F' := F_{\min}(n_{F_{\mathrm{base}}})$ has dimension $\dim F' = 2$. Then $F_{\mathrm{base}}$ cannot be an octahedron, and $P$ is affinely equivalent to one of the following $4$-dimensional faces of Hanner polytopes:
\begin{enumerate}[label=(\roman*)]
    \item $\Delta_2 \times [-1, 1]^2$ ($|\mathcal{V}(P)| = 12$, when $F_{\mathrm{base}}$ is a parallelepiped);
    \item $\Delta_2 \times \Delta_2$ ($|\mathcal{V}(P)| = 9$, when $F_{\mathrm{base}}$ is a triangular prism and $F'$ is a triangle); or
    \item a $4$-polytope already classified in Corollary~\ref{cor:apex-case-4d} ($\dim F_{\min}(n_H) = 0$) or Theorem~\ref{thm:dim1-branch-4d} ($\dim F_{\min}(n_H) = 1$) for another facet $H$ of $P$ (namely, $\operatorname{Pyr}(\mathcal{C}^2) \times [-1, 1]$, $\Delta_3 \times [-1, 1]$, or a $4$-dimensional pyramid $\operatorname{Pyr}(K_3)$).
\end{enumerate}
\end{theorem}

\begin{proof}
By Corollary~\ref{cor:3faces-general}, $F_{\mathrm{base}}$ belongs to one of the five $3$-dimensional Hanner face types. Lemma~\ref{lem:dim2-oct-par}(i) excludes the octahedron, Lemma~\ref{lem:dim2-oct-par}(ii) yields~(i) when $F_{\mathrm{base}}$ is a parallelepiped, Lemma~\ref{lem:dim2-prism} yields~(ii) or~(iii) when $F_{\mathrm{base}}$ is a triangular prism, and Lemma~\ref{lem:dim2-pyr-tet} reduces the pyramid-over-parallelogram and tetrahedral base cases directly to~(iii).
\end{proof}

Finally, we analyze the remaining regime where $\dim F_{\min}(n_H) = 3$ for \emph{every} facet $H$ of $P$. In this regime, every facet $F$ of $P$ is paired with a unique parallel opposite facet $F' := F_{\min}(n_F)$ having outer normal $n_{F'} = -n_F$, common $3$-dimensional direction subspace $W_F := n_F^\perp = \operatorname{span}(F - F) = \operatorname{span}(F' - F')$, and disjoint vertex partition $\mathcal{V}(P) = \mathcal{V}(F) \sqcup \mathcal{V}(F')$.

\begin{lemma}[Central Symmetry of Equality Polytopes with $\dim F_{\min}(n_H) \equiv 3$ in $\R^4$]
\label{lem:dim3-antipodal-reduction}
Let $P \subset \R^4$ be a full-dimensional convex polytope attaining equality in Winter's inequality~\eqref{eq:winter-main}, and suppose that $\dim F_{\min}(n_H) = 3$ for every facet $H$ of $P$. Then $P$ is centrally symmetric up to translation (that is, $P - c_0 = -(P - c_0)$ for some point $c_0 \in \operatorname{int}(P)$), and consequently $P$ is affinely equivalent to one of the four $4$-dimensional Hanner polytopes $\mathcal{C}^4$, $\mathcal{O}^4$, $\mathcal{O}^3 \times [-1, 1]$, or $\mathcal{C}^3 \oplus [-1, 1]$ of Theorem~\ref{thm:dim4-cs-classification}.
\end{lemma}

\begin{proof}
Let $(F, F')$ be any pair of parallel opposite facets of $P$ ($F' = F_{\min}(n_F)$, $n_{F'} = -n_F$), with common $3$-dimensional direction subspace $W := n_F^\perp$. For any $2$-dimensional ridge $R \subset \partial F$ with outer normal $\nu_R \in W^* \setminus \{0\}$ inside $W$ and neighboring facet $H_R \neq F$, we have $n_{H_R}|_W = \lambda_R \nu_R$ ($\lambda_R > 0$), and $R' := H_R \cap F' \subset \partial F'$ is the non-empty proper face of $F'$ ($\dim R' \le 2 < 3 = \dim F'$) on which $\nu_R$ attains its maximum over $F'$, with $\mathcal{V}(H_R) = \mathcal{V}(R) \sqcup \mathcal{V}(R')$. By hypothesis, the opposite supporting face $(H_R)' := F_{\min}(n_{H_R})$ is also a $3$-dimensional facet of $P$. Since $\mathcal{V}(P) = \mathcal{V}(F) \sqcup \mathcal{V}(F') = \mathcal{V}(H_R) \sqcup \mathcal{V}((H_R)')$ by Theorem~\ref{thm:2level-4d}, and since $\mathcal{V}(R) \subsetneq \mathcal{V}(F)$ and $\mathcal{V}(R') \subsetneq \mathcal{V}(F')$, the intersections $R_{\mathrm{opp}} := (H_R)' \cap F$ and $R'_{\mathrm{opp}} := (H_R)' \cap F'$ are the non-empty proper faces of $F$ and $F'$ on which $n_{H_R}$ attains its minimum $c_{H_R} - 1$ (equivalently, on which $-\nu_R$ attains its maximum over $F$ and $F'$), and they partition the vertex sets of $F$ and $F'$:
\begin{equation}
\label{eq:dim3-double-partition}
\mathcal{V}(F) = \mathcal{V}(R) \sqcup \mathcal{V}(R_{\mathrm{opp}})
\qquad \text{and} \qquad
\mathcal{V}(F') = \mathcal{V}(R') \sqcup \mathcal{V}(R'_{\mathrm{opp}}).
\end{equation}
In particular, if $F'$ possesses a ridge $T \subset \partial F'$ such that $\mathcal{V}(F') \setminus \mathcal{V}(T) = \{v_*\}$ is a singleton, applying~\eqref{eq:dim3-double-partition} to the neighboring facet $M_T \neq F'$ across $T$ shows that the opposite facet $K := (M_T)' = F_{\min}(n_{M_T})$ satisfies $\mathcal{V}(K \cap F') = \mathcal{V}(F') \setminus \mathcal{V}(T) = \{v_*\}$; since $\dim K = 3$ ($|\mathcal{V}(K)| \ge 4$), the proper face $R_* := K \cap F$ of the $3$-polytope $F$ has $|\mathcal{V}(R_*)| = |\mathcal{V}(K)| - 1 \ge 3$ vertices (and hence $\dim R_* = 2$, as $0$- and $1$-dimensional faces have at most $2$ vertices). Thus $R_* \subset \partial F$ is a $2$-dimensional ridge of $F$ whose neighboring facet $H_{R_*} = K = \conv(R_* \cup \{v_*\})$ is of apex type (Type~$\mathrm{P1}$ or~$\mathrm{T1}$, $\dim(H_{R_*} \cap F') = 0$).

We now analyze the possible types of facets of $P$ from Corollary~\ref{cor:3faces-general}:

\textbf{Step 1: Neither parallelepiped, octahedral, nor triangular-prism facets can have an apex-type ridge.}
Let $F$ be a facet of $P$ with $\dim F' = 3$:
\begin{itemize}
    \item If $F$ is a parallelepiped, Proposition~\ref{prop:apex-ridge-sum-obstruction}(i) ($\dim F' = 3 \ge 2$) rules out Type~$\mathrm{P1}$ ridges on $F$.
    \item If $F$ is an octahedron, Proposition~\ref{prop:apex-ridge-sum-obstruction}(ii) ($\dim F' = 3 \ge 1$) rules out Type~$\mathrm{T1}$ ridges on $F$.
   \item Suppose $F = T_0 + [-g_1, g_1]$ is a triangular prism with $T_0 = \conv\{x_1, x_2, x_3\}$ and base plane $U_0 = \operatorname{span}(T_0 - T_0)$. Proposition~\ref{prop:apex-ridge-sum-obstruction}(i) rules out Type~$\mathrm{T1}$ on its two triangular bases $R_\pm = T_0 \pm g_1$. Moreover, suppose for contradiction that a lateral parallelogram ridge $Q_{ij} = [x_i, x_j] + [-g_1, g_1]$ were of Type~$\mathrm{P1}$, so $H_{Q_{ij}} = \conv(Q_{ij} \cup \{a\})$ with $H_{Q_{ij}} \cap F' = \{a\}$ for a single vertex $a \in \mathcal{V}(F')$. By the exact same deterministic active-tuple evaluation ($u_3 = a$) at level $k = 2$ as in the proof of Lemma~\ref{lem:dim2-prism} (Case~2), the two flags on $(Q_{ij}, H_{Q_{ij}})$ with $F_1 = [x_i + g_1, x_j + g_1]$ and $F_1' = [x_i - g_1, x_j - g_1]$ produce functionals $t^{(1)}, t^{(2)} \in \partial Q$ such that $t^{(1)} \equiv c^{(1)}$ on $\mathcal{V}(R_+)$ and $t^{(1)} \equiv c^{(1)} - 1$ on $\mathcal{V}(R_-) \cup \{a\}$, while $t^{(2)} \equiv c^{(2)}$ on $\mathcal{V}(R_-)$ and $t^{(2)} \equiv c^{(2)} - 1$ on $\mathcal{V}(R_+) \cup \{a\}$. Thus $\Sigma_{12} := t^{(1)} + t^{(2)}$ is constant on $\mathcal{V}(F)$, so $\Sigma_{12}|_W \equiv 0$. For every $b \in F'$, we have $b - a \in W$ and $\langle t^{(r)}, b - a\rangle \ge 0$ ($r = 1, 2$) since $a \in F_{\min}(t^{(1)}) \cap F_{\min}(t^{(2)})$; hence $0 = \langle \Sigma_{12}, b - a\rangle$ forces $\langle t^{(1)}, b - a\rangle = 0$. Since $\ker(t^{(1)}|_W) = U_0$, this implies $F' \subseteq a + U_0$ and $\dim F' \le \dim U_0 = 2$, contradicting $\dim F' = 3$.
\end{itemize}
By the singleton co-vertex duality above, it follows that if $F$ is a parallelepiped, an octahedron, or a triangular prism, then $F'$ cannot possess any ridge $T \subset \partial F'$ with $|\mathcal{V}(F') \setminus \mathcal{V}(T)| = 1$; in particular, $F'$ cannot be a tetrahedron ($4 - 3 = 1$) or a pyramid over a parallelogram ($5 - 4 = 1$ for its base ridge).

\textbf{Step 2: If $P$ possesses a parallelepiped facet $F$, then $P \cong_{\mathrm{aff}} \mathcal{C}^4$.}
Suppose $F = c_0 + \sum_{j=1}^3 [-g_j, g_j]$ is a parallelepiped ($8$ vertices), with opposite ridge pairs $R_{j, \pm}$ of outer normals $\pm \nu_j \in W^*$ ($\langle \nu_j, g_k\rangle = \delta_{jk}$). By Step~1, $\dim R'_{j, \pm} \in \{1, 2\}$ (Type~$\mathrm{P2}$ or~$\mathrm{P3}$), so $|\mathcal{V}(R'_{j, \pm})| \in \{2, 4\}$, and $F'$ has $|\mathcal{V}(F')| \in \{6, 8\}$. If $|\mathcal{V}(F')| = 6$, then for each $j \in \{1, 2, 3\}$,~\eqref{eq:dim3-double-partition} gives $|\mathcal{V}(R'_{j, +})| + |\mathcal{V}(R'_{j, -})| = 6$, so one of $R'_{j, +}, R'_{j, -}$ has $4$ vertices (a parallelogram $2$-face of $F'$) and the other has $2$ vertices; thus $F'$ would possess three parallelogram $2$-faces whose outer normals in $W^*$ are $\pm \nu_1, \pm \nu_2, \pm \nu_3$, which is impossible since a $6$-vertex Hanner $3$-polytope is either an octahedron (no parallelogram faces) or a triangular prism (whose three parallelogram faces have coplanar outer normals, whereas $\nu_1, \nu_2, \nu_3$ are linearly independent).

Hence $|\mathcal{V}(F')| = 8$ and $|\mathcal{V}(R'_{j, \pm})| = 4$ for all $j = 1, 2, 3$ (Type~$\mathrm{P3}$). For each $j \in \{1, 2, 3\}$, the neighboring facet $H_{R_{j, +}} = \conv(R_{j, +} \cup R'_{j, +})$ has $4 + 4 = 8$ vertices and is therefore a $3$-dimensional parallelepiped (Corollary~\ref{cor:3faces-general}) in which $R_{j, +}$ and $R'_{j, +}$ are disjoint opposite parallelogram $2$-faces. Consequently, $R'_{j, +}$ is a translate of $R_{j, +}$ and shares its two edge generators $[-g_k, g_k]$ ($k \neq j$) in both direction and length. Varying $j \in \{1, 2, 3\}$ fixes all three edge generators of the parallelepiped $F'$ equal to $[-g_1, g_1], [-g_2, g_2], [-g_3, g_3]$, so $F' = c' + \sum_{j=1}^3 [-g_j, g_j]$ is a translate of $F$, and $P = \conv(F \cup F') = [c', c_0] + \sum_{j=1}^3 [-g_j, g_j]$ is a $4$-parallelepiped (centrally symmetric about $\frac{1}{2}(c_0 + c')$, $P \cong_{\mathrm{aff}} \mathcal{C}^4$).

\textbf{Step 3: If $P$ has no parallelepiped facets and possesses a $6$-vertex facet $F$, then $P \cong_{\mathrm{aff}} \mathcal{O}^3 \times [-1, 1]$.}
By Step~1 and the absence of $8$-vertex facets, every $6$-vertex facet $F$ has $|\mathcal{V}(F')| = 6$ ($|\mathcal{V}(P)| = 12$).

\emph{(a) Existence of an octahedral facet.} Suppose first that $F = T_0 + [-g_1, g_1]$ is a triangular prism ($T_0 = \conv\{x_1, x_2, x_3\}$) with triangular bases $R_\pm = T_0 \pm g_1$ (outer normals $\pm \nu_1$) and lateral parallelogram ridges $Q_{ij} = [x_i, x_j] + [-g_1, g_1]$ (outer normals $\nu_{Q_{ij}}$). By Step~1, $|\mathcal{V}(R'_\pm)| \in \{2, 3\}$; since $|\mathcal{V}(R'_+)| + |\mathcal{V}(R'_-)| = |\mathcal{V}(F')| = 6$ by~\eqref{eq:dim3-double-partition}, we have $|\mathcal{V}(R'_+)| = |\mathcal{V}(R'_-)| = 3$ ($\dim R'_\pm = 2$). For each lateral parallelogram $Q_{ij}$, since $P$ has no $8$-vertex facets, $H_{Q_{ij}}$ cannot be of Type~$\mathrm{P3}$, so Step~1 forces $\dim Q'_{ij} = 1$ (Type~$\mathrm{P2}$, $|\mathcal{V}(Q'_{ij})| = 2$). By~\eqref{eq:dim3-double-partition}, the opposite face $Q'_{ij,\mathrm{opp}} = (H_{Q_{ij}})' \cap F'$ exposed by $-\nu_{Q_{ij}}$ in $F'$ has $|\mathcal{V}(F')| - |\mathcal{V}(Q'_{ij})| = 6 - 2 = 4$ vertices and is therefore a parallelogram $2$-face of $F'$. Thus $F'$ is a triangular prism whose three parallelogram lateral faces $Q'_{ij,\mathrm{opp}}$ have outer normals $-\nu_{Q_{12}}, -\nu_{Q_{23}}, -\nu_{Q_{31}}$ (opposite to those of $F$). Consequently, in the base plane $U_0$, the triangular base $R'_+$ of $F'$ has edge outer normals opposite to those of $R_+$, so $R'_+$ cannot be a positive translate of $R_+$ (ruling out Type~$\mathrm{T3a}$) and hence $H_{R_+} = \conv(R_+ \cup R'_+)$ is an octahedron (Type~$\mathrm{T3b}$).

\emph{(b) Antagonistic ridge pairing on an octahedral facet.} We may therefore choose an octahedral facet $F_{\mathrm{oct}} = c_{\mathrm{oct}} + \conv\{\pm g_1, \pm g_2, \pm g_3\}$ of $P$, with vertices $x_{\pm i} := c_{\mathrm{oct}} \pm g_i$ ($i = 1, 2, 3$), dual basis $\omega_1, \omega_2, \omega_3 \in W^*$ ($\langle \omega_i, g_j\rangle = \delta_{ij}$), and eight ridges $R_\varepsilon = \conv\{x_{\varepsilon_1 1}, x_{\varepsilon_2 2}, x_{\varepsilon_3 3}\}$ ($\varepsilon \in \{\pm 1\}^3$). For each $\varepsilon \in \{\pm 1\}^3$, the complementary vertex set in $F_{\mathrm{oct}}$ is $\mathcal{V}(F_{\mathrm{oct}}) \setminus \mathcal{V}(R_\varepsilon) = \{x_{-\varepsilon_1 1}, x_{-\varepsilon_2 2}, x_{-\varepsilon_3 3}\} = \mathcal{V}(R_{-\varepsilon})$. By~\eqref{eq:dim3-double-partition}, the opposite facet $(H_{R_\varepsilon})' = F_{\min}(n_{H_{R_\varepsilon}})$ intersects $F_{\mathrm{oct}}$ in $R_{-\varepsilon}$; since $F_{\mathrm{oct}}$ and $H_{R_{-\varepsilon}}$ are the unique two facets of $P$ containing the ridge $R_{-\varepsilon}$, this forces $(H_{R_\varepsilon})' = H_{R_{-\varepsilon}}$, $n_{H_{R_{-\varepsilon}}} = -n_{H_{R_\varepsilon}}$, and $R'_{\varepsilon,\mathrm{opp}} = R'_{-\varepsilon}$. By Step~1, $|\mathcal{V}(R'_\varepsilon)|, |\mathcal{V}(R'_{-\varepsilon})| \in \{2, 3\}$, and $|\mathcal{V}(R'_\varepsilon)| + |\mathcal{V}(R'_{-\varepsilon})| = |\mathcal{V}(F'_{\mathrm{oct}})| = 6$ forces $|\mathcal{V}(R'_\varepsilon)| = 3$ for all $\varepsilon \in \{\pm 1\}^3$. Because $n_{H_{R_\varepsilon}}$ equals $c_\varepsilon$ on $R_\varepsilon \cup R'_\varepsilon$ and $c_\varepsilon - 1$ on $R_{-\varepsilon} \cup R'_{-\varepsilon}$, evaluating on $x_{\varepsilon_i i} - x_{-\varepsilon_i i} = 2\varepsilon_i g_i$ gives $\langle n_{H_{R_\varepsilon}}, g_i\rangle = \frac{1}{2}\varepsilon_i$ ($i = 1, 2, 3$), so its restriction to $W$ is $\varphi_\varepsilon := n_{H_{R_\varepsilon}}|_W = \frac{1}{2}(\varepsilon_1\omega_1 + \varepsilon_2\omega_2 + \varepsilon_3\omega_3)$, and for every $y \in \mathcal{V}(F'_{\mathrm{oct}})$ the indicator $I_\varepsilon(y) := \langle n_{H_{R_\varepsilon}}, y\rangle - (c_\varepsilon - 1) \in \{0, 1\}$ equals~$1$ if $y \in \mathcal{V}(R'_\varepsilon)$ and~$0$ if $y \in \mathcal{V}(R'_{-\varepsilon})$.

\emph{(c) Positive-parity indicator profiles of weight~$2$.} Consider the four positive-parity sign triples $\mathcal{E}_+ := \{(+,+,+), (+,-,-), (-,+,-), (-,-,+)\}$. Since $\sum_{\varepsilon \in \mathcal{E}_+} \varphi_\varepsilon = 0$ identically on $W$, the sum $\sum_{\varepsilon \in \mathcal{E}_+} I_\varepsilon(y)$ is constant across all $y \in \mathcal{V}(F'_{\mathrm{oct}})$; averaging over the $6$ vertices of $F'_{\mathrm{oct}}$ (where $\sum_{y \in \mathcal{V}(F'_{\mathrm{oct}})} I_\varepsilon(y) = |\mathcal{V}(R'_\varepsilon)| = 3$ for each $\varepsilon$) shows that $\sum_{\varepsilon \in \mathcal{E}_+} I_\varepsilon(y) = \frac{4 \times 3}{6} = 2$ for every $y \in \mathcal{V}(F'_{\mathrm{oct}})$. Moreover, any three functionals in $\{\varphi_\varepsilon : \varepsilon \in \mathcal{E}_+\}$ are linearly independent in $W^*$ (having determinant $\pm \frac{1}{2}$ in the basis $\{\omega_1, \omega_2, \omega_3\}$), so $\operatorname{span}\{\varphi_\varepsilon : \varepsilon \in \mathcal{E}_+\} = W^*$. Since $I_\varepsilon(y) - I_\varepsilon(y') = \langle \varphi_\varepsilon, y - y'\rangle$ with $y - y' \in W$, distinct vertices $y \neq y'$ in $\mathcal{V}(F'_{\mathrm{oct}})$ cannot share the same indicator profile $(I_\varepsilon(y))_{\varepsilon \in \mathcal{E}_+} \in \{0, 1\}^4$. Because there are exactly $\binom{4}{2} = 6$ profiles in $\{0, 1\}^4$ of weight~$2$, the $6$ vertices of $F'_{\mathrm{oct}}$ realize all $6$ weight-$2$ profiles, in one-to-one correspondence with the $6$ vertices $x_{\pm i}$ of $F_{\mathrm{oct}}$ (whose indicators $I_\varepsilon(x_{\pm i}) := \langle n_{H_{R_\varepsilon}}, x_{\pm i}\rangle - (c_\varepsilon - 1) \in \{0, 1\}$ realize the exact same $6$ weight-$2$ profiles).

\emph{(d) Common translation vector.} Note that this profile bijection does not assume a priori whether each $6$-vertex facet $H_{R_\varepsilon}$ is of Type~$\mathrm{T3a}$ or~$\mathrm{T3b}$; rather, labeling $y_{\pm i} \in \mathcal{V}(F'_{\mathrm{oct}})$ to match the profile of $x_{\pm i} \in \mathcal{V}(F_{\mathrm{oct}})$ ($I_\varepsilon(y_{\pm i}) = I_\varepsilon(x_{\pm i})$ for all $\varepsilon \in \mathcal{E}_+$), we obtain for all $(s, i), (s', j) \in \{\pm\} \times \{1, 2, 3\}$ and all $\varepsilon \in \mathcal{E}_+$:
\[
\bigl\langle \varphi_\varepsilon,\, (y_{s i} - y_{s' j}) - (x_{s i} - x_{s' j})\bigr\rangle = \bigl(I_\varepsilon(y_{s i}) - I_\varepsilon(y_{s' j})\bigr) - \bigl(I_\varepsilon(x_{s i}) - I_\varepsilon(x_{s' j})\bigr) = 0.
\]
Since $(y_{s i} - y_{s' j}) - (x_{s i} - x_{s' j}) \in W$ and $\{\varphi_\varepsilon : \varepsilon \in \mathcal{E}_+\}$ spans $W^*$, the vector $(y_{s i} - y_{s' j}) - (x_{s i} - x_{s' j})$ vanishes identically, which proves simultaneously that $y_{s i} - x_{s i} = y_{s' j} - x_{s' j} =: v_0$ is a single common translation vector independent of $(s, i)$ and that $R'_\varepsilon = R_\varepsilon + v_0$ (so every $H_{R_\varepsilon} = R_\varepsilon + [0, v_0]$ is a triangular prism of Type~$\mathrm{T3a}$). Thus $F'_{\mathrm{oct}} = F_{\mathrm{oct}} + v_0$, and $P = \conv(F_{\mathrm{oct}} \cup F'_{\mathrm{oct}}) = F_{\mathrm{oct}} + [0, v_0]$ is centrally symmetric about $c_{\mathrm{oct}} + \frac{1}{2}v_0$ ($P \cong_{\mathrm{aff}} \mathcal{O}^3 \times [-1, 1]$).

\textbf{Step 4: If all facets of $P$ have $4$ or $5$ vertices, then $P \cong_{\mathrm{aff}} \mathcal{C}^3 \oplus [-1, 1]$ or $P \cong_{\mathrm{aff}} \mathcal{O}^4$.}
Now assume every facet of $P$ has $4$ or $5$ vertices:
\begin{itemize}
    \item \emph{Exclusion of mixed $(5, 4)$ pairs:} Suppose a $5$-vertex pyramid facet $F = \conv(B \cup \{a\})$ (with parallelogram base $B = \conv\{x_1, x_2, x_3, x_4\}$ and base plane $U_B := \operatorname{span}(B - B) \subset W$) were opposite to a $4$-vertex tetrahedron $F' = \conv\{v_1, v_2, v_3, v_4\}$ ($|\mathcal{V}(P)| = 9$). Since no facet of $P$ has $6$ or $8$ vertices, $H_B$ cannot be of Type~$\mathrm{P2}$ or~$\mathrm{P3}$, so $H_B = \conv(B \cup \{v_1\})$ is of Type~$\mathrm{P1}$ ($5$ vertices). By~\eqref{eq:dim3-double-partition}, $(H_B)'$ has vertex set $\{a\} \sqcup \{v_2, v_3, v_4\}$, so $T_1 := (H_B)' \cap F' = \conv\{v_2, v_3, v_4\}$ is the facet of $F'$ exposed by $-\nu_B$; hence $\operatorname{span}(T_1 - T_1) = \ker \nu_B = U_B$. In the tetrahedron $F'$, the other three triangular ridges $T_2, T_3, T_4$ intersect $T_1$ in the three edges of the triangle $T_1 \subset v_2 + U_B$, so their outer normals restricted to $U_B$ span three distinct lines in $U_B^*$. By the singleton co-vertex duality applied to the three distinct ridges $T_2, T_3, T_4 \subset \partial F'$ (whose neighboring facets $M_{T_2}, M_{T_3}, M_{T_4}$ and their opposites $(M_{T_s})'$ are pairwise distinct), each $(M_{T_s})'$ ($s = 2, 3, 4$) is the neighboring facet $H_{R_s}$ of a distinct lateral ridge $R_s \subset \partial F$ ($R_s \neq B$) whose outer normal $-\nu_{R_s}$ exposes $T_s$ in $F'$; this is impossible because the four lateral ridges $L_{ij}$ of the pyramid $F$ intersect $B$ in the two pairs of parallel edges of the parallelogram $B$, so their outer normals restricted to $U_B$ lie in only \emph{two} lines of $U_B^*$.

    \item \emph{Case $(5, 5)$ ($|\mathcal{V}(P)| = 10$, all facets are pyramids over parallelograms):} If $P$ possesses a $5$-vertex facet $F$, the exclusion of $(5, 4)$ pairs forces $|\mathcal{V}(F')| = 5$ and $|\mathcal{V}(P)| = 10$; since $|\mathcal{V}(H)| + |\mathcal{V}(H')| = 10$ and $|\mathcal{V}(H)|, |\mathcal{V}(H')| \le 5$ for every facet $H$ of $P$, \emph{every} facet of $P$ has exactly $5$ vertices. Fix $F = \conv(B \cup \{a\})$ ($B = \conv\{x_1, x_2, x_3, x_4\}$) and its opposite $5$-vertex facet $F'$. Since $|\mathcal{V}(H_B)| = 5$, $H_B = \conv(B \cup \{a'\})$ (Type~$\mathrm{P1}$) for a single vertex $a' \in \mathcal{V}(F')$, and by~\eqref{eq:dim3-double-partition} the opposite $5$-vertex facet $(H_B)'$ satisfies $(H_B)' = \conv(B' \cup \{a\})$, where $B' := \conv(\mathcal{V}(F') \setminus \{a'\})$ is the $4$-vertex parallelogram base of $F' = \conv(B' \cup \{a'\})$ with $\operatorname{span}(B' - B') = U_B$. For each lateral ridge $L_{ij} = \conv\{x_i, x_j, a\}$ of $F$, since $|\mathcal{V}(H_{L_{ij}})| = 5$ and $|\mathcal{V}(L_{ij})| = 3$, we have $|\mathcal{V}(H_{L_{ij}} \cap F')| = 5 - 3 = 2$ (Type~$\mathrm{T2}$), so $H_{L_{ij}}$ exposes the edge of $B'$ with outer normal $\nu_{L_{ij}}|_{U_B}$, while $(H_{L_{ij}})'$ exposes the opposite edge of $B'$ and $a'$. Labeling $\mathcal{V}(B') = \{y_1, y_2, y_3, y_4\}$ so that the edge of $B'$ exposed by $\nu_{L_{12}}|_{U_B}$ is $[y_3, y_4]$ and the edge exposed by $\nu_{L_{23}}|_{U_B}$ is $[y_4, y_1]$, we have
    \[
    \mathcal{V}(H_{L_{12}}) = \{x_1, x_2, a, y_3, y_4\}, \qquad \mathcal{V}((H_{L_{12}})') = \{x_3, x_4, a', y_1, y_2\},
    \]
    \[
    \mathcal{V}(H_{L_{23}}) = \{x_2, x_3, a, y_4, y_1\}, \qquad \mathcal{V}((H_{L_{23}})') = \{x_4, x_1, a', y_2, y_3\}.
    \]
    Since $B \cap L_{12} \cap L_{23} = \{x_2\}$ in $F$, the four supporting hyperplanes $\aff(F)$, $\aff(H_B)$, $\aff(H_{L_{12}})$, and $\aff(H_{L_{23}})$ in $\R^4$ intersect in the single point $\{x_2\}$, so their outer normals $\{n_F, n_{H_B}, n_{H_{L_{12}}}, n_{H_{L_{23}}}\}$ form a basis of $(\R^4)^*$. For each of these four functionals, one vertex of each pair $\{x_r, y_r\}$ ($r = 1, 2, 3, 4$) and $\{a, a'\}$ lies in the maximum facet $H$ (value $c_H$) and the other lies in the minimum facet $H'$ (value $c_H - 1$). Hence all five midpoints $\frac{1}{2}(x_r + y_r)$ and $\frac{1}{2}(a + a')$ have the same inner product $c_H - \frac{1}{2}$ with every basis functional, proving that $\frac{1}{2}(x_1 + y_1) = \dots = \frac{1}{2}(x_4 + y_4) = \frac{1}{2}(a + a') =: c_0$. Thus $P - c_0 = -(P - c_0)$, and Theorem~\ref{thm:dim4-cs-classification}(iv) yields $P \cong_{\mathrm{aff}} \mathcal{C}^3 \oplus [-1, 1]$.

    \item \emph{Case $(4, 4)$ ($|\mathcal{V}(P)| = 8$, all facets are tetrahedra):} Fix a tetrahedral facet $F = \conv\{x_1, x_2, x_3, x_4\}$ and its opposite tetrahedral facet $F'$. For each ridge $R_j := \conv(\mathcal{V}(F) \setminus \{x_j\})$ ($j = 1, 2, 3, 4$), the $4$-vertex neighboring facet $H_{R_j}$ is of Type~$\mathrm{T1}$, so $H_{R_j} = \conv(R_j \cup \{y_j\})$ for a vertex $y_j \in \mathcal{V}(F')$, and $(H_{R_j})' = \conv(\{x_j\} \cup (\mathcal{V}(F') \setminus \{y_j\}))$. If $y_i = y_j$ for some $i \neq j$, then $(H_{R_i})'$ and $(H_{R_j})'$ would both contain the $2$-dimensional ridge $T' := \conv(\mathcal{V}(F') \setminus \{y_i\}) \subset \partial F'$ of $F'$; since $F'$ and a unique neighboring facet share $T'$ in $P$, this would force $(H_{R_i})' = (H_{R_j})'$ and hence $H_{R_i} = H_{R_j}$, contradicting $H_{R_i} \cap F = R_i \neq R_j = H_{R_j} \cap F$. Thus $y_1, y_2, y_3, y_4$ are the four distinct vertices of $F'$. Since $F \cap H_{R_2} \cap H_{R_3} \cap H_{R_4} = \{x_1\}$, the four normals $\{n_F, n_{H_{R_2}}, n_{H_{R_3}}, n_{H_{R_4}}\}$ form a basis of $(\R^4)^*$, and each attains its maximum on one vertex of $\{x_r, y_r\}$ and its minimum on the other for every $r \in \{1, 2, 3, 4\}$. Hence all four midpoints $\frac{1}{2}(x_r + y_r)$ coincide at a common center $c_0$, so $P - c_0 = -(P - c_0)$ and Theorem~\ref{thm:dim4-cs-classification}(ii) yields $P \cong_{\mathrm{aff}} \mathcal{O}^4$. \qedhere
\end{itemize}
\end{proof}

Combining Corollary~\ref{cor:apex-case-4d} ($\dim F' = 0$), Theorem~\ref{thm:dim1-branch-4d} ($\dim F' = 1$), Theorem~\ref{thm:dim2-branch-4d} ($\dim F' = 2$), and Lemma~\ref{lem:dim3-antipodal-reduction} ($\dim F_{\min}(n_H) \equiv 3$) completes the unconditional classification of all convex polytopes in $\R^4$ attaining equality in Winter's inequality~\eqref{eq:winter-main}:

\begin{theorem}[Complete Classification of Equality Polytopes in $\R^4$]
\label{thm:dim4-general-classification}
Let $P \subset \R^4$ be a full-dimensional convex polytope. Then $P$ attains equality in Winter's inequality~\eqref{eq:winter-main} ($\mathcal{W}(P) = 1$) if and only if $P$ is affinely equivalent to a $4$-dimensional face of a Hanner polytope, namely to one of the following $13$ affine polytope types:
\begin{enumerate}[label=(\roman*)]
    \item \emph{The $5$ four-dimensional pyramids $\operatorname{Pyr}(K_3)$ over the $3$-dimensional Hanner face types ($\min_F \dim F_{\min}(n_F) = 0$):} $\Delta_4 = \operatorname{Pyr}(\Delta_3)$ ($5$ vertices), $\operatorname{Pyr}(\operatorname{Pyr}(\mathcal{C}^2))$ ($6$ vertices), $\operatorname{Pyr}(\Delta_2 \times [-1, 1])$ ($7$ vertices), $\operatorname{Pyr}(\mathcal{O}^3)$ ($7$ vertices), and $\operatorname{Pyr}(\mathcal{C}^3)$ ($9$ vertices);
    \item \emph{The $4$ non-symmetric Cartesian products ($\min_F \dim F_{\min}(n_F) \in \{1, 2\}$):} $\Delta_3 \times [-1, 1]$ ($8$ vertices), $\operatorname{Pyr}(\mathcal{C}^2) \times [-1, 1]$ ($10$ vertices), $\Delta_2 \times \Delta_2$ ($9$ vertices), and $\Delta_2 \times \mathcal{C}^2 = \Delta_2 \times [-1, 1]^2$ ($12$ vertices);
    \item \emph{The $4$ centrally symmetric $4$-dimensional Hanner polytopes ($\min_F \dim F_{\min}(n_F) = 3$):} $\mathcal{O}^4$ ($8$ vertices), $\mathcal{C}^3 \oplus [-1, 1]$ ($10$ vertices), $\mathcal{O}^3 \times [-1, 1]$ ($12$ vertices), and $\mathcal{C}^4 = [-1, 1]^4$ ($16$ vertices).
\end{enumerate}
Consequently, by downward induction on dimension via Lemma~\ref{lem:equality-inheritance}, every $4$-dimensional face of any equality polytope in arbitrary dimension $d \ge 4$ belongs to these $13$ affine types.
\end{theorem}

\begin{proof}
If $P \subset \R^4$ attains equality in~\eqref{eq:winter-main}, let $m(P) := \min\{\dim F_{\min}(n_F) : F \text{ a facet of } P\} \in \{0, 1, 2, 3\}$. If $m(P) = 0$, Corollary~\ref{cor:apex-case-4d} yields the $5$ pyramids in~(i). If $m(P) = 1$, Theorem~\ref{thm:dim1-branch-4d} yields $\Delta_3 \times [-1, 1]$ or $\operatorname{Pyr}(\mathcal{C}^2) \times [-1, 1]$ in~(ii) (the other two cases in Theorem~\ref{thm:dim1-branch-4d} having $m(P) = 0$). If $m(P) = 2$, Theorem~\ref{thm:dim2-branch-4d} yields $\Delta_2 \times \Delta_2$ or $\Delta_2 \times \mathcal{C}^2 = \Delta_2 \times [-1, 1]^2$ in~(ii). Finally, if $m(P) = 3$, Lemma~\ref{lem:dim3-antipodal-reduction} shows that $P - c_0$ is centrally symmetric for some $c_0 \in \operatorname{int}(P)$, and Theorem~\ref{thm:dim4-cs-classification} proves that the four Hanner polytopes in~(iii) are the only centrally symmetric equality polytopes in $\R^4$.

Conversely, we prove both by explicit realization and by structural induction on Hanner decomposition trees that the $13$ affine types in~(i)--(iii) coincide with the class of all $4$-dimensional faces of Hanner polytopes, and that all of them attain $\mathcal{W}(P) = 1$. First, each of the $13$ types is explicitly realized as a $4$-dimensional face of a Hanner polytope (with $I := [-1, 1]$ and $\mathcal{C}^k = I^k$):
\begin{itemize}
    \item the $4$ centrally symmetric polytopes in~(iii) are $4$-dimensional Hanner polytopes themselves (the improper faces $F = H$ for $\dim H = 4$);
    \item the $5$ pyramids $\operatorname{Pyr}(K_3)$ in~(i) occur as $4$-dimensional facets of $5$-dimensional Hanner polytopes: $\Delta_4$ as a facet of $\mathcal{O}^5$; $\operatorname{Pyr}(\operatorname{Pyr}(\mathcal{C}^2))$ as the join of a square $2$-face $\mathcal{C}^2 \subset \partial\mathcal{C}^3$ with an edge $I \subset \partial\mathcal{C}^2$ in $\mathcal{C}^3 \oplus \mathcal{C}^2$ (or as a facet of $(\mathcal{C}^3 \oplus I) \oplus I$); both $\operatorname{Pyr}(\Delta_2 \times I)$ and $\operatorname{Pyr}(\mathcal{O}^3)$ as facets of $(\mathcal{O}^3 \times I) \oplus I$, formed by joining an endpoint of the free summand $I$ with a triangular-prism lateral facet $\Delta_2 \times I$ or an octahedral base facet $\mathcal{O}^3 \times \{1\}$ of $\mathcal{O}^3 \times I$, respectively; and $\operatorname{Pyr}(\mathcal{C}^3)$ as a facet of $\mathcal{C}^4 \oplus I$;
    \item the $4$ non-symmetric Cartesian products in~(ii) occur as $4$-dimensional faces of $5$- and $6$-dimensional Hanner polytopes: $\Delta_3 \times I$ as a facet of $\mathcal{O}^4 \times I$; $\operatorname{Pyr}(\mathcal{C}^2) \times I$ as a facet of $(\mathcal{C}^3 \oplus I) \times I$ (since the facets of $\mathcal{C}^3 \oplus I$ are square pyramids $\operatorname{Pyr}(\mathcal{C}^2)$); $\Delta_2 \times \Delta_2$ as a $4$-face of $\mathcal{O}^3 \times \mathcal{O}^3$; and $\Delta_2 \times \mathcal{C}^2 = \Delta_2 \times I^2$ as a facet of $\mathcal{O}^3 \times \mathcal{C}^2 = \mathcal{O}^3 \times I^2$.
\end{itemize}
Second, we verify by induction on the ambient dimension $N \ge 4$ of a Hanner polytope $H \subset \R^N$ that every $4$-dimensional face $F$ of $H$ belongs to these $13$ affine types. In the base case $N = 4$, the only $4$-dimensional face of $H$ is the improper face $F = H$ itself, which is one of the $4$ centrally symmetric $4$-dimensional Hanner polytopes in~(iii). For the inductive step ($N \ge 5$), $F$ is a non-empty proper exposed face of $H$. Recall that if $H = A \times B$, every non-empty face of $H$ is a Cartesian product $F_A \times F_B$ of non-empty (proper or improper) faces of the factors ($\dim(F_A \times F_B) = \dim F_A + \dim F_B$). If instead $H = A \oplus B = \conv((A \times \{0\}) \cup (\{0\} \times B))$ ($0 \in \operatorname{int}(A),\, 0 \in \operatorname{int}(B)$), the improper face $F = H$ has dimension $N \ge 5$, while for any non-zero linear functional $(u, v) \neq (0, 0)$ the support function $h_{A \oplus B}(u, v) = \max\{h_A(u), h_B(v)\} > 0$ shows that every non-empty proper exposed face of $A \oplus B$ falls into one of two regimes:
\begin{itemize}
    \item \emph{unilateral:} a proper exposed face contained entirely in one summand ($F_A \times \{0\}$ when $h_A(u) > h_B(v) \ge 0$, or $\{0\} \times F_B$ when $h_B(v) > h_A(u) \ge 0$), which is a $4$-dimensional proper face of $A$ or $B$ and is therefore covered by the induction hypothesis; or
    \item \emph{a join:} the affine join $F_A * F_B := \conv((F_A \times \{0\}) \cup (\{0\} \times F_B))$ of non-empty proper exposed faces $F_A \subset \partial A$ and $F_B \subset \partial B$ (when $h_A(u) = h_B(v) > 0$), of dimension $\dim(F_A * F_B) = \dim F_A + \dim F_B + 1$.
\end{itemize}
Recall that the $1$-dimensional Hanner face is $I = \Delta_1$, the $2$-dimensional Hanner faces are $\Delta_2$ and $\mathcal{C}^2 = I^2$ (Theorem~\ref{thm:planar-equality}), and the $3$-dimensional Hanner faces are $\Delta_3$, $\operatorname{Pyr}(\mathcal{C}^2)$, $\Delta_2 \times I$, $\mathcal{O}^3$, and $\mathcal{C}^3 = I^3$ (Theorem~\ref{thm:dim3-classification}). Consequently, any $4$-dimensional face $F$ of $H \subset \R^N$ ($N \ge 4$) that does not reduce unilaterally to a single summand is either:
\begin{enumerate}[label=(\alph*)]
    \item the improper face $F = H$ when $N = 4$ (or $F = F_A \times \{v_*\}$ when $\dim F_A = 4$ and $\dim F_B = 0$ in a product $A \times B$), which by the $N = 4$ base case and induction hypothesis belongs to the $13$ types;
    \item a Cartesian product $F_A \times F_B$ with $(\dim F_A, \dim F_B) \in \{(3, 1), (1, 3)\}$, which ranges over $K_3 \times I$ for the $5$ three-dimensional Hanner faces $K_3$ and yields $\Delta_3 \times I$, $\operatorname{Pyr}(\mathcal{C}^2) \times I$, and $(\Delta_2 \times I) \times I = \Delta_2 \times \mathcal{C}^2 = \Delta_2 \times I^2$ in~(ii), together with $\mathcal{O}^3 \times I$ and $\mathcal{C}^3 \times I = \mathcal{C}^4$ in~(iii);
    \item a Cartesian product $F_A \times F_B$ with $(\dim F_A, \dim F_B) = (2, 2)$, which ranges over the three pairings of $\{\Delta_2, \mathcal{C}^2 = I^2\}$ and yields $\Delta_2 \times \Delta_2$ and $\Delta_2 \times \mathcal{C}^2 = \Delta_2 \times I^2$ in~(ii), together with $\mathcal{C}^2 \times \mathcal{C}^2 = \mathcal{C}^4$ in~(iii);
    \item a join $F_A * F_B$ of proper faces with $(\dim F_A, \dim F_B) \in \{(3, 0), (0, 3)\}$, which yields the $5$ pyramids $\operatorname{Pyr}(K_3)$ in~(i); or
    \item a join $F_A * F_B$ of proper faces with $(\dim F_A, \dim F_B) \in \{(2, 1), (1, 2)\}$, which joins $\Delta_1$ with $\Delta_2$ or $\mathcal{C}^2$ and yields the twofold iterated pyramids $\Delta_1 * \Delta_2 \cong_{\mathrm{aff}} \Delta_4$ and $\Delta_1 * \mathcal{C}^2 \cong_{\mathrm{aff}} \operatorname{Pyr}(\operatorname{Pyr}(\mathcal{C}^2))$ already included in~(i).
\end{enumerate}
Every such polytope attains $\mathcal{W}(P) = 1$ by Lemma~\ref{lem:equality-inheritance} and Corollary~\ref{cor:deconstructibility-general}. Finally, the assertion for $4$-dimensional faces of general equality polytopes in $\R^d$ ($d \ge 5$) follows by downward induction on $d$ from Lemma~\ref{lem:equality-inheritance}.
\end{proof}

\begin{corollary}[Pairwise Combinatorial and Affine Inequivalence of the Thirteen $4$-Dimensional Types]
\label{cor:13-types-distinct}
The thirteen $4$-dimensional equality polytope types classified in Theorem~\ref{thm:dim4-general-classification} have pairwise distinct $f$-vectors $(f_0, f_1, f_2, f_3)$---indeed, already the pairs $(f_0, f_1)$ of vertex and edge counts are pairwise distinct---as recorded in Table~\ref{tab:13-types-fvectors}. Consequently, they are pairwise combinatorially non-isomorphic and pairwise affinely inequivalent.
\end{corollary}

\begin{table}[ht]
\centering
\footnotesize
\setlength{\tabcolsep}{6pt}
\begin{tabular}{@{}clccc@{}}
\toprule
\textbf{\#} & \textbf{Affine Type $P \subset \R^4$} & \textbf{Branch $m(P)$} & \textbf{$f$-Vector $(f_0, f_1, f_2, f_3)$} & \textbf{Flags $\Flags(P)$} \\
\midrule
1  & $\Delta_4 = \operatorname{Pyr}(\Delta_3)$ & $0$ & $(5,\, 10,\, 10,\, 5)$ & $120$ \\
2  & $\operatorname{Pyr}(\operatorname{Pyr}(\mathcal{C}^2))$ & $0$ & $(6,\, 13,\, 13,\, 6)$ & $160$ \\
3  & $\operatorname{Pyr}(\Delta_2 \times I)$ & $0$ & $(7,\, 15,\, 14,\, 6)$ & $180$ \\
4  & $\operatorname{Pyr}(\mathcal{O}^3)$ & $0$ & $(7,\, 18,\, 20,\, 9)$ & $240$ \\
5  & $\operatorname{Pyr}(\mathcal{C}^3)$ & $0$ & $(9,\, 20,\, 18,\, 7)$ & $240$ \\
\midrule
6  & $\Delta_3 \times I$ & $1$ & $(8,\, 16,\, 14,\, 6)$ & $192$ \\
7  & $\operatorname{Pyr}(\mathcal{C}^2) \times I$ & $1$ & $(10,\, 21,\, 18,\, 7)$ & $256$ \\
8  & $\Delta_2 \times \Delta_2$ & $2$ & $(9,\, 18,\, 15,\, 6)$ & $216$ \\
9  & $\Delta_2 \times \mathcal{C}^2 = \Delta_2 \times I^2$ & $2$ & $(12,\, 24,\, 19,\, 7)$ & $288$ \\
\midrule
10 & $\mathcal{O}^4$ & $3$ & $(8,\, 24,\, 32,\, 16)$ & $384$ \\
11 & $\mathcal{C}^3 \oplus I$ & $3$ & $(10,\, 28,\, 30,\, 12)$ & $384$ \\
12 & $\mathcal{O}^3 \times I$ & $3$ & $(12,\, 30,\, 28,\, 10)$ & $384$ \\
13 & $\mathcal{C}^4 = I^4$ & $3$ & $(16,\, 32,\, 24,\, 8)$ & $384$ \\
\bottomrule
\end{tabular}
\caption{Combinatorial invariants of the $13$ affine equivalence classes of $4$-dimensional equality polytopes in Winter's inequality~\eqref{eq:winter-main}, grouped by $m(P) = \min_F \dim F_{\min}(n_F) \in \{0, 1, 2, 3\}$ (with $I = [-1, 1]$).}
\label{tab:13-types-fvectors}
\end{table}

\begin{proof}
Any affine equivalence between two $4$-polytopes induces an isomorphism of their face lattices and therefore preserves their $f$-vectors $(f_0, f_1, f_2, f_3)$. For the five $4$-pyramids $P = \operatorname{Pyr}(K_3)$ in rows~1--5, the face counts are given in terms of the $f$-vector $(f_0(K_3), f_1(K_3), f_2(K_3))$ of the $3$-dimensional base $K_3$ by
\[
\begin{aligned}
f_0(P) &= f_0(K_3) + 1, &\qquad f_1(P) &= f_1(K_3) + f_0(K_3), \\
f_2(P) &= f_2(K_3) + f_1(K_3), &\qquad f_3(P) &= f_2(K_3) + 1,
\end{aligned}
\]
with $\Flags(P) = 5\,\Flags(K_3)$ by Corollary~\ref{cor:deconstructibility-general}(ii), applied to $f(\Delta_3) = (4, 6, 4)$, $f(\operatorname{Pyr}(\mathcal{C}^2)) = (5, 8, 5)$, $f(\Delta_2 \times I) = (6, 9, 5)$, $f(\mathcal{O}^3) = (6, 12, 8)$, and $f(\mathcal{C}^3) = (8, 12, 6)$. For the Cartesian products $A \times B$ in rows~6--9, 12, and~13, every $k$-face is a product of faces of the factors, so $f_k(A \times B) = \sum_{i+j=k} f_i(A)f_j(B)$ (with $f_{\dim A}(A) = f_{\dim B}(B) = 1$) and $\Flags(A \times B) = \binom{\dim A + \dim B}{\dim A}\Flags(A)\Flags(B)$ by Corollary~\ref{cor:deconstructibility-general}(i). Finally, for $\mathcal{O}^4$ (row~10) one has $f_k(\mathcal{O}^4) = 2^{k+1}\binom{4}{k+1}$ ($0 \le k \le 3$), while for $\mathcal{C}^3 \oplus I = (\mathcal{O}^3 \times I)^\circ$ (row~11) polar duality reverses the $f$-vector of $\mathcal{O}^3 \times I$: $f_k(\mathcal{C}^3 \oplus I) = f_{3-k}(\mathcal{O}^3 \times I)$. Inspection of Table~\ref{tab:13-types-fvectors} shows that the $13$ pairs $(f_0, f_1)$ are already pairwise distinct, so no two of the $13$ polytopes can be combinatorially or affinely equivalent.
\end{proof}

\section{Conclusions and Future Directions}
\label{sec:conclusions}

In this paper we have developed a self-contained, computer-free geometric and combinatorial rigidity framework for the equality cases of Winter's flag--volume inequality~\eqref{eq:winter-main} and its centrally symmetric specialization~\eqref{eq:winter-cs}. Rather than treating~\eqref{eq:winter-main} as an aggregate volume estimate, our approach exploits the exact flag-by-flag simplex covering $\bigcup_{\mathbf{u} \in \mathcal{U}(F)} D_{\mathbf{u}} Q_{\mathbf{u}} = \Delta_d$ (Lemma~\ref{lem:outer-facet}), evaluated at the canonical corners $e_k \in \Delta_d$ (Lemmas~\ref{lem:opposite-hyperplanes}--\ref{lem:flag-facet-incidence}) and across coordinate hyperplane sections, to establish three principal theorems:

\begin{enumerate}[label=(\arabic*)]
    \item \emph{Hereditary facet saturation in arbitrary dimension:} Intersecting the simplex covering of $\Delta_d$ with $\Pi_0 = \{x_d = 0\}$ proves that equality in~\eqref{eq:winter-main} is inherited by all facets---and hence inductively by all $k$-dimensional faces ($2 \le k \le d-1$)---in every dimension $d \ge 3$ (Lemma~\ref{lem:equality-inheritance}). Projecting the resulting opposite-support constraints onto $2$-faces resolves the planar case ($d=2$) and classifies every $2$-face of any $d$-dimensional equality polytope ($d \ge 2$) as a triangle or a parallelogram (Lemma~\ref{lem:subface-inheritance} and Theorems~\ref{thm:planar-equality} and~\ref{thm:2faces-general}).
    \item \emph{Complete characterization of equality zonotopes in $\R^d$:} Applying Edge-to-Opposite-Facet Rigidity (Lemma~\ref{lem:edge-opposite-facet}) to exposed generator edges shows that the pairwise non-collinear segment generators of any equality zonotope $Z \subset \R^d$ ($d \ge 2$) admit a biorthogonal system of facet normals, forcing $Z$ to be a parallelepiped (Theorem~\ref{thm:zonotopes-general})---the flag--volume counterpart to the Reisner and Gordon--Meyer--Reisner theorem for the Mahler volume \cite{Reisner1986,GordonMeyerReisner1988}.
    \item \emph{Unconditional $2$-level rigidity and complete classification in dimensions $d = 3$ and $d = 4$:} Combining height reduction with fiber collapse in $\R^3$ (Lemma~\ref{lem:height-reduction-3d}, Proposition~\ref{prop:three-level-fiber}, and Theorem~\ref{thm:2level-3d}), and combining the seven ridge-gluing configurations with four-dimensional subspace matching and normal-cone sign dichotomy in $\R^4$ (Lemma~\ref{lem:ridge-neighbor-4d}, Theorem~\ref{thm:gluing-classification-4d}, Proposition~\ref{prop:fiber-collapse-pair-4d}, Lemma~\ref{lem:normal-cone-sign-dichotomy}, and Theorem~\ref{thm:2level-4d}), we proved that every equality polytope in $\R^3$ and $\R^4$ is unconditionally $2$-level. Coupled with our geometric $3$-dimensional classification (Theorem~\ref{thm:geometric-2level-3d}) and our corner-functional summation obstruction on apex-type ridges in $\R^4$ (Proposition~\ref{prop:apex-ridge-sum-obstruction}, ruling out non-Hanner $2$-level polytopes such as $\Delta(2,5)$ in Corollary~\ref{cor:hypersimplex-exclusion} and $\Delta_2 \oplus \Delta_2$ in Theorem~\ref{thm:dim1-branch-4d}), this resolves Winter's equality conjecture completely in $\R^3$ ($2$ linear Hanner classes when $P = -P$ and $5$ affine Hanner face classes in general, Theorem~\ref{thm:dim3-classification}) and in $\R^4$ ($4$ linear Hanner classes when $P = -P$ and $13$ pairwise combinatorially non-isomorphic affine Hanner face classes in general, Theorems~\ref{thm:dim4-cs-classification} and~\ref{thm:dim4-general-classification} and Corollary~\ref{cor:13-types-distinct}).
\end{enumerate}

As direct consequences of this framework in higher dimensions, downward induction via Lemma~\ref{lem:equality-inheritance} restricts every $3$-dimensional face ($d \ge 4$) and every $4$-dimensional face ($d \ge 5$) of any equality polytope $P \subset \R^d$ to the $5$ three-dimensional and $13$ four-dimensional affine Hanner face types (Corollary~\ref{cor:3faces-general} and Theorem~\ref{thm:dim4-general-classification}). Independently, Edge-to-Opposite-Facet Rigidity rules out all type-$D_d$ root-system polytopes $\mathcal{Z}_d$ and their polars $\mathcal{Z}_d^\circ$ for every $d \ge 3$ (Corollary~\ref{cor:exclusion-root-polytopes}), while the exact multiplicativity of the Winter ratio $\mathcal{W}(P)$ under Cartesian products and centrally symmetric orthogonal free sums classifies all reducible centrally symmetric equality polytopes in $\R^d$ ($d \ge 5$) built from factors of dimension at most~$4$ (Corollary~\ref{cor:deconstructibility-general} and Theorem~\ref{thm:dim4-cs-classification}).

\medskip
The methods established here open four concrete directions for future research:

\begin{enumerate}[label=\textbf{(\roman*)}, leftmargin=2.1em, itemsep=0.35em]
    \item \textbf{Inductive $2$-level rigidity and classification in dimensions $d \ge 5$.}
    With Winter's equality conjecture resolved unconditionally up to $d=4$ and every $4$-face of an equality $d$-polytope ($d \ge 5$) restricted to the $13$ affine Hanner face classes, a natural objective is to extend the subspace-matching and normal-cone sign dichotomy mechanism (Proposition~\ref{prop:fiber-collapse-pair-4d} and Lemma~\ref{lem:normal-cone-sign-dichotomy}), together with higher-codimension corner-functional summation obstructions (Proposition~\ref{prop:apex-ridge-sum-obstruction}; compare \cite{Aprile2024,KupavskiiTsarev2026}), by induction to dimensions $d \ge 5$.

    \item \textbf{Unconditional, locally anti-blocking, and Hansen polytopes.}
    Sanyal and Winter \cite{Sanyal2025} recently established Kalai's $3^d$ conjecture for unconditional and locally anti-blocking polytopes, while Freij, Henze, Schmitt, and Ziegler \cite{Freij2013} investigated the flag conjecture for Hansen polytopes of split graphs (among which Hanner polytopes correspond to threshold graphs, i.e., graphs free of induced $P_4$, $C_4$, and $2K_2$). For $1$-unconditional or Hansen equality polytopes in $\R^d$ ($d \ge 5$), our low-dimensional face classifications (Theorem~\ref{thm:2faces-general}, Corollary~\ref{cor:3faces-general}, and Theorem~\ref{thm:dim4-general-classification}) and root-polytope exclusions (Corollary~\ref{cor:exclusion-root-polytopes}) impose strong local constraints. Developing a coordinate-section inheritance counterpart to Lemma~\ref{lem:equality-inheritance}, or translating Flag--Facet Intersection Rigidity (Lemma~\ref{lem:flag-facet-incidence}) directly into forbidden induced subgraph obstructions, is a promising route toward resolving Winter's equality conjecture across these combinatorial classes in all dimensions.

    \item \textbf{Quantitative stability of Winter's inequality.}
    Once the equality cases of an affine geometric inequality are classified, a central question is to establish quantitative stability bounds of Bianchi--B\"or\"oczky type. Because~\eqref{eq:global-to-flag-fubini} expresses $1 - \mathcal{W}(P)$ as the average over all $F \in \Flags(P)$ of the relative uncovered simplex volumes $1 - \vol_d\bigl(\bigcup_{\mathbf{u} \in \mathcal{U}(F)} D_{\mathbf{u}} Q_{\mathbf{u}}\bigr)/\vol_d(\Delta_d) \ge 0$, any polytope $P \subset \R^d$ satisfying $\mathcal{W}(P) \ge 1 - \varepsilon$ obeys the uniform per-flag deficit bound
    \[
    \vol_d\Bigl(\Delta_d \setminus \bigcup_{\mathbf{u} \in \mathcal{U}(F)} D_{\mathbf{u}} Q_{\mathbf{u}}\Bigr) \le \Flags(P)\,\varepsilon\,\vol_d(\Delta_d)
    \qquad \text{for \emph{every} flag } F \in \Flags(P).
    \]
    Converting the angular deficit in~\eqref{eq:angle-inequality} ($d=2$) and the functional cone separations in Proposition~\ref{prop:three-level-fiber}, Lemma~\ref{lem:normal-cone-sign-dichotomy}, and Proposition~\ref{prop:apex-ridge-sum-obstruction} ($d=3,4$) into quantitative lower bounds on this uncovered volume for a single violating flag would yield explicit Banach--Mazur stability estimates to the class of Hanner faces (at fixed combinatorial complexity, and potentially uniformly in $\Flags(P)$ via averaging).

    \item \textbf{Higher-order asymptotics in Funk and Hilbert geometries.}
    The centrally symmetric flag--volume bound~\eqref{eq:winter-cs} was motivated in part by the work of Faifman, Vernicos, and Walsh \cite{Faifman2025} on the asymptotic volume growth of metric balls in Funk and Hilbert geometries inside a convex polytope $P \subset \R^d$, whose leading asymptotic coefficient is governed by $\Flags(P)$. Exploring how the radial chamber-saturation identity $\lambda_{\mathbf{u}}(y) \equiv 1$ of Lemma~\ref{lem:outer-facet} interacts with subleading terms in the Funk volume expansion offers an intriguing bridge between affine convex geometry and Finsler geometry.
\end{enumerate}

\section*{Acknowledgments}
\addcontentsline{toc}{section}{Acknowledgments}

The author is deeply grateful to his wife Ver\'onica and to his children Daniel, Rebeca, and Danna for their incomparable love, patience, and constant support throughout the preparation of this manuscript.

\section*{Declarations}
\addcontentsline{toc}{section}{Declarations}

During the editing and preparation of this manuscript, the author used Gemini as an AI assistant for editorial refinement, \LaTeX{} formatting and layout checks, and exploratory verification assistance. All mathematical definitions, statements, proofs, and conclusions were independently reviewed by the author, who takes sole responsibility for the content of the paper.

\end{document}